\documentclass[11pt,a4paper]{amsart}
\usepackage[margin=3cm]{geometry}
\usepackage{amsmath,amssymb,amsthm,mathtools}
\usepackage{enumitem}
\usepackage{xcolor}
\usepackage{tikz}
\usetikzlibrary{arrows.meta}
\usepackage{pgfplots}
\pgfplotsset{compat=1.16}
\usepackage{float}
\usepackage[colorlinks,linkcolor=blue,citecolor=blue,urlcolor=blue]{hyperref}
\allowdisplaybreaks[1]

\newtheorem{theorem}{Theorem}[section]
\newtheorem{lemma}[theorem]{Lemma}
\newtheorem{proposition}[theorem]{Proposition}
\newtheorem{corollary}[theorem]{Corollary}
\theoremstyle{definition}
\newtheorem{definition}[theorem]{Definition}

\theoremstyle{remark}
\newtheorem{remark}[theorem]{Remark}
\newtheorem{example}[theorem]{Example}
\numberwithin{equation}{section}
\newcommand{\E}{\mathbb E}
\newcommand{\PP}{\mathbb P}
\newcommand{\QQ}{\mathbb Q}
\newcommand{\R}{\mathbb R}
\newcommand{\N}{\mathbb N}
\newcommand{\dd}{\,\mathrm d}
\newcommand{\one}{\mathbf 1}
\newcommand{\Law}{\operatorname{Law}}
\newcommand{\Var}{\operatorname{Var}}
\newcommand{\Leb}{\operatorname{Leb}}
\newcommand{\y}{\mathsf y}
\newcommand{\m}{\mathsf m}
\newcommand{\cN}{\mathcal N}
\newcommand{\cF}{\mathcal F}
\newcommand{\cG}{\mathcal G}
\newcommand{\cW}{\mathcal W}
\newcommand{\cE}{\mathcal E}
\newcommand{\PU}{\mathrm{PU}}
\newcommand{\cflat}{c_\flat}
\newcommand{\xt}{\tilde x}
\newcommand{\xh}{\hat x}

\newcommand{\etan}{\eta_n}
\newcommand{\yzero}{\y_0}
\newcommand{\cQ}{c_{\rm Q}}
\newcommand{\cL}{c_\alpha}
\newcommand{\cS}{c_S}
\newcommand{\Mkappa}{M_\kappa}
\newcommand{\Aone}{\mathsf A_1}
\newcommand{\Bone}{\mathsf B_1}
\newcommand{\betastar}{\beta_*}
\newcommand{\Phisharp}{\Phi_\sharp}
\newcommand{\Aflat}{A_\flat}
\newcommand{\pflat}{p_\flat}
\newcommand{\lflat}{\lambda_\flat}
\newcommand{\thr}{\psi_{\y}}
\DeclareRobustCommand{\Pone}{\hyperref[def:family_P1]{(P1)}}
\DeclareRobustCommand{\Ponef}{\hyperref[def:family_P1flat]{(P1$^\flat$)}}
\DeclareRobustCommand{\Ptwo}{\hyperref[def:family_P2]{(P2)}}

\DeclareRobustCommand{\Qone}{\hyperref[thm:Q1]{(Q1)}}
\DeclareRobustCommand{\Mone}{\hyperref[cor:M1pulse]{(M1)}}
\DeclareRobustCommand{\MPb}{\hyperref[thm:MP]{(MP)}}

\title[When does pathwise uniqueness fail for Volterra equations?]{When does pathwise uniqueness fail for stochastic Volterra equations? A kernel criterion and the Mytnik--Salisbury threshold}
\author{Florian Huber}
\address{Lausanne, Switzerland}
\email{dr.huber.florian@gmail.com}
\email{fhuber@univie.ac.at}
\date{Draft, \today}

\begin{document}

\begin{abstract}

We consider the stochastic Volterra equation
\[
X_t=x_0+\int_0^tk(t-s)\,\mathfrak b(X_s)\dd s+\nu\int_0^tk(t-s)\,(X_s^+)^\xi\dd B_s
\]
with a completely monotone kernel $k$ that is singular at $0$, an exponent $\xi\in[\frac12,1)$, and a Lipschitz drift $\mathfrak b$ with $\mathfrak b(0)\ge0$. We give a criterion on the kernel under which pathwise uniqueness fails among nonnegative continuous solutions. If $k$ satisfies a two-sided O-regular-variation bound at $0$ and
\[
\int_0^1t^{-1/2}K(t)^{-\xi}\dd t<\infty,\qquad K(t)=\int_0^tk(s)\dd s ,
\]
then for zero initial value and small drift there are two solutions on one Brownian motion that differ with positive probability. For $k(t)=t^{-\alpha}$, $\alpha\in(0,\frac12)$, the criterion holds if and only if $\xi<\frac1{2(1-\alpha)}$, and scaling removes the smallness: pathwise uniqueness fails for every such drift and every initial value with $(x_0,\mathfrak b(0))\ne(0,0)$. For $x_0>0$ the proof is by contradiction: pathwise uniqueness would imply large conditional means, while a Girsanov change of measure keeps a solution in a low tube where they are small. So the H\"older exponent $\frac1{2(1-\alpha)}$ of the pathwise uniqueness theorem of Mytnik and Salisbury cannot be lowered. For linear drifts, Xiong and Zheng (arXiv:2612.05782) obtained this independently by a different method. For kernels with spectral density $x^{\alpha-1}\log(e+x)^\gamma$ and $\gamma>2(1-\alpha)$ the criterion holds at $\xi=\frac1{2(1-\alpha)}$, so pathwise uniqueness can fail at the Mytnik--Salisbury exponent itself. The two solutions are joint limits of two copies of a finite-dimensional Markovian scheme in which the drift at $0$ is replaced by Poisson immigration. The copies have independent immigration and are driven by the same Brownian motion. Their separation follows from a lower bound on the conditional variance of the scheme given the noise, which we prove by a marked Paley--Zygmund argument. The integral criterion is the condition under which both estimates on the marked immigrants are finite. We show that no choice of marks of this type goes beyond it.

\end{abstract}

\maketitle
\tableofcontents

\section{Introduction}\label{sec:intro}

\subsection{The problem}
Let $\alpha\in(0,\frac12)$, $k(t):=t^{-\alpha}$ for $t>0$, and $K(t):=\int_0^tk(s)\dd s=\frac{t^{1-\alpha}}{1-\alpha}$. For $\xi\in[\frac12,1)$ write $\sigma(x):=(x^+)^\xi$. We study the stochastic Volterra equation
\begin{equation}\label{eq:general}
X_t=x_0+\int_0^tk(t-s)\big(b-\lambda X_s\big)\dd s+\nu\int_0^tk(t-s)\,\sigma(X_s)\dd B_s,\qquad t\ge0,
\end{equation}
with $x_0,b\ge0$, $\lambda\in\R$ and $\nu>0$. For $\lambda>0$ the term $-\lambda X$ is a mean reversion, for $\lambda<0$ a linear growth. Most of the paper treats the case $x_0=\lambda=0$,
\begin{equation}\label{eq:main}
X_t=b\,K(t)+\nu\int_0^tk(t-s)\,\sigma(X_s)\dd B_s,\qquad t\ge0 ,
\end{equation}
with $b,\nu>0$. The question is pathwise uniqueness: do two nonnegative continuous solutions driven by the same Brownian motion on the same filtered probability space coincide almost surely? Together with weak existence, pathwise uniqueness turns weak solutions into strong ones (Yamada--Watanabe, in the general form of Kurtz \cite{Kur}).

For Markovian equations ($\alpha=0$) the Yamada--Watanabe theorem \cite{YW} gives pathwise uniqueness for every $\frac12$-H\"older diffusion coefficient. For the Volterra equation with kernel $t^{-\alpha}$, Mytnik and Salisbury \cite[Thm.~1.1]{MS} proved pathwise uniqueness for every bounded continuous drift density, every initial value and every $\sigma$ that is H\"older continuous of order $\gamma>\frac1{2(1-\alpha)}$. Pr\"omel and Scheffels \cite[Thm.~2.3]{PS} proved pathwise uniqueness among $L^p$-solutions, $p>3+\frac{6\alpha}{1-2\alpha}$, for the same H\"older range and a class of drifts depending on the solution. Mytnik and Salisbury remark that the comparison with $\alpha=0$ suggests that their exponent is close to optimal, but that they had not succeeded in constructing a counterexample below it. We show that the exponent is optimal. Xiong and Zheng \cite{XZ26} obtained this independently by a different method (Remark~\ref{rem:XZ}). The main new results of this paper concern other kernels. For completely monotone kernels with an O-regular-variation bound we give an integral criterion for non-uniqueness (Theorem~\ref{thm:general}). For logarithmically enhanced kernels this criterion shows that pathwise uniqueness can fail at the exponent $\frac1{2(1-\alpha)}$ itself (Corollary~\ref{cor:log}). We also give an immigration criterion for non-uniqueness and its converse above the threshold (Theorem~\ref{thm:seedcrit} and Corollary~\ref{cor:above}). Throughout we write
\[
\xi_*:=\frac1{2(1-\alpha)}\in(\tfrac12,1),\qquad H:=\tfrac12-\alpha .
\]

\subsection{Main results}

\begin{theorem}\label{thm:main}
Let $\alpha\in(0,\frac12)$, $\xi\in[\frac12,\xi_*)$ and $b,\nu>0$. On some filtered probability space carrying a Brownian motion $B$ there are two nonnegative continuous solutions $X,X'$ of \eqref{eq:main} with $\PP(X\ne X')>0$. So pathwise uniqueness fails for \eqref{eq:main}, among nonnegative continuous solutions and a fortiori among all continuous solutions.
\end{theorem}

Solutions are defined in Definition~\ref{def:sol}. The two solutions are constructed explicitly. For small $b$ they are a joint limit of two copies of an approximating scheme with independent immigration, driven by the same Brownian motion (Theorem~\ref{thm:coupling}), and the scaling of Lemma~\ref{lem:scal} gives all $b,\nu>0$.

\begin{corollary}\label{cor:sharp}
For $k=t^{-\alpha}$ the H\"older exponent $\xi_*$ of \cite[Thm.~1.1]{MS} cannot be lowered: for every $\xi\in[\frac12,\xi_*)$ there is a $\xi$-H\"older function $\sigma$ (namely $(x^+)^\xi$), a constant drift density and an initial value ($0$) for which pathwise uniqueness fails.
\end{corollary}

Section~\ref{sec:nonzero} extends Theorem~\ref{thm:main} to every initial value and to linear drift of either sign.

\begin{theorem}[Theorems~\ref{thm:mr} and~\ref{thm:N}]\label{thm:intro-general}
Let $\alpha\in(0,\frac12)$, $\xi\in[\frac12,\xi_*)$, $\nu>0$, $\lambda\in\R$ and $x_0,b\ge0$ with $(x_0,b)\ne(0,0)$. Then pathwise uniqueness fails for \eqref{eq:general} among nonnegative continuous solutions.
\end{theorem}

\noindent For $x_0=0$ the two solutions are again constructed (Theorem~\ref{thm:mr}). For $x_0>0$ the proof is by contradiction and has two parts. If pathwise uniqueness held, the conditional mean $\E[X_{t+s}\,|\,\cF_t]$ would be at least $c\,s^{H/(1-\xi)}$ for small $s>0$, with $c>0$ depending only on $(\alpha,\xi)$ (Corollary~\ref{cor:A}). This uses the immigrant estimates of Sections~\ref{sec:seeds}--\ref{sec:MP} on a time window and no restart of the equation. On the other hand, a Girsanov change of measure in the region $\{X>0\}$, where $\sigma$ is nondegenerate, holds every solution in a low tube with positive probability (Proposition~\ref{prop:B}), and in the tube the conditional mean is smaller than $c\,s^{H/(1-\xi)}$. Neither part uses an atom at $0$, uniqueness in law, or the hitting of $0$.

The proofs use the linear drift mainly through comparison, through the bounds between drifts $-\lambda^+x$ and $\lambda^-x$, and through scaling. Section~\ref{sec:drift} therefore treats a class of nonlinear drifts. A \emph{drift} (Definition~\ref{def:drift}) is a Lipschitz function $\mathfrak b:[0,\infty)\to\R$ with $\mathfrak b(0)\ge0$. The class includes the linear drifts $b-\lambda x$. The proofs use only two constants $\lambda^\pm_{\mathfrak b}\ge0$ with $\mathfrak b(x)-\mathfrak b(y)\le\lambda^-_{\mathfrak b}(x-y)$ for $x\ge y\ge0$ and $\mathfrak b(x)\ge\mathfrak b(0)-\lambda^+_{\mathfrak b}x$ for $x\ge0$. The results therefore extend to continuous drifts for which such constants exist (Remark~\ref{rem:drift}).

\begin{theorem}[Theorem~\ref{thm:drift}]\label{thm:intro-drift}
Let $\alpha\in(0,\frac12)$, $\xi\in[\frac12,\xi_*)$, $\nu>0$, let $\mathfrak b$ be a drift, and let $x_0\ge0$ with $(x_0,\mathfrak b(0))\ne(0,0)$. Then pathwise uniqueness fails among nonnegative continuous solutions of
\[
X_t=x_0+\int_0^tk(t-s)\,\mathfrak b(X_s)\dd s+\nu\int_0^tk(t-s)\,\sigma(X_s)\dd B_s .
\]
\end{theorem}

For $\xi=\frac12$, Theorem~\ref{thm:main} is the non-uniqueness of rough CIR \cite{CIR}. For the rough Heston variance equation ($\xi=\frac12$, $x_0>0$, $b>0$ and mean reversion $\lambda>0$), Neuman \cite{Neu26} obtained pathwise non-uniqueness independently and at the same time as \cite{CIR}. His proof is formalised in the Lean~4 proof assistant. The present paper gives a self-contained proof for all $\xi\in[\frac12,\xi_*)$ that uses neither the affine structure of the square root nor the atom of rough CIR at $0$.

\begin{remark}[Related work]\label{rem:XZ}
This paper was announced in \cite[Sec.~1]{CIR}. While it was being completed, Xiong and Zheng \cite{XZ26} posted a proof of pathwise non-uniqueness for \eqref{eq:general} with the kernel $t^{-\alpha}/\Gamma(1-\alpha)$, for every H\"older exponent in $(0,\xi_*)$, every $x_0,b\ge0$ with $x_0+b>0$ and every linear drift $\beta X$ with $\beta\in\R$ \cite[Thm.~1.1]{XZ26}. For this kernel their theorem overlaps with Theorems~\ref{thm:main} and~\ref{thm:intro-general}. It does not cover the nonlinear drifts of Theorem~\ref{thm:intro-drift}. The two proofs were obtained independently and are different. In the present paper both solutions are limits of two copies of one finite-dimensional Markovian scheme, and the separation comes from a marked Paley--Zygmund argument. The same construction also gives the results for completely monotone kernels in Section~\ref{sec:general}, including kernels for which pathwise uniqueness fails at the exponent $\xi_*$ itself (Corollary~\ref{cor:log}), and the immigration criterion of Theorem~\ref{thm:immcrit}.
\end{remark}

\subsection{Results beyond the kernel $t^{-\alpha}$}
\begin{itemize}
\item \emph{General kernels} (Theorem~\ref{thm:general}). For completely monotone $k$ with $k(0+)=\infty$ and a two-sided O-regular-variation bound \eqref{eq:K2} with indices in $(0,\frac12)$, pathwise uniqueness fails for $\sigma=(x^+)^\xi$ and small drift whenever $\int_0^1t^{-1/2}K(t)^{-\xi}\dd t<\infty$. For $k=t^{-\alpha}$ this condition is equivalent to $\xi<\xi_*$. For the logarithmically enhanced kernel $k\asymp t^{-\alpha}\log(e+1/t)^\gamma$ of Corollary~\ref{cor:log}, with $\gamma>2(1-\alpha)$, it includes the exponent $\xi_*$ itself.
\item \emph{General drifts} (Theorems~\ref{thm:drift} and~\ref{thm:generaldrift}). Theorem~\ref{thm:intro-drift} replaces the linear drift by the class of Definition~\ref{def:drift}, for all data. For completely monotone kernels with (RV) and ($\Theta_\xi$), pathwise uniqueness fails for zero initial value and every drift of the class with $0<\mathfrak b(0)\le b_0\nu^{1/(1-\xi)}$ and $\bar\lambda_{\mathfrak b}\le\lambda_0$ (Theorem~\ref{thm:generaldrift}). Xiong and Zheng \cite{XZ26} treat the linear drift $\beta X$. On the uniqueness side, \cite{PS} allow drifts that depend on the solution, above the threshold.
\item \emph{The endpoint} (Proposition~\ref{prop:obstruction}). At $\xi=\xi_*$ the two estimates on which the proof rests cannot both stay bounded, for any choice of marks of the type used. We conjecture that pathwise uniqueness holds at the endpoint (Section~\ref{sec:discussion}).
\item \emph{An immigration criterion} (Theorem~\ref{thm:seedcrit}). Non-uniqueness follows for small drift as soon as the counting functional $H_n$ of single immigrants does not tend to $0$ in probability. Conversely, above the threshold, \cite[Thm.~1.1]{MS} implies that $H_n\to0$ in probability although $\E H_n$ stays bounded below (Corollary~\ref{cor:above}).
\end{itemize}

\subsection{Strategy}\label{subsec:strategy}
\begin{figure}[t]
\centering
\begin{tikzpicture}[x=1cm,y=1cm,
  box/.style={draw,rounded corners=2pt,align=center,font=\footnotesize,inner sep=3pt,text width=4.1cm,minimum height=1.05cm},
  main/.style={box,fill=blue!7},
  ext/.style={box,fill=green!8},
  arr/.style={-{Stealth[length=2mm]},semithick}]
\node[box]  (mk)  at (0,0)     {\S\ref{sec:markov}: Markovian approximations\\ $k_n\le k$, $k_n\to k$ (Lemma~\ref{lem:famB})};
\node[box]  (ps)  at (5.1,0)   {\S\ref{sec:poisson}: Poisson immigration,\\ two copies $V^n,V'^n$ on one $B$\\ (convergence: App.~\ref{app:conv})};
\node[box]  (lb)  at (10.2,0)  {Cor.~\ref{cor:lb}, Lemma~\ref{lem:twocopies}:\\ $\tfrac12\E(V^n_T-V'^n_T)^2\ge b\,\E[p^2G^\varsigma_n]$};
\node[box]  (si)  at (0,-1.85) {\S\ref{sec:seeds}: single immigrants\\ mass tail, forward curve,\\ pulses below point immigrants};
\node[box]  (q1)  at (0,-3.7)  {\S\ref{sec:Q1}: first moment (Q1)\\ $\PP(\xt^{n,s}_T>\y)\ge c_{\rm Q}\varepsilon_n$};
\node[box]  (m1)  at (0,-5.55) {\S\ref{sec:mark}: cost of the mark (M1)\\ needs $\kappa>\kappa_-$};
\node[box]  (mp)  at (0,-7.4)  {\S\ref{sec:MP}: marked pair integral (MP)\\ needs $\kappa<\kappa_+$};
\node[box,fill=gray!10] (pz) at (5.1,-5.55) {\S\ref{subsec:PZ}: marked Paley--Zygmund\\ $\PP(H_n\ge c_H)\ge p_0$\\ (Lemma~\ref{lem:Hmacro})};
\node[main] (vl)  at (10.2,-1.85) {Prop.~\ref{prop:varlb}: for small $b$,\\ $\E(V^n_T-V'^n_T)^2\ge c\,b$};
\node[main] (cp)  at (10.2,-3.7)  {Thm.~\ref{thm:coupling}: two solutions\\ on one $B$; scaling gives\\ Theorem~\ref{thm:main}};
\node[ext]  (nz)  at (10.2,-5.55) {\S\ref{sec:nonzero}: mean reversion;\\ $x_0>0$ (window immigration\\ and Girsanov tube)};
\node[ext]  (gk)  at (5.1,-7.4)   {\S\ref{sec:general}: general kernels;\\ \S\ref{sec:endpoint}: endpoint, criterion};
\draw[arr] (mk)--(ps); \draw[arr] (ps)--(lb);
\draw[arr] (mk)--(si); \draw[arr] (si)--(q1);
\draw[arr] (si.east)--++(0.5,0)|-(m1.east);
\draw[arr] (q1)--(pz.north west); \draw[arr] (m1)--(pz); \draw[arr] (mp)--(pz.south west);
\draw[arr] (lb)--(vl); \draw[arr] (vl)--(cp);
\draw[arr] (pz)--(vl.south west);
\draw[arr] (pz)--(nz);
\draw[arr] (pz)--(gk);
\end{tikzpicture}
\caption{Structure of the proof. The upper row and the right column construct the two solutions. The left column contains the estimates for single immigrants, which enter through the marked Paley--Zygmund lemma. The lower row lists the extensions.}\label{fig:map}
\end{figure}
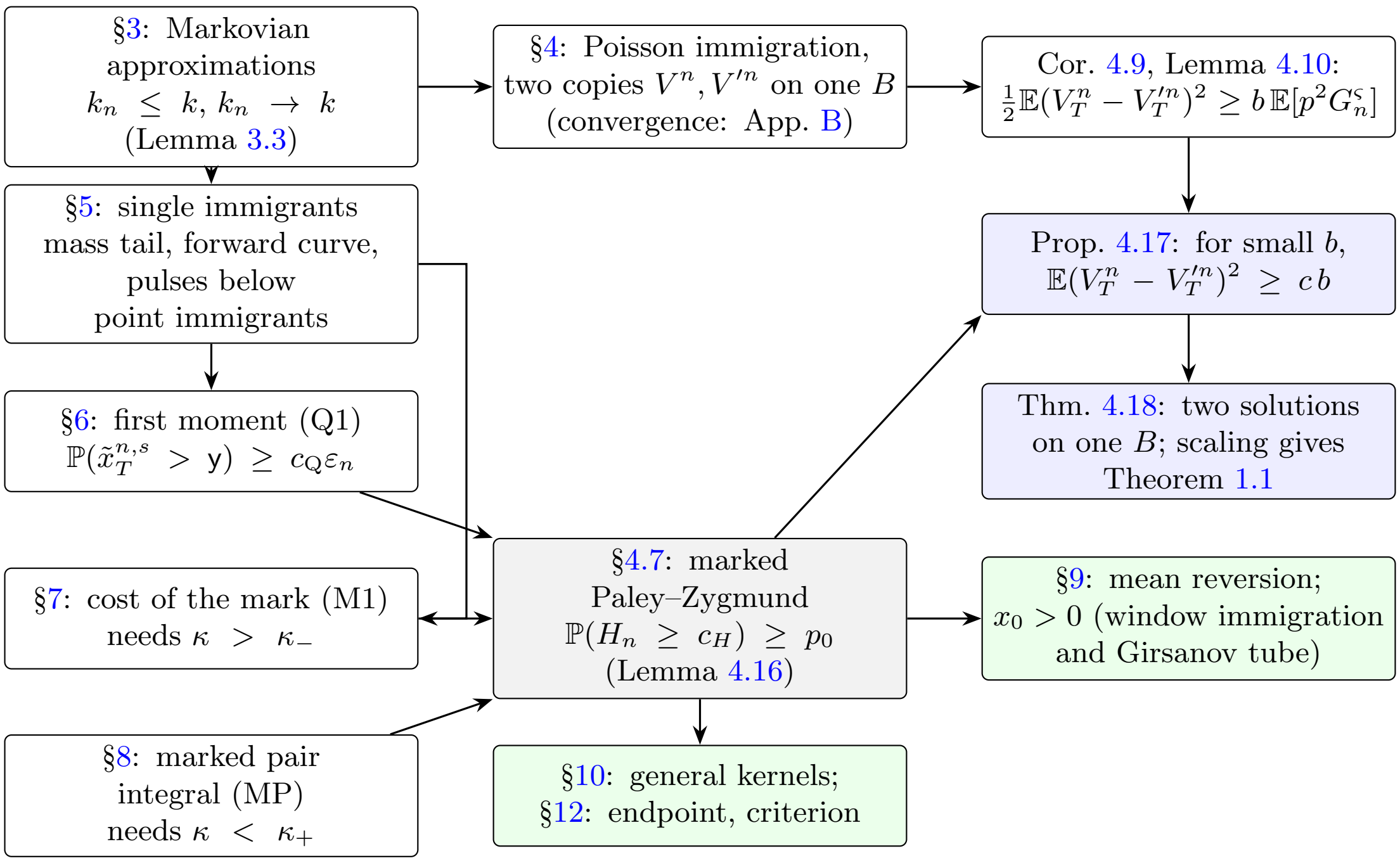

This subsection outlines the proof of Theorem~\ref{thm:main}. Figure~\ref{fig:map} shows how the steps fit together. The steps refer to objects that are defined later.

By scaling (Lemma~\ref{lem:scal}) it suffices to take $\nu=1$ and $b$ small. We approximate $k$ from below by finite sums of exponentials $k_n=\sum_jc_{n,j}e^{-\lambda_{n,j}t}$ with $k_n\le k$ and $k_n\to k$, and two further properties (Definition~\ref{def:family}). An explicit family is constructed in Lemma~\ref{lem:famB}. The idea of representing a Volterra process through a Markov process in more variables goes back to Carmona and Coutin \cite{CC98}, and finite-dimensional approximations of this type are classical for rough volatility \cite{AJE19}. For a finite exponential sum the equation is a finite-dimensional system, and it can be written as a one-dimensional equation with a drift that depends on the past through a nonnegative memory function (Lemmas~\ref{lem:kid} and~\ref{lem:drift}). This gives comparison, strong solutions and explicit forward curves (Section~\ref{sec:markov}). The cutoff time $\eta_n:=k_n(0)^{-1/\alpha}$ is the time scale below which $k_n$ no longer resembles $t^{-\alpha}$. The immigrant mass is $\varepsilon_n:=\eta_n$ and the pulse width is $w_n:=\eta_n^2$.

\emph{Step 1 (Poisson immigration and the conditional variance; Section~\ref{sec:poisson}).} The drift $b\,K=k*b$ is replaced by $k_n*\vartheta$, where $\vartheta$ is a sum of pulses of mass $\varepsilon_n$ and width $w_n$ placed at the points of a Poisson process $\Pi_n$ of intensity $(b/\varepsilon_n)\dd s$, independent of $B$. Let $V^n$ and $V'^n$ be the solutions driven by the same $B$ with two independent Poisson processes $\Pi_n$, $\Pi'_n$. Given $B$, the values $V^n_T$ and $V'^n_T$ are conditionally independent with the same law, so
\[
\E\big(V^n_T-V'^n_T\big)^2=2\,\E\Var\big(V^n_T\,\big|\,B\big)
\]
(Lemma~\ref{lem:twocopies}). Whether the two copies separate is therefore decided by the conditional variance given the noise. If it stays bounded below, every joint limit point of $(V^n,V'^n,B)$ consists of two different solutions on one Brownian motion (Theorem~\ref{thm:coupling}). A first-chaos (Mecke) lower bound for Poisson functionals, combined with monotonicity of the solution in the input, gives
\[
\Var\big(V^n_T\,\big|\,B\big)\ \ge\ b\,p^2\,G^\varsigma_n ,
\]
where $p$ is the conditional probability of $\{V^n_T\le\varsigma\}$ given $B$, and $G^\varsigma_n$ is a functional of $B$ alone built from the lone immigrants $\xt^{n,s}$, the solutions with a single pulse at time $s$ (Corollary~\ref{cor:lb}). Heuristically, on the event that the solution is small, each immigrant acts as if it were alone, and the variance of the Poisson count of the immigrants that survive is of the order of its mean. For small $b$ the probability $p$ is close to $1$, and $G^\varsigma_n$ dominates the counting functional
\[
H_n:=\frac{\y^2}{\varepsilon_n}\Leb\{s\in[0,T/2]:\xt^{n,s}_T>\y\}.
\]
So it suffices to show that $H_n$ is of order one with probability bounded below, uniformly in $n$.

\emph{Step 2 (the first moment (Q1); Section~\ref{sec:Q1}).} A lone immigrant exceeds a fixed level $\y\le\y_1$ at time $T$ with probability at least $c_{\rm Q}\varepsilon_n$, uniformly in $n$ (Proposition~\ref{prop:Q1}). So $\E H_n$ stays bounded away from $0$. The proof uses no affine structure. The mass $\int_s^{s+t}\xt^{n,s}_r\dd r$ of an immigrant has a tail bound $\PP(\,\cdot\ge u)\le c_S\varepsilon_nu^{-\xi}t^{\xi-\frac12}$ with a constant that does not depend on the kernel (Lemma~\ref{lem:tail}), so the mean mass is not carried by small masses. The forward curve (Lemma~\ref{lem:fwd}) then releases the accumulated mass into the value at time $T$, with weights that converge to the resolvent of the first kind $L(t)=c_\alpha t^{\alpha-1}$ of $t^{-\alpha}$ and therefore stay bounded below.

\emph{Step 3 (marked Paley--Zygmund; Section~\ref{subsec:PZ}).} We do not know whether the plain second moment of $H_n$ is bounded uniformly in $n$ (heuristically it diverges), so the Paley--Zygmund inequality is not applied to $H_n$ directly. Instead, each immigrant carries a mark $E_s$, and $H_n$ is split into a marked part, controlled in $L^2$ by the pair integral over marked immigrants, and an unmarked part, controlled in $L^1$ by the one-immigrant cost $\beta_n$ of the mark (Lemma~\ref{lem:markPZ}, Remarks~\ref{rem:markexample} and~\ref{rem:marking}).

\emph{Step 4 (the cost of the mark (M1); Section~\ref{sec:mark}).} The mark requires the mass of the point immigrant of mass $2\varepsilon_n$ born at $s$ to exceed $u\ell^\kappa$ at every dyadic lag $\ell\in[\eta_n,T/4]$. An immigrant whose mass up to the lag $\ell$ is below $\m$ carries at most a constant times $\varepsilon_n\m^{1-\xi}\ell^{\xi+\alpha-\frac32}$ of mean at time $T$ (Theorem~\ref{thm:M1}). Summed over the lags, the cost is at most $\mathsf B_\xi u^{1-\xi}$ (Corollary~\ref{cor:M1pulse}). This needs
\[
\kappa>\kappa_-:=\frac{\frac32-\xi-\alpha}{1-\xi}.
\]

\emph{Step 5 (the marked pair integral (MP); Section~\ref{sec:MP}).} If the older immigrant of a pair (born at $s$) is marked, its mass on $[s,s']$ is at least $\m(s'-s)$. This event is decided at the birth time $s'$ of the newer immigrant, and by the tail bound of Step~2 it has probability $O(\varepsilon_n\m^{-\xi}(s'-s)^{\xi-\frac12})$. The newer immigrant is a functional of the Brownian increments after $s'$, hence independent of that event. So a marked pair costs at most the product of two one-immigrant probabilities, and the marked pair integral is bounded if
\[
\kappa<\kappa_+:=1+\frac1{2\xi}
\]
(Theorem~\ref{thm:MP}). The window $(\kappa_-,\kappa_+)$ is nonempty if and only if $\xi<\xi_*$ (Lemma~\ref{lem:window}). Section~\ref{subsec:coupling} assembles the steps.

\paragraph{Consistency with the Markovian case.} For $\alpha=0$ the equation is Markovian and pathwise unique for $\xi\ge\frac12$ \cite{YW}, so the argument must fail there. At $\alpha=0$ one has $\xi_*=\frac12$, and the window $(\kappa_-,\kappa_+)$ is empty for every $\xi\ge\frac12$. Steps~1 and~2 do not use $\xi<\xi_*$. The argument breaks only at Steps~4--5. The same happens at $\xi=\xi_*$ for $\alpha>0$, and Proposition~\ref{prop:obstruction} shows that no choice of levels at the dyadic lags repairs this.

\emph{Nonzero data and mean reversion (Section~\ref{sec:nonzero}).} With mean reversion and $x_0=0$, the comparison principle shows that the term $-\lambda X$ only lowers the immigrants, by an amount that is small for small $\lambda$, and scaling reaches every $\lambda$. A growth term ($\lambda<0$) only raises the immigrants. This helps the lower bounds and changes the moment bounds by constants. For $x_0>0$ the two parts are described after Theorem~\ref{thm:intro-general}. The first part runs the immigration scheme on a window $[t,t+1)$ only, so that the initial value enters as part of a deterministic input that is not modified.

\subsection{Organisation}
Section~\ref{sec:setting} fixes the notion of solution and the scaling lemma. Section~\ref{sec:markov} treats finite exponential sums: the kernel family, the memory function, the drift form, comparison, well-posedness and stability. Section~\ref{sec:poisson} contains the reduction: the Poisson-immigration solutions, the conditional lower bound for the variance, the two copies, the marked Paley--Zygmund lemma, and the proof of Theorem~\ref{thm:main} given three inputs on single immigrants, the first moment (Q1), the cost of the mark (M1) and the marked pair bound (MP). Section~\ref{sec:seeds} collects the estimates for single immigrants, and Sections~\ref{sec:Q1}, \ref{sec:mark} and~\ref{sec:MP} prove (Q1), (M1) and (MP). Section~\ref{sec:nonzero} treats mean reversion and nonzero initial values, Section~\ref{sec:general} general kernels, Section~\ref{sec:drift} general drifts, and Section~\ref{sec:endpoint} the endpoint and the immigration criterion. Section~\ref{sec:discussion} discusses open problems. Appendix~\ref{app:general} collects general estimates for Volterra equations: a singular Gr\"onwall inequality, kernel increments, a priori moments and a closedness theorem for several equations on one Brownian motion. Appendix~\ref{app:conv} applies them to the convergence of the Poisson-immigration solutions.

\subsection{Related work}
For Markovian equations the threshold $\frac12$ of \cite{YW} is sharp, by Girsanov's classical example \cite{Gir} of non-uniqueness for $\dd X=|X|^\gamma\dd B$, $X_0=0$, $\gamma<\frac12$. For the stochastic heat equation driven by space-time white noise, Mytnik and Perkins \cite{MP11} proved pathwise uniqueness for H\"older exponents $\gamma>\frac34$. Mueller, Mytnik and Perkins \cite{MMP14} constructed, for $\sigma(u)=|u|^\gamma$ with $\gamma<\frac34$ and zero initial condition, a nonzero solution, so that uniqueness in law and pathwise uniqueness both fail. For nonnegative solutions with an immigration term, Burdzy, Mueller and Perkins \cite{BMP10} proved non-uniqueness for $\gamma<\frac12$, and Chen \cite{Chen15} for the SPDEs of some super-Brownian motions with immigration. Our setting is analogous to that of \cite{BMP10}: a positive drift, nonnegative solutions, and two solutions driven by the same noise. Mytnik and Salisbury point to the methods of \cite{BMP10,MMP14} for the Volterra problem. The method differs: \cite{BMP10} build the two solutions from alternating excursions, whereas we use two independent Poisson immigration processes and a conditional-variance bound, and we do not use that solutions spend time at $0$. Uniqueness in law is not addressed here. For $\xi=\frac12$, $x_0>0$ and a nonnegative bounded continuous drift density, Mytnik and Salisbury \cite[Thm.~1.2]{MS} prove uniqueness of nonnegative weak solutions. Their result does not cover $x_0=0$. For $\xi=\frac12$ (rough Cox--Ingersoll--Ross) the result is proved in \cite{CIR} and, for the rough Heston variance, in \cite{Neu26}. The argument in \cite{CIR} uses a proof by contradiction based on the affine structure, and the coupling used here.

\section{Setting and scaling}\label{sec:setting}

\subsection{Notation}
Throughout, $\alpha\in(0,\frac12)$ and $\xi\in[\frac12,1)$ are fixed, $\sigma(x)=(x^+)^\xi$, $k(t)=t^{-\alpha}$, $K(t)=t^{1-\alpha}/(1-\alpha)$, $H:=\frac12-\alpha$ (so $2H=1-2\alpha\in(0,1)$), and $Q_R:=\int_0^Rk^2(s)\dd s=R^{2H}/(2H)$. We also set
\begin{equation*}
\xi_*=\frac1{2(1-\alpha)}\in(\tfrac12,1),\qquad\mathfrak A:=\frac{H}{1-\xi},\qquad\gamma_\xi:=1-\alpha-\mathfrak A .
\end{equation*}
A horizon $T>0$ is fixed, and $I:=[0,T/2]$.
For a random variable $Y$ and $p>0$ we write $\|Y\|_p:=(\E|Y|^p)^{1/p}$ (a norm for $p\ge1$), and $\mathsf c_p$ denotes the constant in the Burkholder--Davis--Gundy inequality $\E\sup_{t\le\tau}|M_t|^p\le\mathsf c_p^p\,\E\langle M\rangle_\tau^{p/2}$ for continuous local martingales $M$ with $M_0=0$.

\emph{Kernel notation.} We write $k$ for the kernel and $K(t)=\int_0^tk(s)\dd s$ for its integral. $k_n$ denotes the $n$-th term of a Markovian approximation of $k$ (a finite sum of exponentials $c\,e^{-\lambda t}$ with $c>0$, $\lambda\ge0$, Definition~\ref{def:family}) and $K_n(t)=\int_0^tk_n(s)\dd s$. $\mathrm k$ denotes a generic finite exponential sum (the kernel of a Markovian equation) and $\mathrm K(t)=\int_0^t\mathrm k (s)\dd s$. Convolution on $[0,\infty)$ is $(f*g)(t)=\int_0^tf(t-u)g(u)\dd u$. For a process $Z$ and a kernel $\tilde k$, $\tilde k*(Z\dd B)$ denotes $t\mapsto\int_0^t\tilde k(t-u)Z_u\dd B_u$, and $(h*_sz)(t):=\int_s^th(t-u)z_u\dd u$. $C([0,\infty))$ carries the topology of uniform convergence on compacts, under which it is Polish. ``Filtered space'' means a filtered probability space satisfying the usual conditions. For a filtration $(\cF_t)$, a process $B$ is an $(\cF_t)$-Brownian motion if it is a continuous adapted process with $B_0=0$ whose increments $B_{t+\cdot}-B_t$ are independent of $\cF_t$ and have the Wiener law. $\mathsf c_q$ denotes the Burkholder--Davis--Gundy (BDG) constant: $\E\sup_{t\le\tau}|N_t|^q\le\mathsf c_q^q\,\E\langle N\rangle_\tau^{q/2}$ for continuous local martingales $N$ with $N_0=0$, $q>0$. Constants called $\cS$, $\cQ$, $\cflat$, $\Aone$, $\Bone$, $\mathsf C_q$ are defined where they first appear and keep their meaning. We use repeatedly
\begin{equation}\label{eq:sigma}
0\le\sigma(x)^2\le1+x^2,\qquad(\sigma(x)-\sigma(y))^2\le|x-y|^{2\xi}\qquad(x,y\in\R),
\end{equation}
and $\sigma(x)^2\le x$ for $x\in[0,1]$. The second inequality holds because $x\mapsto(x^+)^\xi$ is $\xi$-H\"older with constant $1$. We also use Jensen's inequality in the following form: for a finite measure $\varrho$ on $[0,t]$, a measurable $f\ge0$ and $p\ge1$,
\begin{equation}\label{eq:jensen}
\Big(\int_{[0,t]}f\dd\varrho\Big)^p\le\varrho([0,t])^{p-1}\int_{[0,t]}f^p\dd\varrho .
\end{equation}

\subsection{Solutions and pathwise uniqueness}

The next definition fixes the objects of Theorem~\ref{thm:main} and is used in every statement about pathwise uniqueness.

\begin{definition}[Solutions, $\PU_\nu(b)$]\label{def:sol}
Let $b\ge0$ and $\nu>0$. A \emph{solution of \eqref{eq:main} with data $(b,\nu)$} is a tuple $(\Omega,\mathcal A,(\cF_t),\PP,B,X)$ where $(\Omega,\mathcal A,(\cF_t),\PP)$ is a filtered space, $B$ is an $(\cF_t)$-Brownian motion and $X$ is a continuous, $(\cF_t)$-adapted, nonnegative process with
\[
X_t=b\,K(t)+\nu\int_0^tk(t-s)\sigma(X_s)\dd B_s\qquad\text{a.s., for every }t\ge0 .
\]
$\PU_\nu(b)$ holds if any two solutions $X,X'$ with data $(b,\nu)$ on one filtered space with one Brownian motion $B$ satisfy $X=X'$ a.s. We define $\PU(b):=\PU_1(b)$.
\end{definition}

The stochastic integral exists because $\int_0^tk(t-s)^2\sigma(X_s)^2\dd s\le Q_t\sup_{[0,t]}(1+X^2)<\infty$ a.s.\ for a continuous $X$. Theorem~\ref{thm:main} states that $\PU_\nu(b)$ fails for all $b,\nu>0$.

The next lemma records a symmetry of \eqref{eq:main} that we use. It reduces Theorem~\ref{thm:main} to $\nu=1$ and small $b$ (Section~\ref{subsec:coupling}), and it explains the role of $\xi_*$: the exponent $\gamma_\xi$ in part (b) vanishes exactly at $\xi=\xi_*$.

\begin{lemma}[Scaling]\label{lem:scal}
Let $c,\lambda>0$, and let $X$ be a solution with data $(b,\nu)$ on $(\Omega,\mathcal A,(\cF_t),\PP)$ with Brownian motion $B$. Put $\cG_t:=\cF_{\lambda t}$, $B^\lambda_t:=\lambda^{-1/2}B_{\lambda t}$ and $Y_t:=cX_{\lambda t}$. Then $B^\lambda$ is a $(\cG_t)$-Brownian motion and $Y$ is a solution with data $(b',\nu')=(c\lambda^{1-\alpha}b,\ c^{1-\xi}\lambda^H\nu)$ for $(\cG_t)$ and $B^\lambda$. Consequently $\PU_\nu(b)\Leftrightarrow\PU_{\nu'}(b')$, and the map preserves $\{X\ne X'\}$. In particular (a) $\PU_\nu(b)\Leftrightarrow\PU(\nu^{-1/(1-\xi)}b)$ (take $c=\nu^{-1/(1-\xi)}$, $\lambda=1$), and (b) $\PU(b)\Leftrightarrow\PU(\lambda^{\gamma_\xi} b)$ for every $\lambda>0$ (take $c=\lambda^{-\mathfrak A}$), where $\gamma_\xi>0$ iff $\xi<\xi_*$.
\end{lemma}

\begin{proof}
The idea is to substitute $s=\lambda r$ in both integrals of the equation at time $\lambda t$. The only non-elementary step is the time change of the stochastic integral.

\emph{Step 1 (time change).}\phantomsection\label{lem:scal_proof_step_1} $(\cG_t)$ satisfies the usual conditions, and by Brownian scaling $B^\lambda$ is a $(\cG_t)$-Brownian motion. By the time-change formula for It\^o integrals (see \cite[Sec.~8.5]{Oks03} or \cite{RY}), for every $(\cF_t)$-progressive $f$ with $\int_0^{\lambda t}f^2<\infty$ a.s., $r\mapsto f(\lambda r)$ is $(\cG_r)$-progressive and
\begin{equation}\label{eq:timechange}
\int_0^{\lambda t}f(s)\dd B_s=\lambda^{1/2}\int_0^tf(\lambda r)\dd B^\lambda_r\quad\text{a.s.}
\end{equation}

\emph{Step 2 (the equation).}\phantomsection\label{lem:scal_proof_step_2} Fix $t$. Since $K(\lambda t)=\lambda^{1-\alpha}K(t)$, the equation at time $\lambda t$ multiplied by $c$ yields $Y_t=c\lambda^{1-\alpha}b\,K(t)+c\nu\int_0^{\lambda t}(\lambda t-s)^{-\alpha}\sigma(X_s)\dd B_s$. Apply \eqref{eq:timechange} with $f(s)=(\lambda t-s)^{-\alpha}\sigma(X_s)\one_{\{s<\lambda t\}}$, for which $f(\lambda r)=\lambda^{-\alpha}(t-r)^{-\alpha}c^{-\xi}\sigma(Y_r)$:
\[
c\nu\int_0^{\lambda t}f\dd B=c\nu\lambda^{1/2-\alpha}c^{-\xi}\int_0^tk(t-r)\sigma(Y_r)\dd B^\lambda_r=\nu'\int_0^tk(t-r)\sigma(Y_r)\dd B^\lambda_r .
\]
So $Y$ is a continuous, nonnegative and $(\cG_t)$-adapted solution with coefficients $(b',\nu')$.

\emph{Step 3 (PU).}\phantomsection\label{lem:scal_proof_step_3} The map $(X,B,(\cF_t))\mapsto(Y,B^\lambda,(\cG_t))$ has an inverse of the same form, with $(c^{-1},\lambda^{-1})$. It maps two solutions on one filtered space with one Brownian motion to two such solutions, and preserves equality of paths. For the special cases: $c=\nu^{-1/(1-\xi)}$, $\lambda=1$ gives $\nu'=1$, $b'=\nu^{-1/(1-\xi)}b$. $c=\lambda^{-\mathfrak A}$ gives $\nu'=\lambda^{-\mathfrak A(1-\xi)+H}\nu=\nu$ and $b'=\lambda^{1-\alpha-\mathfrak A}b=\lambda^{\gamma_\xi} b$. Finally $\gamma_\xi>0\iff H<(1-\alpha)(1-\xi)\iff\xi<1-\frac H{1-\alpha}=\xi_*$.
\end{proof}

\begin{remark}[Strong solutions]\label{rem:kurtz}
We use the Yamada--Watanabe theorem \cite{YW}, in the general form of Kurtz \cite[Thm.~1.5]{Kur}, among nonnegative continuous solutions. We apply it to \eqref{eq:main} and to the other equations below: equations with a deterministic continuous input, the equations with kernel $k_n$ of Proposition~\ref{prop:wp} and the lift systems in their proofs, and those of Lemma~\ref{lem:mrK}. The theorem states that if weak solutions exist and pathwise uniqueness holds (among solutions on filtered spaces satisfying the usual conditions), then there is a Borel map $F:C([0,\infty))\to C([0,\infty))$ such that every solution, on every filtered space, satisfies $X=F(B)$ a.s.. Conversely, on every filtered space with an $(\cF_t)$-Brownian motion $B$, $F(B)$ is a solution. The nonnegativity constraint is a condition on the joint law of $(X,B)$, which is allowed in \cite{Kur}. Weak existence for the lift systems, whose coefficients are continuous with linear growth, follows from \cite{IW,SV}. In Section~\ref{subsec:partA} the theorem is applied to \eqref{eq:general} itself, in the form of \cite{Kur07}, and the hypotheses are checked there.
\end{remark}

\section{Markovian approximations}\label{sec:markov}

\subsection{The kernel family}

The proof runs along a sequence of finite exponential sums that approximate $k$ from below. The next definition collects the three properties used and such a family is constructed in Lemma~\ref{lem:famB}.

\begin{definition}[Markovian approximation; admissible family]\label{def:family}
Consider finite exponential sums $k_n(t)=\sum_{j=1}^{m_n}c_{n,j}e^{-\lambda_{n,j}t}$, $n\in\N$, with $c_{n,j}>0$ and distinct $\lambda_{n,j}\ge0$. Put
\[
C_n:=k_n(0),\qquad\etan:=C_n^{-1/\alpha},\qquad a_n:=\frac{|k_n'(0)|}{C_n}=\frac{\sum_{j=1}^{m_n}c_{n,j}\lambda_{n,j}}{C_n},\qquad K_n(t):=\int_0^tk_n(s)\dd s .
\]
We call $\etan$ the cutoff time, the time at which $k$ reaches the height of $k_n$ at $0$, i.e.\ $k(\etan)=k_n(0)$ (see Remark~\ref{rem:family}). The properties are:
\begin{itemize}
\item[(P1)]\phantomsection\label{def:family_P1} $k_n\le k$ on $(0,\infty)$ and $k_n\to k$ pointwise on $(0,\infty)$.
\item[(P1$^\flat$)]\phantomsection\label{def:family_P1flat} There are $\cflat>0$ and $n_\flat$ with $K_n(t)\ge\cflat t^{1-\alpha}$ for all $t\in[\etan,T]$ and $n\ge n_\flat$.
\item[(P2)]\phantomsection\label{def:family_P2} $a_*:=\sup_na_n\etan<\infty$.
\end{itemize}
We call $(k_n)$ a Markovian approximation of $k$ if \Pone{} holds, and admissible if moreover \Ponef{} and \Ptwo{} hold. We fix the immigrant mass and the pulse width as functions of the cutoff time: $\varepsilon_n:=\etan$ and $w_n:=\etan^2$.
\end{definition}

\begin{remark}\label{rem:family}
\emph{The cutoff time.} A finite exponential sum is bounded, $k_n\le k_n(0)=C_n$, whereas $k(t)=t^{-\alpha}$ exceeds $C_n$ exactly for $t<\etan$. So on $(0,\etan)$ the approximation cannot follow the singularity of $k$: there $k-k_n\ge t^{-\alpha}-C_n>0$, and $k_n$ is, in effect, $k$ cut off at the height $C_n$. Above $\etan$, \Ponef{} requires $k_n$ to carry a fixed fraction of the mass of $k$, $K_n(t)\ge\cflat t^{1-\alpha}$. Thus $\etan$ is the time scale below which $k_n$ no longer resembles $k$, and all the difficulty of the limit $n\to\infty$ sits at times of order $\etan$ and smaller.

\emph{Elementary consequences.} \Pone{} implies $C_n\to\infty$, since $C_n\ge k_n(t)\to t^{-\alpha}$ for every $t>0$. Hence, $\etan\to0$, $\varepsilon_n\to0$, $w_n\to0$. Also $K_n\le K$ and, by dominated convergence, $\int_0^R(k-k_n)^2\to0$ for every $R$. \Pone{} is used throughout, \Ponef{} in Theorem~\ref{thm:M1} and Corollary~\ref{cor:M1pulse} and Theorem~\ref{thm:Q1} and \Ptwo{} only in Corollary~\ref{cor:M1pulse}. With the choice $\varepsilon_n=\etan$, $w_n=\etan^2$, $\varepsilon_nC_n=\etan^{1-\alpha}$, $\varepsilon_nC_n^2=\etan^{1-2\alpha}$ and $w_nC_n=\etan^{2-\alpha}$ all tend to $0$. The second limit uses $\alpha<\frac12$. These are the conditions \eqref{eq:coupling} of Section~\ref{sec:poisson}: the first two make the immigration input converge to $bK$ (Lemma~\ref{lem:shot}), and the third makes a pulse behave like a point immigrant (Theorem~\ref{thm:pp}).
\end{remark}

The tightness of the approximating solutions and the noise estimates of the Girsanov tube need an $L^2$ bound on the increments of the kernels, uniformly along the family. Lemma~\ref{lem:kinc} in Appendix~\ref{app:general} gives this bound. It applies to $k$ and to every $k_n$ with \Pone.

The spectral measure of $k$ is $\mathfrak m(\dd\lambda):=\lambda^{\alpha-1}\dd\lambda/\Gamma(\alpha)$ on $(0,\infty)$. Indeed $\int_0^\infty e^{-\lambda t}\mathfrak m(\dd\lambda)=t^{-\alpha}$. Set $\varpi_\alpha:=\Gamma(1+\alpha)^{1/\alpha}$. The next lemma shows that right-endpoint quadratures of $\mathfrak m$ on geometric grids whose ratio tends to $1$ form an admissible family.

\begin{lemma}[Family B]\label{lem:famB}
For $n\in\N$ let $\lambda_{0,n}>0$, $q_n>1$, $N_n\in\N$, put $y_0:=0$, $y_j:=\lambda_{0,n}q_n^{j-1}$ for $1\le j\le N_n+1$, $R_n:=y_{N_n+1}$, and
\[
k_n(t):=\sum_{j=1}^{N_n+1}\mathfrak m\big((y_{j-1},y_j]\big)e^{-y_jt}.
\]
So $m_n=N_n+1$, $c_{n,j}=\mathfrak m\big((y_{j-1},y_j]\big)$ and $\lambda_{n,j}=y_j$ in the notation of Definition~\ref{def:family}.
Assume $\lambda_{0,n}\to0$, $q_n\to1$ and $R_n\to\infty$ (for instance $\lambda_{0,n}=1/n$, $q_n=1+1/n$, $N_n=n^2$). Then:
\begin{enumerate}[label=(\alph*)]
\item\label{lem:famB_a} $C_n=R_n^\alpha/\Gamma(1+\alpha)$, $\etan=\varpi_\alpha/R_n\le1/R_n$, and $a_n\etan\le\varpi_\alpha\le1$, so \Ptwo{} holds with $a_*\le1$.
\item\label{lem:famB_b} \Pone{} holds.
\item\label{lem:famB_c} $k_n(t)\ge e^{-1}q_n^{-\alpha}t^{-\alpha}$ for $t\in[\etan,1/\lambda_{0,n}]$, so \Ponef{} holds with $\cflat=e^{-1}2^{-\alpha}$ and any $n_\flat$ such that $q_n\le2$ and $\lambda_{0,n}\le1/T$ for $n\ge n_\flat$.
\end{enumerate}
\end{lemma}

\begin{proof}
(a)\phantomsection\label{lem:famB_proof_a} The cells $(y_{j-1},y_j]$, $1\le j\le N_n+1$, partition $(0,R_n]$, so $C_n=k_n(0)=\sum_{j=1}^{N_n+1}\mathfrak m((y_{j-1},y_j])=\mathfrak m((0,R_n])$. The mass of an initial interval under the spectral measure is
\begin{equation}\label{eq:famB-mass}
\mathfrak m((0,y])=\frac1{\Gamma(\alpha)}\int_0^y\lambda^{\alpha-1}\dd\lambda=\frac{y^\alpha}{\alpha\Gamma(\alpha)}=\frac{y^\alpha}{\Gamma(1+\alpha)},\qquad y>0,
\end{equation}
so $C_n=R_n^\alpha/\Gamma(1+\alpha)$ and $\etan=C_n^{-1/\alpha}=\varpi_\alpha/R_n$. Moreover
\begin{equation}\label{eq:famB-gamma}
\Gamma(1+\alpha)\le1\qquad\text{for }\alpha\in(0,1),
\end{equation}
since $\Gamma$ is log-convex on $(0,\infty)$ with $\Gamma(1)=\Gamma(2)=1$, so $\log\Gamma\le0$ on $[1,2]$. Hence $\varpi_\alpha=\Gamma(1+\alpha)^{1/\alpha}\le1$ and $\etan\le1/R_n$. The rates are distinct and at most $R_n$, so $a_n\le R_n$ and $a_n\etan\le\varpi_\alpha\le1$.

(b)\phantomsection\label{lem:famB_proof_b} \emph{$k_n\le k$.} For $\lambda\in(y_{j-1},y_j]$, $e^{-y_jt}\le e^{-\lambda t}$. Summing over the cells, $k_n(t)\le\int_{(0,R_n]}e^{-\lambda t}\mathfrak m(\dd\lambda)\le k(t)$.

\emph{Convergence.} Fix $t>0$ and $R'>0$, and let $n$ be so large that $R_n>2R'$ and $q_n\le2$. Put $\mathrm{mesh}_n:=\max\{y_j-y_{j-1}:y_{j-1}<R'\}\le\max(\lambda_{0,n},(q_n-1)R')$ (for $j\ge2$, $y_j-y_{j-1}=y_{j-1}(q_n-1)$). Cells with $y_{j-1}<R'$ lie in $(0,2R']$, and on them $0\le e^{-\lambda t}-e^{-y_jt}\le t(y_j-\lambda)\le t\,\mathrm{mesh}_n$. Cells with $y_{j-1}\ge R'$ lie in $(R',\infty)$. Hence
\[
0\le k(t)-k_n(t)\le t\,\mathrm{mesh}_n\,\mathfrak m((0,2R'])+2\int_{(R',\infty)}e^{-\lambda t}\mathfrak m(\dd\lambda).
\]
Let $n\to\infty$ ($\mathrm{mesh}_n\to0$), then $R'\to\infty$.

(c)\phantomsection\label{lem:famB_proof_c} \emph{$t\in[1/R_n,1/\lambda_{0,n}]$.} Then $1/t\in[y_1,y_{N_n+1}]$. Let $j:=\max\{i\ge1:y_i\le1/t\}$. If $j\le N_n$, then $1/t<y_{j+1}=q_ny_j$. If $j=N_n+1$, then $y_j=R_n\ge1/t$. In both cases $y_j\ge1/(tq_n)$. For $i\le j$, $y_it\le1$, so by \eqref{eq:famB-mass} and \eqref{eq:famB-gamma}
\[
k_n(t)\ge\sum_{i\le j}\mathfrak m((y_{i-1},y_i])e^{-y_it}\ge e^{-1}\mathfrak m((0,y_j])=\frac{e^{-1}y_j^\alpha}{\Gamma(1+\alpha)}\ge e^{-1}(tq_n)^{-\alpha}.
\]
\emph{$t\in[\etan,1/R_n)$.} All rates satisfy $y_it\le1$, so $k_n(t)\ge e^{-1}C_n=e^{-1}\etan^{-\alpha}\ge e^{-1}t^{-\alpha}$.

\emph{\Ponef{}.} For $n\ge n_\flat$, $[\etan,T]\subset[\etan,1/\lambda_{0,n}]$ and $q_n^{-\alpha}\ge2^{-\alpha}$. $k_n$ is nonincreasing, so $K_n(t)\ge tk_n(t)\ge e^{-1}2^{-\alpha}t^{1-\alpha}$.
\end{proof}

\subsection{The memory function of a finite exponential sum}

In the rest of this section, unless said otherwise, $\tilde k=k_n$ is one finite exponential sum. To lighten notation we write
\begin{gather*}
\mathrm k(t)=\sum_{j=1}^mc_je^{-\lambda_jt},\quad c_j>0,\ \lambda_1>\dots>\lambda_m\ge0,\\
C:=\mathrm k(0),\qquad a:=\frac{\sum_jc_j\lambda_j}C,\qquad \mathrm K(t):=\int_0^t\mathrm k(s)\dd s .
\end{gather*}
The next lemma rewrites the memory of $\mathrm k$ as a convolution with a nonnegative kernel $h$. It turns the Volterra equation into a one-dimensional equation with a path-dependent drift (Lemma~\ref{lem:drift}), and every comparison argument below rests on $h\ge0$.

\begin{lemma}[Kernel identity]\label{lem:kid}
If $m\ge2$, there are $\zeta_i\in(\lambda_{i+1},\lambda_i)$ and $\gamma_i>0$, $1\le i\le m-1$, such that $h(t):=\sum_{i=1}^{m-1}\gamma_ie^{-\zeta_it}$ satisfies
\begin{equation}\label{eq:kid}
\mathrm k'(t)=-a\,\mathrm k(t)+(h*\mathrm k)(t)\qquad(t\ge0),
\end{equation}
and
\begin{equation}\label{eq:rho0}
\rho_0:=a-\sum_{i=1}^{m-1}\frac{\gamma_i}{\zeta_i}=\frac C{\int_0^\infty\mathrm k}\ \ge0\qquad(\rho_0=0\text{ iff }\lambda_m=0).
\end{equation}
If $m=1$, \eqref{eq:kid} holds with $h\equiv0$, and $\rho_0:=a$. In all cases $h\ge0$ is nonincreasing, $h\le h(0)<\infty$, $\int_0^\infty h=a-\rho_0\le a$, and
\begin{equation}\label{eq:kidhat}
\frac C{\hat{\mathrm k}(z)}=z+a-\hat h(z)=z+\rho_0+\int_0^\infty(1-e^{-zw})h(w)\dd w\qquad(z>0).
\end{equation}
\end{lemma}

\begin{proof}
 In Laplace variables \eqref{eq:kid} becomes $z-C/\hat{\mathrm k}(z)=-a+\hat h(z)$. The zeros of the rational function $\hat{\mathrm k}$ interlace with its poles, so $C/\hat{\mathrm k}$ has simple poles with negative residues, and partial fractions give $\hat h$ with positive coefficients. The case $m=1$ is $\mathrm k'=-\lambda_1\mathrm k$, $a=\lambda_1$.

\emph{Step 1 (zeros of $\hat{\mathrm k}$).}\phantomsection\label{lem:kid_proof_step_1} $\hat{\mathrm k}(z)=\sum_ic_i/(z+\lambda_i)=P(z)/Q(z)$ with $Q(z)=\prod_i(z+\lambda_i)$ and $P$ a polynomial of degree $m-1$ with leading coefficient $C$. On each interval $(-\lambda_j,-\lambda_{j+1})$, $\hat{\mathrm k}$ is continuous and strictly decreasing ($\hat{\mathrm k}'=-\sum_ic_i(z+\lambda_i)^{-2}<0$), with limits $+\infty$ and $-\infty$ at the ends. So it has exactly one zero $-\zeta_j$ there. These $m-1$ distinct zeros are all the zeros of $P$, and none is a zero of $Q$.

\emph{Step 2 (partial fractions).}\phantomsection\label{lem:kid_proof_step_2} $C/\hat{\mathrm k}=CQ/P=\prod_i(z+\lambda_i)/\prod_j(z+\zeta_j)$ has degree $1$ at infinity and simple poles at $-\zeta_j$ with residues $C/\hat{\mathrm k}'(-\zeta_j)<0$. Write $-\gamma_j$ for them. As $z\to\infty$, $\hat{\mathrm k}(z)=Cz^{-1}-aCz^{-2}+O(z^{-3})$, so $C/\hat{\mathrm k}(z)=z+a+O(z^{-1})$. Hence
\[
\frac C{\hat{\mathrm k}(z)}=z+a-\sum_j\frac{\gamma_j}{z+\zeta_j},\qquad\text{i.e.}\qquad z-\frac C{\hat{\mathrm k}(z)}=-a+\hat h(z).
\]
\emph{Step 3 (back to time).}\phantomsection\label{lem:kid_proof_step_3} Multiplying by $\hat{\mathrm k}(z)$, $z\hat{\mathrm k}(z)-C=-a\hat{\mathrm k}(z)+\hat h(z)\hat{\mathrm k}(z)$ for real $z>0$. The left side is the Laplace transform of $\mathrm k'$ (as $\mathrm k(0)=C$), the right side that of $-a\mathrm k+h*\mathrm k$. Both functions are continuous and of exponential order, so they agree, which proves \eqref{eq:kid}.

\emph{Step 4 (\eqref{eq:rho0}).}\phantomsection\label{lem:kid_proof_step_4} If $\lambda_m>0$, evaluate the identity of Step~2 at $z=0$: $C/\hat{\mathrm k}(0)=a-\sum_j\gamma_j/\zeta_j$ and $\hat{\mathrm k}(0)=\int_0^\infty\mathrm k$. If $\lambda_m=0$, $\hat{\mathrm k}(z)\to\infty$ as $z\downarrow0$, so $a-\sum_j\gamma_j/\zeta_j=\lim_{z\downarrow0}C/\hat{\mathrm k}(z)=0$. The remaining claims follow from $\gamma_j,\zeta_j>0$ and $\int_0^\infty h=\sum_j\gamma_j/\zeta_j=a-\rho_0$: the first equality in \eqref{eq:kidhat} is Step~2, and the second is $a-\hat h(z)=\rho_0+\int_0^\infty(1-e^{-zw})h(w)\dd w$. For $m=1$, $C/\hat{\mathrm k}(z)=z+\lambda_1=z+a$.
\end{proof}

\noindent\emph{Sanity check.} For $m=2$, $c_1=c_2=1$, $\lambda_1=4$, $\lambda_2=1$: $\hat{\mathrm k}(z)=\frac{2z+5}{(z+4)(z+1)}$, $\zeta_1=\frac52$, $a=\frac52$, $\frac C{\hat{\mathrm k}}=\frac{2(z+4)(z+1)}{2z+5}=z+\frac52-\frac{9/4}{z+5/2}$, so $\gamma_1=\frac94$ and $\rho_0=\frac52-\frac9{10}=\frac85=C/\int_0^\infty\mathrm k$.

\begin{remark}[Relation to the resolvent of the first kind]\label{rem:kid}
Lemma~\ref{lem:kid} is a time-domain form of a classical fact. Let $L$ be the resolvent of the first kind of $\mathrm k$, i.e.\ $\mathrm k*L=1$, or $z\hat{\mathrm k}(z)\hat L(z)=1$. By \eqref{eq:kidhat},
\[
L(\dd t)=C^{-1}\big(\delta_0(\dd t)+\ell(t)\dd t\big),\qquad \ell(t):=\rho_0+\int_t^\infty h(w)\dd w,
\]
and conversely $h=-\ell'$. So the existence of $h\ge0$ with \eqref{eq:kid} is equivalent to $L$ being an atom at $0$ plus a nonincreasing density. For completely monotone kernels this structure of the resolvent of the first kind is known \cite[Thm.~5.5.4]{GLS}. 
Equivalently, \eqref{eq:kidhat} says that $C/\hat{\mathrm k}$ is a complete Bernstein function, $C/\hat{\mathrm k}(z)=\rho_0+z+\int_0^\infty(1-e^{-zt})h(t)\dd t$, with drift $1$, constant term (``killing term'' in the terminology of \cite{SSV10}) $\rho_0=C/\int_0^\infty\mathrm k$ and completely monotone L\'evy density $h$, in accordance with the duality between Stieltjes and complete Bernstein functions \cite[Chs.~6--7]{SSV10}. What the lemma adds is the explicit form for finite exponential sums with $h\ge0$, which is what the comparison arguments below use: through Lemma~\ref{lem:drift}, a solution becomes a one-dimensional semimartingale whose drift depends on its past monotonically.
\end{remark}

The cost estimate of Theorem~\ref{thm:M1} and the first-moment bound of Theorem~\ref{thm:Q1} need the memory function at positive lags, and the integral of a related function near $0$, uniformly along the family. The next lemma bounds both by the kernel's own integral $\mathrm K$. The lemma is the Laplace form of \eqref{eq:kid}.

\begin{lemma}[Bernstein form and two bounds]\label{lem:bern}
Put $\bar H(t):=\int_t^\infty h$ and $\Theta(t):=(\rho_0+\bar H(t))/C$ for $t\ge0$. Then $\Theta$ is continuous, nonnegative and nonincreasing, and:
\begin{enumerate}[label=(\alph*)]
\item\label{lem:bern_a} $\int_0^\infty e^{-zt}\Theta(t)\dd t=\dfrac1{z\hat{\mathrm k}(z)}-\dfrac1C$ for $z>0$;
\item\label{lem:bern_b} $\int_0^\ell\Theta\le e^2\ell/\mathrm K(\ell)$ for $\ell>0$;
\item\label{lem:bern_c} $h(t)/C\le2e^2/\big(t\,\mathrm K(t/2)\big)$ for $t>0$.
\end{enumerate}
\end{lemma}

\begin{proof}
\emph{(a).}\phantomsection\label{lem:bern_proof_a} Start from \eqref{eq:kidhat}. Write $1-e^{-zw}=z\int_0^we^{-zt}\dd t$. Tonelli's theorem gives $\int_0^\infty(1-e^{-zw})h(w)\dd w=z\int_0^\infty e^{-zt}\bar H(t)\dd t$. Divide by $Cz$ and use $\rho_0/(Cz)=\int_0^\infty e^{-zt}(\rho_0/C)\dd t$. Monotonicity and continuity of $\Theta$ follow from $h\ge0$ continuous, $\rho_0\ge0$.

\emph{(b).}\phantomsection\label{lem:bern_proof_b} $e^{-t/\ell}\ge e^{-1}$ on $[0,\ell]$, so by (a) at $z=1/\ell$, $\int_0^\ell\Theta\le e\int_0^\infty e^{-t/\ell}\Theta(t)\dd t\le e\ell/\hat{\mathrm k}(1/\ell)$. And $\hat{\mathrm k}(1/\ell)\ge\int_0^\ell e^{-t/\ell}\mathrm k(t)\dd t\ge e^{-1}\mathrm K(\ell)$.

\emph{(c).}\phantomsection\label{lem:bern_proof_c} $h$ is nonincreasing, so $h(t)\le\frac2t\int_{t/2}^th=\frac{2C}t\big(\Theta(t/2)-\Theta(t)\big)\le\frac{2C}t\Theta(t/2)$. $\Theta$ is nonincreasing, so by (b) $\Theta(t/2)\le\frac2t\int_0^{t/2}\Theta\le\frac2t\cdot\frac{e^2t/2}{\mathrm K(t/2)}$.
\end{proof}

\noindent\emph{Interpretation.} (a) says that $C/\hat{\mathrm k}$ is a Bernstein function with drift $1$, killing rate $\rho_0$ and L\'evy density $h$. For $\mathrm k=k_n$, $n\ge n_\flat$ and $2\etan\le t\le2T$, (c) and \Ponef{} give $h_n(t)/C_n\le2^{2-\alpha}e^2/(\cflat t^{2-\alpha})$, uniformly in $n$, which is the order $t^{\alpha-2}$ of the L\'evy density of a $(1-\alpha)$-stable subordinator.

\subsection{Equations with kernel $\mathrm k$}

All processes below live on a filtered space with an $(\cF_t)$-Brownian motion $B$, and $\sigma(x)=(x^+)^\xi$. We consider three kinds of inputs:
\begin{itemize}
\item \emph{density inputs} $\mathrm k*\vartheta$ with $\vartheta\ge0$ deterministic, measurable and locally bounded and the equation is
\begin{equation}\label{eq:Kn}
X_t=(\mathrm k*\vartheta)(t)+\int_0^t\mathrm k(t-u)\,\sigma(X_u)\dd B_u.
\end{equation}
\item \emph{pulses}: for $\varepsilon,w>0$ and $s\ge0$, the density input with $\vartheta=\varepsilon w^{-1}\one_{[s,s+w]}$. Its solution is the \emph{pulse immigrant} $\xt^s$ of mass $\varepsilon$, width $w$, born at $s$.
\item \emph{point immigrants}: for $\varepsilon>0$ and $s\ge0$, the process $x^s$ which is $0$ on $[0,s)$ and solves
\begin{equation}\label{eq:seed}
x^s_t=\varepsilon\,\mathrm k(t-s)+\int_s^t\mathrm k(t-u)\,\sigma(x^s_u)\dd B_u ,\qquad t\ge s .
\end{equation}
\end{itemize}
After the shift $t\mapsto s+t$, with the $(\cF_{s+t})$-Brownian motion $B_{s+\cdot}-B_s$, \eqref{eq:seed} is an equation on $[0,\infty)$ with the continuous input $\varepsilon\mathrm k$. Statements proved for continuous inputs on $[0,\infty)$ apply to it.

Lemma~\ref{lem:apriori}(a) in Appendix~\ref{app:general} shows that every solution with a bounded kernel, with or without mean reversion, is integrable. All martingale arguments of this section use it. For a deterministic input $g$ and $\lambda=0$ it gives $\E X_t=g(t)$ and $\E X_t^2=g(t)^2+\int_0^t\mathrm k(t-r)^2\E\sigma(X_r)^2\dd r$.

\begin{lemma}[Drift form]\label{lem:drift}
\begin{enumerate}[label=(\alph*)]
\item\label{lem:drift_a} Let $X$ be a continuous adapted solution of \eqref{eq:Kn}. Then a.s., for all $t\ge0$,
\[
X_t=\int_0^t\Big(C\vartheta(u)-aX_u+(h*X)(u)\Big)\dd u+C\int_0^t\sigma(X_u)\dd B_u .
\]
\item\label{lem:drift_b} Let $x$ be a continuous adapted solution of \eqref{eq:seed} on $[s,\infty)$. Then a.s., for all $t\ge s$,
\[
x_t=C\varepsilon+\int_s^t\Big(-ax_u+(h*_sx)(u)\Big)\dd u+C\int_s^t\sigma(X_u)\dd B_u .
\]
\end{enumerate}
\end{lemma}

\begin{proof}

(a)\phantomsection\label{lem:drift_proof_a} Let $A_t:=\int_0^t\vartheta(s)\dd s+\int_0^t\sigma(X_s)\dd B_{s}$ and $U^j_t:=\int_0^te^{-\lambda_j(t-u)}\dd A_u$. It\^o's product rule for $e^{-\lambda_jt}\int_0^te^{\lambda_ju}\dd A_u$ gives $\dd U^j=\dd A-\lambda_jU^j\dd t$. Since $X=\sum_jc_jU^j$, $\dd X=C\dd A-\sum_jc_j\lambda_jU^j_t\dd t$, and $-\sum_jc_j\lambda_jU^j_t=\int_0^t\mathrm k'(t-u)\dd A_u$. By \eqref{eq:kid},
\[
\int_0^t\mathrm k'(t-u)\dd A_u=-a\int_0^t\mathrm k(t-u)\dd A_u+\int_0^t(h*\mathrm k)(t-u)\dd A_u=-aX_t+\int_0^th(t-v)X_v\dd v .
\]
The last equality exchanges $\int_0^t\int_u^t\,h(t-v)\mathrm k(v-u)\dd v\dd A_u$ via Fubini's theorem for the $\vartheta\dd u$ part and the stochastic Fubini theorem \cite{Ver} for the $\dd B$ part, whose integrand is $h(t-v)\mathrm k(v-u)\one_{\{u\le v\}}\sigma(X_u)$ with a bounded deterministic factor. The identity holds a.s.\ for each $t$, and both sides are continuous in $t$.

(b)\phantomsection\label{lem:drift_proof_b} The same computation with $\dd A:=\varepsilon\delta_s+\sigma(x)\dd B$ on $[s,\infty)$, $U^j_t=\varepsilon e^{-\lambda_j(t-s)}+\int_s^te^{-\lambda_j(t-u)}\sigma(X_u)\dd B_u$, $U^j_s=\varepsilon$, $x_s=C\varepsilon$.
\end{proof}

The next lemma is the comparison principle behind uniqueness, monotonicity in the input, and the domination of pulses by point immigrants (Theorem~\ref{thm:pp}).

\begin{lemma}[Comparison]\label{lem:cmp}
Let $t_0\in[0,T)$, $\Lambda\in\cF_{t_0}$, $\bar a\in\R$, $\bar C>0$, and $\mathfrak h:[0,\infty)\to[0,\infty)$ bounded and measurable. For $i=1,2$ let $Y^i$ be continuous adapted processes on $[t_0,T]$ with $\sup_{t_0\le t\le T}\E|Y^i_t|^2<\infty$ and
\[
Y^i_t=Y^i_{t_0}+\int_{t_0}^t\Big(g^i_u-\bar aY^i_u+\int_{t_0}^u\mathfrak h(u-w)Y^i_w\dd w\Big)\dd u+\bar C\int_{t_0}^t\sigma(Y^i_u)\dd B_u ,
\]
with progressive $g^i$, $\int_{t_0}^T|g^i_u|\dd u<\infty$ a.s. If, on $\Lambda$, $Y^1_{t_0}\le Y^2_{t_0}$ and $g^1_u\le g^2_u$ for all $u\in[t_0,T]$ with $Y^1_u>Y^2_u$, then $Y^1\le Y^2$ on $[t_0,T]$ a.s.\ on $\Lambda$.
\end{lemma}

\begin{proof}
We will use Tanaka's formula for the positive part of the difference of the two solutions. 

\emph{Step 1 (the difference on $\Lambda$).}\phantomsection\label{lem:cmp_proof_step_1} Put $\Delta:=\one_\Lambda(Y^1-Y^2)$. Since $\Lambda\in\cF_{t_0}$, $\one_\Lambda$ can be moved inside the integrals:
\[
\Delta_t=\Delta_{t_0}+\int_{t_0}^t\one_\Lambda\Big(g^1_u-g^2_u-\bar a\Delta_u+\int_{t_0}^u\mathfrak h(u-w)\Delta_w\dd w\Big)\dd u+\bar C\int_{t_0}^t\one_\Lambda\big(\sigma(Y^1_u)-\sigma(Y^2_u)\big)\dd B_u .
\]
\emph{Step 2 (no local time).}\phantomsection\label{lem:cmp_proof_step_2} By \eqref{eq:sigma}, $\dd\langle\Delta\rangle_u\le\bar C^2|\Delta_u|^{2\xi}\dd u$, and $\int\one_{\{\Delta>0\}}\Delta^{-1}\dd\langle\Delta\rangle\le\bar C^2\int_{t_0}^T|\Delta_u|^{2\xi-1}\dd u<\infty$ a.s., because $\Delta$ is continuous and $2\xi-1\ge0$. By the local-time lemma \cite{RY}, $L^0(\Delta)\equiv0$.

\emph{Step 3 (Tanaka and signs).}\phantomsection\label{lem:cmp_proof_step_3} $\Delta^+_{t_0}=0$. By Tanaka's formula \cite{RY} and Step~2,
\[
\Delta^+_t=\int_{t_0}^t\one_{\{\Delta_u>0\}}\Big(g^1_u-g^2_u-\bar a\Delta_u+\int_{t_0}^u\mathfrak h(u-w)\Delta_w\dd w\Big)\dd u+N_t ,
\]
where $N$ is the stochastic integral of $\one_{\{\Delta>0\}}\bar C(\sigma(Y^1)-\sigma(Y^2))$, whose square is at most $\bar C^2|Y^1-Y^2|^{2\xi}\le\bar C^2(1+2|Y^1|^2+2|Y^2|^2)$, integrable on $[t_0,T]\times\Omega$. Hence, we have that $\E N_t=0$. On $\{\Delta_u>0\}\subset\Lambda$: $g^1_u-g^2_u\le0$, $-\bar a\Delta_u\le\bar a^-\Delta^+_u$, where $\bar a^-:=\max(-\bar a,0)$, and $\int \mathfrak h(u-w)\Delta_w\dd w\le\|\mathfrak h\|_\infty\int_{t_0}^u\Delta^+_w\dd w$. Set $\phi(t):=\E\Delta^+_t$, then  $\phi(t)\le(\bar a^-+\|\mathfrak h\|_\infty T)\int_{t_0}^t\phi(s)\dd s$.

\emph{Step 4 (Gr\"onwall).}\phantomsection\label{lem:cmp_proof_step_4} $\phi$ is bounded on $[t_0,T]$ by hypothesis, so $\phi\equiv0$. Hence $\Delta_t\le0$ a.s.\ for each $t$, and for all $t$ by continuity.
\end{proof}

The next proposition gives existence, uniqueness, sign and the strong form of the solutions. We use it for every immigrant and every deterministic configuration below.

\begin{proposition}[Well-posedness]\label{prop:wp}
\begin{enumerate}[label=(\alph*)]
\item\label{prop:wp_a} Let $\vartheta\ge0$ be deterministic, measurable and locally bounded, and $g:=\mathrm k*\vartheta$. On every filtered space with a Brownian motion $B$, \eqref{eq:Kn} has a continuous adapted solution, and any two such solutions are indistinguishable. The solution is nonnegative, and $X=\Psi_\vartheta(B)$ a.s.\ for a Borel map $\Psi_\vartheta:C([0,\infty))\to C([0,\infty))$ that depends only on $(\mathrm k,\vartheta)$. For every $t$, $X_t$ is a.s.\ equal to a $\sigma(B_r:r\le t)$-measurable variable. Moreover $\E\sup_{t\le R}X_t^q\le\mathsf M_q(\max_{[0,R]}g,C,R)$ (Lemma~\ref{lem:apriori}(a)), $\E X_t=g(t)$ and $\E X_t^2=g(t)^2+\int_0^t\mathrm k(t-r)^2\E X_r^{2\xi}\dd r$.
\item\label{prop:wp_b} If $\vartheta\le\vartheta'$ are as in (a), the solutions on one $B$ satisfy $X\le X'$ a.s.
\item\label{prop:wp_c} Let $\varepsilon>0$ and $s\ge0$. \eqref{eq:seed} has a continuous adapted solution on $[s,\infty)$, unique up to indistinguishability, which is nonnegative and  $x^s_{s+\cdot}=\Psi^{\rm pt}_\varepsilon(B_{s+\cdot}-B_s)$ a.s.\ for a Borel map $\Psi^{\rm pt}_\varepsilon$ that does not depend on $s$. In particular $x^s$ on $[s,\infty)$ is independent of $\cF_s$. Moreover $\E\sup_{s\le t\le s+R}(x^s_t)^q\le\mathsf M_q(\varepsilon C,C,R)$ and $\E x^s_t=\varepsilon\mathrm k(t-s)$.
\end{enumerate}
\end{proposition}

\begin{proof}
\emph{(a), existence.}\phantomsection\label{prop:wp_proof_a} The input $g$ is continuous. Consider the system
\[
\dd V^j_t=-\lambda_jV^j_t\dd t+\sigma\Big(g(t)+\sum_ic_iV^i_t\Big)\dd B_t,\qquad V^j_0=0,\quad1\le j\le m,
\]
whose coefficients are continuous with linear growth ($\sigma(x)\le1+|x|$). By standard weak existence results (see \cite{IW,SV}) it has a weak solution on some filtered space with a Brownian motion $W$. By It\^o's product rule, $V^j_t=\int_0^te^{-\lambda_j(t-u)}\sigma(X_u)\dd W_u$ with $X:=g+\sum_jc_jV^j$, so $X=g+\mathrm k*(\sigma(X)\dd W)$.

\emph{(a), uniqueness.} Let $X,X'$ be continuous adapted solutions on one $B$. By Lemma~\ref{lem:apriori}(a) (deterministic input), they have all moments. By Lemma~\ref{lem:drift}(a), both have the drift form with $g^1=g^2=C\vartheta$. Lemma~\ref{lem:cmp} ($t_0=0$, $\Lambda=\Omega$, $\bar a=a$, $\bar C=C$, $\mathfrak h=h$) gives $X\le X'$ and $X'\le X$ on $[0,T]$, for every $T$.

\emph{(a), sign.} Let $X$ be a solution. $\dd\langle X\rangle=C^2\sigma(X)^2\dd t$ vanishes on $\{X<0\}$, so the local time of $-X$ at $0$ vanishes \cite{RY}. Tanaka's formula for $X^-=(-X)^+$ and Lemma~\ref{lem:drift}(a) give
\[
X^-_t=\int_0^t\one_{\{X_u<0\}}\big(-C\vartheta(u)+aX_u-(h*X)(u)\big)\dd u-C\int_0^t\one_{\{X_u<0\}}\sigma(X_u)\dd B_u ;
\]
the stochastic integral vanishes because its integrand does. On $\{X_u<0\}$, $-C\vartheta\le0$, $aX_u\le0$, and $-(h*X)(u)\le(h*X^-)(u)\le h(0)\int_0^uX^-$. So $X^-_t\le h(0)T\int_0^tX^-$ for $t\le T$, pathwise, and Gr\"onwall's lemma yields $X^-\equiv0$.

\emph{(a), strong form and moments.} Two solutions $V,V'$ of the system on one Brownian motion give two solutions $X,X'$ of \eqref{eq:Kn}, so $X=X'$ and then $V^j=V'^j$ (each $V^j$ is determined by $X$ and $B$). So the system is pathwise unique and has weak solutions. By the Yamada--Watanabe theorem (Remark~\ref{rem:kurtz}) there is a Borel $F$ with $V=F(B)$ for every solution on every filtered space, and $F(B)$ is a solution on every filtered space with a Brownian motion $B$ (second half of the Yamada--Watanabe theorem, Remark~\ref{rem:kurtz}). This gives existence on the given space, and $\Psi_\vartheta:=g+\sum_jc_jF_j$. Applying this on the augmented filtration of $B$ gives the measurability claim. The moments and the means come from Lemma~\ref{lem:apriori}(a), with $\sigma(X)^2=X^{2\xi}$.

\emph{(b).}\phantomsection\label{prop:wp_proof_b} By Lemma~\ref{lem:drift}(a), Lemma~\ref{lem:cmp} applies with $Y^1=X$, $Y^2=X'$, $g^1=C\vartheta\le g^2=C\vartheta'$, $Y^1_0=Y^2_0=0$, $\Lambda=\Omega$. The moment hypothesis holds by (a).

\emph{(c).}\phantomsection\label{prop:wp_proof_c} Existence: the lift system above with $g\equiv0$, started at time $s$ from $V^j_s=\varepsilon$, has a weak solution (see \cite{IW,SV}). $x:=\sum_jc_jV^j$ satisfies $V^j_t=\varepsilon e^{-\lambda_j(t-s)}+\int_s^te^{-\lambda_j(t-u)}\sigma(X_u)\dd W_u$, hence \eqref{eq:seed}. Uniqueness and sign: as in (a), with Lemma~\ref{lem:drift}(b), Lemma~\ref{lem:cmp} with $t_0=s$ and equal values $C\varepsilon$ at $s$, Lemma~\ref{lem:apriori}(a) after the shift (input $\varepsilon\mathrm k\le\varepsilon C$). Strong form for $s=0$: as in (a), giving $\Psi^{\rm pt}_\varepsilon$. For general $s$: $W:=B_{s+\cdot}-B_s$ is an $(\cF_{s+u})_u$-Brownian motion. Set $Y:=0$ on $[0,s)$ and $Y_{s+u}:=\Psi^{\rm pt}_\varepsilon(W)_u$. By the time shift of stochastic integrals, $\int_s^{s+u}\mathrm k(s+u-r)\sigma(Y_r)\dd B_r=\int_0^u\mathrm k(u-v)\sigma(Y_{s+v})\dd W_v$, so $Y$ solves \eqref{eq:seed}, and uniqueness gives $x^s=Y$. Independence of $\cF_s$ follows since $W$ is independent of $\cF_s$. The moments and $\E x^s_t=\varepsilon\mathrm k(t-s)$ are Lemma~\ref{lem:apriori}(a) after the shift.
\end{proof}

The counting functional of the introduction integrates pulse immigrants over their birth time, so the pulses must form a jointly measurable family. The next lemma shows that they are shifts of one Borel functional.

\begin{lemma}[Pulses are shifts of one functional]\label{lem:pulseshift}
Fix $\varepsilon,w>0$ and write $\xt^s$ for the pulse immigrant of mass $\varepsilon$ and width $w$ born at $s$. There is a Borel map $\tilde\Psi:C([0,\infty))\to C([0,\infty))$ such that for every $s\ge0$, a.s., $\xt^s=0$ on $[0,s]$ and $\xt^s_{s+u}=\tilde\Psi(B_{s+\cdot}-B_s)_u$ for all $u\ge0$. Consequently $(s,\omega)\mapsto\tilde\Psi(B_{s+\cdot}-B_s)_{T-s}\one_{\{s<T\}}$ is jointly measurable and, for every $s$, a version of $\xt^s_T$ and $\xt^s_T$ is independent of $\cF_s$.
\end{lemma}

\begin{proof}
Let $\tilde\Psi:=\Psi_{\vartheta_0}$ (Proposition~\ref{prop:wp}(a)) for $\vartheta_0:=\varepsilon w^{-1}\one_{[0,w]}$. Fix $s$, let $W:=B_{s+\cdot}-B_s$ (an $(\cF_{s+u})_u$-Brownian motion), $Z:=\tilde\Psi(W)$, $Y:=0$ on $[0,s]$ and $Y_{s+u}:=Z_u$. $Y$ is continuous ($Z_0=0$) and adapted. For $t\le s$ the right side of \eqref{eq:Kn} with $\vartheta=\varepsilon w^{-1}\one_{[s,s+w]}$ at $Y$ is $0$. For $t=s+u$ the input is $(\mathrm k*\vartheta_0)(u)$, and the time shift of stochastic integrals gives $\int_0^{s+u}\mathrm k(s+u-r)\sigma(Y_r)\dd B_r=\int_0^u\mathrm k(u-v)\sigma(Z_v)\dd W_v$. So $Y$ solves the pulse equation and equals $\xt^s$ by Proposition~\ref{prop:wp}(a). For each $\omega$, $s\mapsto B_{s+\cdot}(\omega)-B_s(\omega)$ is continuous into $C([0,\infty))$, and for each $s$ measurable in $\omega$, so it is jointly measurable, and composing with $\tilde\Psi$ and the continuous evaluation $(z,u)\mapsto z_u$ gives the measurability claim.
\end{proof}

The Poisson-immigration solution of Section~\ref{sec:poisson} is built from solutions with rounded immigrant times and we need to control the error of the rounding at fixed $\mathrm k$.

\begin{lemma}[$L^1$-stability in the input density]\label{lem:stab}
Let $\vartheta,\vartheta'$ be as in Proposition~\ref{prop:wp}(a), and $X,X'$ the solutions on one $B$. For $R>0$ and $\Gamma_R\ge\max_{[0,R]}(\mathrm k*\vartheta)\vee\max_{[0,R]}(\mathrm k*\vartheta')$ put $\mathsf d:=\int_0^R|\vartheta(s)-\vartheta'(s)|\dd s$ and $\mathsf M_2:=\mathsf M_2(\Gamma_R,C,R)$ (Lemma~\ref{lem:apriori}(a)). Then
\[
\begin{gathered}\E\sup_{t\le R}|X_t-X'_t|\le L(R)\,(\mathsf d+\mathsf d^{1-\xi}),\\ L(R):=Ce^{h(0)R^2}\big(1+(a+h(0)R)R\big)+\mathsf c_1C\,R^{1/2}(4\mathsf M_2)^{\xi-\frac12}\big(Ce^{h(0)R^2}\big)^{1-\xi}.\end{gathered}
\]
In particular, if $\vartheta=\vartheta'$ a.e.\ on $[0,R]$, then $X=X'$ on $[0,R]$ a.s.
\end{lemma}

\begin{proof}
Once again, the proof heavily relies on Tanaka's formula.

\emph{Step 1 (difference).}\phantomsection\label{lem:stab_proof_step_1} By Lemma~\ref{lem:drift}(a) and Proposition~\ref{prop:wp}(a) ($X,X'\ge0$), $\Delta:=X-X'$ satisfies
\[
\Delta_t=\int_0^t\big(C(\vartheta-\vartheta')(r)-a\Delta_r+(h*\Delta)(r)\big)\dd r+C\int_0^t\big(\sigma(X_r)-\sigma(X'_r)\big)\dd B_r .
\]
\emph{Step 2 ($\E|\Delta|$).}\phantomsection\label{lem:stab_proof_step_2} By \eqref{eq:sigma}, $\dd\langle\Delta\rangle\le C^2|\Delta|^{2\xi}\dd t$, so $\int_0^R\one_{\{\Delta>0\}}\Delta^{-1}\dd\langle\Delta\rangle<\infty$ a.s.\ as in Lemma~\ref{lem:cmp}, $L^0(\Delta)\equiv0$ by the local-time lemma \cite{RY}, and Tanaka's formula (with $\operatorname{sgn}(0):=-1$) gives $|\Delta_t|=\int_0^t\operatorname{sgn}(\Delta_r)\dd\Delta_r$. The stochastic part has mean $0$ (its integrand has square $\le C^2(1+2X^2+2X'^2)$, integrable by Proposition~\ref{prop:wp}(a)). In the drift, $\operatorname{sgn}(\Delta)(-a\Delta)\le0$ and $\operatorname{sgn}(\Delta)(h*\Delta)\le h*|\Delta|$. With $f(t):=\E|\Delta_t|$ and $0\le h\le h(0)$,
\[
f(t)\le C\mathsf d+h(0)R\int_0^tf(r)\dd r\quad(t\le R),\qquad\text{hence}\qquad f(t)\le C\mathsf d\,e^{h(0)R^2}\ \ (t\le R).
\]
\emph{Step 3 (supremum).}\phantomsection\label{lem:stab_proof_step_3} From Step~1, with $N_t:=\int_0^t(\sigma(X_r)-\sigma(X'_r))\dd B_r$,
\[
\sup_{t\le R}|\Delta_t|\le C\mathsf d+(a+h(0)R)\int_0^R|\Delta_r|\dd r+C\sup_{t\le R}|N_t| .
\]
By BDG, Jensen's inequality and \eqref{eq:sigma}, $\E\sup_{t\le R}|N_t|\le\mathsf c_1(\int_0^R\E|\Delta_r|^{2\xi}\dd r)^{1/2}$. Since $2\xi=(2-2\xi)\cdot1+(2\xi-1)\cdot2$, H\"older's inequality gives $\E|\Delta_r|^{2\xi}\le f(r)^{2-2\xi}(\E\Delta_r^2)^{2\xi-1}$ (for $\xi=\frac12$ the second factor is $1$, with $0^0:=1$), and $\E\Delta_r^2\le2\E X_r^2+2\E X_r'^2\le4\mathsf M_2$. With Step~2, $\E\sup_{t\le R}|N_t|\le\mathsf c_1R^{1/2}(4\mathsf M_2)^{\xi-\frac12}(C\mathsf d\,e^{h(0)R^2})^{1-\xi}$.
\end{proof}

\section{\texorpdfstring{Poisson immigration and the reduction}{Poisson immigration and the reduction}}\label{sec:poisson}

This section reduces Theorem~\ref{thm:main} to three estimates on single immigrants. Section~\ref{subsec:poisetting} introduces the approximating scheme, in which the drift is replaced by immigrants at the points of a Poisson process, and Section~\ref{subsec:construction} constructs its solutions. Section~\ref{subsec:convstate} states their convergence and moments. The proofs are in Appendix~\ref{app:conv}. Section~\ref{sec:variance} bounds the conditional variance of the scheme given the noise from below by a functional of single immigrants, and Section~\ref{subsec:twocopies} relates this variance to the distance between two copies of the scheme. Section~\ref{subsec:PZ} contains the marked Paley--Zygmund lemma and the mark used in this paper. Section~\ref{subsec:inputs} states the three estimates \Qone, \Mone{} and \MPb, and Section~\ref{subsec:coupling} proves Theorem~\ref{thm:main} assuming them.

\subsection{Setting}\label{subsec:poisetting}
From now on, $(k_n)$ is a sequence of finite exponential sums satisfying \Pone{} (Definition~\ref{def:family}). For each $n$ the objects of Sections~\ref{sec:markov}--\ref{sec:seeds} for $\mathrm k=k_n$ carry an index $n$: $C_n$, $a_n$, $h_n$, $\rho_{0,n}$, $\Theta_n$. Immigrant masses $\varepsilon_n>0$ and pulse widths $w_n>0$ are given, and $b>0$ is fixed. We assume
\begin{equation}\label{eq:coupling}
\varepsilon_nC_n^2\to0,\qquad w_nC_n\to0,\qquad\bar e:=\sup_n\varepsilon_nC_n<\infty ;
\end{equation}
by Remark~\ref{rem:family} the coupling $\varepsilon_n=\etan$, $w_n=\etan^2$ satisfies \eqref{eq:coupling}. Put $\iota_n:=w_n^{-1}\one_{[0,w_n]}$, $\bar\iota_n(v):=\min(v^+/w_n,1)=\int_{-\infty}^v\iota_n$, and $p_n:=k_n*\iota_n$ (extended by $0$ to $(-\infty,0]$), and $0\le p_n\le C_n$.

\begin{definition}[Configurations, inputs and lone immigrants]\label{def:config}
\begin{enumerate}[label=(\alph*)]
\item\label{def:config_a} A configuration is a counting measure $\mu$ on $[0,\infty)$ with $\mu[0,t]<\infty$ for all $t$. $\cN$ denotes the set of configurations, with the $\sigma$-field generated by the maps $\mu\mapsto\mu(A)$, $A\subset[0,\infty)$ Borel.
\item\label{def:config_b} For $\mu\in\cN$ the immigration density and the input are
\[
\vartheta^\mu_n:=\varepsilon_n\sum_{s\in\mu}\iota_n(\cdot-s),\qquad g^\mu_n:=k_n*\vartheta^\mu_n=\varepsilon_n\sum_{s\in\mu}p_n(\cdot-s),
\]
with points counted with multiplicity.
\item\label{def:config_c} $F_n(B,\mu)$ denotes the solution of Proposition~\ref{prop:wp}(a) with kernel $k_n$ and density $\vartheta=\vartheta^\mu_n$, and $\Psi_{n,\mu}$ the corresponding Borel map, so that $F_n(B,\mu)=\Psi_{n,\mu}(B)$ a.s.
\item\label{def:config_d} The lone pulse immigrant born at $s\ge0$ is $\xt^{n,s}:=F_n(B,\delta_s)$: a single pulse of mass $\varepsilon_n$ and width $w_n$, with kernel $k_n$.
\end{enumerate}
\end{definition}

\noindent Since $\mu$ has finitely many points in every bounded interval and $\iota_n$ is bounded, $\vartheta^\mu_n\ge0$ is locally bounded, so Proposition~\ref{prop:wp}(a) applies.

Let $\Pi_n$ and $\Pi'_n$ be Poisson processes on $[0,\infty)$ with intensity $(b/\varepsilon_n)\dd s$, such that $\Pi_n$, $\Pi'_n$ and $B$ are independent, and $(\cF_t)$ be the augmentation of $\sigma(\Pi_n,\Pi'_n)\vee\sigma(B_r:r\le t)$. $B$ is an $(\cF_t)$-Brownian motion because it is independent of $(\Pi_n,\Pi'_n)$, and $(\cF_t)$ satisfies the usual conditions: conditionally on $(\Pi_n,\Pi'_n)$, $B$ is a Brownian motion, and the augmented Brownian filtration is right-continuous (Blumenthal's zero--one law), so $\cF_{t+}=\cF_t$.

\subsection{Construction}\label{subsec:construction}

Solutions with the random input $g^{\Pi_n}_n$ need the solution map to depend measurably on the configuration. The next lemma constructs it from countably many deterministic configurations.

\begin{lemma}[The Poisson-immigration solution]\label{lem:meas}
Fix $n$.
\begin{enumerate}[label=(\alph*)]
\item\label{lem:meas_a} There is a Borel map $\Phi_n:\cN\times C([0,\infty))\to C([0,\infty))$ such that, for every configuration $\mu$ and every Brownian motion $B$ on every filtered space, $\Phi_n(\mu,B)=F_n(B,\mu)$ a.s.
\item\label{lem:meas_b} Let $\Lambda$ be an $\cN$-valued random variable independent of $B$, and $(\cF^\Lambda_t)$ the augmentation of $\sigma(\Lambda)\vee\sigma(B_r:r\le t)$ (it satisfies the usual conditions: conditionally on $\Lambda$, $B$ is a Brownian motion, and the augmented Brownian filtration is right-continuous by Blumenthal's zero--one law). Then $B$ is an $(\cF^\Lambda_t)$-Brownian motion, and $V:=\Phi_n(\Lambda,B)$ is continuous, nonnegative and $(\cF^\Lambda_t)$-adapted, and $V_t=g^\Lambda_n(t)+\int_0^tk_n(t-r)\sigma(V_r)\dd B_r$ a.s.\ for every $t$. For every measurable $f\ge0$ on $\cN\times C([0,\infty))^2$, $\E f(\Lambda,V,B)=\int\E f(\mu,\Phi_n(\mu,B),B)\,\PP_\Lambda(\dd\mu)$.
\item\label{lem:meas_c} If $\mu\le\mu'$ are configurations, then $\Phi_n(\mu,B)\le\Phi_n(\mu',B)$ a.s. For $\Lambda$ as in (b), $(s,\omega)\mapsto\Phi_n(\Lambda+\delta_s,B)$ is jointly measurable, and for every $s\ge0$, a.s., $\Phi_n(\Lambda,B)\le\Phi_n(\Lambda+\delta_s,B)$ and $\Phi_n(\delta_s,B)\le\Phi_n(\Lambda+\delta_s,B)$.
\end{enumerate}
\end{lemma}
\begin{proof}
We first round the immigrant times up to a dyadic grid. Restricted to a bounded window the rounded configurations take countably many values, so the solution maps compose to a Borel map. Lemma~\ref{lem:stab} shows that the rounded solutions converge to the true one fast enough for an almost sure limit. For the random configuration, the equation is verified through left Riemann sums, which are jointly measurable and do not involve the filtration.

\emph{Step 1 (rounded configurations).}\phantomsection\label{lem:meas_proof_step_1} For $k\ge1$ let $u_k(s):=2^{-k}\lceil2^ks\rceil\ge s$ and $\varrho_k(\mu):=\mu\circ u_k^{-1}$, a measurable map $\cN\to\cN$. For $R\in\N$ let $\pi_R(\mu):=\mu|_{[0,R+1]}$. Then $\pi_R\circ\varrho_k$ takes values in the countable set $\mathcal D_{k,R}$ of finite counting measures on $2^{-k}\N_0\cap[0,R+1]$, and
\[
\Phi^{k,R}(\mu,{\mathfrak w}):=\sum_{\nu\in\mathcal D_{k,R}}\one_{\{\pi_R\varrho_k(\mu)=\nu\}}\Psi_{n,\nu}({\mathfrak w})
\]
is a Borel map on $\cN\times C([0,\infty))$.

\emph{Step 2 (rounding error on $[0,R]$).}\phantomsection\label{lem:meas_proof_step_2} Fix $\mu,k,R$ and $\mu^{k,R}:=\pi_R\varrho_k(\mu)$. For $t\le R$, points $s>R$ of $\mu$ and points $u_k(s)>R$ contribute nothing to the densities at $t$, since $\iota_n(t-s)=0$ for $s>t$. Points $s\le R$ have $u_k(s)\le s+2^{-k}\le R+1$ and are kept by $\pi_R$. Single shifted pulses cost little in $L^1$: for $u,s\ge0$,
\begin{equation}\label{eq:meas-shift}
\int_\R|\iota_n(t-u)-\iota_n(t-s)|\dd t=\frac{\Leb\big([u,u+w_n]\,\triangle\,[s,s+w_n]\big)}{w_n}=\frac{2\min(|u-s|,w_n)}{w_n}\le\frac{2|u-s|}{w_n}.
\end{equation}
Summing \eqref{eq:meas-shift} over the points of $\mu$ in $[0,R]$, with $u=u_k(s)$ and $u_k(s)-s\le2^{-k}$,
\[
\int_0^R\big|\vartheta^\mu_n-\vartheta^{\mu^{k,R}}_n\big|\le\varepsilon_n\sum_{s\in\mu\cap[0,R]}\frac{2(u_k(s)-s)}{w_n}\le \mathsf d_k:=\frac{2\varepsilon_n\mu[0,R]}{w_n}2^{-k}.
\]

\emph{Step 3 (a.s.\ convergence for fixed $\mu$).}\phantomsection\label{lem:meas_proof_step_3} By Lemma~\ref{lem:stab} (with $\Gamma_R:=\varepsilon_nC_n\mu[0,R+1]$, which bounds both inputs on $[0,R]$ uniformly in $k$) and Step~2, $\E\sup_{t\le R}|\Phi^{k,R}(\mu,B)_t-F_n(B,\mu)_t|\le L_n(R)(\mathsf d_k+\mathsf d_k^{1-\xi})$, which is summable in $k$ since $1-\xi>0$. By Markov's inequality and the Borel--Cantelli lemma, $\Phi^{k,R}(\mu,B)\to F_n(B,\mu)$ uniformly on $[0,R]$, a.s., for every $\mu$ and $R$.

\emph{Step 4 ((a)).}\phantomsection\label{lem:meas_proof_step_4} Let $A$ be the set of $(\mu,{\mathfrak w})$ such that for every $R\in\N$ the restrictions of $\Phi^{k,R}(\mu,{\mathfrak w})$ to $[0,R]$ are Cauchy in $C([0,R])$ and the limits $\phi_R$ satisfy $\phi_{R'}|_{[0,R]}=\phi_R$ for $R<R'$. $A$ is Borel. On $A$ let $\Phi_n(\mu,{\mathfrak w})$ be the path whose restriction to $[0,R]$ is $\phi_R$ and outside of $A$ let $\Phi_n:=0$. By Step~3, $(\mu,B)\in A$ a.s.\ and $\Phi_n(\mu,B)=F_n(B,\mu)$ a.s.

\emph{Step 5 ((b): Brownian motion, sign, adaptedness, law).}\phantomsection\label{lem:meas_proof_step_5} Since $\Lambda$ is independent of $B$ and $B$ has independent increments, $B_{t+h}-B_t$ is independent of $\sigma(\Lambda)\vee\sigma(B_r:r\le t)$, hence of its augmentation $\cF^\Lambda_t$, so $B$ is an $(\cF^\Lambda_t)$-Brownian motion. By Fubini's theorem over the product law of $(\Lambda,B)$ and (a), $V\ge0$ a.s., and the identity for $\E f(\Lambda,V,B)$ holds. For $t\le R$ each $\Psi_{n,\nu}(B)_t$ is a.s.\ equal to a $\sigma(B_r:r\le t)$-measurable variable (Proposition~\ref{prop:wp}(a)), so $\Phi^{k,R}(\Lambda,B)_t$ is $\cF^\Lambda_t$-measurable, and so is its limit $V_t$ (by Fubini's theorem and Step~4, $(\Lambda,B)\in A$ a.s., so $\Phi^{k,R}(\Lambda,B)_t\to V_t$ a.s.).

\emph{Step 6 ((b): the equation).}\phantomsection\label{lem:meas_proof_step_6} We use the following fact on left Riemann sums \cite{RY}: if $W$ is an $(\mathcal G_r)$-Brownian motion and $H$ is continuous and $(\mathcal G_r)$-adapted on $[0,t]$, then $\sum_{i<k}H_{t_i}(W_{t_{i+1}}-W_{t_i})\to\int_0^tH_r\dd W_r$ in probability as $k\to\infty$, for $t_i:=it/k$. Fix $t$ and put
\[
S_k(\mu,{\mathfrak w}):=\sum_{i<k}k_n(t-t_i)\sigma(\Phi_n(\mu,{\mathfrak w})_{t_i})\,(\mathfrak w_{t_{i+1}}-\mathfrak w_{t_i}),
\]
a Borel function. 

\emph{Fixed $\mu$:} by (a), $\Phi_n(\mu,B)=F_n(B,\mu)$ a.s., which is continuous and adapted to the augmented filtration of $B$. The above fact, with $H_r=k_n(t-r)\sigma(F_n(B,\mu)_r)$, and the equation of $F_n(B,\mu)$ give $p_k(\mu):=\PP(|S_k(\mu,B)-(\Phi_n(\mu,B)_t-g^\mu_n(t))|>\delta)\to0$ for every $\delta>0$.

\emph{Random $\Lambda$:} by Fubini's theorem and dominated convergence ($0\le p_k\le1$), $\PP(|S_k(\Lambda,B)-(V_t-g^\Lambda_n(t))|>\delta)=\int p_k\dd\PP_\Lambda\to0$. On the other hand, $V$ is continuous and $(\cF^\Lambda_t)$-adapted (Step~5) and $B$ is an $(\cF^\Lambda_t)$-Brownian motion, so the fact above with $H_r=k_n(t-r)\sigma(V_r)$ gives $S_k(\Lambda,B)\to\int_0^tk_n(t-r)\sigma(V_r)\dd B_r$ in probability. Limits in probability are a.s.\ unique, which gives the equation.

\emph{Step 7 ((c)).}\phantomsection\label{lem:meas_proof_step_7} For $\mu\le\mu'$, $\vartheta^\mu_n\le\vartheta^{\mu'}_n$, and Proposition~\ref{prop:wp}(b) with (a) gives the first claim. $(s,\mu)\mapsto\mu+\delta_s$ is measurable, which gives joint measurability. For fixed $s$, $\Lambda\le\Lambda+\delta_s$ and $\delta_s\le\Lambda+\delta_s$. Now Fubini's theorem over $(\Lambda,B)$ and the first claim yield the inequalities.
\end{proof}

\begin{remark}[Versions]\label{rem:versions}
From now on we set $V^n:=\Phi_n(\Pi_n,B)$ and $V'^n:=\Phi_n(\Pi'_n,B)$. For each $s$, $\Phi_n(\delta_s,B)$ and the version of $\xt^{n,s}$ given by Lemma~\ref{lem:pulseshift} are both versions of $F_n(B,\delta_s)$, and both are jointly measurable in $(s,\omega)$. Due to Fubini's theorem they agree for a.e.\ $s$, a.s. So integrals over $s$ of functionals of $\xt^{n,s}_T$ do not depend on the version, up to a null set.
\end{remark}

\subsection{\texorpdfstring{Convergence and moments}{Convergence and moments}}\label{subsec:convstate}

The two copies $V^n$, $V'^n$ of Remark~\ref{rem:versions} must converge, jointly with $B$, to two solutions of \eqref{eq:main} driven by one Brownian motion, and the distance between them must pass to the limit. The next two propositions give the convergence and the moment bounds needed for uniform integrability. Their proofs are in Appendix~\ref{app:conv}.

\begin{proposition}[Joint closedness of the scheme]\label{prop:jointclose}\label{lem:jointclose}
Assume \eqref{eq:coupling}. The laws of $(V^n,V'^n,B)$ on $C([0,\infty))^3$ are tight. Every limit point is the law of a triple $(X,X',W)$ on a filtered space on which $W$ is a Brownian motion and $X$, $X'$ are nonnegative, continuous, adapted solutions of \eqref{eq:main} with data $(b,1)$, both driven by $W$.
\end{proposition}

\begin{proposition}[Moments]\label{prop:H5}
Assume \eqref{eq:coupling}. Then $\sup_n\E(V^n_T)^4<\infty$, $\E V^n_T=b(K_n*\iota_n)(T)\le bK(T)$, and $\E\,\Phi_n(\Pi_n+\delta_s,B)_T^2<\infty$ for all $n$ and $s$. If moreover $b\le1$, then $\sup_n\E(V^n_T)^2\le\mathsf M^\natural_2\,b$ with $\mathsf M^\natural_2$ independent of $b$. The same holds for $V'^n$.
\end{proposition}

\subsection{\texorpdfstring{The counting functionals}{The counting functionals}}\label{sec:criterion}\label{sec:variance}

We keep the Setting of Section~\ref{subsec:poisetting}. For $\varsigma>0$ and a level $\y>0$ put
\begin{gather*}
G^\varsigma_n:=\frac1{\varepsilon_n}\int_0^T\big((\xt^{n,s}_T-\varsigma)^+\big)^2\dd s,\qquad H_n:=\frac{\y^2}{\varepsilon_n}\Leb\{s\in I:\xt^{n,s}_T>\y\},
\end{gather*}
with the jointly measurable version of Lemma~\ref{lem:pulseshift} (Remark~\ref{rem:versions}). These are functionals of $B$ alone and do not depend on $b$. For the Poisson-immigration solution put $p^\varsigma_n:=\PP(V^n_T\le\varsigma\,|\,B)$ and let $\Var(V^n_T|B)$ be the conditional variance. Concretely, with $f_{\mathfrak w}(\mu):=\Phi_n(\mu,{\mathfrak w})_T$, independence of $\Pi_n$ and $B$ gives the regular versions $p^\varsigma_n=\PP_{\Pi_n}(f_B(\Pi_n)\le\varsigma)$ and $\Var(V^n_T|B)=\Var_{\PP_{\Pi_n}}(f_B(\Pi_n))$ (where finite).

\subsection{A conditional lower bound}

For a Poisson process $\eta$ with intensity $\lambda$ and $F=f(\eta)$, the difference operator (or add-one cost) at $x$ is $D_xF:=f(\eta+\delta_x)-f(\eta)$, the change of $F$ when a point is added at $x$. For a function $g$, the first-order Wiener--It\^o integral (compensated Poisson integral) is $I(g):=\int g(x)\,\eta(\dd x)-\int g(x)\,\lambda(\dd x)$ \cite{LP17}. The next lemma bounds the variance of $F$ from below by the integrated squared mean of its add-one cost. Corollary~\ref{cor:lb} applies it conditionally on $B$, where the add-one cost is the increase of $V^n_T$ caused by one additional immigrant.

\begin{lemma}[First-chaos lower bound]\label{lem:mecke}
Let $\eta$ be a Poisson process on a measurable space $(\mathbb X,\mathcal X)$ with $\sigma$-finite intensity measure $\lambda$, and $f$ a measurable function on the space of counting measures with $F:=f(\eta)\in L^2$. Assume $\E|f(\eta+\delta_x)|<\infty$ for $\lambda$-a.e.\ $x$, and put $\bar g(x):=\E f(\eta+\delta_x)-\E f(\eta)$. Then $\int\bar g^2\dd\lambda\le\Var F$.
\end{lemma}

\begin{proof}
We test $F$ against the first-order Wiener--It\^o integral $I(\bar g)$. By Mecke's formula their covariance is $\int\bar g^2\dd\lambda$, and by Campbell's formula the variance of $I(\bar g)$ is also $\int\bar g^2\dd\lambda$. The Cauchy--Schwarz inequality then yields the claim. A truncation makes all integrals finite.

\emph{Step 1 (truncation).}\phantomsection\label{lem:mecke_proof_step_1} Choose $A_k\uparrow\mathbb X$ with $\lambda(A_k)<\infty$ and put $g_k:=\bar g\one_{A_k\cap\{|\bar g|\le k\}}$ ($\bar g$ is measurable by Fubini's theorem and finite $\lambda$-a.e.). Then $g_k$ is bounded, vanishes off $A_k$, $g_k\bar g=g_k^2$ and $g_k^2\uparrow\bar g^2$ $\lambda$-a.e.

\emph{Step 2 (covariance).}\phantomsection\label{lem:mecke_proof_step_2} By Campbell's formula \cite{LP17}, $\int|g_k|\dd\eta\in L^2$, so $\E[|F|\int|g_k|\dd\eta]<\infty$. By Mecke's formula \cite{LP17} with $h=|g_k(x)||f(\eta)|$, $\int|g_k(x)|\E|f(\eta+\delta_x)|\lambda(\dd x)<\infty$, so Mecke's formula applies to $h=g_k(x)f(\eta)$, and with $I(g_k):=\int g_k\dd\eta-\int g_k\dd\lambda$,
\[
\operatorname{Cov}\big(F,I(g_k)\big)=\int g_k(x)\big(\E f(\eta+\delta_x)-\E F\big)\lambda(\dd x)=\int g_k^2\dd\lambda .
\]
\emph{Step 3 (Cauchy--Schwarz).}\phantomsection\label{lem:mecke_proof_step_3} By Campbell's formula $\E I(g_k)^2=\int g_k^2\dd\lambda$, so $(\int g_k^2\dd\lambda)^2\le\Var F\int g_k^2\dd\lambda$ and $\int g_k^2\dd\lambda\le\Var F$. Monotone convergence finishes the statement.
\end{proof}

\begin{remark}
Lemma~\ref{lem:mecke} is the first term of the chaos expansion of Poisson functionals \cite{LP11}. It is a lower bound on the variance. The Poisson--Poincar\'e inequality is the corresponding upper bound $\Var F\le\E\int(f(\eta+\delta_x)-f(\eta))^2\lambda(\dd x)$, which would be useless here.
\end{remark}

The add-one cost of an immigrant is bounded below by the lone immigrant on the event where the base solution is small and needs only monotonicity in the input. 

\begin{lemma}[Comparison below a threshold]\label{lem:cmpthr}
Let $\Lambda$ be as in Lemma~\ref{lem:meas}(b), $s\ge0$, $t\ge0$ and $\varsigma\ge0$. Then a.s.
\[
\Phi_n(\Lambda+\delta_s,B)_t-\Phi_n(\Lambda,B)_t\ \ge\ \big(\Phi_n(\delta_s,B)_t-\varsigma\big)^+\,\one_{\{\Phi_n(\Lambda,B)_t\le\varsigma\}}\ \ge0 .
\]
\end{lemma}

\begin{proof}
By Lemma~\ref{lem:meas}(c), the left side is $\ge0$, and on $\{\Phi_n(\Lambda,B)_t\le\varsigma\}$ it is $\ge\Phi_n(\Lambda+\delta_s,B)_t-\varsigma\ge\Phi_n(\delta_s,B)_t-\varsigma$. The maximum of the two lower bounds is the claim.
\end{proof}

\begin{corollary}[Conditional lower bound]\label{cor:lb}
Assume \eqref{eq:coupling}. For every $n$ and $\varsigma>0$, a.s., $b\,(p^\varsigma_n)^2G^\varsigma_n\le\Var(V^n_T\,|\,B)$.
\end{corollary}

\begin{proof}
  We write $\mathfrak w$ for a generic element of $C([0,\infty))$, i.e.\ a deterministic path. Maps such as $\Phi_n(\mu,\mathfrak w)$ are Borel functions of a configuration and a path, and statements ``for $\PP_B$-a.e.\ $\mathfrak w$'' are statements about the possible values of $B$.
We apply Lemma~\ref{lem:mecke} for fixed $B={\mathfrak w}$ to $f_{\mathfrak w}(\Pi_n)$, and bound the mean add-one cost by Lemma~\ref{lem:cmpthr}.

\emph{Step 1 (integrability).}\phantomsection\label{cor:lb_proof_step_1} By Proposition~\ref{prop:H5} and Fubini's theorem over the product law of $(\Pi_n,B)$ (and over $s\in[0,T]$), for $\PP_B$-a.e.\ ${\mathfrak w}$: $f_{\mathfrak w}(\Pi_n)\in L^2$ and $\E|f_{\mathfrak w}(\Pi_n+\delta_s)|<\infty$ for a.e.\ $s\in[0,T]$. For $s\ge T$ and every $\mu$, $\vartheta^{\mu+\delta_s}_n=\vartheta^\mu_n$ on $[0,T)$, so Lemma~\ref{lem:stab} gives $\Phi_n(\mu+\delta_s,B)_T=\Phi_n(\mu,B)_T$ a.s. By Fubini's theorem, for a.e.\ ${\mathfrak w}$ and a.e.\ $s\ge T$, $f_{\mathfrak w}(\Pi_n+\delta_s)=f_{\mathfrak w}(\Pi_n)$ a.s.

\emph{Step 2 (the add-one cost).}\phantomsection\label{cor:lb_proof_step_2} By Lemma~\ref{lem:cmpthr} with $\Lambda=\Pi_n$, $t=T$, and Fubini's theorem, for a.e.\ ${\mathfrak w}$ and a.e.\ $s\in[0,T]$, a.s.\ in $\Pi_n$,
\[
f_{\mathfrak w}(\Pi_n+\delta_s)-f_{\mathfrak w}(\Pi_n)\ge\big(\Phi_n(\delta_s,{\mathfrak w})_T-\varsigma\big)^+\one_{\{f_{\mathfrak w}(\Pi_n)\le\varsigma\}} .
\]
Taking the expectation over $\Pi_n$: $\bar g_{\mathfrak w}(s)\ge(\Phi_n(\delta_s,{\mathfrak w})_T-\varsigma)^+p^\varsigma_n({\mathfrak w})\ge0$, and $\bar g_{\mathfrak w}(s)=0$ for a.e.\ $s\ge T$.

\emph{Step 3 (Lemma~\ref{lem:mecke}).}\phantomsection\label{cor:lb_proof_step_3} With $\lambda=(b/\varepsilon_n)\dd s$ on $[0,\infty)$, for a.e.\ ${\mathfrak w}$,
\[
\Var(V^n_T|B={\mathfrak w})\ge\frac b{\varepsilon_n}\int_0^T\bar g_{\mathfrak w}(s)^2\dd s\ge b\,p^\varsigma_n({\mathfrak w})^2\,\frac1{\varepsilon_n}\int_0^T\big((\Phi_n(\delta_s,{\mathfrak w})_T-\varsigma)^+\big)^2\dd s ,
\]
and the last integral is $G^\varsigma_n$ by Remark~\ref{rem:versions}.
\end{proof}

\subsection{\texorpdfstring{Two copies}{Two copies}}\label{subsec:twocopies}

The next lemma identifies the conditional variance of Corollary~\ref{cor:lb} with the distance between two copies of the scheme driven by the same Brownian motion. This identity turns the variance bound into two different solutions (Theorem~\ref{thm:coupling}).

\begin{lemma}[Two copies]\label{lem:twocopies}
\begin{enumerate}[label=(\alph*)]
\item\label{lem:twocopies_a} $B$ is an $(\cF_t)$-Brownian motion, and $V^n$, $V'^n$ are continuous, nonnegative, $(\cF_t)$-adapted solutions of the equation with kernel $k_n$ and inputs $g^{\Pi_n}_n$, $g^{\Pi'_n}_n$ respectively.
\item\label{lem:twocopies_b} $\Var(V^n_T\,|\,B)=\frac12\E[(V^n_T-V'^n_T)^2\,|\,B]$ a.s.
\end{enumerate}
\end{lemma}

\begin{proof}
(a)\phantomsection\label{lem:twocopies_proof_a} $B$ is independent of $(\Pi_n,\Pi'_n)$, so $B_{t+\cdot}-B_t$ is independent of $\cF_t$. Lemma~\ref{lem:meas}(b) with $\Lambda=\Pi_n$ gives the claims for the augmentation of $\sigma(\Pi_n)\vee\sigma(B_r:r\le t)$, which is contained in $\cF_t$. Adaptedness persists, and the stochastic integral $\int_0^tk_n(t-r)\sigma(V^n_r)\dd B_r$ is the same for both filtrations, since in both it is the limit in probability of the same left Riemann sums \cite{RY}. The same holds for $V'^n$.
(b)\phantomsection\label{lem:twocopies_proof_b} With $f_{\mathfrak w}(\mu):=\Phi_n(\mu,{\mathfrak w})_T$, independence and Fubini's theorem give that, for $\PP_B$-a.e.\ ${\mathfrak w}$, $f_{\mathfrak w}(\Pi_n)$ and $f_{\mathfrak w}(\Pi'_n)$ are i.i.d.\ regular conditional versions of $V^n_T$, $V'^n_T$ given $B={\mathfrak w}$, square integrable by Proposition~\ref{prop:H5}. For i.i.d.\ square integrable $Y,Y'$, $\E(Y-Y')^2=2\Var Y$.
\end{proof}

\subsection{A marked Paley--Zygmund lemma}\label{sec:PZ}\label{subsec:PZ}

By \Qone{} below, $\E H_n$ is bounded away from $0$. The separation of the two copies needs more: $H_n$ must be of order one with probability bounded below. The plain Paley--Zygmund inequality would give this if $\E H_n^2$ were bounded, but we do not know whether it is. The next lemma splits $H_n$ into a part controlled in $L^2$ by a pair integral over marked immigrants and a part controlled in $L^1$ by a one-immigrant quantity. Lemma~\ref{lem:Hmacro} uses it.

\begin{definition}[Marks]\label{def:marks}
Let $I\subset[0,\infty)$ be an interval. A mark is a family of events $(E_s)_{s\in I}$ such that $(s,\omega)\mapsto\one_{E_s}(\omega)$ is jointly measurable. If the events are attached to immigrants indexed by their birth times $s$, the immigrant born at $s$ is called marked (on $\omega$) if $\omega\in E_s$. 
\end{definition}

The family $(E_s)$ is not a marking in the sense of marked point processes \cite{LP17}: $E_s$ is not an independent label but an event that, in our application, is determined by the Brownian increments after $s$.

\begin{lemma}[Marked Paley--Zygmund]\label{lem:markPZ}
Let $(x^s)_{s\in I}$ be nonnegative random variables, jointly measurable in $(s,\omega)$, let $\varepsilon,\y>0$, and let $(E_s)_{s\in I}$ be a mark (Definition~\ref{def:marks}). Set $H:=\y^2\varepsilon^{-1}\Leb\{s\in I:x^s>\y\}$, $H^\sharp:=\y^2\varepsilon^{-1}\Leb\{s\in I:x^s>\y,\ \omega\in E_s\}$, $H^\flat:=H-H^\sharp\ge0$, and
\[
\beta:=\frac1\varepsilon\int_I\PP(\{x^s>\y\}\cap E_s^c)\dd s,\qquad\Phi^\sharp:=\frac1{\varepsilon^2}\int_I\!\!\int_I\PP\big(\{x^s>\y\}\cap E_s\cap \{x^{s'}>\y\}\cap E_{s'}\big)\dd s\dd s'.
\]
\begin{enumerate}[label=(\alph*)]
\item\label{lem:markPZ_a} $\E H^\flat=\y^2\beta$ and $\E(H^\sharp)^2=\y^4\Phi^\sharp$.
\item\label{lem:markPZ_b} If $\E H\ge\mu>\y^2\beta$ and $\Phi^\sharp<\infty$, then $\PP\big(H\ge\frac12(\mu-\y^2\beta)\big)\ge(\mu-\y^2\beta)^2/(4\y^4\Phi^\sharp)$.
\end{enumerate}
\end{lemma}

\begin{proof}
Throughout, write $A_s:=\{x^s>\y\}\cap E_s$ (mass is alive above $\y$ and marked) and $A^\flat_s:=\{x^s>\y\}\cap E_s^c$ (mass is alive above $\y$ and not marked). By the joint measurability of $(s,\omega)\mapsto x^s(\omega)$ and $(s,\omega)\mapsto\one_{E_s}(\omega)$, the indicators $(s,\omega)\mapsto\one_{A_s}(\omega)$ and $(s,\omega)\mapsto\one_{A^\flat_s}(\omega)$ are jointly measurable, so the integrals below are random variables and Tonelli's theorem applies.

\emph{Step 1 (the three functionals as integrals).}\phantomsection\label{lem:markPZ_proof_step_1} Writing Lebesgue measures as integrals of indicators,
\[
H=\frac{\y^2}\varepsilon\int_I\one_{\{x^s>\y\}}\dd s,\qquad H^\sharp=\frac{\y^2}\varepsilon\int_I\one_{A_s}\dd s,\qquad H^\flat=\frac{\y^2}\varepsilon\int_I\one_{A^\flat_s}\dd s .
\]
For the last identity: $\{x^s>\y\}$ is the disjoint union of $A_s$ and $A^\flat_s$, so $\one_{\{x^s>\y\}}=\one_{A_s}+\one_{A^\flat_s}$, and integrating over $s\in I$ gives $H=H^\sharp+H^\flat$. In particular $0\le H^\sharp\le H$ and $H^\flat=H-H^\sharp\ge0$. All three are bounded by $\y^2|I|/\varepsilon$.

\emph{Step 2 (first moment of $H^\flat$; first half of (a)).}\phantomsection\label{lem:markPZ_proof_step_2} By Tonelli's theorem,
\[
\E H^\flat=\frac{\y^2}\varepsilon\int_I\E\one_{A^\flat_s}\dd s=\frac{\y^2}\varepsilon\int_I\PP\big(\{x^s>\y\}\cap E^c_s\big)\dd s=\y^2\beta .
\]

\emph{Step 3 (second moment of $H^\sharp$; second half of (a)).}\phantomsection\label{lem:markPZ_proof_step_3} The square of an integral is a double integral: for a nonnegative jointly measurable $f$, $\big(\int_If(s)\dd s\big)^2=\int_I\int_If(s)f(s')\dd s\dd s'$. With $f(s)=\one_{A_s}$,
\[
(H^\sharp)^2=\frac{\y^4}{\varepsilon^2}\int_I\int_I\one_{A_s}\one_{A_{s'}}\dd s\dd s'=\frac{\y^4}{\varepsilon^2}\int_I\int_I\one_{A_s\cap A_{s'}}\dd s\dd s' .
\]
By Tonelli's theorem, $\E(H^\sharp)^2=\frac{\y^4}{\varepsilon^2}\int_I\int_I\PP(A_s\cap A_{s'})\dd s\dd s'=\y^4\Phi^\sharp$. This proves (a).

\emph{Step 4 (the Paley--Zygmund inequality).}\phantomsection\label{lem:markPZ_proof_step_4} We use it in the following form: if $Z\ge0$ and $0<\E Z^2<\infty$, then
\begin{equation}\label{eq:PZ}
\PP\big(Z\ge\tfrac12\E Z\big)\ge\frac{(\E Z)^2}{4\,\E Z^2}.
\end{equation}
Indeed, split $\E Z$ according to whether $Z<\frac12\E Z$ or not, and apply the Cauchy--Schwarz inequality to the second part:
\[
\E Z=\E\big[Z\one_{\{Z<\frac12\E Z\}}\big]+\E\big[Z\one_{\{Z\ge\frac12\E Z\}}\big]\le\tfrac12\E Z+\big(\E Z^2\big)^{1/2}\PP\big(Z\ge\tfrac12\E Z\big)^{1/2}.
\]
Subtracting $\frac12\E Z$ and squaring gives \eqref{eq:PZ}.

\emph{Step 5 (proof of (b)).}\phantomsection\label{lem:markPZ_proof_step_5} Assume $\E H\ge\mu>\y^2\beta$ and $\Phi^\sharp<\infty$. 

\emph{The marked part has a positive mean:} by Step~1 and Step~2,
\[
\E H^\sharp=\E H-\E H^\flat\ge\mu-\y^2\beta>0 .
\]
\emph{Its second moment is finite and positive:} $\E(H^\sharp)^2=\y^4\Phi^\sharp<\infty$ by Step~3, and $\E(H^\sharp)^2>0$ because $H^\sharp\ge0$ has positive mean. We apply \eqref{eq:PZ} to $Z=H^\sharp$:
\[
\PP\big(H^\sharp\ge\tfrac12\E H^\sharp\big)\ge\frac{(\E H^\sharp)^2}{4\,\E(H^\sharp)^2}\ge\frac{(\mu-\y^2\beta)^2}{4\y^4\Phi^\sharp},
\]
where the last step uses $\E H^\sharp\ge\mu-\y^2\beta>0$ in the numerator and Step~3 in the denominator. Next, we pass from $H^\sharp$ to $H$: on the event $\{H^\sharp\ge\frac12\E H^\sharp\}$ we have, by Step~1 and the bound on $\E H^\sharp$,
\[
H\ge H^\sharp\ge\tfrac12\E H^\sharp\ge\tfrac12\big(\mu-\y^2\beta\big),
\]
so this event is contained in $\{H\ge\frac12(\mu-\y^2\beta)\}$. Hence $\PP\big(H\ge\frac12(\mu-\y^2\beta)\big)\ge(\mu-\y^2\beta)^2/(4\y^4\Phi^\sharp)$, which is (b).
\end{proof}

The lemma is useful only for a good choice of the mark. The next definition gives the mark used in this paper: an immigrant is marked if it has taken off at every dyadic time scale between the cutoff time $\etan$ and $T/4$.

\begin{definition}[Mass-profile mark]\label{def:mark}
Let $(k_n)$ satisfy \Pone, and put
\[
\ell_0:=T/4,\qquad\ell_k:=2^{-k}\ell_0\quad(k\ge0),\qquad J_n:=\max\{k\ge0:\ell_k\ge\etan\}\quad(\etan\le T/4).
\]
For $\hat\varepsilon_n>0$ and $s\ge0$ let $\xh^{n,s}$ be the point immigrant \eqref{eq:seed} of mass $\hat\varepsilon_n$ for $k_n$ born at $s$, and $S^{n,s}(\ell):=\int_s^{s+\ell}\xh^{n,s}_r\dd r$. For $\kappa>0$ and $u\in(0,1]$ the \emph{mass-profile mark} is the family of events
\[
E^{n,u}_s:=\bigcap_{k=0}^{J_n}\big\{S^{n,s}(\ell_k)\ge u\,\ell_k^\kappa\big\},\qquad s\in I .
\]
Put
\[
\kappa_-:=\frac{\frac32-\xi-\alpha}{1-\xi},\qquad\kappa_+:=1+\frac1{2\xi},\qquad\chi:=\kappa(1-\xi)+\xi+\alpha-\tfrac32 .
\]
\end{definition}

\noindent Then $\chi>0$ if and only if $\kappa>\kappa_-$. Except in Theorem~\ref{thm:M1}, where $\hat\varepsilon_n$ is arbitrary, the mark is used with $\hat\varepsilon_n=2\varepsilon_n$: by Theorem~\ref{thm:pp}, the point immigrant of double mass lies above the pulse born at the same time, outside a small event.

\begin{remark}[\texorpdfstring{An example of a mark}{An example of a mark}]\label{rem:markexample}
In Lemma~\ref{lem:markPZ} the mark is an arbitrary jointly measurable family of events and the lemma is true, but useless, for a trivial mark such as $E_s=\emptyset$ (then $H^\sharp=0$ and $\y^2\beta=\E H$). The mark used in this paper is the mass-profile mark of Definition~\ref{def:mark}: with the dyadic lags $\ell_k=2^{-k}T/4$, $0\le k\le J_n$, down to the cutoff time $\etan$, a level $u\in(0,1]$ and an exponent $\kappa>0$,
\[
E^{n,u}_s:=\bigcap_{k=0}^{J_n}\Big\{\int_s^{s+\ell_k}\xh^{n,s}_r\dd r\ \ge\ u\,\ell_k^\kappa\Big\},
\]
where $\xh^{n,s}$ is the point immigrant of mass $2\varepsilon_n$ born at $s$. The event $E^{n,u}_s$ is determined by the Brownian increments after $s$ (Corollary~\ref{cor:M1pulse}). This mark is not trivial: for $\y\in(0,\yzero]$ and $u$ with $\Bone u^{1-\xi}<\cQ(\y)|I|$, the first-moment bound (Theorem~\ref{thm:Q1}) and the cost bound (Corollary~\ref{cor:M1pulse}) give
\[
\liminf_{n\to\infty}\frac1{\varepsilon_n}\int_I\PP\big(\{\xt^{n,s}_T>\y\}\cap E^{n,u}_s\big)\dd s\ \ge\ \cQ(\y)|I|-\Bone u^{1-\xi}>0 ,
\]
so for large $n$ the event $E^{n,u}_s$ has probability at least of order $\varepsilon_n$ for a set of $s$ of positive measure. Conversely, $E^{n,u}_s\subset\{S^{n,s}(\ell_0)\ge u\ell_0^\kappa\}$, and $\PP(E^{n,u}_s)\le2\cS\varepsilon_n(u\ell_0^\kappa)^{\-\xi}\ell_0^{\xi-\frac12}$ by the tail bound of Lemma~\ref{lem:tail}(c). So the mark is an event of the same order $\varepsilon_n$ as survival, and the marked immigrants are, up to a small fraction, the surviving ones. Remark~\ref{rem:marking} explains the heuristics behind this choice.
\end{remark}

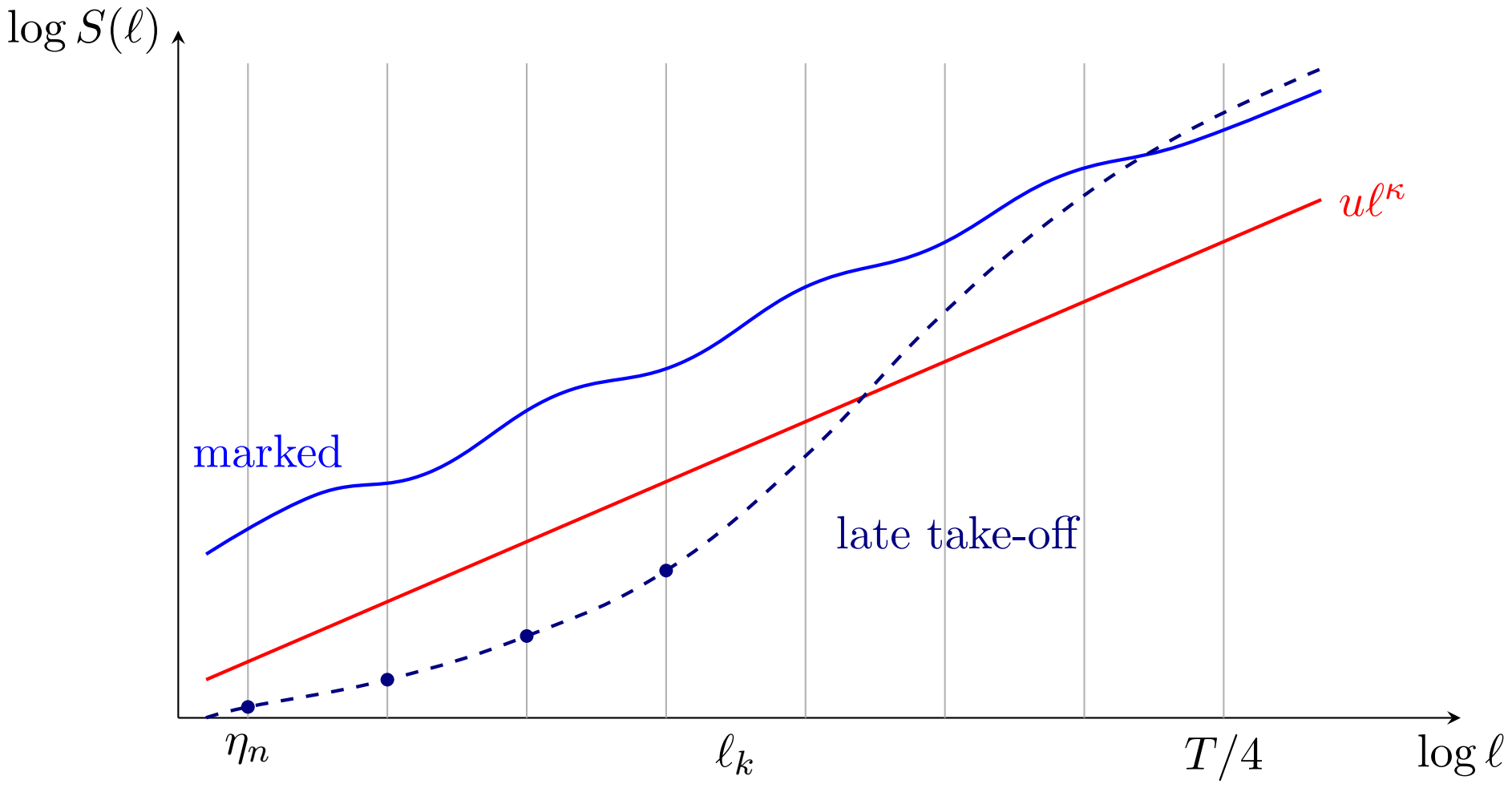
\begin{figure}[H]
\centering
\begin{tikzpicture}[x=1.15cm,y=0.9cm,>=stealth]
\draw[->] (0,0) -- (9.2,0) node[below] {$\log\ell$};
\draw[->] (0,0) -- (0,6.3) node[left] {$\log S(\ell)$};
\foreach \x in {0.5,1.5,...,7.5} \draw[gray!60] (\x,0) -- (\x,6);
\node[below] at (0.5,0) {$\eta_n$};
\node[below] at (7.5,0) {$T/4$};
\node[below] at (4,0) {$\ell_k$};
\draw[thick,red] (0.2,0.35) -- (8.2,4.75) node[right] {$u\ell^\kappa$};
\draw[thick,blue] plot[smooth,tension=0.7] coordinates {(0.2,1.5) (1.0,2.05) (1.8,2.25) (2.7,2.95) (3.6,3.25) (4.5,3.95) (5.4,4.3) (6.3,4.95) (7.2,5.25) (8.2,5.75)};
\node[blue,above left] at (1.3,2.15) {marked};
\draw[thick,blue!50!black,dashed] plot[smooth,tension=0.7] coordinates {(0.2,0.0) (0.5,0.1) (1.5,0.35) (2.5,0.75) (3.5,1.35) (4.5,2.4) (5.4,3.6) (6.3,4.6) (7.2,5.35) (8.2,5.95)};
\node[blue!50!black,below right] at (4.6,2.0) {late take-off};
\foreach \x/\y in {0.5/0.1,1.5/0.35,2.5/0.75,3.5/1.35} \fill[blue!50!black] (\x,\y) circle (1.6pt);
\end{tikzpicture}
\caption{The mass-profile mark, schematically, on doubly logarithmic axes. The integrated mass $S(\ell)=\int_s^{s+\ell}\xh^{n,s}_r\dd r$ of an immigrant must lie above the line $u\ell^\kappa$ (red) at every dyadic lag between $\etan$ and $T/4$ (grey). The solid curve is marked. The dashed curve belongs to an immigrant that may still survive, but took off late: it fails the mark at the small lags (dots). Such survivors are rare (Theorem~\ref{thm:M1}). Excluding them removes the pairs of immigrants that survive on the same piece of noise (Theorem~\ref{thm:MP}).}\label{fig:fig_mark}\label{fig:mark}
\end{figure}

\begin{remark}[What the marking does, in simple terms]\label{rem:marking}

  \emph{The problem.} $H_n$ counts (up to the factor $b/\y^2$) the conditional expected number of immigrants that are still above the level $\y$ at time $T$, given $B$. Its mean is of order one (Proposition~\ref{prop:EH}), and the separation of the two copies needs $H_n$ to be of order one with probability bounded from below (Proposition~\ref{prop:varlb}). To obtain this from the Paley--Zygmund inequality, one needs $\E H_n^2$, i.e.\ the probability that two immigrants born at $s<s'$ both survive, integrated over $(s,s')$. All immigrants are driven by the same Brownian motion, so two immigrants born close together can survive together, for the same reason: a favourable stretch of noise right after both birth times. We do not know whether $\E H_n^2$ is bounded in general. We only know that above the threshold it is not (Corollary~\ref{cor:above}).

\emph{What the mark does.} A mark is a rule that declares some survivors marked. It is an event $E_s$ determined by the noise after the birth time $s$, not an independent label as in marked point processes. Lemma~\ref{lem:markPZ} splits $H_n$ into marked and unmarked survivors and treats the two parts differently. For the unmarked survivors only their mean is needed, and it must be small. This mean is the one-immigrant cost $\beta_n$. For the marked survivors the second moment is needed, but only over pairs of marked immigrants, which gives the term $\Phi^\sharp_n$. A good mark therefore has to do two opposite things at once: it must be weak enough that almost all survivors are marked, and strong enough that marked survivors do not cluster.

\emph{The mark we use.} An immigrant is marked if it has taken off at every time scale: its integrated mass $\int_s^{s+\ell}\xh^{n,s}_r\dd r$ is at least $u\ell^\kappa$ at all dyadic lags $\ell\in[\etan,T/4]$ (Definition~\ref{def:mark}, where $\xh^{n,s}$ is the point immigrant of mass $2\varepsilon_n$ born at $s$). The two requirements then become the two conditions on $\kappa$.
\begin{itemize}
\item \emph{Few unmarked survivors ($\kappa>\kappa_-$).} An immigrant that has spent little mass up to the lag $\ell$ (below $u\ell^\kappa$) carries only a small mean to time $T$, of order $\varepsilon_nu^{1-\xi}\ell^{\chi}$ (Theorem~\ref{thm:M1}). Summed over the dyadic lags, these means are finite, and small for small $u$, if $\chi>0$, that is, if $\kappa>\kappa_-$. So survivors that fail the mark at some scale are rare (Corollary~\ref{cor:M1pulse}).
\item \emph{No clustering of marked survivors ($\kappa<\kappa_+$).} Let $s<s'$ with lag $r=s'-s$. If the older immigrant is marked, then by time $s'$ it has already spent mass at least of order $ur^\kappa$. Such a mass is a large deviation that has already happened at time $s'$: by the tail bound of Lemma~\ref{lem:tail} it has probability at most (a constant times) $\varepsilon_n(ur^\kappa)^{-\xi}r^{\xi-\frac12}$. The newer immigrant depends only on the noise after $s'$, hence is independent of this event, and survives with probability of order $\varepsilon_n$. So a marked pair at lag $r$ costs at most about $\varepsilon_n^2r^{-\kappa\xi+\xi-\frac12}$, which is integrable at $r=0$ if and only if $\kappa\xi-\xi+\frac12<1$, that is, $\kappa<\kappa_+$ (Theorem~\ref{thm:MP}).
\end{itemize}

\emph{Heuristic picture.} Clustering happens when two immigrants owe their survival to the same piece of noise. The mark requires each marked survivor to have ``paid for'' its own success at every scale down to the lag between the two immigrants. Then the older one's success is already decided by the time the younger one is born, and the younger one has to succeed on fresh noise. Marking thus converts a correlation into a product of two one-immigrant probabilities, at the price of discarding the few survivors that took off late.

\emph{Why $\xi<\xi_*$ matters.} Both requirements hold for some $\kappa$ if and only if $\kappa_-<\kappa_+$, that is, $\xi<\xi_*$ (Lemma~\ref{lem:window}). At $\xi=\xi_*$ no choice of levels at the dyadic lags keeps both bounds finite (Proposition~\ref{prop:obstruction}). For $\alpha=0$ one has $\xi_*=\frac12$, and the window is empty for every $\xi\ge\frac12$, consistent with pathwise uniqueness of Markovian equations \cite{YW}.

\emph{Relation to the truncated second moment method.} The marking is an instance of a standard method. When the second moment of a counting variable is inflated by rare, strongly correlated configurations, one applies the Paley--Zygmund inequality to a restricted count, consisting of the objects that satisfy a condition at every scale. The condition is chosen so that the restricted first moment is essentially unchanged while the restricted second moment is of the order of the first moment squared. For the maximum of branching random walk the condition is a barrier on the ancestral path of a particle (the modified second moment method, see e.g.\ \cite{BDZ16}). For thick points of the Gaussian free field it is a condition on the circle averages at all dyadic radii (perfect thick points, \cite{HMP10}). In our setting the objects are immigrants, the scales are the dyadic lags $\ell_k$, and the barrier is the lower barrier $u\ell^\kappa$ on the integrated mass. Two features are specific to our setting: the condition is placed on the integrated mass, whose large values have a tail bound that does not depend on the kernel (Lemma~\ref{lem:tail}), and the restriction only needs to give a positive probability (Lemma~\ref{lem:Hmacro}), not a sharp asymptotic.
\end{remark}

\subsection{Three inputs}\label{subsec:inputs}

The proof of Theorem~\ref{thm:main} in Section~\ref{subsec:coupling} uses three estimates on lone immigrants, which are proved in Sections~\ref{sec:Q1}, \ref{sec:mark} and~\ref{sec:MP}. We state them here. Let $(k_n)$ be family~B (Lemma~\ref{lem:famB}) with $\varepsilon_n=\etan$ and $w_n=\etan^2$. By Lemma~\ref{lem:famB} and Remark~\ref{rem:family}, \Pone, \Ponef, \Ptwo{} and \eqref{eq:coupling} hold. For $\y>0$, $\kappa>0$ and $u\in(0,1]$ let $E^{n,u}_s$ be the mass-profile mark of Definition~\ref{def:mark} with $\hat\varepsilon_n=2\varepsilon_n$, and let
\[\begin{gathered}
\beta_n(u):=\frac1{\varepsilon_n}\int_I\PP\big(\{\xt^{n,s}_T>\y\}\cap (E^{n,u}_s)^c\big)\dd s,\\\Phi^\sharp_n(u):=\frac1{\varepsilon_n^2}\int_I\!\!\int_I\PP\big(\{\xt^{n,s}_T>\y\}\cap E^{n,u}_s\cap \{\xt^{n,s'}_T>\y\}\cap E^{n,u}_{s'}\big)\dd s\dd s'
\end{gathered}\]
be the quantities $\beta$ and $\Phi^\sharp$ of Lemma~\ref{lem:markPZ} for $x^s=\xt^{n,s}_T$, $\varepsilon=\varepsilon_n$ and $E_s=E^{n,u}_s$.
\begin{itemize}
\item[\Qone] \emph{First moment} (Propositions~\ref{prop:Q1} and~\ref{prop:EH}). There are $\yzero>0$ and $n_5$ such that for every $\y\in(0,\yzero]$ there is $\cQ(\y)>0$ with $\PP(\xt^{n,s}_T>\y)\ge \cQ(\y)\varepsilon_n$ for all $n\ge n_5$ and $s\in I$. Consequently $\E H_n\ge\y^2\cQ(\y)|I|$ for $n\ge n_5$.
\item[\Mone] \emph{Cost of the mark} (Corollary~\ref{cor:M1pulse}). For every $\y>0$ and $\kappa>\kappa_-$ there is $\Bone<\infty$, which depends on $(\alpha,\xi,T,\cflat,\y,\kappa)$ but not on $u$, with $\limsup_{n\to\infty}\beta_n(u)\le\Bone u^{1-\xi}$ for every $u\in(0,1]$.
\item[\MPb] \emph{Marked pair bound} (Theorem~\ref{thm:MP}). For every $\y>0$, $\kappa\in(0,\kappa_+)$ and $u\in(0,1]$ there is $\Phisharp(u)<\infty$, which depends on $(\alpha,\xi,T,\y,\kappa,u)$, with $\Phi^\sharp_n(u)\le\Phisharp(u)$ for every $n$ with $\etan\le T/4$.
\end{itemize}
The constants $\yzero$, $\cQ(\y)$ and $n_5$ depend only on $(\alpha,\xi,T)$, the family and $\y$. By Lemma~\ref{lem:window}, an exponent $\kappa$ for which both \Mone{} and \MPb{} apply exists if and only if $\xi<\xi_*$.

\subsection{Two solutions on one Brownian motion}\label{app:coupling}\label{subsec:coupling}\label{sec:coupling}\label{sec:conclusion}

\noindent\emph{Setting.} Let $(k_n)$ be family~B, $\varepsilon_n=\etan$, $w_n=\etan^2$, and $b>0$, and let $\Pi_n,\Pi'_n,B,(\cF_t),V^n,V'^n$ be as in Section~\ref{subsec:poisetting} and Remark~\ref{rem:versions}. By Lemma~\ref{lem:famB} and Remark~\ref{rem:family}, \Pone, \Ponef, \Ptwo{} and \eqref{eq:coupling} hold.

\noindent\emph{Parameters.} Let $\xi\in[\frac12,\xi_*)$. Fix $\y\in(0,\yzero]$ (\Qone) and $\kappa\in(\kappa_-,\kappa_+)$ (the interval is nonempty because $\xi<\xi_*$, Lemma~\ref{lem:window}). Let $\Bone$ be the constant of \Mone, which depends on $\y$, $\kappa$, $T$, $\alpha$, $\xi$ and $\cflat$, but not on $u$. Choose $u\in(0,1]$ with $\Bone u^{1-\xi}<\cQ (\y)|I|$, and put $\betastar:=\frac12(\Bone u^{1-\xi}+\cQ (\y)|I|)<\cQ (\y)|I|$ and $\Phisharp:=\Phisharp(u)<\infty$, with $\Phisharp(u)$ from \MPb. By \Mone{} and \MPb{} there is $n_4\ge n_5$ with $\beta_n(u)\le\betastar$ and $\Phi^\sharp_n(u)\le\Phisharp$ for $n\ge n_4$. Put
\[
c_H:=\tfrac12\y^2\big(\cQ(\y)|I|-\betastar\big),\qquad p_0:=\frac{(\cQ (\y)|I|-\betastar)^2}{4\Phisharp},\qquad \bar b_0:=\frac{p_0\,\y}{8K(T)} .
\]
These constants and $n_4$ do not depend on $b$: they are defined through lone immigrants, which are functionals of $B$ alone.

The marked Paley--Zygmund lemma, with the three inputs, shows that the counting functional is of order one with probability bounded below, which gives the immigrant side of the proof of Proposition~\ref{prop:varlb}.

\begin{lemma}[$H_n$ is macroscopic]\label{lem:Hmacro}
For $n\ge n_4$, $\PP(H_n\ge c_H)\ge p_0$.
\end{lemma}

\begin{proof}
Apply Lemma~\ref{lem:markPZ} with $x^s=\xt^{n,s}_T$, $\varepsilon=\varepsilon_n$ and $E_s=E^{n,u}_s$ (a mark by Corollary~\ref{cor:M1pulse}, and the version of $\xt^{n,s}_T$ is jointly measurable by Lemma~\ref{lem:pulseshift}). Then $H=H_n$, $\beta=\beta_n(u)\le\betastar$ and $\Phi^\sharp=\Phi^\sharp_n(u)\le\Phisharp$. By \Qone, $\E H_n\ge\mu_*:=\y^2\cQ(\y)|I|>\y^2\betastar\ge\y^2\beta_n(u)$. Lemma~\ref{lem:markPZ}(b) with $\mu=\mu_*$, together with $\mu_*-\y^2\beta_n(u)\ge\y^2(\cQ(\y)|I|-\betastar)$ and $\Phi^\sharp_n(u)\le\Phisharp$, gives the claim.
\end{proof}

\begin{proposition}[A variance lower bound]\label{prop:varlb}
If $b\in(0,\bar b_0]$, then for all $n\ge n_4$,
\[
\E\Var(V^n_T\,|\,B)\ge\frac{c_Hp_0}{32}\,b,\qquad\text{equivalently}\qquad\E(V^n_T-V'^n_T)^2\ge\frac{c_Hp_0}{16}\,b .
\]
\end{proposition}

\begin{proof}

\emph{Step 1 (conditional bound).}\phantomsection\label{prop:varlb_proof_step_1} Let $\varsigma:=\y/2$ and $p^\varsigma_n:=\PP(V^n_T\le\varsigma\,|\,B)$ (as in Corollary~\ref{cor:lb}). By Corollary~\ref{cor:lb} (whose proof uses Lemmas~\ref{lem:mecke}, \ref{lem:cmpthr}, \ref{lem:meas}, \ref{lem:stab}, Remark~\ref{rem:versions} and Proposition~\ref{prop:H5}, but not PU), $b\,(p^\varsigma_n)^2G^\varsigma_n\le\Var(V^n_T|B)$ a.s.

\emph{Step 2 ($G^\varsigma_n$ dominates $H_n$).}\phantomsection\label{prop:varlb_proof_step_2} For $x>\y$, $((x-\varsigma)^+)^2\ge(\y-\varsigma)^2=\frac14\y^2$. Since $I\subset[0,T]$, $G^\varsigma_n\ge\frac1{\varepsilon_n}\int_I\frac14\y^2\one_{\{\xt^{n,s}_T>\y\}}\dd s=\frac14H_n$.

\emph{Step 3 ($p^\varsigma_n$ is close to $1$).}\phantomsection\label{prop:varlb_proof_step_3} $\E V^n_T=\int g^\mu_n(T)\,\PP_{\Pi_n}(\dd\mu)=b(K_n*\iota_n)(T)\le bK(T)$ (Lemma~\ref{lem:meas}(b), Proposition~\ref{prop:wp}(a), Lemma~\ref{lem:shot}). By Markov's inequality, $\E[1-p^\varsigma_n]=\PP(V^n_T>\varsigma)\le2bK(T)/\y$, hence $\PP(p^\varsigma_n<\frac12)\le4bK(T)/\y\le\frac12p_0$ for $b\le\bar b_0$.

\emph{Step 4 (the immigrant side).}\phantomsection\label{prop:varlb_proof_step_4} For $n\ge n_4$, Lemma~\ref{lem:Hmacro} gives $\PP(H_n\ge c_H)\ge p_0$.

\emph{Step 5.}\phantomsection\label{prop:varlb_proof_step_5} On $\{H_n\ge c_H\}\cap\{p^\varsigma_n\ge\frac12\}$, which has probability at least $p_0-\frac12p_0$, Steps~2 and~4 give $(p^\varsigma_n)^2G^\varsigma_n\ge\frac14\cdot\frac14c_H$. So $\E[(p^\varsigma_n)^2G^\varsigma_n]\ge\frac{c_Hp_0}{32}$, and Step~1 gives the first claim. The second follows from Lemma~\ref{lem:twocopies}(b).
\end{proof}

\begin{theorem}[Two solutions on one Brownian motion]\label{thm:coupling}
Let $\xi\in[\frac12,\xi_*)$ and $b\in(0,\bar b_0]$. Along a subsequence, $(V^n,V'^n,B)$ converges in law to a triple $(X,X',W)$ as in Proposition~\ref{prop:jointclose}, and
\[
\E(X_T-X'_T)^2\ge\frac{c_Hp_0}{16}\,b>0 .
\]
In particular $X$ and $X'$ are two nonnegative continuous solutions of \eqref{eq:main} with data $(b,1)$ on one filtered space with one Brownian motion, and $\PP(X\ne X')>0$. Consequently $\PU_\nu(b)$ fails for all $b,\nu>0$. 
\end{theorem}
This proves Theorem~\ref{thm:main}.

\begin{proof}
\emph{Step 1 (limit).}\phantomsection\label{thm:coupling_proof_step_1} By Proposition~\ref{prop:jointclose} a subsequence converges in law to such a triple.

\emph{Step 2 (separation).}\phantomsection\label{thm:coupling_proof_step_2} By Proposition~\ref{prop:H5} applied to each copy, $\sup_n\E[(V^n_T)^4+(V'^n_T)^4]<\infty$, and $(V^n_T-V'^n_T)^4\le8((V^n_T)^4+(V'^n_T)^4)$, hence $(V^n_T-V'^n_T)^2$ is uniformly integrable. The map $(y,y',w)\mapsto(y_T-y'_T)^2$ is continuous, so along the subsequence $\E(X_T-X'_T)^2=\lim\E(V^n_T-V'^n_T)^2\ge\frac{c_Hp_0}{16}b$ by Proposition~\ref{prop:varlb}.

\emph{Step 3 (all data).}\phantomsection\label{thm:coupling_proof_step_3} Lemma~\ref{lem:scal} maps two solutions on one filtered space with one Brownian motion to two such solutions and preserves $X\ne X'$. With $c=\lambda^{-\mathfrak A}$ it maps data $(b,1)$ to $(\lambda^{\gamma_\xi} b,1)$, and $\{\lambda^{\gamma_\xi} b:\lambda>0\}=(0,\infty)$ since $\gamma_\xi>0$. With $c=\nu^{1/(1-\xi)}$, $\lambda=1$ it maps $(b,1)$ to $(\nu^{1/(1-\xi)}b,\nu)$. So for all $b,\nu>0$ there are two different solutions with data $(b,\nu)$ on one Brownian motion, i.e.\ $\PU_\nu(b)$ fails.
\end{proof}

\begin{proof}[Proof of Corollary~\ref{cor:sharp}]
$\sigma(x)=(x^+)^\xi$ is H\"older continuous of order $\xi$ \eqref{eq:sigma}, $b\,K(t)=\int_0^tk(t-s)b\dd s$ is the drift term of \cite{MS} with the bounded continuous density $g\equiv b$, and the initial value is $0$. Theorem~\ref{thm:main} with $\nu=1$ gives the failure of pathwise uniqueness for every $\xi\in[\frac12,\xi_*)$.
\end{proof}

\begin{remark}[On the construction]\label{rem:coupling}
\begin{enumerate}[label=(\roman*)]
\item\label{rem:coupling_i} The proof uses the Yamada--Watanabe theorem only for the finite-dimensional Markovian lifts (Proposition~\ref{prop:wp}), where the classical Yamada--Watanabe theorem suffices. It does not use uniqueness in law for \eqref{eq:main}, an affine structure, a Riccati equation, or an atom of the solution at $0$.
\item\label{rem:coupling_ii} It is constructive up to the choice of a subsequence: for $b\le\bar b_0$ and $\nu=1$ the two solutions are limits of one scheme with two independent immigration processes, on one Brownian motion. By Lemma~\ref{lem:twocopies}(b), the conditional variance of the scheme given the noise is half the mean-square distance between the two copies.
\item\label{rem:coupling_iii} We do not know whether the whole sequence converges, nor whether the limit is conditionally i.i.d.\ given $W$ (conditional independence is not preserved under weak convergence in general).
\item\emph{Separation of order $b$.} Conversely $\E(X_T-X'_T)^2\le2\E X_T^2+2\E X_T'^2$, and by Fatou's lemma and Proposition~\ref{prop:H5}, $\E X_T^2\le\liminf_n\E(V^n_T)^2\le\mathsf M^\natural_2b$ for $b\le1$. So the separation is of order exactly $b$ for small $b$.
\item\emph{Moments.} By Lemma~\ref{lem:close}(c), $X$ and $X'$ have moments of all orders, bounded on compacts. So they belong to every class of $L^p$-solutions. In particular the comparison with \cite[Thm.~2.3]{PS}, which proves pathwise uniqueness among $L^p$-solutions for $p>3+\frac{6\alpha}{1-2\alpha}$ and H\"older exponents above $\frac1{2(1-\alpha)}$, is meaningful.
\item\emph{Other data.} Mean reversion and nonzero initial values are treated in Section~\ref{sec:nonzero}. For $x_0>0$ the proof there is by contradiction (Remark~\ref{rem:x0}).
\end{enumerate}
\end{remark}

\section{\texorpdfstring{Single immigrants}{Single immigrants}}\label{sec:seeds}

This section collects the three properties of a single immigrant on which the inputs \Qone, \Mone{} and \MPb{} rest. They are a tail bound for its mass that does not depend on the kernel, the forward curve, and the domination of a pulse by the point immigrant of double mass. In this section $\mathrm k$ is one finite exponential sum, with the notation of Section~\ref{sec:markov}, and $h=\sum_{i=1}^{m-1}\gamma_ie^{-\zeta_it}$ is its memory function (Lemma~\ref{lem:kid}). Set $\cS:=\sqrt{2/\pi}$.

\subsection{\texorpdfstring{A tail bound for the mass of an immigrant}{A tail bound for the mass of an immigrant}}

The next lemma bounds the probability that an immigrant accumulates a large mass. The bound is linear in the immigrant mass and does not depend on $\mathrm k$. The bound enters the first-moment bound (Proposition~\ref{prop:Q1}), in the cost of the mark (Lemma~\ref{lem:kill}) and in the pair bound (Theorem~\ref{thm:MP}).

\begin{lemma}[Mass tail]\label{lem:tail}
Let $x=x^s$ be the point immigrant of mass $\varepsilon$ born at $s$, or $x=\xt^s$ the pulse immigrant of mass $\varepsilon$ and width $w$ born at $s$, and put $S(t):=\int_s^{s+t}x_u\dd u$ for $t\in[0,\infty]$.
\begin{enumerate}[label=(\alph*)]
\item Let $\Upsilon_i(t):=\int_s^t\gamma_ie^{-\zeta_i(t-r)}x_r\dd r\ge0$ and $Y_t:=x_t+\sum_i\Upsilon_i(t)/\zeta_i$ for $t\ge s$ (for $m=1$, $Y=x$). Then $Y\ge x\ge0$ and, for the point immigrant, $Y_s=C\varepsilon$ and $\dd Y_t=-\rho_0x_t\dd t+C\sigma(x_t)\dd B_t$. 

For the pulse immigrant, $Y_s=0$ and $\dd Y_t=(C\varepsilon w^{-1}\one_{[s,s+w]}(t)-\rho_0x_t)\dd t+C\sigma(x_t)\dd B_t$.
\item For all $v>0$, $\PP\big(\int_s^\infty x_r^{2\xi}\dd r\ge v\big)\le \cS\,\varepsilon\,v^{-1/2}$.
\item For all $t>0$ and $u>0$, $\PP\big(S(t)\ge u\big)\le \cS\,\varepsilon\,u^{-\xi}\,t^{\xi-\frac12}$.
\end{enumerate}
The constants do not depend on $\mathrm k$, $s$, $w$ or $\varepsilon$.
\end{lemma}

\begin{proof}
The memory coordinates $\Upsilon_i/\zeta_i$ absorb the memory drift exactly, so $Y$ is a nonnegative process whose drift is $\le0$ and whose martingale part has bracket $C^2\int x^{2\xi}$. A time change turns the martingale part into a Brownian motion that cannot go below $-C\varepsilon$. The bracket is therefore at most a hitting time.

\emph{Step 1 ((a)).} By Lemma~\ref{lem:drift}(b) and $x\ge0$ (Proposition~\ref{prop:wp}(c)), for the point immigrant $\dd x=(-ax+\sum_i\Upsilon_i)\dd t+C\sigma(x)\dd B$ with $x_s=C\varepsilon$, since $(h*_sx)(t)=\sum_i\Upsilon_i(t)$, and $\dd \Upsilon_i=(\gamma_ix-\zeta_i\Upsilon_i)\dd t$, $\Upsilon_i(s)=0$. Recall $\zeta_i>0$ (Lemma~\ref{lem:kid}). The drift of $Y$ is $-ax+\sum_i\Upsilon_i+\sum_i(\gamma_i/\zeta_i)x-\sum_i\Upsilon_i=-(a-\sum_i\gamma_i/\zeta_i)x=-\rho_0x$ by \eqref{eq:rho0}. For the pulse, $\xt^s=0$ on $[0,s]$ (Lemma~\ref{lem:pulseshift}), and Lemma~\ref{lem:drift}(a) with $\vartheta=\varepsilon w^{-1}\one_{[s,s+w]}$ gives the drift $C\vartheta-a\xt^s+\sum_i\Upsilon_i$ on $[s,\infty)$, with $\xt^s_s=0$. The same computation applies.

\emph{Step 2 ((b)).} $N_t:=\int_s^tC\sigma(x_r)\dd B_r$, $t\ge s$, is a continuous local martingale with $\langle N\rangle_t=C^2\int_s^tx^{2\xi}$. By (a), $N_t=Y_t-C\varepsilon+\rho_0S(t-s)\ge-C\varepsilon$ for the point immigrant, and $N_t=Y_t-\int_s^tC\vartheta+\rho_0S(t-s)\ge-C\varepsilon$ for the pulse, since $\int_s^tC\vartheta\le C\varepsilon$. By the Dambis--Dubins--Schwarz theorem \cite{RY} there is a Brownian motion $\beta$, possibly on an enlarged space, with $N_t=\beta_{\langle N\rangle_t}$ for all $t\ge s$. Every $v<\langle N\rangle_\infty$ equals $\langle N\rangle_t$ for some $t$ (continuity), so $\beta\ge-C\varepsilon$ on $[0,\langle N\rangle_\infty)$. Let $\tau:=\inf\{v:\beta_v=-C\varepsilon\}$. Since $\beta$ takes values $<-C\varepsilon$ in every interval $(\tau,\tau+\delta)$, a.s. \cite{RY}, $\langle N\rangle_\infty\le\tau$ a.s. Hence, with $\PP(\tau\ge v')=\PP(\tau>v')=\PP(|\beta_{v'}|<C\varepsilon)\le2C\varepsilon/\sqrt{2\pi v'}$ \cite{RY} at $v'=C^2v$,
\[
\PP\Big(\int_s^\infty x^{2\xi}\ge v\Big)\le\PP(\tau\ge C^2v)\le\frac{2C\varepsilon}{\sqrt{2\pi C^2v}}=\cS\,\varepsilon\,v^{-1/2}.
\]
\emph{Step 3 ((c)).} For $\xi=\frac12$, $S(t)\le\int_s^\infty x$ and the claim is (b). For $\xi>\frac12$, H\"older's inequality with exponents $2\xi$ and $\frac{2\xi}{2\xi-1}$ gives $S(t)\le(\int_s^{s+t}x^{2\xi})^{1/(2\xi)}t^{1-1/(2\xi)}$, so $\{S(t)\ge u\}\subset\{\int_s^\infty x^{2\xi}\ge u^{2\xi}t^{1-2\xi}\}$, and (b) gives $\cS\varepsilon u^{-\xi}t^{\xi-\frac12}$.
\end{proof}

\begin{remark}[On the tail bound]\label{rem:tail}
(i) The constant is asymptotically sharp at $\xi=\frac12$: for one rate with $\lambda_1=0$ (Feller's diffusion) the total integral is $C^{-2}$ times the first passage time of a Brownian motion to $-C\varepsilon$, whose tail is $\sim\varepsilon\sqrt{2/(\pi u)}$. 

(ii) The tail is linear in the mass, like for branching processes. This linearity is what the counting functional needs (Theorem~\ref{thm:MP}). 

(iii) Only $h\ge0$, $\rho_0\ge0$ and $x\ge0$ are used. The H\"older step loses the factor $t^{\xi-\frac12}$, which the cost and pair bounds of Sections~\ref{sec:mark} and~\ref{sec:MP} keep.
\end{remark}

\subsection{Forward curves}\label{subsec:fwd}

The cost estimate (Lemma~\ref{lem:cost}) and the first-moment bound (Theorem~\ref{thm:Q1}) replace the terminal value of an immigrant by its conditional mean at an earlier time. The next lemma computes that conditional mean, which is linear in the path of the immigrant, with nonnegative weights, and does not involve $\sigma$.

\begin{lemma}[Forward curve]\label{lem:fwd}
Let $x=x^s$ be the point immigrant of mass $\varepsilon$ born at $s<T$, and $t\in[s,T]$. Put
\[
\mathsf w_t(v):=\frac1C\int_t^T\mathrm k(T-v')\,h(v'-v)\dd v'\ \ge0\qquad(s\le v\le t).
\]
Then, a.s.,
\[
\E[x_T\,|\,\cF_t]=\frac{\mathrm k(T-t)}C\,x_t+\int_s^t\mathsf w_t(v)\,x_v\dd v .
\]
The same formula holds for the pulse immigrant $\xt^s$ of mass $\varepsilon$ and width $w$ in place of $x$, for $t\in[s+w,T]$.
\end{lemma}

\begin{proof}
After time $t$ the immigrant solves a linear equation in expectation, driven by the memory it has accumulated before $t$. Its solution is explicit by \eqref{eq:kid}, because $\mathrm k/C$ is the solution of the homogeneous equation started from $1$. We verify the identity against every event of $\cF_t$.
\begin{enumerate}
  \item{(T-i)} For an $\cF_t$-measurable integrable $z_0$ and an $\cF_t$-measurable continuous function $\mathfrak f\ge0$ on $[t,T]$, the function
\[
Z(v):=\frac{\mathrm k(v-t)}Cz_0+\frac1C\int_t^v\mathrm k(v-w)\mathfrak f(w)\dd w
\]
satisfies $Z'(v)=\mathfrak f(v)-aZ(v)+\int_t^vh(v-u)Z(u)\dd u$ on $[t,T]$ and $Z(t)=z_0$. Indeed, differentiating and using $\mathrm k(0)=C$ and \eqref{eq:kid},
\[
Z'(v)=\mathfrak f(v)+\frac{(-a\mathrm k+h*\mathrm k)(v-t)}Cz_0+\frac1C\int_t^v(-a\mathrm k+h*\mathrm k)(v-w)\mathfrak f(w)\dd w ,
\]
and $\int_t^vh(v-u)Z(u)\dd u=\frac{(h*\mathrm k)(v-t)}Cz_0+\frac1C\int_t^v\mathfrak f(w)\int_w^vh(v-u)\mathrm k(u-w)\dd u\dd w$, where the inner integral is $(h*\mathrm k)(v-w)$.
\end{enumerate}

\emph{Step 1 (the equation after $t$).}\phantomsection\label{lem:fwd_proof_step_1} Set $\mathfrak f(u):=\int_s^th(u-r)x_r\dd r$ for $u\ge t$. The function $\mathfrak f$ is $\cF_t$-measurable, continuous and $\ge0$. By Lemma~\ref{lem:drift}(b), for $v\in[t,T]$,
\[
x_v=x_t+\int_t^v\Big(-ax_u+\mathfrak f(u)+\int_t^uh(u-r)x_r\dd r\Big)\dd u+C\int_t^v\sigma(X_u)\dd B_u .
\]
Let $Z$ be the function of (T-i) with $z_0=x_t$, which satisfies the same equation without the stochastic integral.

\emph{Step 2 (testing against $\Lambda\in\cF_t$).}\phantomsection\label{lem:fwd_proof_step_2} Fix $\Lambda\in\cF_t$ and put $D(v):=\E[(x_v-Z(v))\one_\Lambda]$ for $v\in[t,T]$. By Proposition~\ref{prop:wp}(c), $\E\sup_{[s,T]}x^2<\infty$, so $D$ is bounded, the stochastic integral has mean $0$ on $\Lambda$ (its integrand has square $\le C^2(1+x^2)$), and Fubini's theorem applies:
\[
D(v)=\int_t^v\Big(-aD(u)+\int_t^uh(u-r)D(r)\dd r\Big)\dd u,\qquad\text{so}\qquad|D(v)|\le(a+h(0)T)\int_t^v|D(u)|\dd u .
\]
Gr\"onwall's lemma gives $D\equiv0$. Hence $\E[x_T|\cF_t]=Z(T)$.

\emph{Step 3 (the weights).}\phantomsection\label{lem:fwd_proof_step_3} $Z(T)=\frac{\mathrm k(T-t)}Cx_t+\frac1C\int_t^T\mathrm k(T-v')\int_s^th(v'-v)x_v\dd v\dd v'$, and Tonelli's theorem gives the stated form.
\end{proof}

\noindent\emph{Pulses.} For $t\ge s+w$, Lemma~\ref{lem:drift}(a) gives for $\xt^s$ on $[t,T]$ the same equation as in Step~1 (the input $C\vartheta$ vanishes after $s+w$), with $\mathfrak f(u)=\int_s^th(u-r)\xt^s_r\dd r$, and Steps~2--3 apply verbatim (moments by Proposition~\ref{prop:wp}(a)).

\noindent\emph{Sanity check.} For one rate, $h\equiv0$ and $\E[x_T|\cF_t]=x_te^{-\lambda_1(T-t)}$, the conditional mean of the Markov process $\dd x=-\lambda_1x\dd t+C\sigma(x)\dd B$. Taking expectations at $t=s$ gives $\E x_T=\varepsilon\mathrm k(T-s)$, as in Proposition~\ref{prop:wp}(c).

\subsection{Pulses below point immigrants}\label{subsec:pp}

The counting functional $H_n$ of Section~\ref{sec:criterion} is built from pulses, while the cost estimate and the tail bound concern point immigrants. Lemma~\ref{lem:win} and the theorem following it show that a pulse lies below the point immigrant of twice its mass born at the same time, outside an event of small probability. Corollary~\ref{cor:M1pulse} uses this domination. The input of Lemma~\ref{lem:win} is a bound on the mass spent in the first window, for the immigrant stopped when it leaves $[0,1)$. Below $1$, $\sigma(x)^2=x^{2\xi}\le x$, which is all the square-root case used.

\begin{lemma}[Stopped window moments]\label{lem:win}
Let $\varepsilon,w>0$ with $Cw\le\varepsilon$, $s\ge0$, $M\ge1$, and let $\gamma\ge0$ be measurable with $\gamma\le MC$ on $[0,w]$. Let $x\ge0$ be continuous and adapted with $x_t=\varepsilon\gamma(t-s)+\int_s^t\mathrm k(t-v)\sigma(x_v)\dd B_v$ a.s.\ for every $t\in[s,s+w]$. Put $\theta:=\inf\{t\ge s:x_t\ge1\}\wedge(s+w)$ and
\[
\mathsf I:=\int_s^{\theta}x_u\dd u,\qquad\Sigma:=\sup_{s\le u\le\theta}\Big|\int_s^u\sigma(x_v)\dd B_v\Big| .
\]
Then for every $j\ge1$: (a) $\|\mathsf I\|_j\le(2M+\mathsf c_j^2)\,\varepsilon Cw$; (b) $\E\Sigma^j\le\mathsf c_j^j\big((2M+\mathsf c_{\max(j/2,1)}^2)\varepsilon Cw\big)^{j/2}$.
\end{lemma}

\begin{proof}
At each fixed time BDG bounds the Volterra stochastic integral, stopped at $\theta$, by the square root of the mass already spent. Minkowski's inequality integrates this over the window, and $Cw\le\varepsilon$ absorbs the resulting quadratic term. Throughout, $\|Y\|_p:=(\E|Y|^p)^{1/p}$ for $p>0$.

 Since $x\le1$ on $[s,\theta]$ by continuity, $\mathsf I\le w$, so $\|\mathsf I\|_j<\infty$, and
\begin{equation}\label{eq:sigmabelow1}
\sigma(x_v)^2=x_v^{2\xi}\le x_v\qquad(s\le v\le\theta).
\end{equation}

\emph{Step 1 (one time).}\phantomsection\label{lem:win_proof_step_1} Fix $u\in[s,s+w]$ and put $N_r:=\int_s^{r\wedge\theta}\mathrm k(u-v)\sigma(x_v)\dd B_v$, $r\in[s,u]$. The process $N$ is a continuous martingale with $N_u=\mathcal M_u:=\int_s^{u\wedge\theta}\mathrm k(u-v)\sigma(x_v)\dd B_v$ and, since $\mathrm k\le\mathrm k(0)=C$, \eqref{eq:sigmabelow1} and $[s,u]\subset[s,s+w]$,
\[
\langle N\rangle_u=\int_s^{u\wedge\theta}\mathrm k(u-r)^2x_r^{2\xi}\dd r\le C^2\mathsf I .
\]
By the BDG inequality, $\|\mathcal M_u\|_j\le\mathsf c_jC\,\|\mathsf I\|_{j/2}^{1/2}$. By the ordering of $L^p$ spaces (on a domain with finite measure), we have $\|\mathsf I\|_{j/2}\le\|\mathsf I\|_j$. Hence
\begin{equation}\label{eq:win1}
\|\mathcal M_u\|_j\le\mathsf c_jC\,\|\mathsf I\|_j^{1/2}\qquad\text{for every }u\in[s,s+w].
\end{equation}
On $\{u\le\theta\}$, $\mathcal M_u=\int_s^u\mathrm k(u-v)\sigma(x_v)\dd B_v$ a.s.

\emph{Step 2 (integrate).}\phantomsection\label{lem:win_proof_step_2} For $u\in[s,s+w]$ we have $u-s\in[0,w]$, so $\varepsilon\gamma(u-s)\le M\varepsilon C$ and, on $\{u<\theta\}$, $x_u\le M\varepsilon C+|\mathcal M_u|$. Integrating over the window, $\mathsf I=\int_s^{s+w}x_u\one_{\{u<\theta\}}\dd u\le M\varepsilon Cw+\int_s^{s+w}|\mathcal M_u|\dd u$. Take $\|\cdot\|_j$ ($j\ge1$): by the triangle inequality and then Minkowski's integral inequality $\|\int_s^{s+w}|\xi_u|\dd u\|_j\le\int_s^{s+w}\|\xi_u\|_j\dd u$, and finally \eqref{eq:win1},
\[
\|\mathsf I\|_j\le M\varepsilon Cw+\int_s^{s+w}\|\mathcal M_u\|_j\dd u\le M\varepsilon Cw+\mathsf c_jCw\,\|\mathsf I\|_j^{1/2}.
\]

\emph{Step 3 (absorb).}\phantomsection\label{lem:win_proof_step_3} Put $z:=\|\mathsf I\|_j$, $a_1:=M\varepsilon Cw$, $a_2:=\mathsf c_jCw$. Step~2 is now phrased as $z\le a_1+a_2z^{1/2}$. Since $(z^{1/2}-a_2)^2\ge0$, $a_2z^{1/2}\le\frac12z+\frac12a_2^2$, so $z\le a_1+\frac12z+\frac12a_2^2$. As $z<\infty$, we may subtract $\frac12z$ and get $z\le2a_1+a_2^2$, i.e.
\[
\|\mathsf I\|_j\le2M\varepsilon Cw+\mathsf c_j^2C^2w^2\le(2M+\mathsf c_j^2)\,\varepsilon Cw,
\]
where $C^2w^2=(Cw)\,Cw\le\varepsilon Cw$ because $Cw\le\varepsilon$. This yields (a).

\emph{Step 4 ((b)).}\phantomsection\label{lem:win_proof_step_4} The martingale $u\mapsto\int_s^{u\wedge\theta}\sigma(x_v)\dd B_v$ has bracket $\int_s^\theta x^{2\xi}\le\mathsf I$ at time $s+w$, by \eqref{eq:sigmabelow1}, so BDG gives $\E\Sigma^j\le\mathsf c_j^j\,\E\mathsf I^{j/2}$. If $j\ge2$, then $\E\mathsf I^{j/2}=\|\mathsf I\|_{j/2}^{j/2}$ and (a) with $j/2\ge1$ in place of $j$ applies. If $1\le j<2$, Jensen's inequality gives $\E\mathsf I^{j/2}=\|\mathsf I\|_{j/2}^{j/2}\le\|\mathsf I\|_1^{j/2}$, and (a) with $1$ in place of $j$ applies. In both cases $\E\mathsf I^{j/2}\le\big((2M+\mathsf c_{\max(j/2,1)}^2)\varepsilon Cw\big)^{j/2}$, which yields (b).
\end{proof}
\begin{theorem}[Pulses below point immigrants of double mass]\label{thm:pp}
Let $\varepsilon,w>0$ with $Cw\le\varepsilon$ and $4C\varepsilon\le1$, $q\ge2$ and $s\in[0,T-w]$. Let $\xt^s$ be the pulse immigrant of mass $\varepsilon$ and width $w$ and $\xh^s$ the point immigrant of mass $2\varepsilon$, both born at $s$ and driven by $B$. There is an event $\cW^s\in\cF_{s+w}$ such that
\begin{enumerate}[label=(\alph*)]
\item\label{thm:pp_a} a.s.\ on $\cW^s$, $\xt^s\le\xh^s$ on $[s,T]$;
\item\label{thm:pp_b} $\PP\big((\cW^s)^c\big)\le\mathsf C_q\big((aw)^q+(Cw/\varepsilon)^{q/2}\big)$, with $\mathsf C_q:=2\cdot8^q\big((4+\mathsf c_q^2)^q+\mathsf c_q^q(4+\mathsf c_{q/2}^2)^{q/2}\big)$.
\end{enumerate}
\end{theorem}
\begin{proof}
On the window $[s,s+w]$ the pulse rises from $0$ to at most about $C\varepsilon$, and the point immigrant falls from $2C\varepsilon$ by at most a small amount, if the masses spent and the martingale parts are small. Lemma~\ref{lem:win} gives a control on them, making sure they are small. On the good event both immigrants stay below $1$ on the window, so the stopping in Lemma~\ref{lem:win} is not active. On the good event the pulse lies below the point immigrant on the whole window, so its value at $s+w$ and the memory it carries past $s+w$ are both smaller. Lemma~\ref{lem:cmp} propagates the order. Only $h\ge0$ and $\int h\le a$ are used on the window.

\emph{Step 1 (the good event).}\phantomsection\label{thm:pp_proof_step_1} Both immigrants satisfy the hypotheses of Lemma~\ref{lem:win} on $[s,s+w]$ (recall $Cw\le\varepsilon$): the pulse $\xt^s$ with $\gamma=\mathrm k*w^{-1}\one_{[0,w]}\le C$ and $M=1$, the point immigrant $\xh^s$ with mass $\varepsilon$, $\gamma=2\mathrm k\le2C$ and $M=2$. Write $\tilde\theta,\tilde{\mathsf I},\tilde\Sigma$ and $\hat\theta,\hat{\mathsf I},\hat\Sigma$ for the stopping times and window quantities of Lemma~\ref{lem:win} for $\xt^s$ and $\xh^s$, and define
\[
\cW^s:=\big\{a\tilde{\mathsf I}\le\tfrac18C\varepsilon\big\}\cap\big\{a\hat{\mathsf I}\le\tfrac18C\varepsilon\big\}\cap\big\{\tilde\Sigma\le\tfrac18\varepsilon\big\}\cap\big\{\hat\Sigma\le\tfrac18\varepsilon\big\}\in\cF_{s+w}.
\]

\emph{Step 2 (order on the window).}\phantomsection\label{thm:pp_proof_step_2} By Lemma~\ref{lem:drift}(a) with $\vartheta=\varepsilon w^{-1}\one_{[s,s+w]}$, and since $\xt^s=0$ on $[0,s]$ (Lemma~\ref{lem:pulseshift}),
\[
\dd\xt^s=\big(C\varepsilon w^{-1}\one_{[s,s+w]}-a\xt^s+h*_s\xt^s\big)\dd t+C\sigma(\xt^s)\dd B\ \text{ on }[s,\infty),\qquad\xt^s_s=0,
\]
and by Lemma~\ref{lem:drift}(b),
\[
\dd\xh^s=\big(-a\xh^s+h*_s\xh^s\big)\dd t+C\sigma(\xh^s)\dd B\ \text{ on }[s,\infty),\qquad\xh^s_s=2C\varepsilon .
\]
Both are nonnegative (Proposition~\ref{prop:wp}). Fix $u\in[s,s+w]$ and integrate from $s$ to $u$, for $u\le\tilde\theta$ (pulse) and $u\le\hat\theta$ (point immigrant). The memory term is controlled as follows: for $z\ge0$, by Tonelli's theorem and $\int_0^\infty h(s)\dd s\le a$ (Lemma~\ref{lem:kid}),
\begin{equation}\label{eq:pp-mem}
0\le\int_s^u(h*_sz)(v)\dd v=\int_s^uz_r\int_r^uh(v-r)\dd v\dd r\le a\int_s^{u}z_r\dd r .
\end{equation}
\emph{Pulse:} drop $-a\int_s^u\xt^s\le0$, use $\int_s^uC\varepsilon w^{-1}\one_{[s,s+w]}\le C\varepsilon$, \eqref{eq:pp-mem} with $z=\xt^s$, and $|\int_s^u\sigma(\xt^s)\dd B|\le\tilde\Sigma$.

\emph{Point immigrant:} drop $\int_s^u(h*_s\xh^s)\ge0$, use $a\int_s^u\xh^s\le a\hat{\mathsf I}$ and $|\int_s^u\sigma(\xh^s)\dd B|\le\hat\Sigma$. On $\cW^s$ this gives, for all $u\in[s,\tilde\theta]$, resp.\ $u\in[s,\hat\theta]$,
\[
\xt^s_u\le C\varepsilon+a\tilde{\mathsf I}+C\tilde\Sigma\le\tfrac54C\varepsilon,\qquad\xh^s_u\ge2C\varepsilon-a\hat{\mathsf I}-C\hat\Sigma\ge\tfrac74C\varepsilon .
\]
Dropping $-a\xh^s\le0$ instead, $\xh^s_u\le2C\varepsilon+a\hat{\mathsf I}+C\hat\Sigma\le\frac94C\varepsilon$ for $u\le\hat\theta$. Since $4C\varepsilon\le1$, all these bounds are $<1$. By continuity neither immigrant reaches $1$ before $s+w$, so $\tilde\theta=\hat\theta=s+w$ on $\cW^s$, and $\xt^s\le\frac54C\varepsilon<\frac74C\varepsilon\le\xh^s$ on $[s,s+w]$.

\emph{Step 3 (after the window).}\phantomsection\label{thm:pp_proof_step_3} Put $t_0:=s+w$. Splitting $h*_s$ at $t_0$, on $[t_0,T]$ both immigrants have the form of Lemma~\ref{lem:cmp} with $\bar a=a$, $\bar C=C$, $\mathfrak h=h$ and the forcings $\tilde g(t):=\int_s^{t_0}h(t-u)\xt^s_u\dd u$, $\hat g(t):=\int_s^{t_0}h(t-u)\xh^s_u\dd u$ (the pulse density vanishes after $t_0$). Both forcings are continuous and progressive, and the moment hypothesis holds by Proposition~\ref{prop:wp}. On $\cW^s$, Step~2 and $h\ge0$ give $\xt^s_{t_0}\le\xh^s_{t_0}$ and $\tilde g\le\hat g$. Lemma~\ref{lem:cmp} with $\Lambda=\cW^s$ gives (a).

\emph{Step 4 ((b)).}\phantomsection\label{thm:pp_proof_step_4} By Markov's inequality $\PP(Y>c)\le c^{-q}\E Y^q$ ($Y\ge0$, $c>0$) and Lemma~\ref{lem:win}(a) with $j=q$ and $M\le2$,
\[
\PP(a\tilde{\mathsf I}>\tfrac18C\varepsilon)+\PP(a\hat{\mathsf I}>\tfrac18C\varepsilon)\le2\Big(\frac{8a}{C\varepsilon}\Big)^q\big((4+\mathsf c_q^2)\varepsilon Cw\big)^q=2\cdot8^q(4+\mathsf c_q^2)^q(aw)^q ;
\]
by Markov's inequality and Lemma~\ref{lem:win}(b) with $j=q\ge2$ (so $\max(q/2,1)=q/2$),
\[
\PP(\tilde\Sigma>\tfrac18\varepsilon)+\PP(\hat\Sigma>\tfrac18\varepsilon)\le2\Big(\frac8\varepsilon\Big)^q\mathsf c_q^q\big((4+\mathsf c_{q/2}^2)\varepsilon Cw\big)^{q/2}=2\cdot8^q\mathsf c_q^q(4+\mathsf c_{q/2}^2)^{q/2}\Big(\frac{Cw}\varepsilon\Big)^{q/2}.
\]
By the union bound, $\PP((\cW^s)^c)$ is at most the sum of the four probabilities, which gives (b). (If $a=0$ the first two events are certain.)
\end{proof}

\section{\texorpdfstring{The first moment \Qone}{The first moment \Qone}}\label{sec:Q1}

This section proves \Qone: a lone immigrant exceeds a fixed small level at time $T$ with probability at least a constant times its mass, uniformly in $n$ and in the birth time $s\in I$. In the square-root case this follows from the affine structure and the atom of rough CIR at $0$. In the present setting it follows from three facts. First, the mean mass that an immigrant accumulates is not carried by small masses (Lemma~\ref{lem:tail}). Second, the forward curve releases accumulated mass into the value at time $T$, with weights that converge to the resolvent of the first kind of $t^{-\alpha}$ (Lemma~\ref{lem:Theta}). Third, second moments are of the order of the mass (Lemma~\ref{lem:pulsemom}). Throughout, $(k_n)$ satisfies \Pone{} and \Ponef, and the objects of Sections~\ref{sec:markov}--\ref{sec:seeds} for $\mathrm k=k_n$ carry the index $n$.

\subsection{\texorpdfstring{The memory weights}{The memory weights}}

The forward curve of Lemma~\ref{lem:fwd} is expressed through the memory function $h_n$, and its weights are increments of $\Theta_n=(\rho_{0,n}+\bar H_n)/C_n$ (Lemma~\ref{lem:bern}). The release step of Proposition~\ref{prop:Q1} needs these increments to stay bounded below as $n\to\infty$. The next lemma identifies the limit of $\Theta_n$. Set
\[
L(t):=\cL t^{\alpha-1}\quad(t>0),\qquad \cL:=\frac1{\mathrm B(1-\alpha,\alpha)} ;
\]
by the Beta integral
\begin{equation}\label{eq:beta}
\int_0^t(t-r)^{p-1}r^{q-1}\dd r=\frac{\Gamma(p)\Gamma(q)}{\Gamma(p+q)}\,t^{p+q-1}\qquad(p,q>0)
\end{equation}
with $p=1-\alpha$ and $q=\alpha$ $k*L\equiv1$ on $(0,\infty)$, so $L$ is the resolvent of the first kind of $k$.

\begin{lemma}[Limit of the memory weights]\label{lem:Theta}
Let $(k_n)$ satisfy \Pone{} and \Ponef. Then $\Theta_n(t)\to L(t)$ for every $t>0$.
\end{lemma}

\begin{proof}
The functions $\Theta_n$ are nonincreasing, so Helly's selection theorem gives subsequential limits, whose Laplace transforms are determined by Lemma~\ref{lem:bern}(a), and they converge to the Laplace transform of $L$.

\emph{Step 1 (bounds uniform in $n$).} By Lemma~\ref{lem:bern}(b) and monotonicity, $\int_0^\ell\Theta_n\le e^2\ell/K_n(\ell)$ and $\Theta_n(\ell)\le e^2/K_n(\ell)$ for $\ell>0$. With \Ponef, for $\etan\le\delta\le T$ and $n\ge n_\flat$, $\Theta_n\le e^2/(\cflat\delta^{1-\alpha})$ on $[\delta,\infty)$ and $\int_0^\delta\Theta_n\le e^2\delta^\alpha/\cflat$. 

\emph{Step 2 (subsequential limits).} By Helly's selection theorem (applied on $[\delta_m,\infty)$ for a sequence $\delta_m\downarrow0$, where the bounds hold for $n\ge n(\delta_m)$, with a diagonal subsequence) every subsequence has a further subsequence along which the nonincreasing $\Theta_n$ converge pointwise on $(0,\infty)$ to a nonincreasing $\Theta^*$, and by these bounds and dominated convergence on $[\delta,\infty)$, $\int_0^\infty e^{-zt}\Theta_n\to\int_0^\infty e^{-zt}\Theta^*$ for $z>0$ (on $[0,\delta]$ both integrals are at most $e^2\delta^\alpha/\cflat$, for $\Theta^*$ by Fatou's lemma). 

\emph{Step 3 (identification by Laplace transforms).} By Lemma~\ref{lem:bern}(a), $\int e^{-zt}\Theta_n=1/(z\hat k_n(z))-1/C_n\to1/(z\hat k(z))=z^{-\alpha}/\Gamma(1-\alpha)=\int e^{-zt}L$, since $\hat k_n(z)\to\hat k(z)=\Gamma(1-\alpha)z^{\alpha-1}$ by dominated convergence (\Pone) and $C_n\to\infty$. Hence the continuous functions $\int_0^t\Theta^*$ and $\int_0^tL=\cL t^\alpha/\alpha$ (both $O(1+t)$) have equal Laplace transforms, so they agree, and $\Theta^*=L$ a.e.\ by Lebesgue's differentiation theorem. A nonincreasing function that equals the continuous $L$ a.e.\ equals it everywhere on $(0,\infty)$. So the whole sequence converges.
\end{proof}

\subsection{\texorpdfstring{Second moments of a lone pulse}{Second moments of a lone pulse}}

The first-moment bound converts a lower bound on a mean into a lower bound on a probability, by the Cauchy--Schwarz inequality. This needs second moments of the order of the immigrant mass, which the next lemma provides.

\begin{lemma}[Second moments]\label{lem:pulsemom}
Let $(k_n)$ satisfy \Pone, $\varepsilon_n,w_n>0$ with $\bar e:=\sup_n\varepsilon_nC_n<\infty$, $s\in[0,T)$, $\xt:=\xt^{n,s}$ the lone pulse of mass $\varepsilon_n$ and width $w_n$ born at $s$, and $g:=\varepsilon_np_n(\cdot-s)$, $p_n=k_n*\iota_n$. Put $U(v):=\E\xt_v^2$ and
\[
f(v):=\bar eg(v)+\int_s^vk(v-r)^2g(r)\dd r,\qquad(r_1*_sf)(v):=\int_s^vr_1(v-r)f(r)\dd r\qquad(v\ge s).
\]
Then $\E\xt_v=g(v)$, $0\le g\le\bar e$, and $U\le f+r_1*_sf$ on $[s,T]$. Moreover $\int_s^vg\le\varepsilon_nK(T)$ and $\int_s^vf\le(\bar e+Q_T)\varepsilon_nK(T)$ for $v\le T$.
\end{lemma}

\begin{proof}
By Proposition~\ref{prop:wp}(a), $\E\xt_v=g(v)$ and $\xt$ has finite moments of all orders, bounded on $[0,T]$. Lemma~\ref{lem:apriori}(c), with $\tilde k=k_n$, $\mathfrak h=H$, $\mathfrak C=1$, $\lambda=0$ and $\gamma=g$, gives $U\le f_2+r_1*f_2$ with $f_2:=g^2+k_n^2*g$. Since $0\le g\le\varepsilon_nC_n\le\bar e$, $g^2\le\bar eg$. Together with $k_n\le k$ this gives $f_2\le f$. Both $g$ and $f$ vanish on $[0,s)$, so $r_1*f=r_1*_sf$ and $U\le f+r_1*_sf$. Finally $\int_s^vg\le\varepsilon_n(K_n*\iota_n)(T)\le\varepsilon_nK(T)$ because $K_n\le K$ is nondecreasing and $\iota_n$ is a probability density, and $\int_s^v\int_s^{v'}k(v'-r)^2g(r)\dd r\dd v'\le Q_T\int_s^vg$ by Tonelli's theorem.
\end{proof}

\subsection{The first moment: \Qone}

\noindent The next theorem is \Qone{}: a lone pulse immigrant exceeds a fixed small level at time $T$ with probability at least a constant times its mass, uniformly in $n$ and in the birth time $s\in I$. Proposition~\ref{prop:EH} uses it as the lower bound for $\E H_n$.

\begin{theorem}[(Q1) uniformly in $n$]\label{thm:Q1}\label{prop:Q1}
Let $(k_n)$ satisfy \Pone{} and \Ponef, and let $\varepsilon_n\to0$, $w_n\to0$ with $\bar e:=\sup_n\varepsilon_nC_n<\infty$ (the specific choice $\varepsilon_n=\etan$, $w_n=\etan^2$ is not needed). There is $\yzero=\yzero(\alpha,\xi,T,\cflat)>0$ and $n_5$ such that for every $\y\in(0,\yzero]$ there is $\cQ(\y)>0$ (depending also on $\bar e$, $\cflat$, $\xi$, $\alpha$ and $T$) with
\[
\PP(\xt^{n,s}_T>\y)\ge \cQ(\y)\,\varepsilon_n\qquad\text{for all }n\ge n_5\text{ and }s\in I .
\]
\end{theorem}

\begin{proof}
With $t:=s+T/8$: the mass $S:=\int_s^t\xt^{n,s}_r\dd r$ exceeds a level $\m$ with probability of order $\varepsilon_n$ (Step~1). On that event the forward curve at $t$ predicts a value of order $\m$ at $T$ (Step~2). A second-moment bound converts this into the claim (Steps~3 and~4). We set $\xt:=\xt^{n,s}$, and let $g$, $f$, $U$ be as in Lemma~\ref{lem:pulsemom}. Since $k_n\le k$ are nonincreasing and $\iota_n$ is a probability density on $[0,w_n]$,
\begin{equation}\label{eq:pnbounds}
k_n(r)\le p_n(r)\le k(r-w_n)\qquad(r\ge w_n).
\end{equation}

\emph{Step 1 (the mass accumulates).} Let $n$ be so large that $w_n\le T/16$, $\etan\le T/8$, $n\ge n_\flat$, and $K(w_n)\le\frac12\cflat(T/8)^{1-\alpha}$. By \eqref{eq:pnbounds}, Lemma~\ref{lem:pulsemom} and \Ponef, $\E S\ge\varepsilon_n\int_{w_n}^{T/8}k_n=\varepsilon_n(K_n(T/8)-K_n(w_n))\ge\varepsilon_n\mu_1$ with $\mu_1:=\frac12\cflat(T/8)^{1-\alpha}$. By Lemma~\ref{lem:tail}(c) for the pulse, with $t=T/8$, for $\m>0$,
\[
\E\big[S\one_{\{S\le\m\}}\big]\le\int_0^\m\PP(S>v)\dd v\le \cS\varepsilon_n(T/8)^{\xi-\frac12}\frac{\m^{1-\xi}}{1-\xi},
\]
which is $\le\frac12\varepsilon_n\mu_1$ for $\m\le\m_1:=\big((1-\xi)\mu_1/(2\cS(T/8)^{\xi-\frac12})\big)^{1/(1-\xi)}$. By the Cauchy--Schwarz inequality in time and Lemma~\ref{lem:pulsemom}, $\E S^2\le\frac T8\int_s^t U\le\frac T8\mathsf E_1(T)\int_s^tf\le c_3\varepsilon_n$ with $c_3:=\frac T8\mathsf E_1(T)(\bar e+Q_T)K(T)$ (Tonelli's theorem gives $\int_s^t(r_1*_sf)\le\int_0^Tr_1\cdot\int_s^tf$). Hence, for $\m\le\m_1$, by the Cauchy--Schwarz inequality, $\frac12\varepsilon_n\mu_1\le\E[S\one_{\{S>\m\}}]\le(\E S^2\,\PP(S>\m))^{1/2}$, so
\[
\PP(S>\m)\ge\frac{\mu_1^2}{4c_3}\,\varepsilon_n .
\]
\emph{Step 2 (release by the forward curve).} By Lemma~\ref{lem:fwd} for pulses ($t\ge s+w_n$), dropping the first term, $\E[\xt_T|\cF_t]\ge\int_s^t\mathsf w_t(v)\xt_v\dd v$. For $v\in[s,t]$ and $v'\in[t,T]$, $k_n(T-v')\ge k_n(T)$, and $\int_a^bh_n=\bar H_n(a)-\bar H_n(b)=C_n(\Theta_n(a)-\Theta_n(b))$ for $a\le b$. Hence $\mathsf w_t(v)\ge k_n(T)(\Theta_n(t-v)-\Theta_n(T-v))\ge k_n(T)(\Theta_n(T/8)-\Theta_n(3T/8))$, because $t-v\le T/8$, $T-v\ge T-t\ge3T/8$ ($s\le T/2$) and $\Theta_n$ is nonincreasing. By Lemma~\ref{lem:Theta} and \Pone{} the right side tends to $2c_4:=k(T)(L(T/8)-L(3T/8))>0$. So for large $n$, $\E[\xt_T|\cF_t]\ge c_4S$, and with $\mathcal S:=\{S>\m\}\in\cF_t$,
\[
\E\big[\xt_T\one_{\mathcal S}\big]\ge c_4\m\,\PP(\mathcal S).
\]
\emph{Step 3 (second moment at $T$).} For $v\in[(s+T)/2,T]$, $v-s\ge T/4$, so $g(v)\le\varepsilon_nk(T/4-w_n)\le\varepsilon_nk(T/8)$ by \eqref{eq:pnbounds}. Splitting $\int_s^vk(v-r)^2g(r)\dd r$ at $(s+v)/2$ (on the left $v-r\ge T/8$, and on the right $r-s\ge T/8$ and $g(r)\le\varepsilon_nk(T/16)$) gives $f(v)\le c_6\varepsilon_n$ with $c_6:=\bar ek(T/8)+k(T/8)^2K(T)+k(T/16)Q_T$. Splitting $(r_1*_sf)(T)$ at $(s+T)/2$ (on the left $T-r\in[T/4,T]$, where $r_1\le\bar r:=\max_{[T/4,T]}r_1$) gives
\[
\E\xt_T^2=U(T)\le f(T)+\bar r(\bar e+Q_T)\varepsilon_nK(T)+c_6\varepsilon_n\int_0^Tr_1\le c_5\varepsilon_n,\qquad c_5:=c_6\mathsf E_1(T)+\bar r(\bar e+Q_T)K(T).
\]
\emph{Step 4 (conclusion).} Put $\yzero:=\frac12c_4\m_1$, let $\y\le\yzero$ and $\m:=2\y/c_4\le\m_1$. Then
\[
\E\big[\xt_T\one_{\{\xt_T>\y\}}\big]\ge\E\big[\xt_T\one_{\mathcal S}\big]-\E\big[\xt_T\one_{\mathcal S}\one_{\{\xt_T\le\y\}}\big]\ge c_4\m\,\PP(\mathcal S)-\y\,\PP(\mathcal S)=\y\,\PP(\mathcal S).
\]
By the Cauchy--Schwarz inequality and Step~3, $\y\,\PP(\mathcal S)\le(\E\xt_T^2\,\PP(\xt_T>\y))^{1/2}$, so, with Step~1,
\[
\PP(\xt_T>\y)\ge\frac{\y^2\,\PP(\mathcal S)^2}{c_5\varepsilon_n}\ge\frac{\y^2\mu_1^4}{16c_3^2c_5}\,\varepsilon_n=:\cQ(\y)\,\varepsilon_n .
\]
The thresholds on $n$ in Steps~1 and~2 depend only on $(\alpha,T,\cflat)$ and the family. We call the largest $n_5$.
\end{proof}

\begin{remark}[No atom is used]\label{rem:noatom}
Unlike the proof for rough CIR, the argument does not use an atom of the process. In the square-root case the atom gives the first moment through the affine transform. Its role is played by the release of accumulated mass through the forward curve: a lone immigrant that has accumulated mass $\m$ by time $s+T/8$ predicts a value of order $\m$ at time $T$. The reason is that the memory weights $\Theta_n$ converge to the resolvent of the first kind $L=\cL t^{\alpha-1}$, which is strictly decreasing. 
\end{remark}

\noindent The next proposition collects what \Qone{} and Markov's inequality give for the counting functional. Fix $\y\in(0,\yzero]$ and put
\[
\mu_*:=\y^2\cQ(\y)|I| .
\]

\begin{proposition}[Mean of $H_n$]\label{prop:EH}
Let $(k_n)$ satisfy \Pone{} and \Ponef, and $\varepsilon_n\to0$, $w_n\to0$, $\bar e<\infty$. Then for all $n$, $\pi_n(s):=\PP(\xt^{n,s}_T>\y)$ satisfies $\int_I\pi_n\le\varepsilon_nK(T)/\y$, and $\E H_n=\y^2\varepsilon_n^{-1}\int_I\pi_n\le\y\,K(T)$.
For $n\ge n_5$, $\E H_n\ge\mu_*$.
\end{proposition}

\begin{proof}
By Fubini's theorem (Lemma~\ref{lem:pulseshift}), $\E H_n=\y^2\varepsilon_n^{-1}\int_I\pi_n$. By Markov's inequality and Proposition~\ref{prop:wp}(a), $\pi_n(s)\le\E\xt^{n,s}_T/\y=\varepsilon_np_n(T-s)/\y$, and $\int_Ip_n(T-\cdot)\le(K_n*\iota_n)(T)\le K(T)$. The lower bound is Theorem~\ref{thm:Q1}.
\end{proof}

\section{The one-immigrant cost of the mark}\label{sec:M1}\label{sec:mark}

This section proves the cost bound \Mone{}, Corollary~\ref{cor:M1pulse}. Its two tools, forward curves and the domination of pulses by point immigrants, are in Section~\ref{sec:seeds}.

\subsection{\texorpdfstring{Killing and the cost of the mark}{Killing and the cost of the mark}}

In this subsection we return to one finite exponential sum $\mathrm k$ (notation of Section~\ref{sec:markov}). For a point immigrant $x=x^s$ of mass $\varepsilon$ born at $s<T$ put $\tau_s:=T-s$ and let
\[
S(\ell):=\int_s^{s+\ell}x_v\dd v,\qquad\ell\ge0,
\]
be its integrated mass up to the lag $\ell$. The aim of this subsection is to show that an immigrant whose integrated mass up to a lag $\ell$ is small carries little mean to time $T$, i.e.\ to bound $\E\big[x_T\one_{\{S(\ell)<\m\}}\big]$ (Lemma~\ref{lem:cost}).

\emph{Why the early path is what matters.} The mean at time $T$ is a weighted integral of the past path: by Lemma~\ref{lem:fwd}, $\E[x_T|\cF_t]$ is a nonnegative linear combination of $x_t$ and of the values $x_v$, $v\in[s,t]$. Since $S$ is nondecreasing, on $\{S(\ell)<\m\}$ every value $x_v$ with $v\le s+\ell$ is taken at a time at which the integrated mass $S(v-s)$ is still below $\m$. So the quantity to control is the mass that the immigrant carries while its integrated mass is below $\m$. Substituting $\dd S(\sigma)=x_{s+\sigma}\dd\sigma$, this mass equals, pathwise,
\[
\int_0^Rx_{s+\sigma}\one_{\{S(\sigma)<\m\}}\dd\sigma=\min\big(S(R),\m\big)\le\m .
\]
In mean it is much smaller than $\m$: by Lemma~\ref{lem:tail}(c),$\E\min(S(R),\m)=\int_0^\m\PP(S(R)>v)\dd v\le(1-\xi)^{-1}\cS\varepsilon R^{\xi-\frac12}\m^{1-\xi}$.

\emph{Killing.} We replace the indicator $\one_{\{S(\sigma)<\m\}}$ by the smooth weight $e^{-\theta S(\sigma)}$, $\theta>0$, which has the following probabilistic meaning. Let $Z_\theta$ be an exponential variable with rate $\theta>0$, independent of everything else, and kill the immigrant at the moment its integrated mass reaches $Z_\theta$, i.e.\ at rate $\theta$ per unit of integrated mass (not per unit of time). Given the path, the immigrant is still alive at lag $\sigma$ with probability $\PP(Z_\theta>S(\sigma)\,|\,x)=e^{-\theta S(\sigma)}$. Its mean while alive at lag $\sigma$ is therefore $\cE_\theta(\sigma):=\E[x_{s+\sigma}e^{-\theta S(\sigma)}]$, and the total mass it carries before it is killed is $\int_0^\infty\cE_\theta(\sigma)\dd\sigma=\E\min(S(\infty),Z_\theta)$. With $\theta=1/\m$, killing plays the role of the truncation at $\m$ above, since $\one_{\{z<\m\}}\le e\,e^{-z/\m}$: pathwise, $\int_0^Rx_{s+\sigma}\one_{\{S(\sigma)<\m\}}\dd\sigma\le e\int_0^Rx_{s+\sigma}e^{-S(\sigma)/\m}\dd\sigma$, and the mean of the right side is $e\int_0^R\cE_{1/\m}(\sigma)\dd\sigma$, which Lemma~\ref{lem:kill} computes. In the proof of Lemma~\ref{lem:cost} the indicator is replaced in exactly this way (step~(iii) of Step~1).

\emph{Why the exponential.} Two properties make the killed version convenient. First, $\sigma\mapsto e^{-\theta S(\sigma)}$ has derivative $-\theta x_{s+\sigma}e^{-\theta S(\sigma)}$, so the killed occupation integral is an exact derivative and equals $(1-e^{-\theta S(R)})/\theta$ pathwise. Its mean is then given by the Laplace transform of $S$, which is an integral of the tail of $S$. Lemma~\ref{lem:tail}(c) gives a bound with an explicit constant that does not depend on the kernel. Second, the weight $e^{-\theta S(\sigma)}$ attaches to each value $x_{s+\sigma}$ separately and is monotone in $\sigma$, so it passes through the forward-curve representation by Tonelli's theorem (Steps~1--2 of the proof of Lemma~\ref{lem:cost}). The next lemma is this kernel-free input.

\begin{lemma}[Killed occupation integral]\label{lem:kill}
For $\theta>0$ and $\sigma\ge0$ put $\cE_\theta(\sigma):=\E[x_{s+\sigma}e^{-\theta S(\sigma)}]$. Then for every $R\in(0,\infty)$,
\[
\int_0^R\cE_\theta(\sigma)\dd\sigma=\frac{1-\E e^{-\theta S(R)}}\theta=\int_0^\infty e^{-\theta v}\PP(S(R)>v)\dd v\le\cS\Gamma(1-\xi)\,\varepsilon\,R^{\xi-\frac12}\,\theta^{\xi-1}.
\]
\end{lemma}

\begin{proof}
$x$ is continuous and nonnegative (Proposition~\ref{prop:wp}(c)), so $\sigma\mapsto e^{-\theta S(\sigma)}$ is $C^1$ with derivative $-\theta x_{s+\sigma}e^{-\theta S(\sigma)}$. For $R<\infty$, $1-e^{-\theta S(R)}=\theta\int_0^Rx_{s+\sigma}e^{-\theta S(\sigma)}\dd\sigma$ pathwise. Take expectations (Tonelli). Next, $1-e^{-\theta z}=\theta\int_0^ze^{-\theta v}\dd v$ for $z\ge0$, and Tonelli's theorem gives the second equality. By Lemma~\ref{lem:tail}(c), $\PP(S(R)>v)\le\cS\varepsilon v^{-\xi}R^{\xi-\frac12}$, and $\int_0^\infty e^{-\theta v}v^{-\xi}\dd v=\Gamma(1-\xi)\theta^{\xi-1}$.
\end{proof}

The interpretation is the following: Since $\E x_{s+\sigma}=\varepsilon\mathrm k(\sigma)$, the unkilled integral is $\varepsilon \mathrm K(R)$. Killing at rate $\theta=1/\m$ leaves at most $\cS\Gamma(1-\xi)\varepsilon R^{\xi-\frac12}\m^{1-\xi}$, regardless of the kernel: an immigrant carries mean only while its mass is of order at most $\m$.

\noindent The next lemma bounds the mean at time $T$ carried by paths whose mass up to the lag $\ell$ is small. Theorem~\ref{thm:M1} uses it. Mass accumulated just before the mark time has a singular forward weight. Averaging the mark time over $[\ell/2,\ell]$ makes that weight integrable.
\begin{lemma}[Cost of a small early mass]\label{lem:cost}
For $0<\ell\le\tau_s/2$ and $\m>0$,
\[
\E\big[x_T\one_{\{S(\ell)<\m\}}\big]\le 2e\,\cS\Gamma(1-\xi)\,\varepsilon\,\ell^{\xi-\frac12}\m^{1-\xi}\,\Big(\frac{\mathrm k(\tau_s-\ell)}{C\ell}+\frac{e^2\mathrm k(\tau_s/4)}{\mathrm K(\ell)}+\frac{h(\tau_s/4)\,\mathrm K(\tau_s)}C\Big).
\]
\end{lemma}

\begin{proof}
At a lag $\ell'\in[\ell/2,\ell]$ the event $\{S(\ell)<\m\}$ is contained in $\{S(\ell')<\m\}\in\cF_{s+\ell'}$, so $x_T$ may be replaced by its forward curve at $s+\ell'$, which is linear in the path of $x$ on $[s,s+\ell']$ (Lemma~\ref{lem:fwd}). The indicator $\one_{\{S(\ell')<\m\}}$ is replaced by $e\cdot e^{-S(\ell')/\m}$, and each value $x_v$ then meets a factor $e^{-S(v-s)/\m}$, which is the subject of Lemma~\ref{lem:kill}. Averaging over $\ell'$ makes the forward weight of recent mass integrable.

\emph{Step 1 (one lag).}\phantomsection\label{lem:cost_proof_step_1} Throughout, $\cE:=\cE_{1/\m}$ is the killed mean of Lemma~\ref{lem:kill} with $\theta=1/\m$. Fix $\ell'\in[\ell/2,\ell]$ and $t:=s+\ell'<T$. We bound the left side of the lemma in four steps: we enlarge the event, condition on $\cF_t$, replace the indicator by its smooth version, and move the smooth weight to the individual values of the path.

(i)\phantomsection\label{lem:cost_proof_step_1_i}~\emph{Enlarging the event.} Since $S$ is nondecreasing and $\ell'\le\ell$, we have $\{S(\ell)<\m\}\subset\{S(\ell')<\m\}$, i.e.\ $\one_{\{S(\ell)<\m\}}\le\one_{\{S(\ell')<\m\}}$. Since $x_T\ge0$, this yields $\E\big[x_T\one_{\{S(\ell)<\m\}}\big]\le\E\big[x_T\one_{\{S(\ell')<\m\}}\big]$.

(ii)\phantomsection\label{lem:cost_proof_step_1_ii}~\emph{Conditioning.} The event $\{S(\ell')<\m\}$ is determined by the path of $x$ on $[s,t]$, so it lies in $\cF_t$. Since $x_T$ is integrable ($\E x_T=\varepsilon\mathrm k(\tau_s)<\infty$), the defining property of conditional expectation gives $\E\big[x_T\one_{\{S(\ell')<\m\}}\big]=\E\big[\E[x_T|\cF_t]\,\one_{\{S(\ell')<\m\}}\big]$. By Lemma~\ref{lem:fwd}, $\E[x_T|\cF_t]$ is a nonnegative linear combination of $x_t$ and of the values $x_v$, $v\in[s,t]$.

(iii)\phantomsection\label{lem:cost_proof_step_1_iii}~\emph{Smoothing the indicator.} The indicator $\one_{\{S(\ell')<\m\}}$ on the right of (ii) is now replaced by the smooth weight $e^{-S(\ell')/\m}$ of the killing picture (before Lemma~\ref{lem:kill}). For $z\ge0$,
\begin{equation}\label{eq:cost-ind}
\one_{\{z<\m\}}\le e\,e^{-z/\m},
\end{equation}
since the right side is at least $e\cdot e^{-1}=1$ for $z<\m$. Applying \eqref{eq:cost-ind} with $z=S(\ell')$, and using $\E[x_T|\cF_t]\ge0$, (i) and (ii) give
\[
\E\big[x_T\one_{\{S(\ell)<\m\}}\big]\le\E\big[\E[x_T|\cF_t]\,\one_{\{S(\ell')<\m\}}\big]\le e\,\E\Big[\Big(\frac{\mathrm k(T-t)}Cx_t+\int_s^t\mathsf w_t(v)x_v\dd v\Big)e^{-S(\ell')/\m}\Big].
\]
(iv)\phantomsection\label{lem:cost_proof_step_1_iv}~\emph{Moving the weight.} The weight $e^{-S(\ell')/\m}$ is evaluated at the end time $t$, but it can be moved to the time of each value of the path: $S$ is nondecreasing, so $e^{-S(\ell')/\m}\le e^{-S(v-s)/\m}$ for $v\in[s,t]$. Each value $x_{s+\sigma}$ then carries its own weight $e^{-S(\sigma)/\m}$, and $\E[x_{s+\sigma}e^{-S(\sigma)/\m}]=\cE(\sigma)$ is exactly the killed mean of Lemma~\ref{lem:kill}. Using this in the integral term, substituting $v=s+\sigma$ and applying Tonelli's theorem ($\mathsf w_t\ge0$, $x\ge0$),
\[
\E\big[x_T\one_{\{S(\ell)<\m\}}\big]\le e\Big(\frac{\mathrm k(T-t)}C\cE(\ell')+\int_0^{\ell'}\mathsf w_{s+\ell'}(s+\sigma)\cE(\sigma)\dd\sigma\Big).
\]
\emph{Step 2 (average over the lag).}\phantomsection\label{lem:cost_proof_step_2} Average over $\ell'\in[\ell/2,\ell]$ with density $2/\ell$. Since $\mathrm k$ is nonincreasing, $\mathrm k(T-s-\ell')\le\mathrm k(\tau_s-\ell)$. By Tonelli's theorem,
\begin{gather*}
\E\big[x_T\one_{\{S(\ell)<\m\}}\big]\le\frac{2e}\ell\Big(\frac{\mathrm k(\tau_s-\ell)}C\int_{\ell/2}^\ell\cE(\sigma)\dd \sigma+\int_0^\ell\mathsf W_\ell(\sigma)\cE(\sigma)\dd\sigma\Big),\\
\mathsf W_\ell(\sigma):=\int_{\max(\sigma,\ell/2)}^\ell\mathsf w_{s+\ell'}(s+\sigma)\dd\ell'.
\end{gather*}
\emph{Step 3 (the averaged weight).}\phantomsection\label{lem:cost_proof_step_3} Fix $\sigma\in[0,\ell]$ and put $\tau':=\tau_s-\sigma\ge\tau_s-\ell\ge\tau_s/2$. Extend the $\ell'$-integral to $[\sigma,\ell]$, insert the definition of $\mathsf w$ (Lemma~\ref{lem:fwd}), substitute $v'=s+\sigma+z$, and use Tonelli's theorem. Since for fixed $z$, the set of $\ell'\in[\sigma,\ell]$ with $\ell'-\sigma\le z$ has length $\min(z,\ell-\sigma)$,
\[
\mathsf W_\ell(\sigma)\le\frac1C\int_\sigma^\ell\int_{\ell'-\sigma}^{\tau'}\mathrm k(\tau'-z)h(z)\dd z\dd\ell'=\frac1C\int_0^{\tau'}\mathrm k(\tau'-z)h(z)\min(z,\ell-\sigma)\dd z .
\]
On $z\le \tau'/2$: $\mathrm k(\tau'-z)\le\mathrm k(\tau'/2)\le\mathrm k(\tau_s/4)$, and $\min(z,\ell-\sigma)\le\min(z,\ell)$. The remaining integral of $h$ is controlled by Lemma~\ref{lem:bern}: writing $\min(z,\ell)=\int_0^\ell\one_{\{z'<z\}}\dd z'$ and using Tonelli's theorem,
\begin{equation}\label{eq:cost-hmin}
\int_0^\infty h(z)\min(z,\ell)\dd z=\int_0^\ell\bar H(z')\dd z'\le C\int_0^\ell\Theta\le\frac{Ce^2\ell}{\mathrm K(\ell)},
\end{equation}
where $\bar H\le C\Theta$ holds by the definition of $\Theta$ (as $\rho_0\ge0$) and the last step is Lemma~\ref{lem:bern}(b). So this part is at most $\mathrm k(\tau_s/4)e^2\ell/\mathrm K(\ell)$. On $z\in[\tau'/2,\tau']$: $h(z)\le h(\tau_s/4)$ ($h$ nonincreasing, $\tau'/2\ge\tau_s/4$), $\min(z,\ell-\sigma)\le\ell$ and $\int_{\tau'/2}^{\tau'}\mathrm k(\tau'-z)\dd z\le \mathrm K(\tau_s)$, so this part is at most $\ell h(\tau_s/4)\mathrm K(\tau_s)/C$. Hence
\[
\sup_{\sigma\in[0,\ell]}\mathsf W_\ell(\sigma)\le\ell\Big(\frac{e^2\mathrm k(\tau_s/4)}{\mathrm K(\ell)}+\frac{h(\tau_s/4)\mathrm K(\tau_s)}C\Big).
\]
\emph{Step 4 (conclusion).}\phantomsection\label{lem:cost_proof_step_4} Both integrals in Step~2 are bounded by the killed mass up to the lag $\ell$. Lemma~\ref{lem:kill} with $\theta=1/\m$ and $R=\tau'$ gives
\begin{equation}\label{eq:cost-total}
\int_0^{\ell}\cE(\sigma)\dd\sigma\le\cS\Gamma(1-\xi)\varepsilon\ell^{\xi-\frac12}\m^{1-\xi}.
\end{equation}
Since $\cE\ge0$, the first integral in Step~2 satisfies
\[
\int_{\ell/2}^\ell\cE(\sigma)\dd\sigma\le\int_0^{\ell}\cE(\sigma)\dd\sigma\le\cS\Gamma(1-\xi)\varepsilon\ell^{\xi-\frac12}\m^{1-\xi}.
\]
For the second integral we take the supremum of the weight out and use Step~3:
\[
\int_0^\ell\mathsf W_\ell(\sigma)\cE(\sigma)\dd\sigma\le\sup_{\sigma\in[0,\ell]}\mathsf W_\ell(\sigma)\int_0^{\ell}\cE(\sigma)\dd\sigma\le\ell\Big(\frac{e^2\mathrm k(\tau_s/4)}{\mathrm K(\ell)}+\frac{h(\tau_s/4)\mathrm K(\tau_s)}C\Big)\cS\Gamma(1-\xi)\varepsilon\ell^{\xi-\frac12}\m^{1-\xi}.
\]
Inserting both bounds in Step~2 gives
\[
\E\big[x_T\one_{\{S(\ell)<\m\}}\big]\le\frac{2e}\ell\,\cS\Gamma(1-\xi)\varepsilon\ell^{\xi-\frac12}\m^{1-\xi}\,\Big(\frac{\mathrm k(\tau_s-\ell)}C+\ell\,\frac{e^2\mathrm k(\tau_s/4)}{\mathrm K(\ell)}+\ell\,\frac{h(\tau_s/4)\mathrm K(\tau_s)}C\Big),
\]
and multiplying the factor $\frac{2e}\ell$ into the bracket gives the claim, with prefactor $2e\cS\Gamma(1-\xi)\varepsilon\ell^{\xi-\frac12}\m^{1-\xi}$: the first term becomes $\frac{\mathrm k(\tau_s-\ell)}{C\ell}$, while in the other two the factor $\ell$ cancels.
\end{proof}

For $\mathrm k=k_n$ and $\etan\le\ell\le T/4$ the three terms are of order $\ell^{-1}/C_n\le\ell^{\alpha-1}$, $\ell^{\alpha-1}$ and $1$. The middle one is the revival weight per unit of mass at the scale $\ell$.

The next theorem is the one-immigrant cost of the mass-profile mark, uniformly along a family with \Pone{} and \Ponef{}. The mark and the lags $\ell_k$ are those from Definition~\ref{def:mark}. In this lemma the mass $\hat\varepsilon_n$ of the point immigrants $\xh^{n,s}$ is arbitrary, and $S^{n,s}(\ell)=\int_s^{s+\ell}\xh^{n,s}_r\dd r$.

\begin{theorem}[Cost of the mass-profile mark]\label{thm:M1}
Let $(k_n)$ satisfy \Pone{} and \Ponef{}, let $\kappa>\kappa_-$, $u\in(0,1]$, let $E^{n,u}_s$ and $\chi$ be as in Definition~\ref{def:mark}, and let $\hat\varepsilon_n>0$ be arbitrary. Put
\[
h^\sharp:=\frac{16e^2}{T\cflat(T/16)^{1-\alpha}},\qquad\Aone:=2e\,\cS\Gamma(1-\xi)\Big(k(T/4)+\frac{e^2k(T/8)}{\cflat}+(T/4)^{1-\alpha}K(T)h^\sharp\Big).
\]
Then for $n\ge n_\flat$ with $\etan\le T/16$, every $s\in I=[0,\frac{T}{2}]$ and every $\y>0$:
\begin{enumerate}[label=(\alph*)]
\item\label{thm:M1_a} $\E\big[\xh^{n,s}_T\one_{\{S^{n,s}(\ell)<\m\}}\big]\le\Aone\hat\varepsilon_n\m^{1-\xi}\ell^{\xi+\alpha-\frac32}$ for all $\ell\in[\etan,T/4]$ and $\m>0$;
\item\label{thm:M1_b} $\PP\big(\{\xh^{n,s}_T>\y\}\cap (E^{n,u}_s)^c\big)\le\dfrac{\Aone\ell_0^\chi}{\y(1-2^{-\chi})}\,\hat\varepsilon_n u^{1-\xi}$.
\end{enumerate}
\end{theorem}

\begin{proof}
\emph{Step 1 (the memory constant).}\phantomsection\label{thm:M1_proof_step_1} By Lemma~\ref{lem:bern}(c) for $k_n$ at $t=T/8$, and \Ponef{} at $T/16\in[\etan,T]$, $h_n(T/8)/C_n\le16e^2/(TK_n(T/16))\le h^\sharp$.

\emph{Step 2 ((a)).}\phantomsection\label{thm:M1_proof_step_2} Let $s\in I=[0,T/2]$, so the remaining time $\tau_s=T-s$ (defined before Lemma~\ref{lem:kill}) lies in $[T/2,T]$, and $\ell\le T/4\le\tau_s/2$. We apply Lemma~\ref{lem:cost} to $k_n$. By \Pone{} and monotonicity of $k$ and $h_n$: $k_n(\tau_s-\ell)\le k(T/4)$, $k_n(\tau_s/4)\le k(T/8)$, $K_n(\tau_s)\le K(T)$, $h_n(\tau_s/4)\le h_n(T/8)$. We now bound each of the three terms in the bracket of Lemma~\ref{lem:cost} by a constant times $\ell^{\alpha-1}$.
\begin{itemize}
\item \emph{First term.} Since $C_n=\etan^{-\alpha}$ and $\ell\ge\etan$, we have $1/(C_n\ell)=\etan^\alpha/\ell\le\ell^{\alpha-1}$, so $\dfrac{k_n(\tau_s-\ell)}{C_n\ell}\le k(T/4)\,\ell^{\alpha-1}$.
\item \emph{Second term.} By \Ponef{}, $1/K_n(\ell)\le\ell^{\alpha-1}/\cflat$, so $\dfrac{e^2k_n(\tau_s/4)}{K_n(\ell)}\le\dfrac{e^2k(T/8)}{\cflat}\,\ell^{\alpha-1}$.
\item \emph{Third term.} By Step~1, $h_n(\tau_s/4)/C_n\le h_n(T/8)/C_n\le h^\sharp$, and $1\le(T/4)^{1-\alpha}\ell^{\alpha-1}$ since $\ell\le T/4$, so $\dfrac{h_n(\tau_s/4)K_n(\tau_s)}{C_n}\le h^\sharp K(T)\le(T/4)^{1-\alpha}K(T)h^\sharp\,\ell^{\alpha-1}$.
\end{itemize}
Adding the three bounds and multiplying by the prefactor $2e\cS\Gamma(1-\xi)\hat\varepsilon_n\ell^{\xi-\frac12}\m^{1-\xi}$ of Lemma~\ref{lem:cost} gives
\[
\E\big[\xh^{n,s}_T\one_{\{S^{n,s}(\ell)<\m\}}\big]\le 2e\cS\Gamma(1-\xi)\Big(k(T/4)+\frac{e^2k(T/8)}{\cflat}+(T/4)^{1-\alpha}K(T)h^\sharp\Big)\hat\varepsilon_n \m^{1-\xi}\ell^{\xi-\frac12}\ell^{\alpha-1}=\Aone\hat\varepsilon_n \m^{1-\xi}\ell^{\xi+\alpha-\frac32},
\]
which yields (a).

\emph{Step 3 ((b)).}\phantomsection\label{thm:M1_proof_step_3} Set $\m_k:=u\ell_k^\kappa$ for $0\le k\le J_n$. The lags satisfy $\ell_k\in[\etan,T/4]$: $\ell_0=T/4$, and $\ell_k\ge\ell_{J_n}\ge\etan$ by the definition of $J_n$. So (a) applies at each lag $\ell=\ell_k$ with $\m=\m_k$.

By the definition of the mark, $(E^{n,u}_s)^c=\bigcup_{k=0}^{J_n}\{S^{n,s}(\ell_k)<\m_k\}$, so
\[
\PP\big(\{\xh^{n,s}_T>\y\}\cap (E^{n,u}_s)^c\big)\le\sum_{k=0}^{J_n}\E\big[\one_{\{\xh^{n,s}_T>\y\}}\one_{\{S^{n,s}(\ell_k)<\m_k\}}\big].
\]
Since $\xh^{n,s}_T\ge0$, we have $\one_{\{\xh^{n,s}_T>\y\}}\le\xh^{n,s}_T/\y$ pointwise. Multiplying by $\one_{\{S^{n,s}(\ell_k)<\m_k\}}$ and taking expectations, then using (a), gives for each $k$
\[
\E\big[\one_{\{\xh^{n,s}_T>\y\}}\one_{\{S^{n,s}(\ell_k)<\m_k\}}\big]\le\frac1\y\,\E\big[\xh^{n,s}_T\one_{\{S^{n,s}(\ell_k)<\m_k\}}\big]\le\frac{\Aone\hat\varepsilon_n}\y (u\ell_k^\kappa)^{1-\xi}\ell_k^{\xi+\alpha-\frac32}=\frac{\Aone\hat\varepsilon_n u^{1-\xi}}\y\,\ell_k^\chi,
\]
where $\chi=\kappa(1-\xi)+\xi+\alpha-\frac32$.

Since $\ell_k=2^{-k}\ell_0$ and $\chi>0$, $\sum_{k=0}^{J_n}\ell_k^\chi\le\ell_0^\chi\sum_{k\ge0}2^{-k\chi}=\ell_0^\chi/(1-2^{-\chi})$. Summing the bound of the previous step over $k$ gives
\[
\PP\big(\{\xh^{n,s}_T>\y\}\cap (E^{n,u}_s)^c\big)\le\frac{\Aone\ell_0^\chi}{\y(1-2^{-\chi})}\,\hat\varepsilon_n u^{1-\xi}.\qedhere
\]
\end{proof}

\noindent The counting functional is built from pulses, not point immigrants. The next corollary uses the mark of Definition~\ref{def:mark} with $\hat\varepsilon_n=2\varepsilon_n$, that is, through the point immigrant of double mass born at the same time, which is a functional of the same Brownian increments and, by Theorem~\ref{thm:pp}, lies above the pulse outside a small event.

\begin{corollary}[Cost of the mark for pulses]\label{cor:M1pulse}
Let $(k_n)$ satisfy \Pone{}, \Ponef{}, \Ptwo{}, let $\varepsilon_n=\etan$, $w_n=\etan^2$, $\y>0$, $\kappa>\kappa_-$, $u\in(0,1]$, and let $E^{n,u}_s$ be the mark of Definition~\ref{def:mark} for the point immigrants $\xh^{n,s}$ of mass $\hat\varepsilon_n:=2\varepsilon_n$. Then $(E^{n,u}_s)_{s\in I}$ is a mark (in the sense of Lemma~\ref{lem:markPZ}), $E^{n,u}_s=\{\Psi'_n(B_{s+\cdot}-B_s)\in A_n\}$ for a Borel map $\Psi'_n$ and a Borel set $A_n$, and
\[
\limsup_{n\to\infty}\beta_n(u)\le\Bone u^{1-\xi},\qquad\beta_n(u):=\frac1{\varepsilon_n}\int_I\PP\big(\{\xt^{n,s}_T>\y\}\cap (E^{n,u}_s)^c\big)\dd s,\qquad\Bone:=\frac{2\Aone|I|\ell_0^\chi}{\y(1-2^{-\chi})}.
\]
\end{corollary}

\begin{proof}
\emph{Step 1 (the mark).}\phantomsection\label{cor:M1pulse_proof_step_1} We show that $E^{n,u}_s$ is a Borel function of the increments $B_{s+\cdot}-B_s$, and that $(s,\omega)\mapsto\one_{E^{n,u}_s}(\omega)$ is jointly measurable.

\emph{(i) The mark as a function of the increments.}\phantomsection\label{cor:M1pulse_proof_step_1_i} By Proposition~\ref{prop:wp}(c) with mass $2\varepsilon_n$, there is a Borel map $\Psi^{\rm pt}_{2\varepsilon_n}:C([0,\infty))\to C([0,\infty))$ with $\xh^{n,s}_{s+\cdot}=\Psi^{\rm pt}_{2\varepsilon_n}(B_{s+\cdot}-B_s)$ a.s. For $\ell>0$ let
\[
\mathcal I_\ell:C([0,\infty))\to\R,\qquad\mathcal I_\ell(z):=\int_0^\ell z(r)\dd r .
\]
Each $\mathcal I_\ell$ is a real-valued map, and it is continuous for the topology of locally uniform convergence, since $|\mathcal I_\ell(z)-\mathcal I_\ell(z')|\le\ell\sup_{[0,\ell]}|z-z'|$. The integrated mass is $S^{n,s}(\ell)=\int_0^\ell\xh^{n,s}_{s+r}\dd r=\mathcal I_\ell(\xh^{n,s}_{s+\cdot})$. Put
\[
\Psi'_n:=\big(\mathcal I_{\ell_0},\dots,\mathcal I_{\ell_{J_n}}\big)\circ\Psi^{\rm pt}_{2\varepsilon_n}:C([0,\infty))\to\R^{J_n+1},\qquad A_n:=\prod_{k=0}^{J_n}\big[u\,\ell_k^\kappa,\infty\big).
\]
Then $\Psi'_n$ is Borel, $A_n$ is closed, and $E^{n,u}_s=\{\Psi'_n(B_{s+\cdot}-B_s)\in A_n\}$ up to a null set. We take the right side as the definition of $E^{n,u}_s$. This changes the event only on a null set and does not affect any probability below

\emph{(ii) Joint measurability.}\phantomsection\label{cor:M1pulse_proof_step_1_ii} The map $(s,\omega)\mapsto B_{s+\cdot}(\omega)-B_s(\omega)\in C([0,\infty))$ is continuous in $s$ for each $\omega$, since $B(\omega)$ is continuous, and measurable in $\omega$ for each $s$. As $C([0,\infty))$ is a separable metric space, such a map is jointly measurable on $I\times\Omega$. Composing it with the Borel function $\one_{A_n}\circ\Psi'_n$ shows that $(s,\omega)\mapsto\one_{E^{n,u}_s}(\omega)$ is jointly measurable. So $(E^{n,u}_s)_{s\in I}$ is a mark in the sense of Definition~\ref{def:marks}.

\emph{Step 2 (pulse below point immigrant).}\phantomsection\label{cor:M1pulse_proof_step_2} Fix $q>2/(1-\alpha)$ (so $q>2$). For $n$ with $\etan\le\min(1,T/4)$ and $4\etan^{1-\alpha}\le1$: $C_nw_n=\etan^{2-\alpha}\le\etan=\varepsilon_n$, $4C_n\varepsilon_n=4\etan^{1-\alpha}\le1$, $s\le T/2\le T-w_n$, $a_nw_n=a_n\etan\cdot\etan\le a_*\etan$ by \Ptwo{}, and $C_nw_n/\varepsilon_n=\etan^{1-\alpha}$. So the hypotheses of Theorem~\ref{thm:pp} hold with $\varepsilon=\varepsilon_n$, $w=w_n$, $C=C_n$ and $a=a_n$. Let $\cW^s\in\cF_{s+w_n}$ be the event of that theorem: on it, the masses spent and the martingale parts of both immigrants on the window $[s,s+w_n]$ are small (Step~1 of its proof). By Theorem~\ref{thm:pp}(a), $\xt^{n,s}\le\xh^{n,s}$ on $[s,T]$ a.s.\ on $\cW^s$. By Theorem~\ref{thm:pp}(b), inserting $a_nw_n\le a_*\etan$ and $C_nw_n/\varepsilon_n=\etan^{1-\alpha}$,
\[
\PP\big((\cW^s)^c\big)\le\mathsf C_q\big((a_nw_n)^q+(C_nw_n/\varepsilon_n)^{q/2}\big)\le\mathsf C_q\big((a_*\etan)^q+\etan^{(1-\alpha)q/2}\big)=:\delta'_n .
\]
Since $\{\xt^{n,s}_T>\y\}\cap\cW^s\subset\{\xh^{n,s}_T>\y\}$ up to a null set,
\[
\PP\big(\{\xt^{n,s}_T>\y\}\cap (E^{n,u}_s)^c\big)\le\PP\big(\{\xh^{n,s}_T>\y\}\cap (E^{n,u}_s)^c\big)+\delta'_n .
\]
\emph{Step 3.}\phantomsection\label{cor:M1pulse_proof_step_3} Integrate over $I$, divide by $\varepsilon_n$, and use Theorem~\ref{thm:M1}(b) with $\hat\varepsilon_n=2\varepsilon_n$ (for $n\ge n_\flat$, $\etan\le T/16$): $\beta_n(u)\le\Bone u^{1-\xi}+|I|\delta'_n/\varepsilon_n$, and $\delta'_n/\varepsilon_n=\mathsf C_q(a_*^q\etan^{q-1}+\etan^{(1-\alpha)q/2-1})\to0$ because $q>1$ and $(1-\alpha)q/2>1$.
\end{proof}

\section{The marked pair integral}\label{sec:MP}

This section proves \MPb: the pair integral of Lemma~\ref{lem:markPZ}, restricted to pairs of marked immigrants, is bounded uniformly in $n$ when $\kappa<\kappa_+$. It ends with the computation of the window $(\kappa_-,\kappa_+)$ (Lemma~\ref{lem:window}). Throughout, $(k_n)$ satisfies \Pone, \eqref{eq:coupling} holds with $\varepsilon_n=\etan$, and $E^{n,u}_s$ is the mass-profile mark of Definition~\ref{def:mark} with $\hat\varepsilon_n=2\varepsilon_n$.

For $\kappa\in (0,\kappa_+)$ and $u\in(0,1]$ put
\[
\m(r):=u2^{-\kappa}\min(r,\ell_0)^\kappa,\qquad \Mkappa(u):=\int_0^{T/2}\m(r)^{-\xi}r^{\xi-\frac12}\dd r .
\]
$\Mkappa(u)<\infty$: on $(0,\ell_0]$ the integrand is $u^{-\xi}2^{\kappa\xi}r^{-(\kappa\xi-\xi+\frac12)}$ and $\kappa\xi-\xi+\frac12<1$ if and only if $\kappa<\kappa_+$. On $[\ell_0,2\ell_0]$ it is bounded. The next theorem bounds the pair integral over marked pairs. Of the four events in its integrand it keeps only two: the mark of the older immigrant, which implies a large mass fixed at the birth time of the newer immigrant, and the exceedance of the newer immigrant, which is independent of that event.

\begin{theorem}[Marked pair bound]\label{thm:MP}
Let $(k_n)$ satisfy \Pone{}, let \eqref{eq:coupling} hold with $\varepsilon_n=\etan$, let $\y>0$, $\kappa\in (0,\kappa_+)$, $u\in(0,1]$, and let $E^{n,u}_s$ be the mark of Definition~\ref{def:mark} for the point immigrants $\xh^{n,s}$ of mass $2\varepsilon_n$. Recall that $\xt^{n,s}$ is the lone pulse immigrant of Definition~\ref{def:config}(d). Then for every $n$ with $\etan\le T/4$,
\[
\Phi^\sharp_n(u):=\frac1{\varepsilon_n^2}\int_I\!\!\int_I\PP\big(\{\xt^{n,s}_T>\y\}\cap E^{n,u}_s\cap \{\xt^{n,s'}_T>\y\}\cap E^{n,u}_{s'}\big)\dd s\dd s'\le \Phisharp(u):=\frac{4K(T)}\y\big(1+\cS \Mkappa(u)\big).
\]
\end{theorem}

\begin{proof}
The main idea is that for an ordered pair $s<s'$ we keep only two of the four events: the mark of the older immigrant and the exceedance of the newer one. If the gap $r=s'-s$ is not too short, the mark requires the older immigrant to have accumulated a large mass by time $s'$. This event is fixed at time $s'$ and is rare by the mass tail of Lemma~\ref{lem:tail}(c). The exceedance of the newer immigrant is independent of it. For short gaps we keep only the exceedance. Integrating over the pair gives the claim.

\emph{Step 1 (reduction to ordered pairs).}\phantomsection\label{thm:MP_proof_step_1} The integrand of $\Phi^\sharp_n(u)$ is symmetric in $(s,s')$, and the diagonal $\{s=s'\}$ is a Lebesgue null set in $I^2$. Hence
\[
\Phi^\sharp_n(u)=\frac2{\varepsilon_n^2}\iint_{\{(s,s')\in I^2:\,s<s'\}}\PP\big(\{\xt^{n,s}_T>\y\}\cap E^{n,u}_s\cap\{\xt^{n,s'}_T>\y\}\cap E^{n,u}_{s'}\big)\dd s\dd s' .
\]
For $s<s'$ we drop the events $\{\xt^{n,s}_T>\y\}$ and $E^{n,u}_{s'}$, so the integrand is at most
\[
p(s,s'):=\PP\big(E^{n,u}_s\cap\{\xt^{n,s'}_T>\y\}\big),
\]
and we write $r:=s'-s\in(0,T/2]$ for the gap. The exceedance probability of the newer immigrant is $\pi_n(s'):=\PP(\xt^{n,s'}_T>\y)$. By Proposition~\ref{prop:EH},
\begin{equation}\label{eq:MP-pi}
\int_I\pi_n(s')\dd s'\le\frac{\varepsilon_nK(T)}\y,
\end{equation}
by Markov's inequality (it holds for every $\y>0$ and uses neither Theorem~\ref{thm:Q1} nor $\y\le\yzero$).

\emph{Step 2 (long gaps: the old mark fixes a large mass at time $s'$).}\phantomsection\label{thm:MP_proof_step_2} Let $r\ge\ell_{J_n}$, where $\ell_k=2^{-k}\ell_0$, $\ell_0=T/4$ and $J_n$ are as in Definition~\ref{def:mark}, and put
\[
G:=\big\{S^{n,s}(r)\ge\m(r)\big\},\qquad S^{n,s}(r)=\int_s^{s'}\xh^{n,s}_v\dd v .
\]
Since $\xh^{n,s}$ is adapted, $G\in\cF_{s'}$. We claim $E^{n,u}_s\subset G$. The function $S^{n,s}$ is nondecreasing, because $\xh^{n,s}\ge0$. If $r\ge\ell_0$, then on $E^{n,u}_s$ we have $S^{n,s}(r)\ge S^{n,s}(\ell_0)\ge u\ell_0^\kappa\ge u2^{-\kappa}\ell_0^\kappa=\m(r)$. If $\ell_{J_n}\le r<\ell_0$, then $r\in[\ell_{k+1},\ell_k)$ for some $k$ with $k+1\le J_n$, and on $E^{n,u}_s$
\[
S^{n,s}(r)\ge S^{n,s}(\ell_{k+1})\ge u\ell_{k+1}^\kappa=u2^{-\kappa}\ell_k^\kappa\ge u2^{-\kappa}r^\kappa=\m(r).
\]
This proves the claim. Two further facts give the bound on $p(s,s')$.
\begin{itemize}
\item \emph{Independence.} By Lemma~\ref{lem:pulseshift}, $\xt^{n,s'}_T$ is independent of $\cF_{s'}$, and $G\in\cF_{s'}$. So $\PP(G\cap\{\xt^{n,s'}_T>\y\})=\PP(G)\,\pi_n(s')$.
\item \emph{Mass tail.} $\xh^{n,s}$ is a point immigrant of mass $2\varepsilon_n$, so Lemma~\ref{lem:tail}(c) with $t=r$ and level $\m(r)$ gives $\PP(G)\le \cS\,2\varepsilon_n\,\m(r)^{-\xi}r^{\xi-\frac12}$.
\end{itemize}
Together with $E^{n,u}_s\subset G$,
\begin{equation}\label{eq:MP-long}
p(s,s')\le\PP\big(G\cap\{\xt^{n,s'}_T>\y\}\big)=\PP(G)\,\pi_n(s')\le2\cS\varepsilon_n\,\m(r)^{-\xi}r^{\xi-\frac12}\,\pi_n(s')\qquad(r\ge\ell_{J_n}).
\end{equation}

\emph{Step 3 (short gaps).}\phantomsection\label{thm:MP_proof_step_3} For $r<\ell_{J_n}$ we drop the mark as well: $p(s,s')\le\pi_n(s')$.

\emph{Step 4 (integration over the older birth time).}\phantomsection\label{thm:MP_proof_step_4} Fix $s'\in I$. By Steps~2 and~3, for every $s\in I$ with $s<s'$,
\[
p(s,s')\le\pi_n(s')\Big(\one_{\{s'-s<\ell_{J_n}\}}+2\cS\varepsilon_n\,\m(s'-s)^{-\xi}(s'-s)^{\xi-\frac12}\Big).
\]
We integrate over $s$. For the first term, the set of $s$ with $0<s'-s<\ell_{J_n}$ has length at most $\ell_{J_n}$, and $\ell_{J_n}<2\etan=2\varepsilon_n$: by maximality of $J_n$, $\ell_{J_n+1}=\ell_{J_n}/2<\etan$. For the second term, substituting $r=s'-s$ and using $s'\le T/2$,
\[
\int_{\{s\in I:\,s<s'\}}\m(s'-s)^{-\xi}(s'-s)^{\xi-\frac12}\dd s=\int_0^{s'}\m(r)^{-\xi}r^{\xi-\frac12}\dd r\le\int_0^{T/2}\m(r)^{-\xi}r^{\xi-\frac12}\dd r=\Mkappa(u).
\]
Hence
\[
\int_{\{s\in I:\,s<s'\}}p(s,s')\dd s\le\pi_n(s')\big(2\varepsilon_n+2\cS\varepsilon_n\Mkappa(u)\big)=2\varepsilon_n\big(1+\cS \Mkappa(u)\big)\,\pi_n(s').
\]

\emph{Step 5 (conclusion).}\phantomsection\label{thm:MP_proof_step_5} By Tonelli's theorem, Step~4 and \eqref{eq:MP-pi},
\[
\iint_{\{(s,s')\in I^2:\,s<s'\}}p(s,s')\dd s\dd s'\le2\varepsilon_n\big(1+\cS \Mkappa(u)\big)\int_I\pi_n(s')\dd s'\le\frac{2\varepsilon_n^2K(T)}\y\big(1+\cS \Mkappa(u)\big).
\]
Multiplying by $2/\varepsilon_n^2$ (Step~1) gives $\Phi^\sharp_n(u)\le\frac{4K(T)}\y\big(1+\cS \Mkappa(u)\big)$.
\end{proof}

\begin{remark}\label{rem:MP}
The theorem uses one property of the mark: on it, the older immigrant has a mass that is fixed at the newer immigrant's birth and has probability $O(\varepsilon_n\m(r)^{-\xi}r^{\xi-\frac12})$. Every mechanism by which the older immigrant could help the newer one survive acts through the newer immigrant, whose exceedance probability $\pi_n(s')$ is that of a lone immigrant, whatever the older immigrant did before $s'$. Pairs that carry the (heuristic) logarithm of the unmarked pair integral have small old masses. Such pairs contain an unmarked immigrant and do not enter $\Phi^\sharp_n$. In Lemma~\ref{lem:markPZ} the unmarked immigrants are removed from $H_n$, at the cost of the first-moment term $\beta_n$, which Corollary~\ref{cor:M1pulse} bounds.
\end{remark}

The two inputs \Mone{} and \MPb{} require $\kappa>\kappa_-$ and $\kappa<\kappa_+$. The next lemma computes when both can hold.

\begin{lemma}[The window]\label{lem:window}
For $\alpha\in(0,\frac12)$ and $\xi\in[\frac12,1)$, one has $\kappa_->0$ and
\[
\kappa_+-\kappa_-=\frac{1-2\xi(1-\alpha)}{2\xi(1-\xi)} .
\]
So the window $(\kappa_-,\kappa_+)$ is nonempty if and only if $\xi<\xi_*=\frac1{2(1-\alpha)}$. At $\xi=\frac12$ it is $(2-2\alpha,2)$.
\end{lemma}

\begin{proof}
$\frac32-\xi-\alpha>0$ since $\xi<1$ and $\alpha<\frac12$. And $\kappa_+-\kappa_-=\frac{2\xi+1}{2\xi}-\frac{\frac32-\xi-\alpha}{1-\xi}=\frac{(2\xi+1)(1-\xi)-2\xi(\frac32-\xi-\alpha)}{2\xi(1-\xi)}$, whose numerator is $2\xi-2\xi^2+1-\xi-3\xi+2\xi^2+2\alpha\xi=1-2\xi+2\alpha\xi=1-2\xi(1-\alpha)$.
\end{proof}

\section{Mean reversion and nonzero initial values}\label{sec:nonzero}

This section proves Theorem~\ref{thm:intro-general}. We consider \eqref{eq:general} with general coefficients.

\begin{definition}[Solutions with general coefficients]\label{def:solgen}
Let $x_0,b\ge0$, $\lambda\in\R$ and $\nu>0$. We write $\lambda^-:=\max(-\lambda,0)$. A solution of \eqref{eq:general} with data $(x_0,b,\nu,\lambda)$ is a filtered space with an $(\cF_t)$-Brownian motion $B$ and a continuous, adapted, nonnegative $X$ such that \eqref{eq:general} holds a.s.\ for every $t$. $\PU_{\nu,\lambda}(x_0,b)$ holds if any two solutions with these data on one filtered space with one Brownian motion are indistinguishable, and $\PU_\lambda(x_0,b):=\PU_{1,\lambda}(x_0,b)$.
\end{definition}

For $x_0=\lambda=0$, Definition~\ref{def:solgen} reduces to Definition~\ref{def:sol}, with coefficients $(b,\nu)$. The section has two parts. For $x_0=0$ the two solutions are constructed, as in Section~\ref{subsec:coupling}. The term $-\lambda X$ only lowers the immigrants, by an amount that is small for small $\lambda$ (Section~\ref{subsec:meanrev}). For $\lambda<0$ it only raises them.

\begin{theorem}[Mean reversion, zero initial value]\label{thm:mr}
Let $\alpha\in(0,\frac12)$, $\xi\in[\frac12,\xi_*)$, $\lambda\in\R$ and $b,\nu>0$. On some filtered space carrying a Brownian motion $B$ there are two solutions $X,X'$ of \eqref{eq:general} with data $(0,b,\nu,\lambda)$ and $\PP(X\ne X')>0$.
\end{theorem}

For $x_0>0$ the immigration scheme of Section~\ref{sec:poisson} cannot be used directly: the separation of the two copies needs the scheme to be small at the final time. Scaling does not help, because making the drift small makes the rescaled initial value large. The proof is by contradiction instead (Sections~\ref{subsec:fwdN}--\ref{subsec:proofN}).

\begin{theorem}[All data]\label{thm:N}\label{thm:Nmr}
Let $\alpha\in(0,\frac12)$, $\xi\in[\frac12,\xi_*)$, $\nu>0$, $\lambda\in\R$ and $x_0,b\ge0$ with $(x_0,b)\ne(0,0)$. Then $\PU_{\nu,\lambda}(x_0,b)$ fails.
\end{theorem}

\noindent The proof of Theorem~\ref{thm:N} has two parts.
\begin{itemize}
\item[(A)] \emph{Pathwise uniqueness implies large conditional means} (Proposition~\ref{prop:A}, Corollary~\ref{cor:A}). If $\PU_\lambda(x_0,b)$ holds, then every solution satisfies $\E[X_{t+s}|\cF_t]\ge c_{\rm A}s^{\mathfrak A}$ a.s.\ for all $t\ge0$ and all $s$ in an interval $(0,s_\lambda]$, with $c_{\rm A}>0$ depending only on $(\alpha,\xi)$. The proof runs the immigration scheme of Section~\ref{sec:poisson} on the window $[t,t+1)$ only, so that the initial value enters a deterministic input that is not modified, and compares the scheme with the unique solution.
\item[(B)] \emph{Every solution has small conditional means with positive probability} (Proposition~\ref{prop:B}). A Girsanov change of measure in the region $\{X>0\}$, where $\sigma$ is nondegenerate, holds the solution in a low tube on a long time interval. In the tube, the conditional mean is smaller than $c_{\rm A}s^{\mathfrak A}$.
\end{itemize}
Neither part uses an atom at $0$, uniqueness in law, the hitting of $0$, or a restart of the equation.

\subsection{Scaling with general data}

The next lemma extends Lemma~\ref{lem:scal} to general data. It reduces Theorems~\ref{thm:mr} and~\ref{thm:N} to $\nu=1$, and it transfers statements on a time interval of length $1$ to intervals of length $s$. To avoid a clash with the mean-reversion parameter $\lambda$, the time-scaling factor is called $\mu$.

\begin{lemma}[Scaling with general data]\label{lem:scalmr}\label{lem:scal0}
Let $X$ be a solution of \eqref{eq:general} with data $(x_0,b,\nu,\lambda)$ and Brownian motion $B$, and let $c,\mu>0$. With $Y_t:=cX_{\mu t}$, $B^\mu_t:=\mu^{-1/2}B_{\mu t}$ and the filtration $(\cF_{\mu t})_t$, $Y$ is a solution with data $(cx_0,\ c\mu^{1-\alpha}b,\ c^{1-\xi}\mu^H\nu,\ \mu^{1-\alpha}\lambda)$. The map $(X,B)\mapsto(Y,B^\mu)$ is a bijection between pairs of solutions on one filtered space with one Brownian motion, and preserves $\{X\ne X'\}$. In particular:
\begin{enumerate}[label=(\alph*)]
\item with $\mu=1$ and $c=\nu^{-1/(1-\xi)}$, data $(x_0,b,\nu,\lambda)$ become $(cx_0,cb,1,\lambda)$;
\item with $\nu=1$ and $c=\mu^{-\mathfrak A}$, data $(x_0,b,1,\lambda)$ become $(\mu^{-\mathfrak A}x_0,\mu^{\gamma_\xi}b,1,\mu^{1-\alpha}\lambda)$.
\end{enumerate}
\end{lemma}

\begin{proof}
As in Lemma~\ref{lem:scal}, with $\mu$ in place of the scaling factor called $\lambda$ there, the constant $x_0$ becomes $cx_0$. The new term is, by the substitution $r=\mu v$ and $k(\mu(t-v))=\mu^{-\alpha}k(t-v)$,
\[
c\int_0^{\mu t}k(\mu t-r)\big(-\lambda X_r\big)\dd r=-\lambda\mu^{1-\alpha}\int_0^tk(t-v)\,cX_{\mu v}\dd v .\qedhere
\]
\end{proof}

\subsection{Mean reversion with zero initial value}\label{subsec:meanrev}\label{sec:meanrev}

In this subsection $x_0=0$. The proof of Theorem~\ref{thm:mr} follows the coupling of Section~\ref{subsec:coupling}. Mean reversion lowers the immigrants, so it can only lower the counting functional. For small $\lambda$ it is controlled by comparison in $\lambda$ (Lemma~\ref{lem:mrK}(c),(d)), and scaling reaches all $\lambda$ (Lemma~\ref{lem:scalmr}). For $\lambda<0$ the same comparison bounds the counting functional from below directly (Lemma~\ref{lem:mrK}(e)), and only the moment bounds change (Lemma~\ref{lem:H5growth}). For $\xi=\frac12$ the same scheme is used in \cite{CIR}, where the first moment comes from the atom of rough CIR at $0$. In the present paper it comes from Proposition~\ref{prop:Q1}.

For a finite exponential sum $\mathrm k$ (Section~\ref{sec:markov}) and $\vartheta$ as in Proposition~\ref{prop:wp}(a), the equation with kernel $\mathrm k$ and linear drift $-\lambda X$, $\lambda\in\R$, is
\begin{equation}\label{eq:Knmr}
X_t=(\mathrm k*\vartheta)(t)+\int_0^t\mathrm k(t-u)\big(-\lambda X_u\dd u+\sigma(X_u)\dd B_u\big).
\end{equation}
The next lemma extends the results of Section~\ref{sec:markov} to \eqref{eq:Knmr} and adds the comparison in $\lambda$.

\begin{lemma}[Mean reversion for $\mathrm k$]\label{lem:mrK}
Let $\lambda\in\R$.
\begin{enumerate}[label=(\alph*)]
\item\label{lem:mrK_a} A continuous adapted solution of \eqref{eq:Knmr} satisfies, a.s.\ for all $t$, $X_t=\int_0^t\big(C\vartheta(u)-(a+\lambda C)X_u+(h*X)(u)\big)\dd u+C\int_0^t\sigma(X_u)\dd B_u$.
\item\label{lem:mrK_b} (The results of Section~\ref{sec:markov} with mean reversion.) The following three results of Section~\ref{sec:markov} hold with mean reversion, with the changes stated. The a priori moments are Lemma~\ref{lem:apriori}(a), which includes mean reversion.
\begin{enumerate}[label=(\roman*)]

\item\label{lem:mrK_b_i} (Well-posedness.) Proposition~\ref{prop:wp}(a),(b) hold for \eqref{eq:Knmr}, except that $\mathsf M_q$ is replaced by $\mathsf M^\lambda_q$, and the identities for $\E X_t$ and $\E X_t^2$ are replaced by
\[
\E X_t=(\mathrm k*\vartheta)(t)-\lambda\int_0^t\mathrm k(t-u)\E X_u\dd u\qquad(t\ge0);
\]
in particular $0\le\E X_t\le(\mathrm k*\vartheta)(t)$ if $\lambda\ge0$.
\item\label{lem:mrK_b_ii} (Stability.) Lemma~\ref{lem:stab} holds for \eqref{eq:Knmr}, with $a$ replaced by $|a+\lambda C|$, $e^{h(0)R^2}$ by $e^{(|a+\lambda C|+h(0)R)R}$ and $\mathsf M_2$ by $\mathsf M^\lambda_2$ in $L(R)$.
\item\label{lem:mrK_b_iii} (Solution map.) Lemma~\ref{lem:meas} holds for the kernel $k_n$ with mean reversion: there is a Borel map $\Phi^\lambda_n$ with the properties (a)--(c) of Lemma~\ref{lem:meas}, where in (b) the equation of $V$ is $V_t=g^\Lambda_n(t)+\int_0^tk_n(t-r)\big(-\lambda V_r\dd r+\sigma(V_r)\dd B_r\big)$. We write $\xt^{n,s,\lambda}:=\Phi^\lambda_n(\delta_s,B)$ for the lone pulse with mean reversion, which is jointly measurable in $(s,\omega)$, as in Lemma~\ref{lem:pulseshift}.
\end{enumerate}
\item\label{lem:mrK_c} (Comparison in $\lambda$.) If $\lambda\ge\lambda'$ (of either sign), $\vartheta\le\vartheta'$, and $X,X'$ solve \eqref{eq:Knmr} with $(\vartheta,\lambda)$, $(\vartheta',\lambda')$ on one $B$, then $X\le X'$ a.s.
\item\label{lem:mrK_d} Let $\lambda\ge0$. For every $n$ and $s\ge0$: $0\le\xt^{n,s,\lambda}\le\xt^{n,s}$ a.s., and $D^s:=\xt^{n,s}_T-\xt^{n,s,\lambda}_T$ satisfies $\E D^s\le\lambda\varepsilon_nC_D(T)$, where $C_D(T):=(k*k)(T)=\mathrm B(1-\alpha,1-\alpha)T^{2H}$.
\item\label{lem:mrK_e} Let $\lambda\le0$. For every $n$ and $s\ge0$: $\xt^{n,s}\le\xt^{n,s,\lambda}$ a.s.
\end{enumerate}
\end{lemma}

\begin{proof}
\emph{(a).} As in Lemma~\ref{lem:drift}(a) with $\dd A:=(\vartheta-\lambda X)\dd u+\sigma(X)\dd B$: $\dd X=C\dd A+(\mathrm k'*\dd A)\dd t$, and $\mathrm k'*\dd A=-aX+h*X$ by \eqref{eq:kid}, since $X=\mathrm k*\dd A$. The Fubini steps are the same as in Lemma~\ref{lem:drift}(a), with the additional pathwise term $-\lambda X\dd u$.

\emph{(b)(i).}\phantomsection\label{lem:mrK_proof_b_i} \emph{Existence.} The lift system of Proposition~\ref{prop:wp}(a) with the additional drift $-\lambda X$ in each coordinate, $\dd V^j=(-\lambda X-\lambda_jV^j)\dd t+\sigma(X)\dd B$, $X:=\mathrm k*\vartheta+\sum_jc_jV^j$, has continuous coefficients with linear growth, so \cite{IW,SV} applies, and It\^o's product rule gives \eqref{eq:Knmr}. \emph{Uniqueness, monotonicity.} By (a), Lemma~\ref{lem:cmp} applies with $\bar a=a+\lambda C\in\R$. \emph{Sign.} By (a), the drift of $X$ on $\{X<0\}$ is $C\vartheta-(a+\lambda C)X+h*X\ge-(a+\lambda C)^-X^--h*X^-$, so the Tanaka argument of Proposition~\ref{prop:wp}(a) applies, with the Gr\"onwall constant $(a+\lambda C)^-+h(0)T$. \emph{Means.} Since the stochastic integral has mean $0$ by the moment bound, $\E X_t=(\mathrm k*\vartheta)(t)-\lambda\int_0^t\mathrm k(t-u)\E X_u\dd u$, which is at most $(\mathrm k*\vartheta)(t)$ if $\lambda\ge0$, because $X\ge0$.

\emph{(b)(ii).}\phantomsection\label{lem:mrK_proof_b_ii} Lemma~\ref{lem:stab} uses only the drift form with some $\bar a\in\R$ in place of $a$. For $\bar a<0$, $\operatorname{sgn}(\Delta)(-\bar a\Delta)\le|\bar a||\Delta|$ in Step~2, which changes the Gr\"onwall exponent to $(|\bar a|+h(0)R)R$, and Step~3 uses $|\bar a|$, which is now Lemma~\ref{lem:apriori}(a) with $\mathsf M^\lambda_2$.

\emph{(b)(iii).}\phantomsection\label{lem:mrK_proof_b_iii} Lemma~\ref{lem:meas} uses only Proposition~\ref{prop:wp}(b), the stability bound and the equation through left Riemann sums. The drift integral $-\lambda\int_0^t\mathrm k(t-u)V_u\dd u$ is a pathwise functional of $V$.

\emph{(c).} By (a), $X$ has the form of Lemma~\ref{lem:cmp} with $\bar a=a+\lambda'C$, $\mathfrak h=h$ and $g^1_u=C\vartheta(u)-(\lambda-\lambda')CX_u\le C\vartheta(u)\le C\vartheta'(u)=g^2_u$, because $X\ge0$. The process $X'$ has the same form with $g^2$. Lemma~\ref{lem:cmp} gives $X\le X'$.

\emph{(d).} The first claim is (c) with $\vartheta=\vartheta'$ and $\lambda'=0$. Subtracting the equations,
\[
D^s=\lambda\int_0^Tk_n(T-r)\xt^{n,s,\lambda}_r\dd r+\int_0^Tk_n(T-r)\big(\sigma(\xt^{n,s}_r)-\sigma(\xt^{n,s,\lambda}_r)\big)\dd B_r ;
\]
the stochastic integral has mean $0$ by the moment bounds of Lemma~\ref{lem:apriori}(a). By the first claim and Proposition~\ref{prop:wp}(a), $\E\xt^{n,s,\lambda}_r\le\E\xt^{n,s}_r=\varepsilon_np_n(r-s)\le\varepsilon_n(k*\iota_n)(r-s)$. With $k_n\le k$ and Tonelli's theorem, $\E D^s\le\lambda\varepsilon_n\int_0^\infty\iota_n(w)(k*k)(T-s-w)\dd w\le\lambda\varepsilon_nC_D(T)$, since $k*k$ is nondecreasing and $\iota_n$ is a probability density. The value of $k*k$ is the Beta integral \eqref{eq:beta}.

\emph{(e).} Since $0\ge\lambda$, (c) applies to the data $(\vartheta,0)$ and $(\vartheta,\lambda)$ of the lone pulse.
\end{proof}

\begin{corollary}[Joint closedness with mean reversion]\label{cor:jointmr}
Assume \eqref{eq:coupling} and let $V^{n,\lambda}:=\Phi^\lambda_n(\Pi_n,B)$ and $V'^{n,\lambda}:=\Phi^\lambda_n(\Pi'_n,B)$. The laws of $(V^{n,\lambda},V'^{n,\lambda},B)$ are tight, and every limit point is the law of two solutions of \eqref{eq:general} with data $(0,b,1,\lambda)$, driven by one Brownian motion.
\end{corollary}

\begin{proof}
The proof of Proposition~\ref{prop:jointclose} applies, with Lemma~\ref{lem:close} for $\lambda\ne0$ in place of its case $\lambda=0$. The modified solution used there is now the solution of \eqref{eq:Knmr} with $\vartheta=b\bar\iota_n$ (Lemma~\ref{lem:mrK}(b)), and the drift integral commutes with the indicator of the truncation event pathwise.
\end{proof}

The separation of the two copies needs, as in Lemma~\ref{lem:Hmacro}, a counting functional that is macroscopic with probability bounded below. Now it is built from the lone pulses with mean reversion. Fix the setting and the parameters $\y$ and $\kappa$ of Section~\ref{subsec:coupling}, now with $\y\in(0,\yzero/2]$. Let $\Bone$ be the constant of \Mone{} at the level $\y$, choose $u\in(0,1]$ with $\Bone u^{1-\xi}<\cQ(2\y)|I|$, let $\Phisharp(u)$ be the constant of Theorem~\ref{thm:MP}, and let
\begin{gather*}
\beta_\flat:=\tfrac12\big(\Bone u^{1-\xi}+\cQ(2\y)|I|\big),\qquad \Aflat:=\y^2\big(\cQ(2\y)|I|-\beta_\flat\big),\qquad \pflat:=\frac{\Aflat^2}{\y^4\Phisharp(u)},\\
\lflat:=\frac{\pflat \Aflat}{32\,\y\,|I|\,C_D(T)},\qquad b_\flat:=\frac{\pflat\,\y}{128\,K(T)},\qquad\lambda^-_\flat:=\frac1{2K(T)} .
\end{gather*}
Let $\thr(x):=\y\min(\y,(x-\y)^+)$ for $x\ge0$. Then $\y^2\one_{\{x\ge2\y\}}\le\thr(x)\le\y^2\one_{\{x>\y\}}$, and $\thr$ is nondecreasing and $\y$-Lipschitz. It replaces the indicator in $H_n$ by a Lipschitz function, so that the difference $D^s$ of Lemma~\ref{lem:mrK}(d) can be used. With the marks $E^{n,u}_s$ of Definition~\ref{def:mark} ($\hat\varepsilon_n=2\varepsilon_n$), set
\[
\tilde H^\lambda_n:=\frac1{\varepsilon_n}\int_I\thr(\xt^{n,s,\lambda}_T)\dd s,\qquad\tilde H^\sharp_n:=\frac1{\varepsilon_n}\int_I\thr(\xt^{n,s}_T)\one_{E^{n,u}_s}\dd s,\qquad\Delta^\lambda_n:=\frac\y{\varepsilon_n}\int_ID^s\dd s .
\]

\begin{lemma}[The immigrant side with mean reversion]\label{lem:pertmr}
For all large $n$ and every $\lambda\ge0$: $\tilde H^\lambda_n\ge\tilde H^\sharp_n-\Delta^\lambda_n$ a.s., $\E\Delta^\lambda_n\le\y|I|\lambda C_D(T)$, and $\PP(\tilde H^\sharp_n>\frac12\Aflat)\ge\frac14\pflat$. Consequently, for $\lambda\le\lflat$, $\PP(\tilde H^\lambda_n>\frac14\Aflat)\ge\frac18\pflat$. For $\lambda<0$, $\tilde H^\lambda_n\ge\tilde H^\sharp_n$ a.s., so $\PP(\tilde H^\lambda_n>\frac14\Aflat)\ge\frac14\pflat$. The threshold on $n$ does not depend on $(b,\lambda)$.
\end{lemma}

\begin{proof}
Without mean reversion, the marked part $\tilde H^\sharp_n$ is macroscopic with probability bounded below, by the Paley--Zygmund inequality and the inputs \Qone, \Mone, \MPb. Mean reversion lowers each pulse by $D^s$, whose mean is $O(\lambda\varepsilon_n)$.

\emph{Step 1 (comparison).}\phantomsection\label{lem:pertmr_proof_step_1} We compare the two counting functionals pulse by pulse, integrate over the birth times, and then bound the mean of the error term. This step holds for every $n$ and every $\lambda\ge0$.

\emph{Pulse by pulse.} Fix $s\in I$. By Lemma~\ref{lem:mrK}(d), a.s.,
\[
0\le\xt^{n,s,\lambda}_T\le\xt^{n,s}_T,\qquad\text{hence}\qquad D^s=\xt^{n,s}_T-\xt^{n,s,\lambda}_T\ge0 .
\]
On this event we use two properties of $\thr$: it is $\y$-Lipschitz on $[0,\infty)$, and it is nonnegative, so that $\thr(x)\ge\thr(x)\one_E$ for every $x\ge0$ and every event $E$. They give
\begin{equation}\label{eq:pertmr-pulse}
\thr(\xt^{n,s,\lambda}_T)\ge\thr(\xt^{n,s}_T)-\y\big|\xt^{n,s}_T-\xt^{n,s,\lambda}_T\big|=\thr(\xt^{n,s}_T)-\y D^s\ge\thr(\xt^{n,s}_T)\one_{E^{n,u}_s}-\y D^s .
\end{equation}
So for each $s\in I$, \eqref{eq:pertmr-pulse} holds a.s.

\emph{Integration over $I$.} The maps $(s,\omega)\mapsto\xt^{n,s}_T(\omega)$ and $(s,\omega)\mapsto\xt^{n,s,\lambda}_T(\omega)$ are jointly measurable (Lemma~\ref{lem:pulseshift} and Lemma~\ref{lem:mrK}(b)(iii)), and so is $(s,\omega)\mapsto\one_{E^{n,u}_s}(\omega)$, because $(E^{n,u}_s)_{s\in I}$ is a mark (Corollary~\ref{cor:M1pulse} and Definition~\ref{def:marks}). Hence the set $N\subset I\times\Omega$ on which \eqref{eq:pertmr-pulse} fails is measurable, and each of its sections $\{\omega:(s,\omega)\in N\}$ has probability $0$. By Tonelli's theorem, $N$ has $(\dd s\otimes\PP)$-measure $0$, so for a.e.\ $\omega$ the inequality \eqref{eq:pertmr-pulse} holds for a.e.\ $s\in I$. The integrals of $\thr(\xt^{n,s,\lambda}_T)$ and $\thr(\xt^{n,s}_T)\one_{E^{n,u}_s}$ over $I$ are finite, because $0\le\thr\le\y^2$, and $\Delta^\lambda_n\in[0,\infty]$. Integrating \eqref{eq:pertmr-pulse} over $s\in I$ and dividing by $\varepsilon_n$ gives, a.s.,
\[
\tilde H^\lambda_n=\frac1{\varepsilon_n}\int_I\thr(\xt^{n,s,\lambda}_T)\dd s\ge\frac1{\varepsilon_n}\int_I\thr(\xt^{n,s}_T)\one_{E^{n,u}_s}\dd s-\frac\y{\varepsilon_n}\int_ID^s\dd s=\tilde H^\sharp_n-\Delta^\lambda_n .
\]

\emph{The mean of $\Delta^\lambda_n$.} Since $D^s\ge0$ a.s.\ for each $s$, Tonelli's theorem and the bound $\E D^s\le\lambda\varepsilon_nC_D(T)$ of Lemma~\ref{lem:mrK}(d) give
\[
\E\Delta^\lambda_n=\frac\y{\varepsilon_n}\int_I\E D^s\dd s\le\frac\y{\varepsilon_n}\,|I|\,\lambda\varepsilon_nC_D(T)=\y|I|\lambda C_D(T) .
\]

\emph{Step 2 (first moment).}\phantomsection\label{lem:pertmr_proof_step_2} We bound $\E\tilde H^\sharp_n$ from below. A pointwise inequality for $\thr$ splits it into an unmarked part, which \Qone{} bounds from below, and the cost of the mark, which \Mone{} bounds from above.

\emph{A pointwise inequality.} Let $x\ge0$ and let $E$ be an event. We use $\thr(x)\ge\y^2\one_{\{x\ge2\y\}}\ge\y^2\one_{\{x>2\y\}}$, $\one_E=1-\one_{E^c}$, and $\{x>2\y\}\subset\{x>\y\}$:
\begin{equation}\label{eq:pertmr-thr}
\thr(x)\one_E\ge\y^2\one_{\{x>2\y\}}\one_E=\y^2\one_{\{x>2\y\}}-\y^2\one_{\{x>2\y\}}\one_{E^c}\ge\y^2\one_{\{x>2\y\}}-\y^2\one_{\{x>\y\}}\one_{E^c} .
\end{equation}

\emph{Integration over $I$.} Apply \eqref{eq:pertmr-thr} with $x=\xt^{n,s}_T$ and $E=E^{n,u}_s$, take expectations and integrate over $s\in I$. All terms are bounded and jointly measurable in $(s,\omega)$ (Step~1), so Fubini's theorem applies, and $\E[\one_A\one_{A'}]=\PP(A\cap A')$ gives
\[
\E\tilde H^\sharp_n\ge\frac{\y^2}{\varepsilon_n}\int_I\PP(\xt^{n,s}_T>2\y)\dd s-\frac{\y^2}{\varepsilon_n}\int_I\PP\big(\{\xt^{n,s}_T>\y\}\cap(E^{n,u}_s)^c\big)\dd s=\frac{\y^2}{\varepsilon_n}\int_I\PP(\xt^{n,s}_T>2\y)\dd s-\y^2\beta_n(u),
\]
where $\beta_n(u)$ is the cost of the mark of Corollary~\ref{cor:M1pulse} at the level $\y$.

\emph{The unmarked part.} Since $\y\le\yzero/2$, the level $2\y$ lies in $(0,\yzero]$. Theorem~\ref{thm:Q1} at the level $2\y$ gives $\PP(\xt^{n,s}_T>2\y)\ge\cQ(2\y)\varepsilon_n$ for all $n\ge n_5$ and $s\in I$, so the first term is at least $\y^2\cQ(2\y)|I|$ for $n\ge n_5$.

\emph{The cost of the mark.} By the choice of $u$, $\Bone u^{1-\xi}<\cQ(2\y)|I|$, and $\beta_\flat$ is the midpoint of these two numbers, so $\Bone u^{1-\xi}<\beta_\flat<\cQ(2\y)|I|$. Since $\kappa>\kappa_-$, \Mone{} at the level $\y$ gives $\limsup_{n\to\infty}\beta_n(u)\le\Bone u^{1-\xi}<\beta_\flat$. Hence there is $n_6\ge n_5$ with $\beta_n(u)\le\beta_\flat$ for all $n\ge n_6$. The quantities $\beta_n(u)$ depend only on the kernels and on $B$, so $n_6$ depends neither on $b$ nor on $\lambda$.

\emph{Conclusion.} For $n\ge n_6$,
\[
\E\tilde H^\sharp_n\ge\y^2\big(\cQ(2\y)|I|-\beta_\flat\big)=\Aflat>0 ,
\]
where $\Aflat>0$ because $\beta_\flat<\cQ(2\y)|I|$.

\emph{Step 3 (second moment).} The functional $\tilde H^\sharp_n$ is at most the marked part $H^\sharp$ of Lemma~\ref{lem:markPZ} for $x^s=\xt^{n,s}_T$, $\varepsilon=\varepsilon_n$ and $E_s=E^{n,u}_s$. By Lemma~\ref{lem:markPZ}(a) and Theorem~\ref{thm:MP}, $\E(\tilde H^\sharp_n)^2\le\y^4\Phi^\sharp_n(u)\le\y^4\Phisharp(u)$ for large $n$.

\emph{Step 4 (Paley--Zygmund).} By the Paley--Zygmund inequality \cite{PZ32}, $\PP(\tilde H^\sharp_n>\frac12\E\tilde H^\sharp_n)\ge\frac14(\E\tilde H^\sharp_n)^2/\E(\tilde H^\sharp_n)^2\ge\frac14\Aflat^2/(\y^4\Phisharp(u))=\frac14\pflat$, and $\frac12\E\tilde H^\sharp_n\ge\frac12\Aflat$.

\emph{Step 5 (consequence).} By Markov's inequality, $\PP(\Delta^\lambda_n>\frac14\Aflat)\le4\y|I|\lambda C_D(T)/\Aflat\le\frac18\pflat$ for $\lambda\le\lflat$, and $\{\tilde H^\sharp_n>\frac12\Aflat\}\setminus\{\Delta^\lambda_n>\frac14\Aflat\}\subset\{\tilde H^\lambda_n>\frac14\Aflat\}$ by Step~1. The thresholds on $n$ come from Proposition~\ref{prop:Q1}, \Mone{} and Theorem~\ref{thm:MP}, which concern immigrants without mean reversion.

\emph{Step 6 (growth).} For $\lambda<0$, Lemma~\ref{lem:mrK}(e) gives $\xt^{n,s,\lambda}_T\ge\xt^{n,s}_T$ a.s.\ for each $s$. By Fubini's theorem for the jointly measurable versions, the inequality then holds a.s.\ for a.e.\ $s\in I$. Since $\thr$ is nondecreasing and $\one_{E^{n,u}_s}\le1$, $\tilde H^\lambda_n\ge\tilde H^\sharp_n$ a.s.
\end{proof}

\begin{lemma}[Moments with growth]\label{lem:H5growth}

Assume \eqref{eq:coupling}, let $\lambda\in[-\lambda^-_\flat,0)$, and let $V^{n,\lambda}:=\Phi^\lambda_n(\Pi_n,B)$. Then $\sup_n\E(V^{n,\lambda}_T)^4<\infty$, $\E V^{n,\lambda}_T\le2bK(T)$, and $\E\,\Phi^\lambda_n(\Pi_n+\delta_s,B)_T^2<\infty$ for all $n$ and $s$. The same holds if a deterministic input $\gamma_n\ge0$ with $\sup_n\sup_{[0,T]}\gamma_n<\infty$ is added to the input, with $2bK(T)$ replaced by $2(\sup_n\sup_{[0,T]}\gamma_n+bK(T))$.

\end{lemma}

\begin{proof}

We follow the proof of Proposition~\ref{prop:H5} in Appendix~\ref{app:conv}, with Lemma~\ref{lem:apriori}(d) in place of Lemma~\ref{lem:apriori}(c). \emph{Fixed $n$.} For a configuration $\mu$ the input is bounded on $[0,T]$ by $\varepsilon_nC_n\mu[0,T]$ (plus $\sup\gamma_n$), so Lemma~\ref{lem:apriori}(a) gives moments of all orders of $\Phi^\lambda_n(\mu,B)$, bounded by a polynomial in $\mu[0,T]$. Since $\Pi_n[0,T]$ is Poisson, the moments of $V^{n,\lambda}$ and of $\Phi^\lambda_n(\Pi_n+\delta_s,B)$ are finite for each $n$ (Lemma~\ref{lem:meas}(b) and Lemma~\ref{lem:mrK}(b)). \emph{Uniform bounds.} For fixed $\mu$, Lemma~\ref{lem:apriori}(d), with $\tilde k=k_n$, $\mathfrak h=H$, $\mathfrak C=1$ and $R=T$, bounds $\E X_t^2$ and $\E X_t^4$ by sums of terms that are linear in $\gamma^2$, $\tilde k^2*\bar\gamma$, $\gamma^4$ and $\tilde k^2*u_2$, convolved with fixed integrable functions. The function $\bar\gamma=\gamma+r^H_{c_1}*\gamma$ is linear in $\gamma$. Averaging over $\Pi_n$ as in Steps~2 and~3 of the proof of Proposition~\ref{prop:H5} needs only $\E g^{\Pi_n}_n(t)^m$ for $m\le4$, uniformly in $t\le T$ and $n$, and gives $\sup_n\E(V^{n,\lambda}_T)^4<\infty$. \emph{Mean.} The function $m(t):=\E V^{n,\lambda}_t$ is finite and bounded on $[0,T]$. Taking expectations in the equation, whose stochastic integral has mean $0$, and using $k_n\le k$, $m(t)\le\E g^{\Pi_n}_n(t)+\lambda^-(k*m)(t)\le bK(T)+\lambda^-K(T)\sup_{[0,T]}m$. Since $\lambda^-K(T)\le\frac12$, $\sup_{[0,T]}m\le2bK(T)$. With an added input $\gamma_n$ the same argument applies.

\end{proof}

\begin{proposition}[Two solutions for small data]\label{prop:couplingmr}
If $b\in(0,b_\flat]$ and $\lambda\in[-\lambda^-_\flat,\lflat]$, then for all large $n$
\[
\E(V^{n,\lambda}_T-V'^{n,\lambda}_T)^2\ge\frac{\Aflat\,\pflat}{512}\,b,
\]
and every subsequential limit $(X,X',W)$ of $(V^{n,\lambda},V'^{n,\lambda},B)$ consists of two solutions of \eqref{eq:general} with data $(0,b,1,\lambda)$ driven by $W$, with $\E(X_T-X'_T)^2\ge \Aflat \pflat b/512$.
\end{proposition}

\begin{proof}
 As in Proposition~\ref{prop:varlb}, with Lemma~\ref{lem:pertmr} in place of Lemma~\ref{lem:Hmacro}.

\emph{Step 1 (conditional bound and moments).} Let $\lambda\ge0$. By Lemma~\ref{lem:mrK}(c), applied to each deterministic configuration and transferred to the Poisson configuration by Fubini's theorem as in Lemma~\ref{lem:meas}(c), $V^{n,\lambda}\le V^n$ and $\Phi^\lambda_n(\Pi_n+\delta_s,B)\le\Phi_n(\Pi_n+\delta_s,B)$. So Proposition~\ref{prop:H5} gives $\sup_n\E(V^{n,\lambda}_T)^4<\infty$, $\E\Phi^\lambda_n(\Pi_n+\delta_s,B)^2_T<\infty$ and $\E V^{n,\lambda}_T\le bK(T)$. For $\lambda<0$, Lemma~\ref{lem:H5growth} gives the same, with $\E V^{n,\lambda}_T\le2bK(T)$. Lemma~\ref{lem:cmpthr} holds for $\Phi^\lambda_n$, since its proof uses only the comparisons of Lemma~\ref{lem:meas}(c), which hold by Lemma~\ref{lem:mrK}(b). Immigrants born after $T$ do not change $V^{n,\lambda}_T$ (stability, Lemma~\ref{lem:mrK}(b)). The proof of Corollary~\ref{cor:lb} therefore gives $b(p^{\varsigma,\lambda}_n)^2G^{\varsigma,\lambda}_n\le\Var(V^{n,\lambda}_T|B)$ a.s., where $\varsigma:=\y/2$, $p^{\varsigma,\lambda}_n:=\PP(V^{n,\lambda}_T\le\varsigma|B)$ and $G^{\varsigma,\lambda}_n:=\varepsilon_n^{-1}\int_0^T((\xt^{n,s,\lambda}_T-\varsigma)^+)^2\dd s$. As in Lemma~\ref{lem:twocopies}, $\Var(V^{n,\lambda}_T|B)=\frac12\E[(V^{n,\lambda}_T-V'^{n,\lambda}_T)^2|B]$.

\emph{Step 2 ($G^{\varsigma,\lambda}_n$ dominates $\tilde H^\lambda_n$).} For $x>\y$, $((x-\varsigma)^+)^2\ge\frac14\y^2\ge\frac14\thr(x)$, and $\thr=0$ on $[0,\y]$, so $G^{\varsigma,\lambda}_n\ge\frac14\tilde H^\lambda_n$.

\emph{Step 3 (combination).} By Markov's inequality, $\PP(p^{\varsigma,\lambda}_n<\frac12)\le2\PP(V^{n,\lambda}_T>\varsigma)\le8bK(T)/\y\le\frac1{16}\pflat$ for $b\le b_\flat$. On $\{\tilde H^\lambda_n>\frac14\Aflat\}\cap\{p^{\varsigma,\lambda}_n\ge\frac12\}$, which by Lemma~\ref{lem:pertmr} has probability at least $\frac1{16}\pflat$, $(p^{\varsigma,\lambda}_n)^2G^{\varsigma,\lambda}_n\ge\frac14\cdot\frac14\cdot\frac14\Aflat$. Hence $\E\Var(V^{n,\lambda}_T|B)\ge b\Aflat \pflat/1024$, which gives the claim by the identity of Step~1.

\emph{Step 4 (the limit).} Corollary~\ref{cor:jointmr} and uniform integrability (fourth moments, Step~1), as in the proof of Theorem~\ref{thm:coupling}.
\end{proof}

\begin{proof}[Proof of Theorem~\ref{thm:mr}]
By Lemma~\ref{lem:scalmr}(a) we may take $\nu=1$. By Lemma~\ref{lem:scalmr}(b), data $(0,b,1,\lambda)$ become $(0,\mu^{\gamma_\xi}b,1,\mu^{1-\alpha}\lambda)$. Given target data $(0,b^*,1,\lambda^*)$, choose $\mu$ so large that $b:=\mu^{-\gamma_\xi}b^*\le b_\flat$ and $\lambda:=\mu^{\alpha-1}\lambda^*\in[-\lambda^-_\flat,\lflat]$. Such a $\mu$ exists because $\gamma_\xi>0$ and $\alpha<1$. Proposition~\ref{prop:couplingmr} gives two different solutions with data $(0,b,1,\lambda)$ on one Brownian motion, and the scaling maps them to two different solutions with data $(0,b^*,1,\lambda^*)$.
\end{proof}

\subsection{Forward curves}\label{subsec:fwdN}

For $x_0>0$ both parts of the proof of Theorem~\ref{thm:N} use the conditional mean of a solution at a later time, given the present. The next lemma expresses it through the past of the solution. Recall $L(t)=\cL t^{\alpha-1}$ with $\cL=1/\mathrm B(1-\alpha,\alpha)$, so that $k*L\equiv1$ on $(0,\infty)$ (Section~\ref{sec:Q1}). For $t>0$ and $s>0$ let $\mathfrak q_{t,s}$ be the measure on $[0,t]$ with density
\[
\frac{\mathfrak q_{t,s}(\dd r)}{\dd r}:=\frac{\cL s^{1-\alpha}(t-r)^{\alpha-1}}{t+s-r},\qquad r\in[0,t),
\]
and $|\mathfrak q_{t,s}|:=\mathfrak q_{t,s}([0,t])$.

\begin{lemma}[Prediction measure]\label{lem:predict}
Let $t>0$ and $s>0$.
\begin{enumerate}[label=(\alph*)]
\item For $r\in[0,t)$, $k(t+s-r)=\int_{(r,t]}k(v-r)\,\mathfrak q_{t,s}(\dd v)$.
\item $1-|\mathfrak q_{t,s}|=\cL\int_0^s(s-r)^{-\alpha}(t+r)^{\alpha-1}\dd r$. In particular $0\le1-|\mathfrak q_{t,s}|\le\frac{\cL}{1-\alpha}t^{\alpha-1}s^{1-\alpha}$.
\end{enumerate}
\end{lemma}

\begin{proof}
 Both identities are Beta integrals after a substitution.

(a) With $v'=t-v$ and $w:=t-r$ the claim becomes $\cL s^{1-\alpha}\int_0^wv'^{\alpha-1}(s+v')^{-1}(w-v')^{-\alpha}\dd v'=(s+w)^{-\alpha}$. Substitute $v'=w(1-y)s/(s+wy)$, $y\in(0,1)$. Then $w-v'=wy(s+w)/(s+wy)$, $s+v'=s(s+w)/(s+wy)$ and $\dd v'=ws(s+w)(s+wy)^{-2}\dd y$ in absolute value, and the integrand becomes $(s+w)^{-\alpha}y^{-\alpha}(1-y)^{\alpha-1}$, whose integral over $(0,1)$ is $\mathrm B(1-\alpha,\alpha)(s+w)^{-\alpha}$.

(b) By the Beta integral, $\cL s^{1-\alpha}\int_0^\infty v'^{\alpha-1}(s+v')^{-1}\dd v'=1$, so $1-|\mathfrak q_{t,s}|=\cL s^{1-\alpha}\int_t^\infty v'^{\alpha-1}(s+v')^{-1}\dd v'$. Substitute $v'=(t+r)s/(s-r)$, $r\in(0,s)$, which maps onto $(t,\infty)$ with $s+v'=s(s+t)/(s-r)$ and $\dd v'=s(s+t)(s-r)^{-2}\dd r$. The integrand becomes $\cL(s-r)^{-\alpha}(t+r)^{\alpha-1}$. The bound follows from $(t+r)^{\alpha-1}\le t^{\alpha-1}$ and $\int_0^s(s-r)^{-\alpha}\dd r=s^{1-\alpha}/(1-\alpha)$.
\end{proof}

Let $X$ be a solution of \eqref{eq:general} with data $(x_0,b,1,\lambda)$ such that $\sup_{t\le R}\E X_t^q<\infty$ for all $q,R$, and put $N_t:=\int_0^t\sigma(X_r)\dd B_r$. For $t\ge0$ and $s>0$ put
\begin{equation}\label{eq:Fhat}
\hat{\mathsf F}_t(s):=x_0+bK(t+s)-\lambda\int_0^tk(t+s-r)X_r\dd r+k(s)N_t+\int_0^tk'(t+s-w)N_w\dd w ,
\end{equation}
and $\hat{\mathsf F}_t(0):=X_t$. We call $\hat{\mathsf F}_t$ the \emph{forward curve} at time $t$: it is the part of $X_{t+s}$ that is determined at time $t$.

\begin{lemma}[Forward curves]\label{lem:F}
Fix $t\ge0$.
\begin{enumerate}[label=(\roman*)]
\item For each $s>0$, a.s., $X_{t+s}=\hat{\mathsf F}_t(s)+\int_t^{t+s}k(t+s-r)\big(-\lambda X_r\dd r+\sigma(X_r)\dd B_r\big)$.
\item Pathwise, $\hat{\mathsf F}_t\in C^1((0,\infty))$ and $|\hat{\mathsf F}_t'(s)|\le bk(s)+|k'(s)|\big(2\sup_{w\le t}|N_w|+|\lambda|t\sup_{r\le t}X_r\big)$.
\item A.s., $\lim_{s\downarrow0}\hat{\mathsf F}_t(s)=X_t$.
\item If $t>0$, then for each $s>0$, with $\mathfrak q=\mathfrak q_{t,s}$, a.s.
\[
\E[X_{t+s}|\cF_t]\le x_0\big(1-|\mathfrak q|\big)+bK(s)+\int_{[0,t]}X_r\,\mathfrak q(\dd r)+\lambda^-\E\Big[\int_t^{t+s}k(t+s-r)X_r\dd r\,\Big|\,\cF_t\Big].
\]
\end{enumerate}
\end{lemma}

\begin{proof}
We split the integrals in \eqref{eq:general} at time $t$. The part of the stochastic integral up to $t$ is written through $N$ by It\^o's product rule, which gives a function of $s$ that is smooth for $s>0$. The kernel increment bound of Lemma~\ref{lem:kinc} and Kolmogorov's criterion give continuity at $s=0$. For (iv), the prediction measure of Lemma~\ref{lem:predict} turns the past part of the equation into an average of past values of $X$.

(i) The function $r\mapsto k(t+s-r)$ is $C^1$ on $[0,t]$, so It\^o's product rule gives $\int_0^tk(t+s-r)\dd N_r=k(s)N_t+\int_0^tk'(t+s-w)N_w\dd w$ a.s. Insert this in \eqref{eq:general} at time $t+s$, with the integrals split at $t$, and use $x_0+bK(t+s)=x_0+b\int_0^{t+s}k(t+s-r)\dd r$.

(ii) Differentiating \eqref{eq:Fhat},
\[
\hat{\mathsf F}_t'(s)=bk(t+s)-\lambda\int_0^tk'(t+s-r)X_r\dd r+k'(s)N_t+\int_0^tk''(t+s-w)N_w\dd w ;
\]
differentiation under the integrals is justified because $k'$ and $k''$ are continuous and bounded on $[s/2,\infty)$. Since $k''>0$, $\int_0^tk''(t+s-w)\dd w=k'(t+s)-k'(s)\le|k'(s)|$ and $k(t+s)\le k(s)$, $|k'(t+s-r)|\le|k'(s)|$.

(iii) By \eqref{eq:general} at time $t$ and (i), for each $s\in(0,1]$, a.s.,
\[
\begin{gathered}
\hat{\mathsf F}_t(s)=X_t+b\big(K(t+s)-K(t)\big)-\lambda\int_0^t\big(k(t+s-r)-k(t-r)\big)X_r\dd r+Y(s),\\
Y(s):=\int_0^t\big(k(t+s-r)-k(t-r)\big)\sigma(X_r)\dd B_r .
\end{gathered}
\]
The second and third terms are continuous in $s\in[0,1]$ and vanish at $s=0$ (dominated convergence, since $X$ is bounded on $[0,t]$). For $0\le s'<s\le1$ and $p\ge2$ with $pH>1$, BDG, \eqref{eq:jensen} with the finite measure $f(r)^2\dd r$, $f(r):=k(t+s-r)-k(t+s'-r)$, and Lemma~\ref{lem:kinc} give
\[
\begin{gathered}
\E|Y(s)-Y(s')|^p\le\mathsf c_p^p\Big(\int_0^tf(r)^2\dd r\Big)^{p/2}\sup_{r\le t}\E\sigma(X_r)^p,\\
\int_0^tf(r)^2\dd r\le\int_0^\infty\big(k(w)-k(w+s-s')\big)^2\dd w\le C_*(s-s')^{2H}.
\end{gathered}
\]
Kolmogorov's criterion gives a continuous version $\tilde Y$ of $Y$ on $[0,1]$ with $\tilde Y(0)=0$. Both $\hat{\mathsf F}_t$ and the right side with $\tilde Y$ in place of $Y$ are continuous on $(0,1]$ and agree a.s.\ at each rational $s$, hence for all $s\in(0,1]$ a.s.. Letting $s\downarrow0$ gives (iii).

(iv) Write $\dd A_r:=(b-\lambda X_r)\dd r+\sigma(X_r)\dd B_r$, so $X_v-x_0=\int_0^vk(v-r)\dd A_r$ for every $v$, a.s. By \eqref{eq:general} at time $t+s$,
\[
X_{t+s}=x_0+\int_0^tk(t+s-r)\dd A_r+bK(s)-\lambda\int_t^{t+s}k(t+s-r)X_r\dd r+\int_t^{t+s}k(t+s-r)\sigma(X_r)\dd B_r .
\]
The last term has conditional mean $0$ given $\cF_t$, because $v\mapsto\int_0^vk(t+s-r)\sigma(X_r)\dd B_r$, $v\le t+s$, is an $L^2$-martingale (its bracket has finite mean by the moment hypothesis and $\sigma(x)^2\le1+x^2$). The fourth term is at most $\lambda^-\int_t^{t+s}k(t+s-r)X_r\dd r$, which is integrable by the moment hypothesis. For the second term we insert Lemma~\ref{lem:predict}(a) and exchange the integrals: by Tonelli's theorem for the $\dd r$ part ($X$ is continuous, hence bounded on $[0,t]$), and by the stochastic Fubini theorem \cite{Ver} for the $\dd B$ part, with integrand $k(v-r)\one_{\{r<v\}}\sigma(X_r)$ against $\mathfrak q(\dd v)\dd B_r$, which is admissible since $\int_{[0,t]}(\int_0^vk(v-r)^2\E\sigma(X_r)^2\dd r)^{1/2}\mathfrak q(\dd v)<\infty$. The theorem of \cite{Ver} also provides a version of $(v,\omega)\mapsto\int_0^vk(v-r)\dd A_r$ that is jointly measurable and it agrees with $X_v-x_0$ for each $v$ a.s., hence $\mathfrak q\otimes\PP$-a.e.\ by Fubini's theorem, so its $\mathfrak q$-integral equals $\int(X_v-x_0)\,\mathfrak q(\dd v)$ a.s. Hence
\[
\int_0^tk(t+s-r)\dd A_r=\int_{[0,t]}\Big(\int_0^vk(v-r)\dd A_r\Big)\mathfrak q(\dd v)=\int_{[0,t]}(X_v-x_0)\,\mathfrak q(\dd v)\qquad\text{a.s.}
\]
The right-hand side is $\cF_t$-measurable, and $x_0+\int(X_v-x_0)\,\mathfrak q(\dd v)=x_0(1-|\mathfrak q|)+\int X_v\,\mathfrak q(\dd v)$.
\end{proof}

\subsection{Markovian inputs with an initial value}

Part~A runs the immigration scheme with an initial value and a deterministic input of either sign. The next two lemmas extend the drift form and well-posedness of Section~\ref{sec:markov} to such inputs. Let $\mathrm k$ be a finite exponential sum, with $C=\mathrm k(0)$, $a$, $h\ge0$, $\rho_0$ and $\Theta=(\rho_0+\bar H)/C$ as in Lemmas~\ref{lem:kid} and~\ref{lem:bern}. We consider inputs
\begin{equation}\label{eq:input}
\gamma=x_0+\mathrm k*\mathfrak g,\qquad x_0\ge0,\quad\mathfrak g\ \text{deterministic, measurable and locally bounded, of either sign,}
\end{equation}
under the \emph{drift-form positivity condition}
\begin{equation}\label{eq:pos}
\vartheta^\gamma(u):=x_0\Theta(u)+\mathfrak g(u)\ \ge0\qquad\text{for a.e. }u\ge0 .
\end{equation}

\begin{lemma}[Drift form with an initial value]\label{lem:D}
Let $\lambda\in\R$ and let $X$ be continuous and adapted, with $X_t=\gamma(t)+\int_0^t\mathrm k(t-r)(-\lambda X_r\dd r+\sigma(X_r)\dd B_r)$ a.s.\ for every $t$, and $\gamma$ as in \eqref{eq:input}. Then a.s., for all $t$,
\[
X_t=x_0+\int_0^t\Big(C\vartheta^\gamma(u)-(a+\lambda C)X_u+(h*X)(u)\Big)\dd u+C\int_0^t\sigma(X_u)\dd B_u .
\]
\end{lemma}

\begin{proof}
$Z:=X-x_0=\mathrm k*\dd A$ with $\dd A:=(\mathfrak g-\lambda X)\dd u+\sigma(X)\dd B$. The computation of Lemma~\ref{lem:drift}(a), with the additional term of Lemma~\ref{lem:mrK}(a), uses only Fubini's theorem, so it holds for signed locally bounded $\mathfrak g$ and gives $Z_t=\int_0^t(C\mathfrak g-\lambda CX-aZ+h*Z)\dd u+C\int_0^t\sigma(X)\dd B$. Substitute $Z=X-x_0$: $-aZ+h*Z=-aX+h*X+x_0\big(a-\int_0^uh\big)$, and $a-\int_0^uh=\rho_0+\bar H(u)=C\Theta(u)$ by Lemma~\ref{lem:kid}.
\end{proof}

\begin{lemma}[Well-posedness with an initial value]\label{lem:W}
Let $\lambda\in\R$ and let $\gamma,\gamma'$ be as in \eqref{eq:input} with \eqref{eq:pos}.
\begin{enumerate}[label=(\alph*)]
\item On every filtered space with a Brownian motion, the equation of Lemma~\ref{lem:D} has a continuous adapted solution, unique up to indistinguishability. The solution is nonnegative and of the form $\Psi_{\gamma,\lambda}(B)$ with $\Psi_{\gamma,\lambda}$ Borel, $\E\sup_{t\le R}X_t^q\le\mathsf M^\lambda_q(\max_{[0,R]}|\gamma|,C,R)$, and $\E X_t=\gamma(t)-\lambda(\mathrm k*\E X)(t)$, so $0\le\E X_t\le\gamma(t)$ if $\lambda\ge0$. In particular $\gamma\ge0$.
\item If $x_0\le x_0'$, $\lambda\ge\lambda'$ (of either sign) and $\vartheta^\gamma\le\vartheta^{\gamma'}$ a.e., the solutions with $(\gamma,\lambda)$ and $(\gamma',\lambda')$ on one $B$ satisfy $X\le X'$.
\end{enumerate}
\end{lemma}

\begin{proof}
As Proposition~\ref{prop:wp}(a),(b) and Lemma~\ref{lem:mrK}(b),(c). Existence: the lift system with the continuous input $\gamma$ and the drift $-\lambda X$. Uniqueness and (b): Lemma~\ref{lem:D} and Lemma~\ref{lem:cmp} with $\bar a=a+\lambda'C$, initial values $x_0^{(i)}$ and $g^1=C\vartheta^\gamma-(\lambda-\lambda')CX$, $g^2=C\vartheta^{\gamma'}$, using $X\ge0$. Sign: the Tanaka argument of Proposition~\ref{prop:wp}(a) with Lemma~\ref{lem:D}, using $\vartheta^\gamma\ge0$ and $X^-_0=0$, and for $a+\lambda C<0$ the sign bound of the proof of Lemma~\ref{lem:mrK}(b)(i). Moments and means: Lemma~\ref{lem:apriori}(a) (the input is bounded on $[0,R]$). $\gamma\ge0$: for $\lambda=0$, $\gamma=\E X\ge0$.
\end{proof}

\noindent Lemma~\ref{lem:W} extends to inputs $\gamma+g^\mu_n$ with a configuration $\mu$ as in Section~\ref{subsec:poisetting}, since $\vartheta^{\gamma+g^\mu_n}=\vartheta^\gamma+\vartheta^\mu_n\ge\vartheta^\gamma$. Lemmas~\ref{lem:stab} and~\ref{lem:meas} hold for such inputs with the same proofs: they use only the drift form, Lemma~\ref{lem:cmp} and the moment bounds. In the stability estimate only the difference of the $\vartheta^\mu_n$ parts enters, the parts $x_0\Theta_n$ and $\mathfrak g$ cancel, and the base input is bounded on $[0,R]$. The strong form $\Psi_{\gamma,\lambda}(B)$ comes from the lift system and \cite{YW,Kur}, as in Proposition~\ref{prop:wp}(a). We write $\Phi^{\gamma,\lambda}_n(\mu,B)$ for the corresponding Borel solution map. By Lemma~\ref{lem:W}(b),
\begin{equation}\label{eq:mono}
\Phi^{\gamma,\lambda}_n(\mu,B)\le\Phi^{\gamma,\lambda}_n(\mu+\delta_s,B),\qquad\xt^{n,s,\lambda}\le\Phi^{\gamma,\lambda}_n(\mu+\delta_s,B)\quad\text{a.s.},
\end{equation}
since the drift-form data $(0,\vartheta^{\delta_s}_n)$ of the lone pulse $\xt^{n,s,\lambda}=\Phi^{0,\lambda}_n(\delta_s,B)$ are dominated by $(x_0,\vartheta^\gamma+\vartheta^{\mu+\delta_s}_n)$.

\subsection{Part A: pathwise uniqueness \texorpdfstring{implies}{implies} large conditional means}\label{subsec:partA}

The next proposition is Part~A on a time interval of length $1$. Fix family~B, $\varepsilon_n=\etan$, $w_n=\etan^2$, the horizon $T=1$, $I=[0,\frac12]$, $\y\in(0,\yzero/2]$, and the constants $\Aflat$, $\pflat$, $\lflat$ and $\lambda^-_\flat=1/(2K(1))$ of Section~\ref{subsec:meanrev} at $T=1$. They depend only on $(\alpha,\xi)$, not on any drift or initial value. Put $\varsigma:=\y/2$ and
\[
c_{\rm A}:=\tfrac1{32}\,\pflat\,\y .
\]
The proof needs two facts on conditioning and on weak convergence, which we state first.

\begin{lemma}[Conditioning on the Brownian past]\label{lem:condB}
Let $B$ be an $(\cF_t)$-Brownian motion, $(\cF^B_t)$ the augmented filtration of $B$, and $Y=f(B)$ with $f\ge0$ Borel. Then $\E[Y|\cF_t]=\E[Y|\cF^B_t]$ a.s.
\end{lemma}

\begin{proof}
$Y=f_1(B|_{[0,t]},B_{t+\cdot}-B_t)$ for a Borel $f_1$. $B|_{[0,t]}$ is $\cF^B_t$-measurable, and $B_{t+\cdot}-B_t$ is independent of $\cF_t\supset\cF^B_t$ with the Wiener law $\mathbb W$. So both conditional expectations equal $\int f_1(B|_{[0,t]},w)\,\mathbb W(\dd w)$.
\end{proof}

\begin{lemma}[Convergence to a graph]\label{lem:GK}
Let $(\mathbb S,\mathsf d)$ and $\mathbb S'$ be Polish spaces, $\Psi:\mathbb S'\to\mathbb S$ Borel, $\varpi$ a probability measure on $\mathbb S'$, and for each $n$ let $Z_n,Z'_n$ be random elements of $\mathbb S,\mathbb S'$ on a probability space $(\Omega_n,\PP_n)$, with $\Law(Z'_n)=\varpi$ and $\Law(Z_n,Z'_n)\Rightarrow\Law(\Psi(Z'),Z')$ for $Z'\sim\varpi$. Then $\E_n[\mathsf d(Z_n,\Psi(Z'_n))\wedge1]\to0$. In particular $\PP_n(\mathsf d(Z_n,\Psi(Z'_n))>\delta)\to0$ for every $\delta>0$.
\end{lemma}

\begin{proof}
   $\Psi$ is only Borel, so $(z,w)\mapsto\mathsf d(z,\Psi(w))$ is not continuous. We approximate it by bounded continuous functions in $L^1(\varpi)$ in the variable $w$, which suffices because the second marginal is the same for all $n$.

Fix $\delta\in(0,1)$ and a countable dense set $\{z_i\}\subset\mathbb S$. The sets $D_i:=\Psi^{-1}\big(B(z_i,\delta)\setminus\bigcup_{j<i}B(z_j,\delta)\big)$ are disjoint Borel sets covering $\mathbb S'$, choose $N$ with $\varpi(\bigcup_{i\le N}D_i)\ge1-\delta$. Bounded continuous functions are dense in $L^1(\varpi)$, choose continuous $\phi_i:\mathbb S'\to[0,1]$ with $\int|\one_{D_i}-\phi_i|\dd\varpi\le\delta/N$. Put $\phi(z,w):=\sum_{i\le N}(\mathsf d(z,z_i)\wedge1)\phi_i(w)$, which is bounded and continuous on $\mathbb S\times\mathbb S'$. For all $(z,w)$, by the triangle inequality,
\[
\mathsf d(z,\Psi(w))\wedge1\le\sum_{i\le N}\one_{D_i}(w)\big(\mathsf d(z,z_i)\wedge1+\delta\big)+\one_{\{w\notin\cup_{i\le N}D_i\}},
\]
and $\sum_{i\le N}\one_{D_i}(w)(\mathsf d(z,z_i)\wedge1)\le\phi(z,w)+\sum_{i\le N}|\one_{D_i}-\phi_i|(w)$. Since $\Law(Z'_n)=\varpi$,
\[
\E_n[\mathsf d(Z_n,\Psi(Z'_n))\wedge1]\le\E_n\phi(Z_n,Z'_n)+3\delta\ \longrightarrow\ \E\phi(\Psi(Z'),Z')+3\delta .
\]
Finally $\phi(\Psi(w),w)\le\delta\sum_{i\le N}\one_{D_i}(w)+\sum_{i\le N}|\one_{D_i}-\phi_i|(w)$, because $\mathsf d(\Psi(w),z_i)<\delta$ on $D_i$, so $\E\phi(\Psi(Z'),Z')\le2\delta$, and $\limsup_n\E_n[\mathsf d(Z_n,\Psi(Z'_n))\wedge1]\le5\delta$.
\end{proof}

\begin{proposition}[Part A on a unit interval]\label{prop:A}\label{prop:Amr}
Let $\xi\in[\frac12,\xi_*)$, $\lambda\in[-\lambda^-_\flat,\lflat]$, $x_0,b\ge0$ with $(x_0,b)\ne(0,0)$, and assume $\PU_\lambda(x_0,b)$. Then a solution with data $(x_0,b,1,\lambda)$ exists, every solution satisfies $\sup_{t\le R}\E X_t^q<\infty$ for all $q,R$, and for every solution and every $t\ge0$, $\E[X_{t+1}|\cF_t]\ge c_{\rm A}$ a.s.
\end{proposition}

\begin{proof}
Fix $t$. On the window $U_t:=[t,t+1)$ replace part of the drift by Poisson immigration, keeping the initial value and the rest of the drift in a deterministic input. As $n\to\infty$ the scheme converges to a solution. Under pathwise uniqueness this solution is a functional of $B$, so the conditional variance of the scheme given $B$ tends to $0$. On the other hand, by the conditional lower bound of Corollary~\ref{cor:lb} and Lemma~\ref{lem:pertmr}, this variance stays bounded below unless the scheme exceeds a fixed level at time $t+1$ with conditional probability at least $\frac12$. The lone pulses born in $U_t$ depend only on the Brownian increments after $t$, so this holds conditionally on every event of the Brownian past.

\emph{Step 0 (existence, strong solutions).} \emph{Existence.} The inputs $x_0+bK_n$ satisfy \eqref{eq:pos} and converge to $x_0+bK$ uniformly on compacts (Lemma~\ref{lem:shot}), so Lemma~\ref{lem:close} with $J=1$ gives a solution with $\sup_{t\le R}\E X_t^q\le\mathsf M^*_q(R)$.

\emph{The framework of \cite{Kur07}.} The input is $B$, with the Wiener law, and the unknown is $X\in C([0,\infty))$. A pair $(X,B)$ on some probability space is compatible if for every $t$, $B_{t+\cdot}-B_t$ is independent of $\sigma(X_r,B_r:r\le t)$. Equivalently, $B$ is a Brownian motion for the augmentation of the filtration generated by $(X,B)$ (the augmentation is right-continuous and complete, and $B$ remains a Brownian motion for it by the usual limiting argument). A solution on a filtered space is compatible, because $\sigma(X_r,B_r:r\le t)\subset\cF_t$. Conversely, a compatible pair satisfying \eqref{eq:general} with $X\ge0$ is a solution on the augmented filtration of $(X,B)$. For a compatible pair, whether \eqref{eq:general} holds is a property of $\Law(X,B)$: $\int_0^t\sigma(X_r)\dd B_r$ is the limit in probability of left Riemann sums, which are continuous functions of $(X,B)$. The integral $\int_0^tk(t-r)\sigma(X_r)\dd B_r$ is the limit in probability, as $\delta\downarrow0$, of $\mathcal V_{\delta,t}(\int_0^\cdot\sigma(X)\dd B)$ with the continuous functional $\mathcal V_{\delta,t}$ of the proof of Lemma~\ref{lem:close}, since $\int_0^t(k(t-r)-k(t-r+\delta))^2\sigma(X_r)^2\dd r\to0$ a.s. by dominated convergence and $-\lambda(k*X)(t)$ is a continuous functional of $X$. The set of joint laws of compatible solutions with Wiener marginal is convex: under a mixture of two such laws, future increments of $B$ are still independent of the past, and convergence in probability under each component gives convergence in probability under the mixture, so the equation still holds. 
\emph{Pointwise uniqueness} in the sense of \cite{Kur07} (two solutions $X,X'$ with $(X,X',B)$ jointly compatible are a.s.\ equal) follows from $\PU_\lambda(x_0,b)$: put both on the augmented filtration of $(X,X',B)$, for which $B$ is a Brownian motion by joint compatibility. By the Yamada--Watanabe theorem of Kurtz \cite[Thm.~3.14]{Kur07} (if a compatible solution exists, pointwise uniqueness for compatible solutions implies joint uniqueness in law for compatible solutions and the existence of a strong compatible solution, see also \cite[Thm.~3.15]{Kur07} and \cite{Kur}), there is a Borel $F:C([0,\infty))\to C([0,\infty))$ with $X=F(B)$ a.s.\ for every solution on every filtered space. Hence all solutions have the law of $(F(B),B)$, and every solution has the moments above.

\emph{Adaptedness.} Let $X=F(B)$ be a solution and $f$ bounded Borel. $f(X_t)$ is $\sigma(B)$-measurable, and $(X_t,B|_{[0,t]})$ is independent of $B_{t+\cdot}-B_t$, so $f(X_t)=\E[f(X_t)|\sigma(B)]=\E[f(X_t)|\cF^B_t]$ a.s., where $(\cF^B_t)$ is the augmented Brownian filtration. Thus $X_t$ is a.s.\ equal to an $\cF^B_t$-measurable variable. It follows that on every filtered space carrying a Brownian motion $B$, $F(B)$ is adapted, and it solves \eqref{eq:general} there, since the stochastic integral of an adapted integrand does not depend on the filtration, by the Riemann-sum description.

\emph{One space for each $n$.} Below, for each $n$ we use a separate probability space $\Omega_n$ carrying $B$, a Poisson process $\Pi_n$ and $X:=F(B)$. Only $\Law(V^n,B,\Pi_n)$ is used. For a Borel set $\Gamma\subset C([0,t])$ we write $\mathcal O_\Gamma:=\{B|_{[0,t]}\in\Gamma\}$. The probabilities $\PP(\mathcal O_\Gamma)$ and $\PP(\mathcal O_\Gamma\cap\{X_{t+1}\in\cdot\})$ do not depend on $n$.

\emph{Step 1 (the window scheme).} Fix $t\ge0$ and put $U_t:=[t,t+1)$ and $b_U:=\frac12\big(b+x_0L(t+1)\big)>0$. By Lemma~\ref{lem:Theta}, $\Theta_n(t+1)\to L(t+1)$, and $\Theta_n$ is nonincreasing, so there is $n_U$ with $x_0\Theta_n(r)+b\ge b_U$ for $r\in U_t$ and $n\ge n_U$. For $n\ge n_U$ put
\[
\gamma_n:=x_0+k_n*\big(b-b_U\one_{U_t}\big),\qquad\vartheta^{\gamma_n}=x_0\Theta_n+b-b_U\one_{U_t}\ge0 .
\]
On $\Omega_n$, let $\Pi_n$ be a Poisson process on $U_t$ with intensity $(b_U/\varepsilon_n)\dd r$, independent of $B$, let $(\cF_r)$ be the augmentation of $\sigma(\Pi_n)\vee\sigma(B_v:v\le r)$, and let $V^n:=\Phi^{\gamma_n,\lambda}_n(\Pi_n,B)$: the solution with kernel $k_n$, input $\gamma_n+g^{\Pi_n}_n$ and mean reversion $\lambda$. The solution $X=F(B)$ is a solution on this space (Step~0).

\emph{Step 2 (moments).} Let $\lambda\ge0$. By Lemma~\ref{lem:W}(b), $V^n\le\Phi^{\gamma_n,0}_n(\Pi_n,B)$ and $\Phi^{\gamma_n,\lambda}_n(\Pi_n+\delta_r,B)\le\Phi^{\gamma_n,0}_n(\Pi_n+\delta_r,B)$, first for deterministic configurations and then for $\Pi_n$ by Fubini's theorem, as in Lemma~\ref{lem:meas}(c). The proof of Proposition~\ref{prop:H5}, with the deterministic part $\gamma_n$ of the input added, gives $\sup_n\E(\Phi^{\gamma_n,0}_n(\Pi_n,B)_{t+1})^4<\infty$ and $\E\Phi^{\gamma_n,0}_n(\Pi_n+\delta_r,B)_{t+1}^2<\infty$ for all $n,r$. Indeed, $0\le\gamma_n\le x_0+bK(t+1)$ on $[0,t+1]$ (Lemma~\ref{lem:W}(a) and $k_n\le k$), and the bounds there are polynomial in the input. Hence $\sup_n\E(V^n_{t+1})^4<\infty$ and $\E\Phi^{\gamma_n,\lambda}_n(\Pi_n+\delta_r,B)_{t+1}^2<\infty$. For $\lambda<0$ the same two bounds follow from the proof of Lemma~\ref{lem:H5growth} on $[0,t+1]$ in place of $[0,T]$, with the window intensity and the deterministic input $\gamma_n$. The moment part of that proof uses Lemma~\ref{lem:apriori}(a),(d) and needs no bound on $\lambda^-$.

\emph{Step 3 ($V^n\to X$ in probability).} \emph{Deterministic part.} With $f:=b-b_U\one_{U_t}$, $|f|\le b+b_U$ and $|k_n*f-k*f|(r)\le(b+b_U)(K-K_n)(r)$, so $\sup_{r\le R}|k_n*f-k*f|\to0$ by Lemma~\ref{lem:shot}.

\emph{Windowed shot noise.} By Fubini's theorem, $\E\vartheta^{\Pi_n}_n=b_U(\one_{U_t}*\iota_n)$, so $\E g^{\Pi_n}_n=b_U\,k_n*(\one_{U_t}*\iota_n)$. The function $\one_{U_t}*\iota_n-\one_{U_t}$ takes values in $[-1,1]$ and vanishes outside $[t,t+w_n]\cup[t+1,t+1+w_n]$, so $\sup_r|b_U\,k_n*(\one_{U_t}*\iota_n)-b_U\,k_n*\one_{U_t}|\le2b_U\int_0^{w_n}k=2b_Uw_n^{1-\alpha}/(1-\alpha)$, and $\sup_{r\le R}|k_n*\one_{U_t}-k*\one_{U_t}|\le\sup_{r\le R}(K-K_n)\to0$. For the fluctuation we repeat the argument of Lemma~\ref{lem:shot} with $b$ replaced by $b_U$ and $\bar\iota_n$ by $\one_{U_t}*\iota_n$. Put $\hat Z_n(r):=\int_0^r(\vartheta^{\Pi_n}_n-b_U\one_{U_t}*\iota_n)=\varepsilon_n\sum_{s\in\Pi_n}\bar\iota_n(r-s)-b_U\int_0^r\one_{U_t}*\iota_n$ and $\hat N^U_n(v):=\varepsilon_n\Pi_n[t,v]-b_U\Leb([t,v]\cap U_t)$, a martingale with $\E\hat N^U_n(v)^2\le b_U\varepsilon_n$. Since $\bar\iota_n(r-s)\in[0,1]$ equals $1$ for $s\le r-w_n$ and $0$ for $s\ge r$, and $\Leb([t,r-w_n]\cap U_t)\le\int_0^r\one_{U_t}*\iota_n\le\Leb([t,r]\cap U_t)$, we get $\hat N^U_n(r-w_n)-b_Uw_n\le\hat Z_n(r)\le\hat N^U_n(r)+b_Uw_n$. Integration by parts, as in Lemma~\ref{lem:shot}, and Doob's inequality give
\[
\E\sup_{r\le R}\big|g^{\Pi_n}_n(r)-b_U\,k_n*(\one_{U_t}*\iota_n)(r)\big|^2\le8C_n^2\big(4b_U\varepsilon_n+b_U^2w_n^2\big)\to0
\]
by \eqref{eq:coupling}. Altogether, the inputs $\gamma_n+g^{\Pi_n}_n=x_0+k_n*f+g^{\Pi_n}_n$ converge to $x_0+k*f+b_U\,k*\one_{U_t}=x_0+bK$ uniformly on compacts in probability.

\emph{Closedness.} The truncation argument of Proposition~\ref{prop:jointclose} applies with one copy and $g=x_0+bK$. The truncation event lies in $\sigma(\Pi_n)\subset\cF_0$, and the replacement solution is the solution of Lemma~\ref{lem:W} with input $x_0+k_n*f+b_U\,k_n*(\one_{U_t}*\iota_n)$, which satisfies \eqref{eq:pos} and is within $2b_Uw_n^{1-\alpha}/(1-\alpha)+(b+b_U)\sup_{r\le R}(K-K_n)$ of $g$ on $[0,R]$. Lemma~\ref{lem:close}(b),(c) with $J=1$ then shows that the laws of $(V^n,B)$ are tight and that every limit point is the law of a pair $(\bar X,\bar W)$ on a filtered space on which $\bar W$ is a Brownian motion and $\bar X$ is a solution with data $(x_0,b,1,\lambda)$. By Step~0, $\bar X=F(\bar W)$ a.s. Hence $\Law(V^n,B)\Rightarrow\Law(F(B),B)$, and Lemma~\ref{lem:GK} gives $\PP(\sup_{r\le R}|V^n_r-X_r|>\delta)\to0$ for every $R,\delta>0$.

\emph{Step 4 (the conditional variance vanishes).} $X_{t+1}$ is $\sigma(B)$-measurable, so $\Var(V^n_{t+1}|B)\le\E[(V^n_{t+1}-X_{t+1})^2|B]$. By Steps~2 and~3 and $\E X_{t+1}^4<\infty$, the variables $(V^n_{t+1}-X_{t+1})^2$ are uniformly integrable and tend to $0$ in probability. Hence $\E\Var(V^n_{t+1}|B)\to0$.

\emph{Step 5 (conditional lower bound).} Let $p_n^{(t)}:=\PP(V^n_{t+1}\le\varsigma\,|\,B)$ and
\[
G^{(t)}_n:=\frac1{\varepsilon_n}\int_{U_t}\big((\xt^{n,r,\lambda}_{t+1}-\varsigma)^+\big)^2\dd r,\qquad\tilde H^{(t)}_n:=\frac1{\varepsilon_n}\int_{t+I}\thr(\xt^{n,r,\lambda}_{t+1})\dd r .
\]
The proof of Corollary~\ref{cor:lb} applies: Lemma~\ref{lem:mecke} with intensity $(b_U/\varepsilon_n)\dd r$ on $U_t$, the add-one cost bound of Lemma~\ref{lem:cmpthr} for $\Phi^{\gamma_n,\lambda}_n$, whose proof uses only the comparisons \eqref{eq:mono}, and the integrability of Step~2. It gives $b_U(p^{(t)}_n)^2G^{(t)}_n\le\Var(V^n_{t+1}|B)$ a.s. Since $t+I\subset U_t$ and $((x-\varsigma)^+)^2\ge\frac14\thr(x)$ for $x\ge0$, $G^{(t)}_n\ge\frac14\tilde H^{(t)}_n$.

\emph{Step 6 (the lone pulses after $t$).} The equation of $\xt^{n,r,\lambda}$ is time-homogeneous, so the proof of Lemma~\ref{lem:pulseshift} applies: with $Y=0$ on $[0,r]$, the drift term $-\lambda\int_0^{r+v}k_n(r+v-w)Y_w\dd w$ equals $-\lambda(k_n*Y_{r+\cdot})(v)$, and the time shift handles the stochastic integral. So $\xt^{n,r,\lambda}_{t+1}=\tilde\Psi^\lambda(B_{r+\cdot}-B_r)_{t+1-r}$ a.s.\ for each $r$, with the Borel strong solution map $\tilde\Psi^\lambda:=\Phi^{0,\lambda}_n(\delta_0,\cdot)$ (Lemma~\ref{lem:mrK}(b)), and the versions are handled as in Remark~\ref{rem:versions}. Hence $\tilde H^{(t)}_n$ is the same measurable functional of $(B_{t+v}-B_t)_{v\ge0}$ as $\tilde H^\lambda_n$ of Lemma~\ref{lem:pertmr} (at $T=1$) is of $B$. So $\tilde H^{(t)}_n$ is independent of $\cF^B_t$, and by Lemma~\ref{lem:pertmr}, since $\lambda\le\lflat$ (for $\lambda<0$ by its last statement), for large $n$ (with a threshold independent of $\lambda$ and the data) $\PP(\tilde H^{(t)}_n>\frac14\Aflat\,|\,\cF^B_t)\ge\frac18\pflat$ a.s.

\emph{Step 7 (combination).} On $\{\tilde H^{(t)}_n>\frac14\Aflat\}\cap\{p^{(t)}_n\ge\frac12\}$, $(p^{(t)}_n)^2G^{(t)}_n\ge\frac14\cdot\frac14\cdot\frac14\Aflat$, so by Step~5 and Markov's inequality,
\[
\PP\big(\{p^{(t)}_n\ge\tfrac12\}\cap \{\tilde H^{(t)}_n>\tfrac14\Aflat\}\big)\le\frac{64\,\E\Var(V^n_{t+1}|B)}{b_U\Aflat}=:\mathsf d_n\to0
\]
by Step~4. Let $\mathcal O=\mathcal O_\Gamma$ with $\Gamma\subset C([0,t])$ Borel. As $\Gamma$ ranges over the Borel sets, these events form $\sigma(B_r:r\le t)$, so every event of $\cF^B_t$ equals such an event up to a null set. By Step~6,
\[
\PP\big(\mathcal O\cap\{p^{(t)}_n<\tfrac12\}\big)\ge\PP\big(\mathcal O\cap\{\tilde H^{(t)}_n>\tfrac14\Aflat\}\big)-\mathsf d_n\ge\tfrac18\pflat\PP(\mathcal O)-\mathsf d_n .
\]
Since $\mathcal O\in\sigma(B)$ and $1-p^{(t)}_n=\PP(V^n_{t+1}>\varsigma|B)$, Markov's inequality gives $\PP(\mathcal O\cap\{p^{(t)}_n<\frac12\})\le2\E[\one_{\mathcal O}(1-p^{(t)}_n)]=2\PP(\mathcal O\cap\{V^n_{t+1}>\varsigma\})$. By Step~3, for $\delta\in(0,\varsigma)$,
\[
\PP\big(\mathcal O\cap\{V^n_{t+1}>\varsigma\}\big)\le\PP\big(\mathcal O\cap\{X_{t+1}>\varsigma-\delta\}\big)+\PP\big(|V^n_{t+1}-X_{t+1}|>\delta\big),
\]
and the first term on the right does not depend on $n$ (Step~0). Let $n\to\infty$, then $\delta\downarrow0$: $\PP(\mathcal O\cap\{X_{t+1}\ge\varsigma\})\ge\frac1{16}\pflat\PP(\mathcal O)$. As $X\ge0$, $\E[X_{t+1}\one_{\mathcal O}]\ge\frac1{16}\varsigma \pflat\PP(\mathcal O)=c_{\rm A}\PP(\mathcal O)$ for every such $\mathcal O$, hence for every event of $\cF^B_t$. Taking the event $\{\E[X_{t+1}|\cF^B_t]<c_{\rm A}\}$ shows that it is null, that is, $\E[X_{t+1}|\cF^B_t]\ge c_{\rm A}$ a.s.

\emph{Step 8 (identification).} Every solution satisfies $X_{t+1}=F(B)_{t+1}$ a.s.\ (Step~0), so Lemma~\ref{lem:condB} gives $\E[X_{t+1}|\cF_t]=\E[X_{t+1}|\cF^B_t]\ge c_{\rm A}$ a.s.
\end{proof}

\noindent Scaling transfers Proposition~\ref{prop:A} from the unit interval to short intervals, for every $\lambda\in\R$.

\begin{corollary}[Part A]\label{cor:A}\label{cor:Amr}
Let $\xi\in[\frac12,\xi_*)$, $\lambda\in\R$, $x_0,b\ge0$ with $(x_0,b)\ne(0,0)$, assume $\PU_\lambda(x_0,b)$, and put $s_\lambda:=(\lflat/\lambda)^{1/(1-\alpha)}$ for $\lambda>0$, $s_\lambda:=(\lambda^-_\flat/\lambda^-)^{1/(1-\alpha)}$ for $\lambda<0$, and $s_0:=\infty$. Then a solution exists, every solution has the moments of Proposition~\ref{prop:A}, and
\[
\E[X_{t+s}|\cF_t]\ge c_{\rm A}\,s^{\mathfrak A}\qquad\text{a.s., for all }t\ge0\text{ and }s\in(0,s_\lambda]\cap(0,\infty).
\]
\end{corollary}

\begin{proof}
By Lemma~\ref{lem:scalmr}(b) with $\mu=s$, $Y_v:=s^{-\mathfrak A}X_{sv}$ solves \eqref{eq:general} with data $(s^{-\mathfrak A}x_0,s^{\gamma_\xi}b,1,s^{1-\alpha}\lambda)$, filtration $\cF^Y_v=\cF_{sv}$, and $s^{1-\alpha}\lambda\in[-\lambda^-_\flat,\lflat]$. $\PU$ transfers, since the scaling is a bijection on pairs of solutions. Proposition~\ref{prop:A} for $Y$ at time $t/s$ gives $s^{-\mathfrak A}\E[X_{t+s}|\cF_t]=\E[Y_{t/s+1}|\cF^Y_{t/s}]\ge c_{\rm A}$. Existence and moments transfer through $X_r=s^{\mathfrak A}Y_{r/s}$.
\end{proof}

\noindent Without mean reversion, Part~A alone already settles some data, because at time $0$ the conditional mean is deterministic.

\begin{corollary}[Part A alone]\label{cor:A0}
Let $\xi\in[\frac12,\xi_*)$, $x_0,b\ge0$ with $(x_0,b)\ne(0,0)$, and put
\[
\mathcal I(x_0,b):=\inf_{s>0}\frac{x_0+bK(s)}{s^{\mathfrak A}}=(1-\alpha)\Big(\frac{x_0}{\gamma_\xi}\Big)^{\gamma_\xi/(1-\alpha)}\Big(\frac{b}{(1-\alpha)\mathfrak A}\Big)^{\mathfrak A/(1-\alpha)} .
\]
Both exponents are positive, so $\mathcal I(x_0,b)=0$ when $x_0=0$ or $b=0$. If $\mathcal I(x_0,b)<c_{\rm A}$, then $\PU_0(x_0,b)$ fails. In particular $\PU_0(x_0,0)$ fails for every $x_0>0$, and $\PU_0(0,b)$ fails for every $b>0$.
\end{corollary}

\begin{proof}
At $t=0$ and $\lambda=0$, $\E X_s=x_0+bK(s)$, so Corollary~\ref{cor:A} with $s_0=\infty$ would give $x_0+bK(s)\ge c_{\rm A}s^{\mathfrak A}$ for all $s>0$, that is, $\mathcal I(x_0,b)\ge c_{\rm A}$. The formula: for $A',B'>0$, $p=\mathfrak A$ and $q=\gamma_\xi$, so that $p+q=1-\alpha$, the minimum of $A's^{-p}+B's^q$ over $s>0$ is $(p+q)(A'/q)^{q/(p+q)}(B'/p)^{p/(p+q)}$, attained at $s^{p+q}=pA'/(qB')$. Take $A'=x_0$ and $B'=b/(1-\alpha)$. If $b=0<x_0$, then $\mathcal I=\inf_sx_0s^{-\mathfrak A}=0$ (let $s\to\infty$). If $x_0=0<b$, then $\mathcal I=\inf_sbK(s)s^{-\mathfrak A}=0$ (let $s\to0$, using $\gamma_\xi>0$).
\end{proof}

 The quantity $x_0^{\gamma_\xi}b^{\mathfrak A}$, and hence $\mathcal I$, is invariant under the scaling of Lemma~\ref{lem:scalmr}(b). So for $\lambda=0$ Part~B below is needed only for $x_0,b>0$ with $\mathcal I(x_0,b)\ge c_{\rm A}$. For $\lambda\ne0$ Corollary~\ref{cor:A} holds only for $s\le s_\lambda$, and Part~B is used for all $x_0>0$.

\subsection{Part B: holding a solution in a low tube}\label{subsec:partB}

Part~B shows that every solution started at $x_0>0$ stays, with positive probability, in a tube around a small level $\mathfrak a$ on a time interval, without exceeding $2x_0$ before. In the tube, Lemma~\ref{lem:F}(iv) makes the conditional mean small.

\begin{proposition}[Low tube]\label{prop:B}\label{prop:Bmr}
Let $\xi\in[\frac12,1)$, $\lambda\in\R$, $x_0>0$, $b\ge0$, and let $X$ be a solution with data $(x_0,b,1,\lambda)$ and $\sup_{t\le R}\E X_t^q<\infty$ for all $q,R$. Let $0<r_0<t_0$ and $\mathfrak a\in(0,x_0]$. Then
\[
\PP\Big(\{X_r\in[\tfrac{\mathfrak a}2,2\mathfrak a]\ \text{for}\ r\in[t_0-r_0,t_0]\}\cap \{X_r\le2x_0\ \text{for}\ r\in[0,t_0]\}\Big)>0 .
\]
\end{proposition}

\noindent The moment hypothesis is used only for Lemma~\ref{lem:F}. The proof chains finitely many windows. In each window a bounded Girsanov drift cancels the mean-reversion term and the forward curve predicted at the start of the window, which contains all past noise and past controls. Only the new noise of the window remains, and it is small with conditional probability at least $\frac12$ when the window is short on the time scale $\mathfrak a^{1/\mathfrak A}$ of the current level $\mathfrak a$.

\begin{lemma}[One window]\label{lem:win1}
There is $c_{\rm B}=c_{\rm B}(\alpha,\xi)>0$ with the following property. Let $\tau\ge0$ be deterministic, $0<\mathfrak a_{\rm out}\le\mathfrak a_{\rm in}$ with $\mathfrak a_{\rm out}\ge\frac34\mathfrak a_{\rm in}$, $0<\mathsf t\le c_{\rm B}\mathfrak a_{\rm out}^{1/\mathfrak A}$, $\bar\Xi<\infty$, and $\mathcal R\in\cF_\tau$. Let $\QQ\sim\PP$ on $\cF_\tau$ be given, with density process of the form $\mathcal E(\int_0^\cdot\mathfrak u\dd B)$ for a bounded progressive $\mathfrak u$ on $[0,\tau]$. Then there are an $\cF_\tau$-measurable $\Xi<\infty$ a.s., which is, up to a null set, a measurable function of $(X_r,B_r)_{r\le\tau}$ and $(\tau,\mathfrak a_{\rm in},\mathfrak a_{\rm out},\mathsf t)$ only (it does not depend on $\bar\Xi$, $\mathcal R$ or $\QQ$), and a progressive $\mathfrak u'$ on $(\tau,\tau+\mathsf t]$, bounded by $(\bar\Xi+2|\lambda|\mathfrak a_{\rm in})(\mathfrak a_{\rm out}/2)^{-\xi}$, with the following property. Let $\QQ'$ be the extension of $\QQ$ by the density $\mathcal E(\int_\tau^\cdot\mathfrak u'\dd B)$ on $[\tau,\tau+\mathsf t]$ and $\mathcal R_\tau:=\mathcal R\cap\{X_\tau\in[\frac{15}{16}\mathfrak a_{\rm in},\frac{17}{16}\mathfrak a_{\rm in}]\}\cap\{\Xi\le\bar\Xi\}$. Then a.s.\ on $\mathcal R_\tau$,
\[
\QQ'\Big(X_{\tau+v}\in[\tfrac12\mathfrak a_{\rm out},2\mathfrak a_{\rm in}]\ \text{for all}\ v\in[0,\mathsf t],\ X_{\tau+\mathsf t}\in[\tfrac{15}{16}\mathfrak a_{\rm out},\tfrac{17}{16}\mathfrak a_{\rm out}]\ \Big|\ \cF_\tau\Big)\ge\tfrac12 .
\]
\end{lemma}

\begin{proof}
By Lemma~\ref{lem:F}(i), $X_{\tau+v}$ is the forward curve $\hat{\mathsf F}_\tau(v)$ plus a Volterra integral over the window. A Girsanov drift adds $k*\phi$ to it, and since $k*L\equiv1$, $\phi:=L*f'$ gives $k*\phi=f$ for any $C^1$ function $f$ with $f(0)=0$. Choosing $f=\mathfrak a_{\rm out}-\hat{\mathsf F}_\tau$ after a short transition replaces the forward curve by the target level, and only the new noise remains, which is small on a short window. 

\emph{Step 1 (forward curve at $\tau$).} Let $\hat{\mathsf F}:=\hat{\mathsf F}_\tau$ from \eqref{eq:Fhat}, computed from $X$ and $B$, which is $\cF_\tau$-measurable. By Lemma~\ref{lem:F}(iii), which holds $\PP$-a.s.\ and hence $\QQ$-a.s., the $\cF_\tau$-measurable variable
\[
\upsilon:=\tfrac{\mathsf t}2\wedge\sup\Big\{v\in(0,\tfrac{\mathsf t}2]\cap\mathbb Q:\ \sup_{w\in(0,2v]\cap\mathbb Q}|\hat{\mathsf F}(w)-X_\tau|\le\tfrac1{16}\mathfrak a_{\rm in}\Big\}
\]
is a.s.\ positive, and by continuity $|\hat{\mathsf F}(w)-X_\tau|\le\frac1{16}\mathfrak a_{\rm in}$ for $w\in(0,2\upsilon]$.

\emph{Step 2 (the control).} Fix $\varpi\in C^1(\R)$, nondecreasing, with $\varpi=0$ on $(-\infty,0]$ and $\varpi=1$ on $[1,\infty)$. Put $f(v):=\varpi\big((v-\upsilon)/\upsilon\big)\big(\mathfrak a_{\rm out}-\hat{\mathsf F}(v)\big)$ for $v\in(0,\mathsf t]$ and $f(0):=0$. Then $f=0$ on $[0,\upsilon]$, $f\in C^1([0,\mathsf t])$ by Lemma~\ref{lem:F}(ii), and $\Xi:=\|f'\|_{\infty,[0,\mathsf t]}\int_0^{\mathsf t}L(r)\dd r+1$ is $\cF_\tau$-measurable and finite. Put $\phi:=L*f'$ on $[0,\mathsf t]$. Then $|\phi|\le\Xi$ and $k*\phi=k*L*f'=1*f'=f$ on $[0,\mathsf t]$. On $\mathcal R_\tau$ (and $0$ elsewhere) let
\[
\mathfrak u'_r:=\frac{\phi(r-\tau)+\lambda X_r}{\sigma(X_r)}\one_{\{r\le\tau+\mathsf t,\ r<\tau'\}},\qquad\tau':=\inf\{r\ge\tau:X_r\notin(\tfrac12\mathfrak a_{\rm out},2\mathfrak a_{\rm in})\}.
\]
Before $\tau'$, $X<2\mathfrak a_{\rm in}$ and $\sigma(X)\ge(\mathfrak a_{\rm out}/2)^\xi$, so $|\mathfrak u'|\le(\bar\Xi+2|\lambda|\mathfrak a_{\rm in})(\mathfrak a_{\rm out}/2)^{-\xi}$ on $\mathcal R_\tau$. \emph{Measurability.} On the null set $\{\upsilon=0\}$ put $\Xi:=\infty$ and $\mathfrak u':=0$. The map $(v,\omega)\mapsto\hat{\mathsf F}(v)$ is $\mathcal B\otimes\cF_\tau$-measurable (continuous in $v$, $\cF_\tau$-measurable for each $v$), hence so are $f$, $f'$ (a pointwise limit of difference quotients) and $\phi=L*f'$. Thus $r\mapsto\phi(r-\tau)$ is $\cF_\tau\otimes\mathcal B$-measurable on $(\tau,\infty)$, hence progressive there, and $\mathfrak u'$ is progressive. Novikov's condition holds because $\mathfrak u'$ is bounded, $\QQ'\sim\PP$ on $\cF_{\tau+\mathsf t}$, and by Girsanov's theorem \cite{RY}, $\tilde B$ defined by $\tilde B_r-\tilde B_\tau=B_r-B_\tau-\int_\tau^r\mathfrak u'_v\dd v$ for $r\in[\tau,\tau+\mathsf t]$ is a $\QQ'$-Brownian motion on $[\tau,\tau+\mathsf t]$.

\emph{Step 3 (the equation in the window).} By Lemma~\ref{lem:F}(i), for each $v\in(0,\mathsf t]$, a.s.\ (under $\PP$, hence $\QQ'$), $X_{\tau+v}=\hat{\mathsf F}(v)+\int_\tau^{\tau+v}k(\tau+v-r)(-\lambda X_r\dd r+\sigma(X_r)\dd B_r)$. Put $\mathfrak s_r:=\sigma(X_{r\wedge\tau'})\one_{\{r<\tau'\}}$, so $\mathfrak s=\sigma(X)$ on $[\tau,\tau')$ and $|\mathfrak s|\le(2\mathfrak a_{\rm in})^\xi$, and
\[
\mathcal Z(v):=\int_\tau^{\tau+v}k(\tau+v-r)\,\mathfrak s_r\dd\tilde B_r ,
\]
a $\QQ'$-It\^o integral with bounded integrand. \emph{Claim:} for each $v\in(0,\mathsf t]$, $\QQ'$-a.s.\ on $\mathcal R_\tau\cap\{\tau+v\le\tau'\}$,
\[
\int_\tau^{\tau+v}k(\tau+v-r)\sigma(X_r)\dd B_r=\int_\tau^{\tau+v}k(\tau+v-r)\big(\phi(r-\tau)+\lambda X_r\big)\dd r+\mathcal Z(v).
\]
The integrand is singular at $r=\tau+v$, so we truncate the kernel: let $k^{(j)}:=k\wedge j$ for $j\in\N$. (1) The integrand $k^{(j)}(\tau+v-r)\sigma(X_r)$ is progressive and locally bounded, so its integral against the continuous $\PP$-semimartingale $B$ is also its integral against $B$ as a $\QQ'$-semimartingale, $B=\tilde B+\int\mathfrak u'\dd r$ on $[\tau,\tau+\mathsf t]$. On $\{\tau+v\le\tau'\}$, stopping at $\tau'$ (local property of the integral) gives $\int_\tau^{\tau+v}k^{(j)}\sigma(X)\dd B=\int_\tau^{\tau+v}k^{(j)}(\tau+v-r)\sigma(X_r)\mathfrak u'_r\dd r+\int_\tau^{\tau+v}k^{(j)}(\tau+v-r)\mathfrak s_r\dd\tilde B_r$. (2) Let $j\to\infty$. $\int_\tau^{\tau+v}(k-k^{(j)})^2(\tau+v-r)\sigma(X_r)^2\dd r\to0$ a.s.\ by dominated convergence, since $\sigma(X)$ is bounded on $[\tau,\tau+v]$ pathwise, so the $\dd B$-integrals converge in $\PP$-probability, hence in $\QQ'$-probability. On $\mathcal R_\tau$, $|\sigma(X_r)\mathfrak u'_r|\le\Xi+2|\lambda|\mathfrak a_{\rm in}$ on $[\tau,\tau')$, so the $\dd r$-integrals converge a.s.\ to $\int_\tau^{\tau+v}k(\tau+v-r)(\phi(r-\tau)+\lambda X_r)\dd r$ on $\{\tau+v\le\tau'\}$. Finally, $\E_{\QQ'}\big(\int_\tau^{\tau+v}(k-k^{(j)})(\tau+v-r)\mathfrak s_r\dd\tilde B_r\big)^2\le(2\mathfrak a_{\rm in})^{2\xi}\int_0^v(k-k^{(j)})^2\to0$. This proves the claim. With $k*\phi=f$, the $\lambda X$ terms cancel, and
\[
X_{\tau+v}=\hat{\mathsf F}(v)+f(v)+\mathcal Z(v)\qquad\text{on }\mathcal R_\tau\cap\{\tau+v\le\tau'\},
\]
first a.s.\ for each $v$, then for all $v\in[0,\mathsf t]$ simultaneously by continuity, using a continuous version of $\mathcal Z$ (Step~4) and Lemma~\ref{lem:F}(iii) at $v=0$.

\emph{Step 4 (the new noise).} For $0\le v<v'\le\mathsf t$, $\mathcal Z(v')-\mathcal Z(v)=\int_\tau^{\tau+v'}\big(k(\tau+v'-r)-k(\tau+v-r)\one_{\{r<\tau+v\}}\big)\mathfrak s_r\dd\tilde B_r$, and by Lemma~\ref{lem:kinc} the deterministic kernel part has squared $L^2$-norm at most $\int_0^{v'-v}k^2+\int_0^\infty(k(w)-k(w+v'-v))^2\dd w\le\big((2H)^{-1}+C_*\big)(v'-v)^{2H}$. \emph{Conditional BDG.} For $A\in\cF_\tau$, $\one_A(\mathcal Z(v')-\mathcal Z(v))$ is the $\QQ'$-It\^o integral of a progressive integrand on $(\tau,\tau+v']$, so BDG gives $\E_{\QQ'}[\one_A|\mathcal Z(v')-\mathcal Z(v)|^p]\le\mathsf D_p(2\mathfrak a_{\rm in})^{p\xi}(v'-v)^{pH}\QQ'(A)$ with $\mathsf D_p:=\mathsf c_p^p((2H)^{-1}+C_*)^{p/2}$. As $A$ is arbitrary, the same bound holds for $\E_{\QQ'}[\,\cdot\,|\cF_\tau]$. Fix $p=p(\alpha)\ge2$ with $pH>1$, and $\theta\in(0,H-\frac1p)$. Kolmogorov's criterion gives a continuous version of $\mathcal Z$, and the Garsia--Rodemich--Rumsey inequality \cite{GRR}, applied pathwise, gives
\[
\sup_{v\le\mathsf t}|\mathcal Z(v)|^p\le c_{p,\theta}\,\mathsf t^{p\theta}\int_0^{\mathsf t}\!\!\int_0^{\mathsf t}\frac{|\mathcal Z(v)-\mathcal Z(v')|^p}{|v-v'|^{p\theta+2}}\dd v\dd v'
\]
(recall $\mathcal Z(0)=0$), with a constant $c_{p,\theta}$. Taking conditional expectations,
\[
\E_{\QQ'}\Big[\sup_{v\le\mathsf t}|\mathcal Z(v)|^p\,\Big|\,\cF_\tau\Big]\le c_{p,\theta}\mathsf D_p(2\mathfrak a_{\rm in})^{p\xi}\mathsf t^{p\theta}\int_0^{\mathsf t}\!\!\int_0^{\mathsf t}|v-v'|^{p(H-\theta)-2}\dd v\dd v'=\mathsf D'_p(2\mathfrak a_{\rm in})^{p\xi}\mathsf t^{pH},
\]
with $\mathsf D'_p=\mathsf D'_p(\alpha)$, since $p(H-\theta)>1$. By Chebyshev's inequality and $\mathfrak a_{\rm in}\le\frac43\mathfrak a_{\rm out}$,
\[
\QQ'\big(\sup_{v\le\mathsf t}|\mathcal Z(v)|>\tfrac1{16}\mathfrak a_{\rm out}\,\big|\,\cF_\tau\big)\le\mathsf D'_p16^p(\tfrac83)^{p\xi}\mathfrak a_{\rm out}^{-p(1-\xi)}\mathsf t^{pH}\le\tfrac12
\]
if $\mathsf t\le c_{\rm B}\mathfrak a_{\rm out}^{(1-\xi)/H}=c_{\rm B}\mathfrak a_{\rm out}^{1/\mathfrak A}$ with $c_{\rm B}:=(2\mathsf D'_p16^p(8/3)^{p\xi})^{-1/(pH)}$.

\emph{Step 5 (the tube).} On $\mathcal R_\tau\cap\{\sup_{v\le\mathsf t}|\mathcal Z(v)|\le\frac1{16}\mathfrak a_{\rm out}\}$, as long as $\tau+v\le\tau'$: for $v\le\upsilon$, $X_{\tau+v}=\hat{\mathsf F}(v)+\mathcal Z(v)\in[\frac{14}{16}\mathfrak a_{\rm in}-\frac1{16}\mathfrak a_{\rm out},\frac{18}{16}\mathfrak a_{\rm in}+\frac1{16}\mathfrak a_{\rm out}]$. For $v\in[\upsilon,2\upsilon]$, $X_{\tau+v}=(1-\varpi)\hat{\mathsf F}(v)+\varpi\,\mathfrak a_{\rm out}+\mathcal Z(v)$ is a convex combination of a point of $[\frac{14}{16}\mathfrak a_{\rm in},\frac{18}{16}\mathfrak a_{\rm in}]$ and $\mathfrak a_{\rm out}\in[\frac34\mathfrak a_{\rm in},\mathfrak a_{\rm in}]$, plus $\mathcal Z(v)$. For $v\in[2\upsilon,\mathsf t]$, $X_{\tau+v}=\mathfrak a_{\rm out}+\mathcal Z(v)$. In all cases $X_{\tau+v}\in[\frac{11}{16}\mathfrak a_{\rm in},\frac{19}{16}\mathfrak a_{\rm in}]\subset(\frac12\mathfrak a_{\rm out},2\mathfrak a_{\rm in})$. By continuity this excludes $\tau'\le\tau+\mathsf t$, so the representation holds on all of $[0,\mathsf t]$, and $X_{\tau+\mathsf t}=\mathfrak a_{\rm out}+\mathcal Z(\mathsf t)\in[\frac{15}{16}\mathfrak a_{\rm out},\frac{17}{16}\mathfrak a_{\rm out}]$ since $2\upsilon\le\mathsf t$. With Step~4 this proves the lemma.
\end{proof}

\begin{proof}[Proof of Proposition~\ref{prop:B}]
Lower the level geometrically from $x_0$ to $\mathfrak a$, window by window, and then hold it at $\mathfrak a$. Each window succeeds with conditional probability at least $\frac12$ under the measure built so far, outside an event on which the control is too large.

\emph{Step 1 (levels and windows).} Let $\mathsf J_d$ be minimal with $(\frac34)^{\mathsf J_d}x_0\le\mathfrak a$, and put $\mathfrak a_j:=\max((\frac34)^jx_0,\mathfrak a)$ for $j\ge0$, so $\mathfrak a_0=x_0$, $\mathfrak a_j=\mathfrak a$ for $j\ge\mathsf J_d$, and $\mathfrak a_{j+1}\in[\frac34\mathfrak a_j,\mathfrak a_j]$. Choose window lengths $\mathsf t_j\le c_{\rm B}\mathfrak a_{j+1}^{1/\mathfrak A}$ and times $t'_0=0<t'_1<\dots<t'_{\mathsf J}=t_0$ with $t'_{j+1}-t'_j=\mathsf t_j$ and $t'_{\mathsf J_d}\le t_0-r_0$: first $\mathsf J_d$ windows of total length at most $t_0-r_0$, then windows of length at most $c_{\rm B}\mathfrak a^{1/\mathfrak A}$ filling $[t'_{\mathsf J_d},t_0]$.

\emph{Step 2 (induction).} $X_0=x_0=\mathfrak a_0$. Apply Lemma~\ref{lem:win1} successively on $[t'_j,t'_{j+1}]$ with $\mathfrak a_{\rm in}=\mathfrak a_j$, $\mathfrak a_{\rm out}=\mathfrak a_{j+1}$ and $\mathcal R=\mathcal R_j$, where $\mathcal R_0:=\Omega$ and $\mathcal R_{j+1}$ is the event that $\mathcal R_j\cap\{\Xi_j\le\bar\Xi_j\}$ occurred and the conclusion of window $j$ holds. Choose $\bar\Xi_j$ after the controls on $[0,t'_j]$ are fixed, so large that $\QQ_j(\mathcal R_j\cap\{\Xi_j\le\bar\Xi_j\})\ge\frac12\QQ_j(\mathcal R_j)$. Such a choice exists since $\Xi_j<\infty$ a.s., where $\QQ_j$ is the measure built so far. Then $\QQ_{j+1}(\mathcal R_{j+1})\ge\frac12\QQ_j(\mathcal R_j\cap\{\Xi_j\le\bar\Xi_j\})\ge\frac14\QQ_j(\mathcal R_j)$, so $\QQ_{\mathsf J}(\mathcal R_{\mathsf J})\ge4^{-\mathsf J}>0$. For $j=0$ the hypothesis $X_{t'_0}\in[\frac{15}{16}\mathfrak a_0,\frac{17}{16}\mathfrak a_0]$ holds, since $X_0=x_0$.

\emph{Step 3 (conclusion).} On $\mathcal R_{\mathsf J}$, $X\in[\frac12\mathfrak a_{j+1},2\mathfrak a_j]\subset(0,2x_0]$ on each window, and $X\in[\frac12\mathfrak a,2\mathfrak a]$ on every window after the $\mathsf J_d$-th, that is, on $[t'_{\mathsf J_d},t_0]\supset[t_0-r_0,t_0]$. Since $\QQ_{\mathsf J}\sim\PP$ on $\cF_{t_0}$, $\PP(\mathcal R_{\mathsf J})>0$.
\end{proof}

\subsection{Proof of Theorem~\ref{thm:N}}\label{subsec:proofN}

By Lemma~\ref{lem:scalmr}(a) it suffices to take $\nu=1$. Suppose $\PU_\lambda(x_0,b)$ holds. By Corollary~\ref{cor:A} there is a solution $X$, it has moments of all orders, uniformly on compacts, and $\E[X_{t+s}|\cF_t]\ge c_{\rm A}s^{\mathfrak A}$ a.s.\ for all $t\ge0$ and $s\in(0,s_\lambda]$. We derive a contradiction.

\emph{Case $x_0=0$.} Then $b>0$. At $t=0$, taking expectations, $c_{\rm A}s^{\mathfrak A}\le\E X_s=bK(s)-\lambda\E(k*X)(s)$ for $s\in(0,s_\lambda]$. The function $m:=\E X$ is bounded on compacts, and $m(v)\le bK(s)+\lambda^-K(s)\sup_{[0,s]}m$ for $v\le s$. So $\sup_{[0,s]}m\le2bK(s)$ if $\lambda^-K(s)\le\frac12$, and then $c_{\rm A}s^{\mathfrak A}\le2bK(s)=\frac{2b}{1-\alpha}s^{1-\alpha}$. Since $1-\alpha>\mathfrak A$ ($\gamma_\xi>0$), this fails for small $s$.

\emph{Case $x_0>0$.} Take $t_0=1$ and $r_0=\frac12$. For $s\in(0,1)$ let $\mathfrak q=\mathfrak q_{1,s}$. By Lemma~\ref{lem:predict}(b), $1-|\mathfrak q|\le\frac{\cL}{1-\alpha}s^{1-\alpha}$. The density of $\mathfrak q$ at $r=1-v$ is at most $\cL s^{1-\alpha}v^{\alpha-2}$, so $\mathfrak q([0,\frac12))\le \cL s^{1-\alpha}\int_{1/2}^\infty v^{\alpha-2}\dd v=\frac{\cL}{1-\alpha}2^{1-\alpha}s^{1-\alpha}$. Since $1-\alpha>\mathfrak A$, we can choose $s\in(0,\min(1,s_\lambda))$ with $\lambda^-K(s)\le\frac12$ and
\[
\mathsf S(s):=bK(s)+x_0\frac{\cL}{1-\alpha}s^{1-\alpha}+2x_0\frac{\cL}{1-\alpha}2^{1-\alpha}s^{1-\alpha}<\tfrac14c_{\rm A}s^{\mathfrak A},
\]
and put $\mathfrak a:=\min(x_0,\frac1{16}c_{\rm A}s^{\mathfrak A})$. By Proposition~\ref{prop:B}, the event $\mathcal T:=\{X\in[\frac{\mathfrak a}2,2\mathfrak a]\text{ on }[\frac12,1],\ X\le2x_0\text{ on }[0,1]\}$ has positive probability, and $\mathcal T\in\cF_1$. On $\mathcal T$, by Lemma~\ref{lem:F}(iv) at $t=1$ and $\mathfrak q\ge0$, using only the upper bounds $X\le2x_0$ on $[0,\frac12)$ and $X\le2\mathfrak a$ on $[\frac12,1]$,
\[
\E[X_{1+s}|\cF_1]\le x_0(1-|\mathfrak q|)+bK(s)+2x_0\,\mathfrak q([0,\tfrac12))+2\mathfrak a\,|\mathfrak q|+\lambda^-\E\Big[\int_1^{1+s}k(1+s-r)X_r\dd r\,\Big|\,\cF_1\Big] .
\]

The first four terms are at most $\bar{\mathsf A}:=\mathsf S(s)+2\mathfrak a$, and the same holds with $s$ replaced by any $v\in(0,s]$, since the bounds on $1-|\mathfrak q_{1,v}|$ and $\mathfrak q_{1,v}([0,\frac12))$ above are nondecreasing in $v$. If $\lambda\ge0$, this gives $\E[X_{1+s}|\cF_1]\le\bar{\mathsf A}$ on $\mathcal T$. If $\lambda<0$, let $P_\omega$ be a regular conditional distribution of the path $X$ given $\cF_1$, and put $M(v):=\int x_{1+v}\,P_\omega(\dd x)\in[0,\infty]$. Then $M$ is jointly measurable, $M(v)$ is a version of $\E[X_{1+v}|\cF_1]$, $\E[\int_1^{1+v}k(1+v-r)X_r\dd r|\cF_1]=(k*M)(v)$ a.s.\ by Tonelli's theorem, and $\int_0^sM<\infty$ a.s., since $\E\int_0^sX_{1+u}\dd u<\infty$. By Fubini's theorem, a.s.\ on $\mathcal T$, $M(v)\le\bar{\mathsf A}+\lambda^-(k*M)(v)$ for a.e.\ $v\in(0,s]$. Iterating $N$ times, with $(k^{*j}*1)(v)\le K(s)^j$ for $v\le s$, gives $M\le\bar{\mathsf A}\sum_{j<N}(\lambda^-K(s))^j+(\lambda^-)^N(k^{*N}*M)$ a.e.\ on $(0,s]$, where $k^{*N}(v)=\Gamma(1-\alpha)^Nv^{N(1-\alpha)-1}/\Gamma(N(1-\alpha))$. For $N(1-\alpha)\ge1$ the remainder is at most $(\lambda^-)^N\sup_{(0,s]}k^{*N}\int_0^sM\to0$ as $N\to\infty$. So $M\le2\bar{\mathsf A}$ a.e.\ on $(0,s]$, and the inequality at $v=s$ gives $\E[X_{1+s}|\cF_1]=M(s)\le\bar{\mathsf A}+\lambda^-K(s)\,2\bar{\mathsf A}\le2\bar{\mathsf A}$ a.s.\ on $\mathcal T$. In both cases, on $\mathcal T$,
\[
\E[X_{1+s}|\cF_1]\le2\mathsf S(s)+4\mathfrak a<\tfrac12c_{\rm A}s^{\mathfrak A}+\tfrac14c_{\rm A}s^{\mathfrak A}<c_{\rm A}s^{\mathfrak A},
\]

which contradicts Corollary~\ref{cor:A}. Hence $\PU_\lambda(x_0,b)$ fails.\qed

\begin{remark}[On the proof for nonzero data]\label{rem:x0}
(i) The proof never restarts the equation, so it needs neither the inheritance of pathwise uniqueness by restarted problems nor uniqueness in law. For $\xi=\frac12$ the transfer at the zeros of a solution used in \cite{CIR} needs both, together with the atom of rough CIR at $0$. (ii) A Girsanov change of measure that removes the term $-\lambda X$ does not reduce the case $\lambda\ne0$ to $\lambda=0$: this drift depends on the solution, so no single change of measure maps a pair of solutions on one Brownian motion to such a pair. The proof uses Girsanov's theorem only inside Part~B, for one solution. (iii) Part~B holds for all $\xi\in[\frac12,1)$. The restriction $\xi<\xi_*$ enters through Lemma~\ref{lem:pertmr} in Part~A, that is, through the inputs \Qone, \Mone{} and \MPb, and through $\gamma_\xi>0$ in the final choice of $s$. (iv) For $x_0=0$ the argument reproves Theorem~\ref{thm:mr} by contradiction. For $x_0>0$ it does not construct the two solutions.
\end{remark}

\section{General completely monotone kernels}\label{sec:general}

The kernel $t^{-\alpha}$ entered the proof in three ways: through scaling (only at the end, to reach all data), through explicit bounds ($k\le t^{-\alpha}$, $K_n(t)\ge\cflat t^{1-\alpha}$, $\int_0^\delta k^2=\delta^{2H}/(2H)$), and through the power-law levels $u\ell^\kappa$ of the mark. In this section we replace the power by a two-sided regularity condition and the window of Lemma~\ref{lem:window} by an integral condition. The aim is to show that the threshold of the method is set by the behaviour of $K$ at $0$, not by the exact power, and to decide the endpoint $\xi=\xi_*$ for kernels with logarithmic corrections (Corollary~\ref{cor:log}).

\subsection{Assumptions and result}

\noindent\textbf{Assumption (RV).} $k(t)=\int_{[0,\infty)}e^{-xt}\mu(\dd x)$ for a Borel measure $\mu$ on $[0,\infty)$ with $\mu([0,\infty))=\infty$ and $\int\frac{\mu(\dd x)}{1+x}<\infty$ (so $k$ is completely monotone, $k(0+)=\infty$, and $K(t):=\int_0^tk<\infty$), and there are $0<a'\le a<\frac12$, $\mathfrak c_1\in(0,1]$ and $\mathfrak c_3\ge1$ with
\begin{equation}\label{eq:K2}
\mathfrak c_1M^{-a}k(s)\le k(Ms)\le \mathfrak c_3M^{-a'}k(s)\qquad\text{for all }M\ge1,\ s>0\text{ with }Ms\le1 .
\end{equation}

\noindent\textbf{Condition ($\Theta_\xi$).} $\displaystyle\int_0^1t^{-1/2}\,K(t)^{-\xi}\dd t<\infty$.

\begin{theorem}[General kernels]\label{thm:general}
Let $k$ satisfy (RV) and let $\xi\in[\frac12,1)$ satisfy ($\Theta_\xi$). There is $b_0=b_0(k,\xi)>0$ such that for all $b,\nu>0$ with $b\le b_0\nu^{1/(1-\xi)}$, the equation $X=b\,K+\nu k*(\sigma(X)\dd B)$ has, on some filtered space with a Brownian motion, two nonnegative continuous solutions that differ with positive probability.
\end{theorem}

\noindent For $k=t^{-\alpha}$, (RV) holds with $a=a'=\alpha$, $\mathfrak c_1=\mathfrak c_3=1$, and ($\Theta_\xi$) holds iff $\xi(1-\alpha)<\frac12$, i.e.\ $\xi<\xi_*$. With the scaling of Lemma~\ref{lem:scal}(b) this recovers Theorem~\ref{thm:main}. Without scaling we obtain only small $b$ (relative to $\nu^{1/(1-\xi)}$). For kernels that are not scale invariant, this smallness is a genuine restriction of the method.

\begin{example}\label{ex:kernels}
\begin{enumerate}[label=(\roman*)]
\item \emph{Gamma kernels} $k(t)=t^{-\alpha}e^{-\beta t}$, $\alpha\in(0,\frac12)$, $\beta\ge0$: completely monotone as a product of completely monotone functions. For $Ms\le1$, $k(Ms)/k(s)=M^{-\alpha}e^{-\beta(M-1)s}\in[e^{-\beta}M^{-\alpha},M^{-\alpha}]$. Condition ($\Theta_\xi$) holds iff $\xi<\xi_*$, since $K(t)\ge e^{-\beta}t^{1-\alpha}/(1-\alpha)$ and $K(t)\le t^{1-\alpha}/(1-\alpha)$.
\item \emph{Mixtures} $k=\sum_{i=1}^mc_it^{-\alpha_i}$, $c_i>0$, $0<\alpha_1<\dots<\alpha_m<\frac12$: $k(Ms)/k(s)$ is a weighted average of the $M^{-\alpha_i}$, so \eqref{eq:K2} holds with $a=\alpha_m$, $a'=\alpha_1$, $\mathfrak c_1=\mathfrak c_3=1$. Condition ($\Theta_\xi$) holds iff $\xi<\frac1{2(1-\alpha_m)}$. The threshold is set by the most singular component.
\item \emph{Logarithmic corrections}, Corollary~\ref{cor:log} below.
\end{enumerate}
\end{example}

\subsection{Consequences of (RV)}
(The indices $a,a'$ of (RV) are unrelated to the constants $a_n=|k_n'(0)|/C_n$ of Definition~\ref{def:family}.) The next lemma collects the bounds on $k$ and $K$ that replace the explicit formulas for $t^{-\alpha}$.

\begin{lemma}[Consequences of (RV)]\label{lem:K2}
Assume (RV) and put $\mathfrak c_{\rm ker}:=k(1)/\mathfrak c_1$, $\mathfrak c_{\rm int}:=1/(\mathfrak c_1(1-a))$.
\begin{enumerate}[label=(\alph*)]
\item $k(t)\le \mathfrak c_{\rm ker} t^{-a}$ for $t\in(0,1]$, and $k(t)\le \mathfrak c_{\rm ker}R^at^{-a}$ for $t\in(0,R]$, $R\ge1$.
\item $tk(t)\le K(t)\le \mathfrak c_{\rm int}\,tk(t)$ for $t\in(0,1]$, and $K(2t)\le2K(t)$ for all $t>0$.
\item Let $M_0\ge2$ satisfy $e^{-(M_0-1)/2}\le\frac12\mathfrak c_1M_0^{-a}$ and put $\mathfrak c_2:=\frac12\mathfrak c_1M_0^{-a}\le\frac12$. Then $\mu([0,\frac1{2t}])\ge \mathfrak c_2k(t)$ for $t\in(0,1/M_0]$.
\item Let $M_1\ge1$ satisfy $\mathfrak c_3M_1^{-a'}\le \mathfrak c_2$. If $R\ge M_0/2$ and $M_1\le2R$, then $k(\frac{M_1}{2R})\le\mu([0,R])$.
\item For $t\in(0,1]$ and $M\ge1$ with $Mt\le1$: $K(Mt)\ge(\mathfrak c_1/\mathfrak c_{\rm int})M^{1-a}K(t)$.
\end{enumerate}
\end{lemma}

\begin{proof}
(a) \eqref{eq:K2} with $s=t$, $M=1/t$ gives $k(1)\ge \mathfrak c_1t^ak(t)$. For $t\in[1,R]$, $k(t)\le k(1)\le \mathfrak c_{\rm ker}\le \mathfrak c_{\rm ker}R^at^{-a}$.

(b) $k$ is nonincreasing, so $K(t)\ge tk(t)$, and $K$ is concave, so $K(2t)\le2K(t)$. For $u\le t\le1$, \eqref{eq:K2} with $s=u$, $M=t/u$ gives $k(u)\le \mathfrak c_1^{-1}(t/u)^ak(t)$, then integrate over $u\in(0,t)$.

(c) For $M\ge1$ and $t>0$, split $k(Mt)=\int e^{-xMt}\mu(\dd x)$ at $x=\frac1{2t}$: for $x>\frac1{2t}$, $e^{-xMt}=e^{-xt}e^{-x(M-1)t}\le e^{-(M-1)/2}e^{-xt}$. So $k(Mt)\le\mu([0,\frac1{2t}])+e^{-(M-1)/2}k(t)$. With $M=M_0$ and $M_0t\le1$, \eqref{eq:K2} gives $k(M_0t)\ge \mathfrak c_1M_0^{-a}k(t)=2\mathfrak c_2k(t)$, and $e^{-(M_0-1)/2}k(t)\le \mathfrak c_2k(t)$. ($M_0$ exists since $e^{-(M-1)/2}M^a\to0$.)

(d) By (c) with $t=\frac1{2R}\le\frac1{M_0}$, $\mu([0,R])\ge \mathfrak c_2k(\frac1{2R})$, and by \eqref{eq:K2} with $s=\frac1{2R}$, $M=M_1$, $k(\frac{M_1}{2R})\le \mathfrak c_3M_1^{-a'}k(\frac1{2R})\le \mathfrak c_2k(\frac1{2R})$.

(e) By (b) and \eqref{eq:K2}, $K(Mt)\ge Mtk(Mt)\ge \mathfrak c_1M^{1-a}tk(t)\ge(\mathfrak c_1/\mathfrak c_{\rm int})M^{1-a}K(t)$.
\end{proof}

\noindent\emph{Family G.} The Markovian approximations of Lemma~\ref{lem:famB} are built from the spectral measure of $t^{-\alpha}$. For a general kernel we use the same grid with the measure $\mu$. Let $\lambda_{0,n},q_n,N_n,y_j,R_n$ be as in Lemma~\ref{lem:famB}, and
\[
k_n(t):=\mu(\{0\})+\sum_{j=1}^{N_n+1}\mu\big((y_{j-1},y_j]\big)e^{-y_jt},
\]
where terms with zero coefficient are dropped (and the first term is absent if $\mu(\{0\})=0$). Then $C_n=\mu([0,R_n])\to\infty$. Since $k$ is continuous and strictly decreasing from $\infty$ to $\mu(\{0\})$, for large $n$ there is a unique $\etan>0$ with $k(\etan)=C_n$. We use this $\etan$ in place of $C_n^{-1/\alpha}$ in Definition~\ref{def:family}, with the coupling $\varepsilon_n=\etan$, $w_n=\etan^2$.

\begin{lemma}[Family G]\label{lem:famG}
Assume (RV) and let $T\le T_{\rm ker}:=1/M_0$. Then:
\begin{enumerate}[label=(\alph*)]
\item \Pone{} holds: $k_n\le k$ and $k_n\to k$ pointwise, hence $C_n\to\infty$, $K_n\le K$, and $\int_0^R(k-k_n)^2\to0$ for every $R$ (dominated convergence, $k\in L^2_{\rm loc}$ by Lemma~\ref{lem:K2}(a)).
\item For $n$ with $q_n\le2$ and $\lambda_{0,n}\le1/T$: $k_n(t)\ge e^{-1}\mathfrak c_2k(t)$ for $t\in[\etan,T]$, and hence
\[
\text{(P1$^\flat_{\rm g}$)}\qquad K_n(t)\ge\cflat K(t)\quad\text{for }t\in[\etan,T],\qquad\cflat:=\frac{\mathfrak c_2}{e\,\mathfrak c_{\rm int}}.
\]
\item For $n$ with $R_n\ge\max(M_0,M_1)/2$: $\etan\le M_1/(2R_n)$, so $a_n\etan\le M_1/2$, so \Ptwo{} holds.
\item $\etan\to0$, $\varepsilon_nC_n=\etan k(\etan)\le K(\etan)\to0$, $\varepsilon_nC_n^2\le \mathfrak c_{\rm ker}^2\etan^{1-2a}\to0$, $w_nC_n\le\etan K(\etan)\to0$, so \eqref{eq:coupling} holds. Moreover $C_nw_n/\varepsilon_n=\etan k(\etan)\le \mathfrak c_{\rm ker}\etan^{1-a}$.
\end{enumerate}
\end{lemma}

\begin{proof}
(a) The proof of Lemma~\ref{lem:famB}(b), with $\mathfrak m$ replaced by $\mu$ (the atom at $0$ contributes equally to $k_n$ and $k$).
(b) \emph{$t\in[\etan,1/R_n)$:} all rates satisfy $y_it\le1$, so $k_n(t)\ge e^{-1}C_n=e^{-1}k(\etan)\ge e^{-1}k(t)$. \emph{$t\in[1/R_n,1/\lambda_{0,n}]$:} with $j:=\max\{i\ge1:y_i\le1/t\}$, as in Lemma~\ref{lem:famB}(c), $y_j\ge1/(tq_n)\ge\frac1{2t}$, and $k_n(t)\ge e^{-1}\mu([0,y_j])\ge e^{-1}\mu([0,\frac1{2t}])\ge e^{-1}\mathfrak c_2k(t)$ by Lemma~\ref{lem:K2}(c), since $t\le T\le1/M_0$. As $\mathfrak c_2\le1$, the bound holds on $[\etan,T]$. Then $K_n(t)\ge tk_n(t)\ge e^{-1}\mathfrak c_2tk(t)\ge e^{-1}\mathfrak c_2K(t)/\mathfrak c_{\rm int}$ by Lemma~\ref{lem:K2}(b).
(c) By Lemma~\ref{lem:K2}(d), $k(M_1/(2R_n))\le C_n=k(\etan)$, so $\etan\le M_1/(2R_n)$, and $a_n\le R_n$.
(d) $C_n\to\infty$ implies $\etan\to0$. $\etan k(\etan)\le K(\etan)$ by Lemma~\ref{lem:K2}(b), $\etan k(\etan)^2\le \mathfrak c_{\rm ker}^2\etan^{1-2a}$ by Lemma~\ref{lem:K2}(a), and $\etan^2k(\etan)\le\etan K(\etan)$.
\end{proof}

\noindent\emph{The resolvent of the first kind.} The first-moment bound uses the limit of the memory weights $\Theta_n$ (Lemma~\ref{lem:Theta}). For a general kernel the limit is not explicit, and the next lemma shows that it exists and is strictly decreasing on a short interval.

\begin{lemma}[Limit of the memory weights]\label{lem:Lgen}
Assume (RV), let $(k_n)$ be family~G and $\Theta_n$ the functions of Lemma~\ref{lem:bern} for $k_n$. Then $\Theta_n$ converges pointwise on $(0,\infty)$ to a function $L$ that is nonincreasing, convex and finite on $(0,\infty)$, with $L(0+)=\infty$ and $\int_0^\infty e^{-zt}L(t)\dd t=1/(z\hat k(z))$ for $z>0$. In particular, $k*L=1$ a.e. There is $T_L>0$ such that $L(T/8)>L(3T/8)$ for every $T\in(0,T_L]$.
\end{lemma}

\begin{proof}
\emph{Convergence.} Fix $T_0\le T_{\rm ker}$. By Lemma~\ref{lem:bern}(b), monotonicity and (P1$^\flat_{\rm g}$), for $\etan\le\delta\le T_0$ and large $n$, $\Theta_n\le e^2/(\cflat K(\delta))$ on $[\delta,\infty)$ and $\int_0^\delta\Theta_n\le e^2\delta/(\cflat K(\delta))$, which tends to $0$ as $\delta\downarrow0$ because $K(\delta)/\delta\to k(0+)=\infty$. By Lemma~\ref{lem:bern}(a), $\int e^{-zt}\Theta_n=1/(z\hat k_n(z))-1/C_n\to1/(z\hat k(z))$, since $\hat k_n(z)\to\hat k(z)=\int\frac{\mu(\dd x)}{z+x}<\infty$ by dominated convergence and $C_n\to\infty$. By Helly's selection theorem every subsequence has a further subsequence along which $\Theta_n$ converges pointwise on $(0,\infty)$. Every such limit is nonincreasing and convex (see below), hence continuous on $(0,\infty)$, and its Laplace transform is $1/(z\hat k(z))$: on $[\delta,\infty)$ by dominated convergence (the bound above), and on $[0,\delta]$ both $\int_0^\delta e^{-zt}\Theta_n$ and, by Fatou's lemma, $\int_0^\delta e^{-zt}\lim\Theta_n$ are at most $e^2\delta/(\cflat K(\delta))$, uniformly in $n$, which tends to $0$ as $\delta\downarrow0$. (The bounds hold for $n\ge n(\delta)$. Helly's theorem is applied on $[\delta_m,\infty)$ for a sequence $\delta_m\downarrow0$, with a diagonal subsequence.) Two such limits have continuous primitives (of exponential order) with the same Laplace transform, so the primitives agree. The limits are then equal a.e., hence everywhere by continuity. So the whole sequence converges, to $L$ say.

\emph{Convexity.} $\bar H_n(t)=\sum_i(\gamma_i/\zeta_i)e^{-\zeta_it}$ with $\gamma_i,\zeta_i>0$ (Lemma~\ref{lem:kid}), so $\Theta_n=(\rho_{0,n}+\bar H_n)/C_n$ is convex. Pointwise limits of convex functions are convex.

\emph{$k*L=1$.} The Laplace transform of $k*L$ is $\hat k\cdot\frac1{z\hat k}=\frac1z$, so the continuous primitives of $k*L$ and of $1$ have the same Laplace transform and agree, hence $k*L=1$ a.e.

\emph{$L(0+)=\infty$.} If $L\le\Lambda$ on $(0,\delta]$, then $1=(k*L)(t)\le\Lambda K(t)\to0$ for a.e.\ $t\to0$, a contradiction.

\emph{Strict decrease.} Let $t_1:=\inf\{t>0:L\text{ is constant on }[t,\infty)\}\in(0,\infty]$, and $t_1>0$ because $L(0+)=\infty$. Put $T_L:=\min(T_{\rm ker},\frac83t_1)$ (with $\frac83\cdot\infty=\infty$). If $T\le T_L$ and $L(T/8)=L(3T/8)$, then $L$ is constant on $[T/8,3T/8]$. A convex nonincreasing function that is constant on an interval is constant on the half-line to its right, so $L$ is constant on $[T/8,\infty)$, contradicting $T/8<t_1$.
\end{proof}

\noindent\emph{The general mark.} For $T\le\min(T_{\rm ker},T_L,1)$ put $\ell_0:=T/4$, $\ell_k:=2^{-k}\ell_0$, $J_n$ as in Definition~\ref{def:mark}, and
\[
p_k:=\ell_k^{1/2}K(\ell_k)^{-\xi},\qquad P:=\sum_{k\ge0}p_k,\qquad\m_k:=u\,\ell_k\,K(\ell_k)\quad(u\in(0,1]).
\]
For $t\in[\ell_{k+1},\ell_k]$, $t^{-1/2}K(t)^{-\xi}\ge\ell_k^{-1/2}K(\ell_k)^{-\xi}$, so $\int_{\ell_{k+1}}^{\ell_k}t^{-1/2}K^{-\xi}\ge\frac12p_k$ and $P\le2\int_0^{\ell_0}t^{-1/2}K(t)^{-\xi}\dd t<\infty$ by ($\Theta_\xi$). Conversely $\int_{\ell_{k+1}}^{\ell_k}t^{-1/2}K^{-\xi}\le p_{k+1}$, so ($\Theta_\xi$) is equivalent to $P<\infty$. The levels $\m_k$ decrease in $k$, since $t\mapsto tK(t)$ is increasing. The mark is $E^{n,u}_s:=\bigcap_{k=0}^{J_n}\{S^{n,s}(\ell_k)\ge\m_k\}$, and the level function for the pair bound is $\m(r):=\m_{k+1}$ for $r\in[\ell_{k+1},\ell_k)$, $k\ge0$, and $\m(r):=\m_0$ for $r\in[\ell_0,T/2]$. Put
\[
M_{\rm g}(u):=\int_0^{T/2}\m(r)^{-\xi}r^{\xi-\frac12}\dd r\le u^{-\xi}\Big(2^{\xi-\frac12}P+(\ell_0K(\ell_0))^{-\xi}(T/2)^{\xi+\frac12}\Big)<\infty ,
\]
where we used $\int_{\ell_{k+1}}^{\ell_k}r^{\xi-\frac12}\dd r\le\ell_{k+1}\ell_k^{\xi-\frac12}=2^{\xi-\frac12}\ell_{k+1}^{\xi+\frac12}$ and $\m_{k+1}^{-\xi}\ell_{k+1}^{\xi+\frac12}=u^{-\xi}p_{k+1}$.

\subsection{Proof of Theorem~\ref{thm:general}}

Fix $T:=\min(T_{\rm ker},T_L,1)$ and family~G with $\varepsilon_n=\etan$, $w_n=\etan^2$. We list every place where Sections~\ref{sec:markov}--\ref{sec:MP} use the form of $k$, and the replacement. Everything else applies verbatim, because it concerns one finite exponential sum (Lemmas~\ref{lem:kid}, \ref{lem:bern}, Sections~\ref{sec:markov}--\ref{sec:seeds} apart from the items below) or uses only \Pone, \Ponef, \Ptwo, \eqref{eq:coupling} and the bounds listed here.

\begin{enumerate}[label=(G\arabic*)]
\item \emph{Moments and closedness.} On $(0,R]$, $R\ge1$, $k$ and every $k_n$ satisfy $(\mathrm K_{\frac12-a,\,\mathfrak c_{\rm ker}^2R^{2a}})$ (Lemma~\ref{lem:K2}(a) and $k_n\le k$). Moreover, $k$ and $(k_n)$ satisfy the hypotheses of Lemma~\ref{lem:close} with $\mathfrak h=\frac12-a$ (Lemma~\ref{lem:famG}(a)). Lemmas~\ref{lem:VG}, \ref{lem:apriori} and~\ref{lem:close} are stated for such kernels, so they apply without change, with $\mathfrak h=\frac12-a$ and $\mathfrak C=\mathfrak c_{\rm ker}^2R^{2a}$ in place of $\mathfrak h=H$ and $\mathfrak C=1$. In Proposition~\ref{prop:H5}, Step~1, this replaces $r_1$, $r_{c'_4}$ by $r^{\frac12-a}_{\mathfrak c_{\rm ker}^2}$, $r^{\frac12-a}_{c'_4\mathfrak c_{\rm ker}^2}$, and $Q_T$ by $\mathsf Q_T$ (recall $T\le1$).
\item \emph{Increments.} Lemma~\ref{lem:kinc} applies to the $k_n$ with the constants of (G1), since they are convex. The lemma enters only through Lemma~\ref{lem:close}.
\item \emph{Shot noise.} In Step~4 of Lemma~\ref{lem:shot}, $|(K_n*\iota_n)-K_n|\le K(w_n)\to0$.
\item \emph{Coupling and bridge.} Lemma~\ref{lem:famG}(a),(d) replace Remark~\ref{rem:family}. In Corollary~\ref{cor:M1pulse}, Step~2, take $q>2/(1-a)$ and $n$ with $\etan k(\etan)\le\frac14$: then $C_nw_n\le\varepsilon_n$, $4C_n\varepsilon_n\le1$, $a_nw_n\le\frac12M_1\etan$ and $C_nw_n/\varepsilon_n\le \mathfrak c_{\rm ker}\etan^{1-a}$, so $\delta'_n/\varepsilon_n\le\mathsf C_q((\frac12M_1)^q\etan^{q-1}+\mathfrak c_{\rm ker}^{q/2}\etan^{(1-a)q/2-1})\to0$.
\item \emph{First moment} (Proposition~\ref{prop:Q1}). Lemma~\ref{lem:Theta} is replaced by Lemma~\ref{lem:Lgen}. In Step~1 of the proof of Proposition~\ref{prop:Q1}, $\mu_1:=\frac12\cflat K(T/8)$ (by (P1$^\flat_{\rm g}$)) and $n$ is such that $K(w_n)\le\mu_1$. In Step~2, $2c_4:=k(T)(L(T/8)-L(3T/8))>0$ by Lemma~\ref{lem:Lgen}. The constants $c_3,c_5,c_6$ of Proposition~\ref{prop:Q1} are as there, with $Q_T$, and with $\mathsf E^{\frac12-a}_{\mathfrak c_{\rm ker}^2}(T)$, $r^{\frac12-a}_{\mathfrak c_{\rm ker}^2}$ in place of $\mathsf E_1(T)$, $r_1$ (by (G1), Lemma~\ref{lem:apriori}(c) is applied in Lemma~\ref{lem:pulsemom} with $\mathfrak h=\frac12-a$ and $\mathfrak C=\mathfrak c_{\rm ker}^2$, and recall that $T\le1$).
\item \emph{Cost} (Theorem~\ref{thm:M1}(a)). For $\ell\in[\etan,T/4]$ ($\le1$): $\frac1{C_n\ell}\le\frac1{\ell k(\ell)}\le\frac{\mathfrak c_{\rm int}}{K(\ell)}$, since $k(\ell)\le k(\etan)=C_n$, $\frac1{K_n(\ell)}\le\frac1{\cflat K(\ell)}$, $1\le\frac{K(T/4)}{K(\ell)}$, and $h_n(T/8)/C_n\le h^\sharp_{\rm g}:=16e^2/(T\cflat K(T/16))$ by Lemma~\ref{lem:bern}(c). So
\[
\E\big[\xh^{n,s}_T\one_{\{S^{n,s}(\ell)<\m\}}\big]\le\mathsf A_{\rm g}\hat\varepsilon_n\frac{\m^{1-\xi}\ell^{\xi-\frac12}}{K(\ell)}
\]
with
\[
\mathsf A_{\rm g}:=2ec_S\Gamma(1-\xi)\Big(\mathfrak c_{\rm int}k(T/4)+\frac{e^2k(T/8)}{\cflat}+K(T/4)K(T)h^\sharp_{\rm g}\Big).
\]
With $\m=\m_k$, $\m_k^{1-\xi}\ell_k^{\xi-\frac12}/K(\ell_k)=u^{1-\xi}p_k$, and the union bound of Theorem~\ref{thm:M1}(b) becomes $\PP(\{\xh^{n,s}_T>\y\}\cap (E^{n,u}_s)^c)\le\mathsf A_{\rm g}\hat\varepsilon_nu^{1-\xi}P/\y$. Corollary~\ref{cor:M1pulse} holds with $\mathsf B_{\rm g}:=2\mathsf A_{\rm g}|I|P/\y$ in place of $\Bone$.
\item \emph{Pair bound} (Theorem~\ref{thm:MP}). Step~2 needs $E^{n,u}_s\subset\{S^{n,s}(r)\ge\m(r)\}$ for $r\ge\ell_{J_n}$: for $r\in[\ell_{k+1},\ell_k)$ with $k+1\le J_n$, $S^{n,s}(r)\ge S^{n,s}(\ell_{k+1})\ge\m_{k+1}$, and for $r\ge\ell_0$, $S^{n,s}(r)\ge\m_0$. The rest is verbatim, with $M_{\rm g}(u)$ in place of $\Mkappa(u)$.
\item \emph{Conclusion.} Choose $\y\in(0,\yzero]$, then $u$ with $\mathsf B_{\rm g}u^{1-\xi}<\cQ(\y)|I|$, and define $\betastar,\Phisharp,c_H,p_0,\bar b_0$ as in Section~\ref{subsec:coupling} with $M_{\rm g}(u)$, $\mathsf B_{\rm g}$. Lemma~\ref{lem:Hmacro}, Proposition~\ref{prop:varlb} and Theorem~\ref{thm:coupling} then give two solutions with data $(b,1)$ for $b\le\bar b_0$. Finally $Y:=cX$ with $c^{1-\xi}=\nu$ maps solutions with data $(b,1)$ to solutions with data $(cb,\nu)=(\nu^{1/(1-\xi)}b,\nu)$ on the same space (this scaling involves no time change, so it holds for every kernel). Take $b_0:=\bar b_0$.
\end{enumerate}
\qed

\subsection{The obstruction for general kernels, and logarithmic corrections}

The next proposition shows that the integral condition ($\Theta_\xi$) cannot be weakened within the method.

\begin{proposition}[Obstruction for general kernels]\label{prop:obstructionK}
Assume (RV) and $T\le\min(T_{\rm ker},1)$. For levels $\m_1,\dots,\m_N>0$ at the lags $\ell_1,\dots,\ell_N$, let $\bar\m_k:=\max_{k\le j\le N}\m_j$,
\[
\mathcal A_N:=\sum_{k=1}^N\frac{\m_k^{1-\xi}\ell_k^{\xi-\frac12}}{K(\ell_k)},\qquad\mathcal J_N:=\sum_{k=1}^N\bar\m_k^{-\xi}\ell_k^{\xi+\frac12} .
\]
Then $\sum_{k=1}^Np_k\le(\mathfrak c_1/\mathfrak c_{\rm int})^{-\xi}(c'\mathcal A_N)^\xi\mathcal J_N^{1-\xi}$ with $c':=(1-2^{-(\frac32-a-\xi)})^{-1}$. In particular, if ($\Theta_\xi$) fails, the two bounds of the argument (cost, by (G6), and pair, by (G7)) cannot both stay bounded along $J_n\to\infty$.
\end{proposition}

\begin{proof}
As in Proposition~\ref{prop:obstruction}: choose $j(k)\ge k$ with $\bar\m_k=\m_{j(k)}$, write $\mathsf a_j$ for the $j$-th term of $\mathcal A_N$ and $b_k$ for the $k$-th term of $\mathcal J_N$. Then $\mathsf a_{j}^\xi b_k^{1-\xi}=\ell_j^{\xi(\xi-\frac12)}K(\ell_j)^{-\xi}\ell_k^{(1-\xi)(\xi+\frac12)}$ for $j=j(k)$, and $p_k=\ell_k^{\xi(\xi-\frac12)+(1-\xi)(\xi+\frac12)}K(\ell_k)^{-\xi}$. By Lemma~\ref{lem:K2}(e) with $M=\ell_k/\ell_j=2^{j-k}$, $K(\ell_k)\ge(\mathfrak c_1/\mathfrak c_{\rm int})2^{(j-k)(1-a)}K(\ell_j)$, so
\[
\frac{\mathsf a_j^\xi b_k^{1-\xi}}{p_k}=\Big(\frac{\ell_j}{\ell_k}\Big)^{\xi(\xi-\frac12)}\Big(\frac{K(\ell_k)}{K(\ell_j)}\Big)^\xi\ge(\mathfrak c_1/\mathfrak c_{\rm int})^\xi2^{(j-k)\xi(\frac32-a-\xi)} .
\]
With $\theta:=\frac32-a-\xi>0$ and $x_k:=\mathsf a_{j(k)}2^{-\theta(j(k)-k)}$, $p_k\le(\mathfrak c_1/\mathfrak c_{\rm int})^{-\xi}x_k^\xi b_k^{1-\xi}$. H\"older's inequality and $\sum_kx_k\le c'\sum_j\mathsf a_j$ finish.
\end{proof}

\begin{corollary}[Logarithmic corrections at the endpoint]\label{cor:log}
Let $\alpha\in(0,\frac12)$, $\gamma\ge0$, and $\mu(\dd x):=x^{\alpha-1}\log(e+x)^\gamma\dd x/\Gamma(\alpha)$ on $(0,\infty)$, $k(t):=\int_0^\infty e^{-xt}\mu(\dd x)$. Then (RV) holds, and with $\xi_*=\frac1{2(1-\alpha)}$:
\begin{enumerate}[label=(\alph*)]
\item ($\Theta_\xi$) holds for every $\xi\in[\frac12,\xi_*)$;
\item at $\xi=\xi_*$, ($\Theta_{\xi_*}$) holds iff $\gamma>2(1-\alpha)$.
\end{enumerate}
In particular, for $\gamma>2(1-\alpha)$ and $\sigma(x)=(x^+)^{\xi_*}$, pathwise uniqueness fails for $X=bK+\nu k*(\sigma(X)\dd B)$ whenever $b\le b_0\nu^{1/(1-\xi_*)}$. For $\gamma\le2(1-\alpha)$ the method fails at $\xi_*$ (Proposition~\ref{prop:obstructionK}).
\end{corollary}

\begin{proof}
\emph{Two-sided bounds.} Put $\Lambda(t):=\log(e+1/t)\ge1$. Substituting $x=y/t$, $k(t)=t^{-\alpha}\Gamma(\alpha)^{-1}\int_0^\infty e^{-y}y^{\alpha-1}\log(e+y/t)^\gamma\dd y$. For $y\ge1$, $\log(e+y/t)\ge\Lambda(t)$, and $e+y/t\le(e+y)(e+1/t)$ gives $\log(e+y/t)\le\log(e+y)+\Lambda(t)\le\Lambda(t)(1+\log(e+y))$. Hence, for all $t>0$,
\[
\varkappa_-t^{-\alpha}\Lambda(t)^\gamma\le k(t)\le\varkappa_+t^{-\alpha}\Lambda(t)^\gamma,\qquad\varkappa_-:=\tfrac{\int_1^\infty e^{-y}y^{\alpha-1}\dd y}{\Gamma(\alpha)},\quad\varkappa_+:=\tfrac{\int_0^\infty e^{-y}y^{\alpha-1}(1+\log(e+y))^\gamma\dd y}{\Gamma(\alpha)}.
\]
\emph{(RV).} $\mu([0,\infty))=\infty$ and $\int\mu(\dd x)/(1+x)<\infty$ are clear. For $M\ge1$, $Ms\le1$: $\Lambda$ is nonincreasing, so $k(Ms)/k(s)\le(\varkappa_+/\varkappa_-)M^{-\alpha}$, and $e+1/s\le M(e+1/(Ms))$ gives $\Lambda(s)\le\log M+\Lambda(Ms)\le(1+\log M)\Lambda(Ms)$, so $k(Ms)/k(s)\ge(\varkappa_-/\varkappa_+)M^{-\alpha}(1+\log M)^{-\gamma}\ge(\varkappa_-/\varkappa_+)c_\delta^\gamma M^{-\alpha-\gamma\delta}$ for any $\delta>0$, with $c_\delta:=\inf_{M\ge1}M^\delta/(1+\log M)>0$. Choose $\delta$ with $a:=\alpha+\gamma\delta<\frac12$. Then \eqref{eq:K2} holds with $a'=\alpha$.

\emph{($\Theta_\xi$).} By Lemma~\ref{lem:K2}(b), $\varkappa_-t^{1-\alpha}\Lambda(t)^\gamma\le K(t)\le \mathfrak c_{\rm int}\varkappa_+t^{1-\alpha}\Lambda(t)^\gamma$ on $(0,1]$. So $t^{-1/2}K(t)^{-\xi}\asymp t^{-\frac12-\xi(1-\alpha)}\Lambda(t)^{-\gamma\xi}$. For $\xi<\xi_*$ the power is $>-1$ and $\Lambda\ge1$, which gives (a). At $\xi_*$ the power is $-1$, and with $t=e^{-v}$, $\int_0^1t^{-1}\Lambda(t)^{-\gamma\xi_*}\dd t=\int_0^\infty\log(e+e^v)^{-\gamma\xi_*}\dd v$, which is finite iff $\gamma\xi_*>1$, since $v\le\log(e+e^v)\le v+2$ for $v\ge0$. The last statements are Theorem~\ref{thm:general} and Proposition~\ref{prop:obstructionK}.
\end{proof}

\noindent So, at the Mytnik--Salisbury exponent, the outcome for the method is decided by slowly varying corrections to the kernel: a logarithmic enhancement $\log(e+1/t)^\gamma$ of the singularity, with $\gamma>2(1-\alpha)$, gives non-uniqueness at $\xi_*$. We do not know what happens for $\gamma\le2(1-\alpha)$, in particular for $\gamma=0$.

\section{General drifts}\label{sec:drift}

In Sections~\ref{sec:poisson}--\ref{sec:nonzero} the drift $b-\lambda X$ entered in four ways. The first is comparison of solutions (Lemma~\ref{lem:mrK}(c), Lemma~\ref{lem:W}(b)). The second is the linear bounds that make the immigrants of the drift-free scheme lower or upper bounds (Lemma~\ref{lem:mrK}(d),(e)). The third is scaling. The fourth is the bound $|\lambda x|$, used in the a priori moments, the closedness lemma, the forward curves and the Girsanov control of Part~B. Stability (Lemma~\ref{lem:stab}) used the two-sided linear form. Below it is replaced by a comparison argument. This section replaces $b-\lambda x$ by a class of drifts with these four properties and proves the results of Sections~\ref{sec:nonzero} and~\ref{sec:general} for this class.

\subsection{The class of drifts}

\begin{definition}[Drifts]\label{def:drift}
A \emph{drift} is a Lipschitz function $\mathfrak b:[0,\infty)\to\R$ with $\mathfrak b(0)\ge0$. We put
\[
\lambda^-_{\mathfrak b}:=\sup_{x>y\ge0}\Big(\frac{\mathfrak b(x)-\mathfrak b(y)}{x-y}\Big)^+,\qquad\lambda^+_{\mathfrak b}:=\sup_{x>0}\Big(\frac{\mathfrak b(0)-\mathfrak b(x)}x\Big)^+ .
\]
Both are at most the Lipschitz constant of $\mathfrak b$. We also put $\bar\lambda_{\mathfrak b}:=\max(\lambda^+_{\mathfrak b},\lambda^-_{\mathfrak b})$, and $\mathfrak d_{\mathfrak b}(x):=\mathfrak b(x)-\mathfrak b(0)$ for $x\ge0$, $\mathfrak d_{\mathfrak b}(x):=0$ for $x<0$.
\end{definition}

\noindent So a drift is one-sided Lipschitz from above with constant $\lambda^-_{\mathfrak b}$, and bounded below by the line $\mathfrak b(0)-\lambda^+_{\mathfrak b}x$. The function $\mathfrak d_{\mathfrak b}$ is continuous, vanishes at $0$, and
\begin{equation}\label{eq:dsandwich}
-\lambda^+_{\mathfrak b}x\le\mathfrak d_{\mathfrak b}(x)\le\lambda^-_{\mathfrak b}x\qquad(x\ge0),\qquad\mathfrak d_{\mathfrak b}(x)-\mathfrak d_{\mathfrak b}(y)\le\lambda^-_{\mathfrak b}(x-y)\qquad(x\ge y,\ x,y\in\R).
\end{equation}
The upper bound in the first relation is the second relation with $y=0$. For the second relation with $x\ge0>y$, $\mathfrak d_{\mathfrak b}(x)-\mathfrak d_{\mathfrak b}(y)=\mathfrak d_{\mathfrak b}(x)\le\lambda^-_{\mathfrak b}x\le\lambda^-_{\mathfrak b}(x-y)$. For $x,y<0$ both sides are $0$ and $\le0$ is trivial. In particular $\mathfrak d_{\mathfrak b}$ satisfies \eqref{eq:dbound} with $\bar\lambda_{\mathfrak d}=\bar\lambda_{\mathfrak b}$ and $\lambda^-_{\mathfrak d}=\lambda^-_{\mathfrak b}$.

\begin{example}\label{ex:drift}
\begin{enumerate}[label=(\roman*)]
\item\label{ex:drift_i} \emph{Linear drifts.} $\mathfrak b(x)=b-\lambda x$ with $b\ge0$, $\lambda\in\R$: $\lambda^+_{\mathfrak b}=\lambda^+:=\max(\lambda,0)$ and $\lambda^-_{\mathfrak b}=\lambda^-$. These are the drifts of \eqref{eq:general}.
\item\label{ex:drift_ii} \emph{Nonlinear drifts.} Piecewise linear drifts with several regimes of mean reversion are drifts, and so is the saturating mean reversion $\mathfrak b(x)=b-\lambda x/(1+x)$, $\lambda\ge0$, for which $\lambda^+_{\mathfrak b}=\lambda$ and $\lambda^-_{\mathfrak b}=0$.
\item\label{ex:drift_iv} \emph{Not covered.} $\mathfrak b(x)=b-c\sqrt x$ and $\mathfrak b(x)=b-cx^2$, $c>0$, are not Lipschitz. For both, the quotients defining $\lambda^+_{\mathfrak b}$ are unbounded: the mean reversion is too strong near $0$ for the first and at $\infty$ for the second.
\end{enumerate}
\end{example}

\noindent For $\alpha\in(0,\frac12)$, $k(t)=t^{-\alpha}$, $x_0\ge0$, $\nu>0$ and a drift $\mathfrak b$ we consider
\begin{equation}\label{eq:drift}
X_t=x_0+\int_0^tk(t-s)\,\mathfrak b(X_s)\dd s+\nu\int_0^tk(t-s)\,\sigma(X_s)\dd B_s,\qquad t\ge0 .
\end{equation}
A \emph{solution with data $(x_0,\mathfrak b,\nu)$} is defined as in Definition~\ref{def:solgen}, with \eqref{eq:drift} in place of \eqref{eq:general}, and $\PU_\nu(x_0,\mathfrak b)$ is defined as there. For $\mathfrak b(x)=b-\lambda x$ these are the solutions with data $(x_0,b,\nu,\lambda)$ and $\PU_\nu(x_0,\mathfrak b)=\PU_{\nu,\lambda}(x_0,b)$. For $X\ge0$, $\mathfrak b(X)=\mathfrak b(0)+\mathfrak d_{\mathfrak b}(X)$, so \eqref{eq:drift} is
\[
X_t=x_0+\mathfrak b(0)K(t)+\big(k*\mathfrak d_{\mathfrak b}(X)\big)(t)+\nu\int_0^tk(t-s)\sigma(X_s)\dd B_s ,
\]
which is \eqref{eq:Aeq} with $\gamma=x_0+\mathfrak b(0)K$, $\tilde k=k$ and $\mathfrak d=\mathfrak d_{\mathfrak b}$ (for $\nu=1$).

\begin{lemma}[Scaling with a drift]\label{lem:scaldrift}
Let $X$ be a solution with data $(x_0,\mathfrak b,\nu)$ and Brownian motion $B$, and let $c,\mu>0$. With $Y_t:=cX_{\mu t}$, $B^\mu_t:=\mu^{-1/2}B_{\mu t}$ and the filtration $(\cF_{\mu t})_t$, $Y$ is a solution with data $(cx_0,\mathfrak b_{c,\mu},c^{1-\xi}\mu^H\nu)$, where $\mathfrak b_{c,\mu}(y):=c\mu^{1-\alpha}\mathfrak b(y/c)$. $\mathfrak b_{c,\mu}$ is a drift with
\[
\mathfrak b_{c,\mu}(0)=c\mu^{1-\alpha}\mathfrak b(0),\qquad\lambda^\pm_{\mathfrak b_{c,\mu}}=\mu^{1-\alpha}\lambda^\pm_{\mathfrak b}.
\]
The map $(X,B)\mapsto(Y,B^\mu)$ is a bijection between pairs of solutions on one filtered space with one Brownian motion, and preserves $\{X\ne X'\}$. For $\mu=1$ the statement holds for every kernel $k$ in place of $t^{-\alpha}$, with $c^{1-\xi}\nu$ in place of $c^{1-\xi}\mu^H\nu$.
\end{lemma}

\begin{proof}
The proof is as in Lemma~\ref{lem:scalmr}. The drift term becomes, by the substitution $r=\mu v$ and $k(\mu(t-v))=\mu^{-\alpha}k(t-v)$,
\[
c\int_0^{\mu t}k(\mu t-r)\,\mathfrak b(X_r)\dd r=\int_0^tk(t-v)\,c\mu^{1-\alpha}\mathfrak b\big(Y_v/c\big)\dd v=\int_0^tk(t-v)\,\mathfrak b_{c,\mu}(Y_v)\dd v .
\]
For $x>y\ge0$, $\frac{\mathfrak b_{c,\mu}(x)-\mathfrak b_{c,\mu}(y)}{x-y}=\mu^{1-\alpha}\frac{\mathfrak b(x/c)-\mathfrak b(y/c)}{x/c-y/c}$, and similarly for $\lambda^+$, which gives the constants. For $\mu=1$ there is no time change: $cX$ solves the equation with kernel $k$ and data $(cx_0,\mathfrak b_{c,1},c^{1-\xi}\nu)$ on the same space, because $c\,\sigma(x)=c^{1-\xi}\sigma(cx)$.
\end{proof}

\subsection{Markovian approximations with a drift}

Let $\mathrm k$ be a finite exponential sum, with $C$, $a\ge0$, $h\ge0$ and $\Theta$ as in Lemmas~\ref{lem:kid} and~\ref{lem:bern}, and let $\gamma=x_0+\mathrm k*\mathfrak g$ be an input as in \eqref{eq:input} with \eqref{eq:pos}. For a drift $\mathfrak b$ and $\mathfrak d:=\mathfrak d_{\mathfrak b}$ we consider
\begin{equation}\label{eq:Kndrift}
X_t=\gamma(t)+\big(\mathrm k*\mathfrak d(X)\big)(t)+\int_0^t\mathrm k(t-r)\sigma(X_r)\dd B_r .
\end{equation}
For $\mathfrak d(x)=-\lambda x$, \eqref{eq:Kndrift} becomes the equation of Lemma~\ref{lem:D}. In the next lemma $\mathfrak d_1,\mathfrak d_2,\mathfrak d$ are continuous functions on $\R$ with \eqref{eq:dbound}. These conditions cover $\mathfrak d_{\mathfrak b}$ and the linear functions $x\mapsto-\lambda x$.

\begin{lemma}[Comparison and well-posedness with a drift]\label{lem:cmpdrift}
\begin{enumerate}[label=(\alph*)]
\item\label{lem:cmpdrift_a} (Drift form.) A continuous adapted solution of \eqref{eq:Kndrift} satisfies, a.s.\ for all $t$,
\[
X_t=x_0+\int_0^t\Big(C\vartheta^\gamma(u)+C\mathfrak d(X_u)-aX_u+(h*X)(u)\Big)\dd u+C\int_0^t\sigma(X_u)\dd B_u .
\]
\item\label{lem:cmpdrift_b} (Comparison.) Let $\gamma^1,\gamma^2$ be inputs as in \eqref{eq:input} with \eqref{eq:pos}, with initial values $x^1_0\le x^2_0$ and $\vartheta^{\gamma^1}\le\vartheta^{\gamma^2}$ a.e. Let $\mathfrak d_1\le\mathfrak d_2$ on $[0,\infty)$, and assume that $\mathfrak d_1$ or $\mathfrak d_2$ is one-sided Lipschitz from above on $[0,\infty)$ with a constant $\ell\ge0$, that is, $\mathfrak d_i(x)-\mathfrak d_i(y)\le\ell(x-y)$ for $x\ge y\ge0$. If $X^i\ge0$ are continuous adapted solutions of \eqref{eq:Kndrift} with $(\gamma^i,\mathfrak d_i)$ on one Brownian motion, then $X^1\le X^2$ a.s.
\item\label{lem:cmpdrift_c} (Well-posedness.) Let $\mathfrak b$ be a drift and $\mathfrak d=\mathfrak d_{\mathfrak b}$. On every filtered space with a Brownian motion, \eqref{eq:Kndrift} has a continuous adapted solution, unique up to indistinguishability. The solution is nonnegative and of the form $\Psi_{\gamma,\mathfrak d}(B)$ with $\Psi_{\gamma,\mathfrak d}$ Borel. For every $t$, $X_t$ is a.s.\ equal to a $\sigma(B_r:r\le t)$-measurable variable. Moreover, $\E\sup_{t\le R}X_t^q\le\mathsf M^{\mathfrak d}_q(\max_{[0,R]}|\gamma|,C,R)$ (Lemma~\ref{lem:apriori}(a)), and $\E X_t=\gamma(t)+(\mathrm k*\E\mathfrak d(X))(t)$.
\item\label{lem:cmpdrift_d} (Sandwich.) Let $\mathfrak b$ be a drift, $\mathfrak d=\mathfrak d_{\mathfrak b}$, and let $X^{\mathfrak d}$, $X^{\lambda}$ denote the solutions of \eqref{eq:Kndrift} with the input $\gamma$ and the drift $\mathfrak d$, respectively $x\mapsto-\lambda x$, on one Brownian motion. Then $X^{\lambda^+_{\mathfrak b}}\le X^{\mathfrak d}\le X^{-\lambda^-_{\mathfrak b}}$ a.s.
\item\label{lem:cmpdrift_e} (Stability.) Let $\mathfrak b$ be a drift, $\mathfrak d=\mathfrak d_{\mathfrak b}$, $\vartheta,\vartheta'\ge0$ deterministic, measurable and locally bounded, and $X,X'$ the solutions of \eqref{eq:Kndrift} with the inputs $\gamma+\mathrm k*\vartheta$, $\gamma+\mathrm k*\vartheta'$ and the drift $\mathfrak d$, on one Brownian motion. For $R>0$ let $\Gamma_R\ge\max_{[0,R]}|\gamma|+\max_{[0,R]}(\mathrm k*\vartheta)+\max_{[0,R]}(\mathrm k*\vartheta')$, $\mathsf d:=\int_0^R|\vartheta-\vartheta'|$, $c_{\mathfrak d}:=C\lambda^-_{\mathfrak b}+h(0)R$ and $\mathsf M^{\mathfrak d}_2:=\mathsf M^{\mathfrak d}_2(\Gamma_R,C,R)$. Then
\[
\begin{gathered}\E\sup_{t\le R}|X_t-X'_t|\le L^{\mathfrak d}(R)\,(\mathsf d+\mathsf d^{1-\xi}),\\ L^{\mathfrak d}(R):=Ce^{c_{\mathfrak d}R}(1+c_{\mathfrak d}R)+\mathsf c_1C\,R^{1/2}(4\mathsf M^{\mathfrak d}_2)^{\xi-\frac12}\big(Ce^{c_{\mathfrak d}R}\big)^{1-\xi}.\end{gathered}
\]
\end{enumerate}
\end{lemma}

\begin{proof}
\emph{(a).}\phantomsection\label{lem:cmpdrift_proof_a} As in Lemma~\ref{lem:D}, with $\dd A:=(\mathfrak g+\mathfrak d(X))\dd u+\sigma(X)\dd B$ in place of $(\mathfrak g-\lambda X)\dd u+\sigma(X)\dd B$. The computation uses only Fubini's theorem and the stochastic Fubini theorem for the $\dd B$ part, and $u\mapsto\mathfrak d(X_u)$ is continuous and adapted.

\emph{(b).}\phantomsection\label{lem:cmpdrift_proof_b} Put $\bar a:=a-\ell C\in\R$ and $g^i_u:=C\vartheta^{\gamma^i}(u)+C\big(\mathfrak d_i(X^i_u)-\ell X^i_u\big)$. By (a), $X^i$ has the form of Lemma~\ref{lem:cmp} with $t_0=0$, $\Lambda=\Omega$, $\bar C=C$, $\mathfrak h=h$, initial value $x^i_0$ and the progressive $g^i$, which are continuous in $u$ apart from the locally bounded $\vartheta^{\gamma^i}$. The moment hypothesis of Lemma~\ref{lem:cmp} holds by Lemma~\ref{lem:apriori}(a). Let $u$ be such that $X^1_u>X^2_u$ and $\vartheta^{\gamma^1}(u)\le\vartheta^{\gamma^2}(u)$. If $\mathfrak d_2$ is one-sided Lipschitz, then, since $X^1_u>X^2_u\ge0$,
\[
\mathfrak d_1(X^1_u)-\ell X^1_u\le\mathfrak d_2(X^1_u)-\ell X^1_u\le\mathfrak d_2(X^2_u)-\ell X^2_u ;
\]
if $\mathfrak d_1$ is one-sided Lipschitz, then, since $X^2_u\ge0$, $\mathfrak d_1(X^1_u)-\ell X^1_u\le\mathfrak d_1(X^2_u)-\ell X^2_u\le\mathfrak d_2(X^2_u)-\ell X^2_u$. In both cases $g^1_u\le g^2_u$. The deterministic set $\{u:\vartheta^{\gamma^1}(u)>\vartheta^{\gamma^2}(u)\}$ is Lebesgue-null. Replacing $\vartheta^{\gamma^1}$ by $\min(\vartheta^{\gamma^1},\vartheta^{\gamma^2})$ keeps $g^1$ progressive and does not change the equation of $X^1$. Lemma~\ref{lem:cmp} then gives $X^1\le X^2$.

\emph{(c), sign.}\phantomsection\label{lem:cmpdrift_proof_c} Let $X$ be a continuous adapted solution. As in Proposition~\ref{prop:wp}(a), the local time of $-X$ at $0$ vanishes, and Tanaka's formula and (a) give
\[
X^-_t=\int_0^t\one_{\{X_u<0\}}\Big(-C\vartheta^\gamma(u)-C\mathfrak d(X_u)+aX_u-(h*X)(u)\Big)\dd u ,
\]
since $X^-_0=x_0^-=0$. On $\{X_u<0\}$: $\vartheta^\gamma(u)\ge0$ a.e.\ by \eqref{eq:pos}, $\mathfrak d(X_u)=0$, $aX_u\le0$, and $-(h*X)(u)\le h(0)\int_0^uX^-$. Gr\"onwall's lemma gives $X^-\equiv0$.

\emph{(c), existence.} The input $\gamma$ is continuous. The lift system $\dd V^j_t=\big(\mathfrak d(X_t)-\lambda_jV^j_t\big)\dd t+\sigma(X_t)\dd B_t$, $V^j_0=0$, $X:=\gamma+\sum_jc_jV^j$, has continuous coefficients with linear growth ($|\mathfrak d(x)|\le\bar\lambda_{\mathfrak b}|x|$, $\sigma(x)\le1+|x|$), so it has a weak solution \cite{IW,SV}, and It\^o's product rule gives $V^j_t=\int_0^te^{-\lambda_j(t-u)}\big(\mathfrak d(X_u)\dd u+\sigma(X_u)\dd W_u\big)$, hence \eqref{eq:Kndrift}.

\emph{(c), uniqueness, strong form, moments.} By the sign part, any two solutions on one Brownian motion are nonnegative, and (b) with $\mathfrak d_1=\mathfrak d_2=\mathfrak d$, $\ell=\lambda^-_{\mathfrak b}$ (by \eqref{eq:dsandwich}) and $\gamma^1=\gamma^2$ gives indistinguishability. The lift system is then pathwise unique, since each $V^j$ is determined by $X$ and $B$, and the Yamada--Watanabe argument of Proposition~\ref{prop:wp}(a) gives $\Psi_{\gamma,\mathfrak d}$ and existence on every filtered space. Applied on the augmented filtration of $B$, it gives the measurability claim. The moments and the mean are Lemma~\ref{lem:apriori}(a), whose hypothesis \eqref{eq:dbound} holds by \eqref{eq:dsandwich}.

\emph{(d).}\phantomsection\label{lem:cmpdrift_proof_d} All three solutions are nonnegative ((c) and Lemma~\ref{lem:W}(a)). The lower bound is (b) with $\mathfrak d_1(x)=-\lambda^+_{\mathfrak b}x$, $\mathfrak d_2=\mathfrak d$, since $\mathfrak d_1\le\mathfrak d$ on $[0,\infty)$ by \eqref{eq:dsandwich}, and $\mathfrak d_1$ is nonincreasing, so one-sided Lipschitz with $\ell=0$. The upper bound is (b) with $\mathfrak d_1=\mathfrak d$, $\mathfrak d_2(x)=\lambda^-_{\mathfrak b}x$ and $\ell=\lambda^-_{\mathfrak b}$, by \eqref{eq:dsandwich}.

\emph{(e).}\phantomsection\label{lem:cmpdrift_proof_e} The drift is only one-sided Lipschitz, so the difference $X-X'$ is not controlled directly. We compare both solutions with the solutions $X^\wedge$, $X^\vee$ for the inputs $\gamma+\mathrm k*\min(\vartheta,\vartheta')$ and $\gamma+\mathrm k*\max(\vartheta,\vartheta')$, whose difference has a sign.

\emph{Step 1 (envelopes).} The densities $\min(\vartheta,\vartheta')$ and $\max(\vartheta,\vartheta')$ are nonnegative and locally bounded, so $X^\wedge$, $X^\vee$ exist by (c), and their inputs are bounded on $[0,R]$ by $\Gamma_R$, since $0\le\min(\vartheta,\vartheta')\le\vartheta$ and $\max(\vartheta,\vartheta')\le\vartheta+\vartheta'$. By (b) with $\mathfrak d_1=\mathfrak d_2=\mathfrak d$, $X^\wedge\le X,X'\le X^\vee$, so $|X-X'|\le\Delta:=X^\vee-X^\wedge$ and $\Delta\ge0$.

\emph{Step 2 (the drift of $\Delta$).} By (a), the terms $x_0$ and $C\vartheta^\gamma$ cancel, and
\[
\Delta_t=\int_0^t\Big(C|\vartheta-\vartheta'|(u)+C\big(\mathfrak d(X^\vee_u)-\mathfrak d(X^\wedge_u)\big)-a\Delta_u+(h*\Delta)(u)\Big)\dd u+CN_t,
\]
with $N_t:=\int_0^t\big(\sigma(X^\vee_u)-\sigma(X^\wedge_u)\big)\dd B_u$. Since $X^\vee\ge X^\wedge$, \eqref{eq:dsandwich} gives $\mathfrak d(X^\vee)-\mathfrak d(X^\wedge)\le\lambda^-_{\mathfrak b}\Delta$. Moreover, $-a\Delta\le0$ and $0\le(h*\Delta)(u)\le h(0)\int_0^u\Delta$. Hence, for $t\le R$,
\[
\Delta_t\le C\mathsf d+c_{\mathfrak d}\int_0^t\Delta_u\dd u+CN_t .
\]
\emph{Step 3 (mean and supremum).} $N$ is a martingale with $\E N_t=0$, because $|\sigma(X^\vee)-\sigma(X^\wedge)|^2\le1+2(X^\vee)^2+2(X^\wedge)^2$ is integrable on $[0,R]\times\Omega$ by (c). With $f(t):=\E\Delta_t$, $f(t)\le C\mathsf d+c_{\mathfrak d}\int_0^tf$, and Gr\"onwall's lemma gives $f\le C\mathsf d\,e^{c_{\mathfrak d}R}$ on $[0,R]$. Pathwise, $\sup_{t\le R}\Delta_t\le C\mathsf d+c_{\mathfrak d}\int_0^R\Delta_u\dd u+C\sup_{t\le R}|N_t|$. As in Step~3 of the proof of Lemma~\ref{lem:stab}, BDG, \eqref{eq:sigma} and H\"older's inequality give $\E\sup_{t\le R}|N_t|\le\mathsf c_1R^{1/2}(4\mathsf M^{\mathfrak d}_2)^{\xi-\frac12}(C\mathsf d\,e^{c_{\mathfrak d}R})^{1-\xi}$, where $\E\Delta_r^2\le2\E(X^\vee_r)^2+2\E(X^\wedge_r)^2\le4\mathsf M^{\mathfrak d}_2$. Altogether $\E\sup_{t\le R}\Delta_t\le C\mathsf d(1+c_{\mathfrak d}Re^{c_{\mathfrak d}R})+C\,\E\sup_{t\le R}|N_t|\le L^{\mathfrak d}(R)(\mathsf d+\mathsf d^{1-\xi})$.
\end{proof}

\noindent\emph{Configurations.} With Lemma~\ref{lem:cmpdrift}(e) in place of Lemma~\ref{lem:stab}, Lemmas~\ref{lem:pulseshift} and~\ref{lem:meas} hold for \eqref{eq:Kndrift}, with the kernel $k_n$ and inputs $\gamma+g^\mu_n$. Their proofs use only four facts. The first is the strong form. The second is monotonicity in the input (Lemma~\ref{lem:cmpdrift}(b) with $\mathfrak d_1=\mathfrak d_2$). The third is the stability bound, used in Step~3 of the proof of Lemma~\ref{lem:meas} with $\Gamma_R:=\max_{[0,R]}|\gamma|+2\varepsilon_nC_n\mu[0,R+1]$, which is uniform in the rounding index. The fourth is the equation through left Riemann sums, in which the drift integral $\int_0^tk_n(t-r)\mathfrak d(V_r)\dd r$ is a pathwise functional of $V$. In Lemma~\ref{lem:pulseshift} the drift term of the shifted path vanishes on $[0,s]$ because $\mathfrak d(0)=0$, so the lone pulse is again a shift of one Borel functional, as in Step~6 of the proof of Proposition~\ref{prop:A}. We write $\Phi^{\gamma,\mathfrak d}_n(\mu,B)$ for the Borel solution map, $\Phi^{\mathfrak d}_n:=\Phi^{0,\mathfrak d}_n$, and $\xt^{n,s,\mathfrak d}:=\Phi^{\mathfrak d}_n(\delta_s,B)$ for the lone pulse with the drift $\mathfrak d$. For $\mathfrak d(x)=-\lambda x$ these are $\Phi^{\gamma,\lambda}_n$ and $\xt^{n,s,\lambda}$ of Section~\ref{sec:nonzero}. Lemma~\ref{lem:cmpdrift}(b),(d), applied to deterministic configurations and transferred to random ones by Fubini's theorem as in Lemma~\ref{lem:meas}(c), give, a.s.,
\begin{gather}
\Phi^{\gamma,\mathfrak d}_n(\mu,B)\le\Phi^{\gamma,\mathfrak d}_n(\mu+\delta_s,B),\qquad\xt^{n,s,\mathfrak d}\le\Phi^{\gamma,\mathfrak d}_n(\mu+\delta_s,B),\label{eq:monodrift}\\
\Phi^{\gamma,\lambda^+_{\mathfrak b}}_n(\mu,B)\le\Phi^{\gamma,\mathfrak d}_n(\mu,B)\le\Phi^{\gamma,-\lambda^-_{\mathfrak b}}_n(\mu,B),\qquad\xt^{n,s,\lambda^+_{\mathfrak b}}\le\xt^{n,s,\mathfrak d}\le\xt^{n,s,-\lambda^-_{\mathfrak b}},\label{eq:sandconf}
\end{gather}
for deterministic $\mu$, and with $\mu$ replaced by a configuration independent of $B$.

\subsection{Zero initial value}

Fix the setting of Section~\ref{subsec:meanrev}: family~B, $\varepsilon_n=\etan$, $w_n=\etan^2$, the horizon $T$, $I=[0,T/2]$, $\y\in(0,\yzero/2]$, $\varsigma:=\y/2$, and the constants $\Aflat$, $\pflat$, $\lflat$, $b_\flat$ and $\lambda^-_\flat$. For a drift $\mathfrak b$ with $b:=\mathfrak b(0)>0$ and $\mathfrak d:=\mathfrak d_{\mathfrak b}$, let $\Pi_n$, $\Pi'_n$ be the Poisson processes of Section~\ref{subsec:poisetting} with intensity $(b/\varepsilon_n)\dd s$, and
\[
V^{n,\mathfrak d}:=\Phi^{\mathfrak d}_n(\Pi_n,B),\qquad V'^{n,\mathfrak d}:=\Phi^{\mathfrak d}_n(\Pi'_n,B).
\]

\begin{proposition}[Two solutions for small drifts]\label{prop:couplingdrift}
Let $\mathfrak b$ be a drift with $\mathfrak b(0)\in(0,b_\flat]$, $\lambda^+_{\mathfrak b}\le\lflat$ and $\lambda^-_{\mathfrak b}\le\lambda^-_\flat$, and put $b:=\mathfrak b(0)$. Then for all large $n$
\[
\E\big(V^{n,\mathfrak d}_T-V'^{n,\mathfrak d}_T\big)^2\ge\frac{\Aflat\,\pflat}{512}\,b ,
\]
and every subsequential limit $(X,X',W)$ of $(V^{n,\mathfrak d},V'^{n,\mathfrak d},B)$ in law consists of two solutions of \eqref{eq:drift} with data $(0,\mathfrak b,1)$ driven by $W$, with $\E(X_T-X'_T)^2\ge\Aflat\pflat b/512$.
\end{proposition}

\begin{proof}
 By \eqref{eq:sandconf} the scheme with the drift $\mathfrak d$ lies between the schemes with the linear drifts $-\lambda^+_{\mathfrak b}x$ and $\lambda^-_{\mathfrak b}x$. The upper scheme gives the moments, and the lower lone pulses give the counting functional. The rest is the proof of Proposition~\ref{prop:couplingmr}.

\emph{Step 1 (moments).}\phantomsection\label{prop:couplingdrift_proof_step_1} By \eqref{eq:sandconf} with $\gamma=0$, $0\le V^{n,\mathfrak d}\le V^{n,-\lambda^-_{\mathfrak b}}$ and $0\le\Phi^{\mathfrak d}_n(\Pi_n+\delta_s,B)\le\Phi^{-\lambda^-_{\mathfrak b}}_n(\Pi_n+\delta_s,B)$ a.s. If $\lambda^-_{\mathfrak b}>0$, Lemma~\ref{lem:H5growth} with $\lambda=-\lambda^-_{\mathfrak b}\in[-\lambda^-_\flat,0)$ gives $\sup_n\E(V^{n,\mathfrak d}_T)^4<\infty$, $\E\Phi^{\mathfrak d}_n(\Pi_n+\delta_s,B)_T^2<\infty$ for all $n,s$, and $\E V^{n,\mathfrak d}_T\le2bK(T)$. If $\lambda^-_{\mathfrak b}=0$, Proposition~\ref{prop:H5} gives the same with $bK(T)$. The same holds for $V'^{n,\mathfrak d}$.

\emph{Step 2 (conditional bound).}\phantomsection\label{prop:couplingdrift_proof_step_2} Lemma~\ref{lem:cmpthr} holds for $\Phi^{\mathfrak d}_n$, since its proof uses only the two relations of \eqref{eq:monodrift} (with $\gamma=0$). Immigrants born after $T$ do not change $V^{n,\mathfrak d}_T$, by Lemma~\ref{lem:cmpdrift}(e), since their densities vanish on $[0,T]$. With Step~1, the proof of Corollary~\ref{cor:lb} gives, a.s.,
\[
b\,(p^{\mathfrak d}_n)^2G^{\mathfrak d}_n\le\Var(V^{n,\mathfrak d}_T|B),\qquad p^{\mathfrak d}_n:=\PP(V^{n,\mathfrak d}_T\le\varsigma|B),\quad G^{\mathfrak d}_n:=\frac1{\varepsilon_n}\int_0^T\big((\xt^{n,s,\mathfrak d}_T-\varsigma)^+\big)^2\dd s ,
\]
with the jointly measurable version of $(s,\omega)\mapsto\xt^{n,s,\mathfrak d}_T$. As in Lemma~\ref{lem:twocopies}, $\Var(V^{n,\mathfrak d}_T|B)=\frac12\E[(V^{n,\mathfrak d}_T-V'^{n,\mathfrak d}_T)^2|B]$.

\emph{Step 3 (the lone pulses).}\phantomsection\label{prop:couplingdrift_proof_step_3} As in Step~2 of the proof of Proposition~\ref{prop:couplingmr}, $((x-\varsigma)^+)^2\ge\frac14\thr(x)$ for $x\ge0$, so $G^{\mathfrak d}_n\ge\frac14\tilde H^{\mathfrak d}_n$ with $\tilde H^{\mathfrak d}_n:=\varepsilon_n^{-1}\int_I\thr(\xt^{n,s,\mathfrak d}_T)\dd s$. By \eqref{eq:sandconf}, $\xt^{n,s,\mathfrak d}_T\ge\xt^{n,s,\lambda^+_{\mathfrak b}}_T$ a.s.\ for each $s$, hence, by Fubini's theorem for the jointly measurable versions, a.s.\ for a.e.\ $s\in I$. Since $\thr$ is nondecreasing, $\tilde H^{\mathfrak d}_n\ge\tilde H^{\lambda^+_{\mathfrak b}}_n$ a.s. Lemma~\ref{lem:pertmr} with $\lambda=\lambda^+_{\mathfrak b}\in[0,\lflat]$ gives, for all large $n$, $\PP(\tilde H^{\mathfrak d}_n>\frac14\Aflat)\ge\frac18\pflat$.

\emph{Step 4 (combination).}\phantomsection\label{prop:couplingdrift_proof_step_4} By Markov's inequality and Step~1, $\PP(p^{\mathfrak d}_n<\frac12)\le2\PP(V^{n,\mathfrak d}_T>\varsigma)\le8bK(T)/\y\le\frac1{16}\pflat$, since $b\le b_\flat=\pflat\y/(128K(T))$. So the event $\{\tilde H^{\mathfrak d}_n>\frac14\Aflat\}\cap\{p^{\mathfrak d}_n\ge\frac12\}$ has probability at least $\frac1{16}\pflat$, and on it $(p^{\mathfrak d}_n)^2G^{\mathfrak d}_n\ge\frac14\cdot\frac14\cdot\frac14\Aflat$. Hence $\E\Var(V^{n,\mathfrak d}_T|B)\ge b\Aflat\pflat/1024$, and Step~2 gives the display.

\emph{Step 5 (the limit).}\phantomsection\label{prop:couplingdrift_proof_step_5} The proof of Corollary~\ref{cor:jointmr} applies, with Lemma~\ref{lem:close} for $\mathfrak d$, which satisfies \eqref{eq:dbound} by \eqref{eq:dsandwich}, and with the replacement solution given by Lemma~\ref{lem:cmpdrift}(c) for the input $b\,k_n*\bar\iota_n$. The drift integral commutes with the indicator of the truncation event pathwise. So the laws of $(V^{n,\mathfrak d},V'^{n,\mathfrak d},B)$ are tight, and in every limit point $X$, $X'$ are nonnegative continuous adapted solutions of $X=bK+k*\mathfrak d(X)+k*(\sigma(X)\dd W)$, that is, of \eqref{eq:drift} with data $(0,\mathfrak b,1)$, since $b+\mathfrak d(x)=\mathfrak b(x)$ for $x\ge0$. By Step~1 the variables $(V^{n,\mathfrak d}_T-V'^{n,\mathfrak d}_T)^2$ are bounded in $L^2$, hence uniformly integrable, and the lower bound passes to the limit.
\end{proof}

\subsection{Results for the kernel \texorpdfstring{$t^{-\alpha}$}{t\textasciicircum(-alpha)}}

\begin{theorem}[General drifts]\label{thm:drift}
Let $\alpha\in(0,\frac12)$, $\xi\in[\frac12,\xi_*)$, $\nu>0$, let $\mathfrak b$ be a drift, and let $x_0\ge0$ with $(x_0,\mathfrak b(0))\ne(0,0)$. Then $\PU_\nu(x_0,\mathfrak b)$ fails. If $x_0=0$, then on some filtered space carrying a Brownian motion $B$ there are two solutions $X,X'$ with data $(0,\mathfrak b,\nu)$ and $\PP(X\ne X')>0$.
\end{theorem}

\noindent By Example~\ref{ex:drift}(i) this contains Theorem~\ref{thm:intro-general}. The proof for $x_0=0$ is by construction. For $x_0>0$ we list the places where the proof of Theorem~\ref{thm:N} uses the linear form of the drift, and the replacements.

\begin{proof}[Proof of Theorem~\ref{thm:drift} for $x_0=0$]
By Lemma~\ref{lem:scaldrift} with $\mu=1$ and $c=\nu^{-1/(1-\xi)}$ we may take $\nu=1$. By Lemma~\ref{lem:scaldrift} with $c=\mu^{-\mathfrak A}$ and $\mu\in(0,1]$, data $(0,\mathfrak b,1)$ become $(0,\mathfrak b^\mu,1)$ with $\mathfrak b^\mu(y)=\mu^{\gamma_\xi}\mathfrak b(\mu^{\mathfrak A}y)$, $\mathfrak b^\mu(0)=\mu^{\gamma_\xi}\mathfrak b(0)$ and $\lambda^\pm_{\mathfrak b^\mu}=\mu^{1-\alpha}\lambda^\pm_{\mathfrak b}$. Since $\gamma_\xi>0$ and $1-\alpha>0$, for small $\mu$ we have $\mathfrak b^\mu(0)\in(0,b_\flat]$, $\lambda^+_{\mathfrak b^\mu}\le\lflat$ and $\lambda^-_{\mathfrak b^\mu}\le\lambda^-_\flat$. Proposition~\ref{prop:couplingdrift} gives two solutions with data $(0,\mathfrak b^\mu,1)$ on one Brownian motion that differ with positive probability, and the inverse scaling, which is again of the form of Lemma~\ref{lem:scaldrift}, maps them to two such solutions with data $(0,\mathfrak b,1)$.
\end{proof}

\begin{proof}[Proof of Theorem~\ref{thm:drift} for $x_0>0$]
By Lemma~\ref{lem:scaldrift} with $\mu=1$ we may take $\nu=1$. Put $b:=\mathfrak b(0)\ge0$ and $\mathfrak d:=\mathfrak d_{\mathfrak b}$. Sections~\ref{subsec:fwdN}--\ref{subsec:proofN} apply with the following replacements, in which $\lambda^\pm$ of those sections become $\lambda^\pm_{\mathfrak b}$ (Example~\ref{ex:drift}(i)).
\begin{enumerate}[label=(D\arabic*)]
\item\label{D1} \emph{Markovian inputs.} Lemmas~\ref{lem:D} and~\ref{lem:W} and the remark after Lemma~\ref{lem:W} are replaced by Lemma~\ref{lem:cmpdrift} and the paragraph on configurations after it, \eqref{eq:mono} is replaced by \eqref{eq:monodrift}.
\item\label{D2} \emph{Forward curves} (Lemma~\ref{lem:F}). In \eqref{eq:Fhat} the term $-\lambda\int_0^tk(t+s-r)X_r\dd r$ is replaced by $\int_0^tk(t+s-r)\mathfrak d(X_r)\dd r$, and in (i) $-\lambda X_r\dd r$ by $\mathfrak d(X_r)\dd r$. The proof of (i)--(iii) is unchanged, since $\mathfrak d(X)$ is continuous and $|\mathfrak d(X)|\le\bar\lambda_{\mathfrak b}X$. In (ii), $|\lambda|$ is replaced by $\bar\lambda_{\mathfrak b}$. In (iv), $\dd A_r=(b+\mathfrak d(X_r))\dd r+\sigma(X_r)\dd B_r$. The term $\int_t^{t+s}k(t+s-r)\mathfrak d(X_r)\dd r$ is at most $\lambda^-_{\mathfrak b}\int_t^{t+s}k(t+s-r)X_r\dd r$ by \eqref{eq:dsandwich}, and the exchange of integrals in the $\dd r$ part uses Fubini's theorem instead of Tonelli's theorem, since $\mathfrak d(X)$ is bounded on $[0,t]$. So (iv) holds with $\lambda^-_{\mathfrak b}$ in place of $\lambda^-$.
\item\label{D3} \emph{Part~A on a unit interval} (Proposition~\ref{prop:A}). The hypothesis on $\lambda$ is replaced by $\lambda^+_{\mathfrak b}\le\lflat$ and $\lambda^-_{\mathfrak b}\le\lambda^-_\flat$. In Step~0, Lemma~\ref{lem:close} is applied with $\mathfrak d$, and in the framework of \cite{Kur07} the term $-\lambda(k*X)(t)$ is replaced by $(k*\mathfrak d(X))(t)$, which is a continuous functional of $X\in C([0,\infty))$ by dominated convergence, since $\mathfrak d$ is continuous and $k\in L^1_{\rm loc}$. In Step~1, $V^n:=\Phi^{\gamma_n,\mathfrak d}_n(\Pi_n,B)$. In Step~2, by \eqref{eq:sandconf}, $V^n\le\Phi^{\gamma_n,-\lambda^-_{\mathfrak b}}_n(\Pi_n,B)$ and $\Phi^{\gamma_n,\mathfrak d}_n(\Pi_n+\delta_r,B)\le\Phi^{\gamma_n,-\lambda^-_{\mathfrak b}}_n(\Pi_n+\delta_r,B)$, and Step~2 for $\lambda=-\lambda^-_{\mathfrak b}$ gives the two bounds. In Step~3 the replacement solution is the solution of Lemma~\ref{lem:cmpdrift}(c), and Lemma~\ref{lem:close} is applied with $\mathfrak d$. In Step~5 the lone pulses are $\xt^{n,r,\mathfrak d}$ and the add-one bound uses \eqref{eq:monodrift}. In Steps~6 and~7, let $\tilde H^{(t),+}_n$ be $\tilde H^{(t)}_n$ with $\xt^{n,r,\lambda^+_{\mathfrak b}}$ in place of $\xt^{n,r,\mathfrak d}$. By \eqref{eq:sandconf} and the monotonicity of $\thr$, $\tilde H^{(t)}_n\ge\tilde H^{(t),+}_n$ a.s.. Step~6 applies to $\tilde H^{(t),+}_n$ with $\lambda=\lambda^+_{\mathfrak b}\in[0,\lflat]$, and in Step~7 the event $\{\tilde H^{(t)}_n>\frac14\Aflat\}$ is replaced by its subset $\{\tilde H^{(t),+}_n>\frac14\Aflat\}$.
\item\label{D4} \emph{Part~A} (Corollary~\ref{cor:A}). $s_\lambda$ is replaced by
\[
s_{\mathfrak b}:=\min\big((\lflat/\lambda^+_{\mathfrak b})^{1/(1-\alpha)},(\lambda^-_\flat/\lambda^-_{\mathfrak b})^{1/(1-\alpha)}\big),
\]
with the convention $c/0:=\infty$. Lemma~\ref{lem:scaldrift} with $\mu=s$ and $c=s^{-\mathfrak A}$ replaces Lemma~\ref{lem:scalmr}(b): the rescaled drift has $\lambda^\pm=s^{1-\alpha}\lambda^\pm_{\mathfrak b}$, which satisfy the hypothesis of \ref{D3} for $s\le s_{\mathfrak b}$.
\item\label{D5} \emph{Part~B} (Lemma~\ref{lem:win1}, Proposition~\ref{prop:B}). The control is $\mathfrak u'_r:=\big(\phi(r-\tau)-\mathfrak d(X_r)\big)/\sigma(X_r)$ on the same set. Before $\tau'$, $|\mathfrak d(X)|\le\bar\lambda_{\mathfrak b}X\le2\bar\lambda_{\mathfrak b}\mathfrak a_{\rm in}$, so the bound of Lemma~\ref{lem:win1} holds with $\bar\lambda_{\mathfrak b}$ in place of $|\lambda|$. In Step~3 of the proof of Lemma~\ref{lem:win1}, the claim becomes $\int_\tau^{\tau+v}k(\tau+v-r)\sigma(X_r)\dd B_r=\int_\tau^{\tau+v}k(\tau+v-r)(\phi(r-\tau)-\mathfrak d(X_r))\dd r+\mathcal Z(v)$, with the same proof, and the drift terms $\int_\tau^{\tau+v}k(\tau+v-r)\mathfrak d(X_r)\dd r$ cancel in Lemma~\ref{lem:F}(i), which gives $X_{\tau+v}=\hat{\mathsf F}(v)+f(v)+\mathcal Z(v)$ as before.
\item\label{D6} \emph{Proof of Theorem~\ref{thm:N}.} $\lambda^-$ is replaced by $\lambda^-_{\mathfrak b}$ and $s_\lambda$ by $s_{\mathfrak b}$. In the case $x_0=0$ (which is also covered by the first part of the proof), $\E X_s=bK(s)+(k*\E\mathfrak d(X))(s)\le bK(s)+\lambda^-_{\mathfrak b}(k*\E X)(s)$ by \eqref{eq:dsandwich}. In the case $x_0>0$, Lemma~\ref{lem:F}(iv) is used in the form of \ref{D2}, and the rest of the argument is unchanged.
\end{enumerate}
With these replacements the proof of Theorem~\ref{thm:N} shows that $\PU_1(x_0,\mathfrak b)$ fails.
\end{proof}

\subsection{Completely monotone kernels}

\begin{theorem}[General kernels and drifts]\label{thm:generaldrift}
Let $k$ satisfy (RV) and let $\xi\in[\frac12,1)$ satisfy ($\Theta_\xi$). There are $b_0,\lambda_0>0$, depending only on $(k,\xi)$, such that for every $\nu>0$ and every drift $\mathfrak b$ with $0<\mathfrak b(0)\le b_0\nu^{1/(1-\xi)}$ and $\bar\lambda_{\mathfrak b}\le\lambda_0$, the equation
\[
X_t=\int_0^tk(t-s)\,\mathfrak b(X_s)\dd s+\nu\int_0^tk(t-s)\,\sigma(X_s)\dd B_s
\]
has, on some filtered space with a Brownian motion, two nonnegative continuous solutions that differ with positive probability.
\end{theorem}

\begin{proof}
By Lemma~\ref{lem:scaldrift} with $\mu=1$ and $c=\nu^{-1/(1-\xi)}$, which holds for every kernel, the data $(0,\mathfrak b,\nu)$ become $(0,\mathfrak b_{c,1},1)$ with $\mathfrak b_{c,1}(0)=c\,\mathfrak b(0)\le b_0$ and $\lambda^\pm_{\mathfrak b_{c,1}}=\lambda^\pm_{\mathfrak b}$. So we may take $\nu=1$. Fix $T$ and family~G as in the proof of Theorem~\ref{thm:general}, and $\y\in(0,\yzero/2]$. We run Sections~\ref{subsec:meanrev} and~\ref{sec:drift} with the replacements (G1)--(G8) and the following ones.
\begin{enumerate}[label=(G\arabic*$'$)]
\item In Lemma~\ref{lem:mrK}(d), $C_D(T):=\sup_{t\le T}(k*k)(t)$, which is finite since $(k*k)(t)\le\int_0^tk^2$ by the Cauchy--Schwarz inequality and $k\in L^2_{\rm loc}$ (Lemma~\ref{lem:K2}(a)). The proof of Lemma~\ref{lem:mrK}(d) uses only $k_n\le k$ and $\E\xt^{n,s}_r=\varepsilon_np_n(r-s)\le\varepsilon_n(k*\iota_n)(r-s)$, and then $\int_0^\infty\iota_n(w)(k*k)(T-s-w)\dd w\le C_D(T)$.
\item The constants $\Aflat$, $\pflat$, $\lflat$, $b_\flat$, $\lambda^-_\flat$ of Section~\ref{subsec:meanrev} are defined with $\mathsf B_{\rm g}$ (at the level $\y$, by (G6)) in place of $\Bone$, $\Phisharp(u)$ from (G7), and $C_D(T)$ from the previous item. Lemma~\ref{lem:pertmr} then holds verbatim: its proof uses \Qone{} at the level $2\y$ (by (G5)), \Mone{} (by (G6)), \MPb{} (by (G7)) and Lemma~\ref{lem:mrK}(d).
\item Lemma~\ref{lem:H5growth} holds verbatim, with the constants of (G1) in Lemma~\ref{lem:apriori}(d). Its proof uses only $k_n\le k$ and $\lambda^-K(T)\le\frac12$.
\item Corollary~\ref{cor:jointmr} and Step~5 of Proposition~\ref{prop:couplingdrift} use Lemma~\ref{lem:close}, which applies by (G1).
\end{enumerate}
Proposition~\ref{prop:couplingdrift} then holds for family~G, and gives the claim with $b_0:=b_\flat$ and $\lambda_0:=\min(\lflat,\lambda^-_\flat)$.
\end{proof}

\noindent For the linear drift $b-\lambda x$, Theorem~\ref{thm:generaldrift} gives non-uniqueness for completely monotone kernels with (RV) and ($\Theta_\xi$), for $0<b\le b_0\nu^{1/(1-\xi)}$ and $|\lambda|\le\lambda_0$. Without scaling in time, neither the size of the drift nor the nonzero initial value can be removed by this method (Section~\ref{sec:discussion}).

\begin{remark}[What the class needs]\label{rem:drift}
(i) The lower bound $\mathfrak b(x)\ge\mathfrak b(0)-\lambda^+_{\mathfrak b}x$ gives the lower lone pulses (Step~3 of the proof of Proposition~\ref{prop:couplingdrift} and \ref{D3}). The one-sided Lipschitz bound from above gives comparison (Lemma~\ref{lem:cmpdrift}(b)), the moment bounds through the upper sandwich, and the forward curve bound (\ref{D2}). Together the two bounds give the two-sided bound $|\mathfrak d_{\mathfrak b}(x)|\le\bar\lambda_{\mathfrak b}|x|$, which is used in Lemma~\ref{lem:apriori}(a), in the existence part of Lemma~\ref{lem:cmpdrift}(c), in Lemma~\ref{lem:close}, and in Part~B (\ref{D5}). (ii) The class is invariant under the scaling of Lemma~\ref{lem:scaldrift}, with $\lambda^\pm_{\mathfrak b}$ scaling like the coefficient $\lambda$ of a linear drift. For $k=t^{-\alpha}$ this scaling reduces all drifts to small ones. (iii) The condition $\mathfrak b(0)\ge0$ is the condition $b\ge0$ of \eqref{eq:general}. It gives the positivity condition \eqref{eq:pos} for the inputs $x_0+\mathfrak b(0)K_n$, hence nonnegative solutions, and it is the immigration intensity $\mathfrak b(0)/\varepsilon_n$ of the scheme. (iv) The proofs use only the continuity of $\mathfrak b$ and the finiteness of $\lambda^\pm_{\mathfrak b}$, through \eqref{eq:dsandwich}. The Lipschitz constant itself does not enter. All results of this section therefore extend to continuous $\mathfrak b$ with $\mathfrak b(0)\ge0$ and $\lambda^\pm_{\mathfrak b}<\infty$. Such $\mathfrak b$ need not be Lipschitz and an example is $\mathfrak b(x)=b-c\sqrt{(x-1)^+}$ with $c>0$.
\end{remark}


\section{The endpoint}\label{sec:endpoint}

At $\xi=\xi_*$ the window of Lemma~\ref{lem:window} is empty, and Theorem~\ref{thm:main} says nothing. This section shows that the emptiness is not an artefact of the power-law levels $u\ell^\kappa$: no choice of levels at the dyadic lags keeps both bounds of the argument bounded at $\xi_*$. The statement concerns the two \emph{bounds} (the union bound of Theorem~\ref{thm:M1}(b) and the pair integral of Theorem~\ref{thm:MP}), not the quantities $\beta_n$ and $\Phi^\sharp_n$ themselves.

\noindent\emph{General marks.} Let $N\ge1$, $\ell_k=2^{-k}\ell_0$, and levels $\m_1,\dots,\m_N>0$. The mark $\bigcap_{k=1}^N\{S(\ell_k)\ge\m_k\}$ implies, since $S$ is nondecreasing, $S(r)\ge\bar\m_k:=\max_{k\le j\le N}\m_j$ for $r\ge\ell_k$, which is the best lower bound on $S(r)$, $r\in[\ell_k,\ell_{k-1})$, that the mark gives. Put
\[
\mathcal A_N:=\sum_{k=1}^N\m_k^{1-\xi}\ell_k^{\xi+\alpha-\frac32},\qquad\mathcal J_N:=\sum_{k=1}^N\bar\m_k^{-\xi}\ell_k^{\xi+\frac12} .
\]
By Theorem~\ref{thm:M1}(a), the union bound of Theorem~\ref{thm:M1}(b) for this mark is
\[
\frac{\Aone\hat\varepsilon_n}\y\sum_{k=1}^N\m_k^{1-\xi}\ell_k^{\xi+\alpha-\frac32}=\frac{\Aone\hat\varepsilon_n}\y\mathcal A_N .
\] If the proof of Theorem~\ref{thm:MP} is run with this mark, the level function is $\bar\m_k$ on $[\ell_k,\ell_{k-1})$, and since $r^{\xi-\frac12}$ is nondecreasing and $\ell_{k-1}-\ell_k=\ell_k$, $\int_{\ell_N}^{\ell_0}\m(r)^{-\xi}r^{\xi-\frac12}\dd r\ge\mathcal J_N$.

The next proposition shows that $\mathcal A_N$ and $\mathcal J_N$ cannot both stay bounded at $\xi_*$.

\begin{proposition}[H\"older obstruction]\label{prop:obstruction}
For all $N$ and all levels,
\[
\sum_{k=1}^N\ell_k^{\frac12-\xi(1-\alpha)}\le\big(c_\xi\,\mathcal A_N\big)^\xi\,\mathcal J_N^{1-\xi},\qquad c_\xi:=\big(1-2^{-(\frac32-\xi-\alpha)}\big)^{-1}.
\]
In particular, at $\xi=\xi_*$ the left side equals $N$, so $\max(c_\xi\mathcal A_N,\mathcal J_N)\ge N$. Along the family, $N=J_n\sim\log_2(T/(4\etan))\to\infty$, and the two bounds cannot both stay bounded. For $\xi>\xi_*$ the left side is at least $\ell_N^{-(\xi(1-\alpha)-\frac12)}$, which grows polynomially in $1/\etan$. For $\xi<\xi_*$ the left side is bounded in $N$, consistent with Lemma~\ref{lem:window}.
\end{proposition}

\begin{proof}
\emph{Idea.} Each term on the left is a geometric mean of a cost term and a pair term, up to a factor that decays geometrically in the distance between $k$ and the lag $j(k)$ at which the level $\bar\m_k$ is attained. H\"older's inequality concludes.

For $k\le N$ choose $j(k)\in[k,N]$ with $\bar\m_k=\m_{j(k)}$, and put $\mathsf a_j:=\m_j^{1-\xi}\ell_j^{\xi+\alpha-\frac32}$, $b_k:=\bar\m_k^{-\xi}\ell_k^{\xi+\frac12}$, $\theta:=\frac32-\xi-\alpha>0$ and $x_k:=\mathsf a_{j(k)}2^{-\theta(j(k)-k)}$. Since $\ell_{j}=2^{-(j-k)}\ell_k$, $\ell_{j(k)}^{\xi(\xi+\alpha-\frac32)}=\ell_k^{\xi(\xi+\alpha-\frac32)}2^{\xi\theta(j(k)-k)}$, so
\[
x_k^\xi b_k^{1-\xi}=\m_{j(k)}^{\xi(1-\xi)}\bar\m_k^{-\xi(1-\xi)}\,\ell_k^{\xi(\xi+\alpha-\frac32)+(1-\xi)(\xi+\frac12)}=\ell_k^{\frac12-\xi(1-\alpha)},
\]
because $\xi(\xi+\alpha-\frac32)+(1-\xi)(\xi+\frac12)=\frac12-\xi(1-\alpha)$. H\"older's inequality with exponents $\frac1\xi$ and $\frac1{1-\xi}$ gives $\sum_kx_k^\xi b_k^{1-\xi}\le(\sum_kx_k)^\xi(\sum_kb_k)^{1-\xi}$. Finally $\sum_kx_k=\sum_j\mathsf a_j\sum_{k\le j:\,j(k)=j}2^{-\theta(j-k)}\le c_\xi\sum_j\mathsf a_j$. The remaining claims follow from $\frac12-\xi(1-\alpha)=0$, $<0$, $>0$ for $\xi=\xi_*$, $\xi>\xi_*$, $\xi<\xi_*$.
\end{proof}

\noindent\emph{Two variants.} (i) Using lags only down to some $\ell_N\gg\etan$ does not help: the short-gap term $\ell_N/\varepsilon_n$ in the proof of Theorem~\ref{thm:MP} then blows up. (ii) If the tail bound of Lemma~\ref{lem:tail} is capped at $1$ in the pair estimate, a lag $k$ at which the cap is active still contributes at least $\ell_k/\varepsilon_n\ge1$ to the (normalised) pair bound, since $\ell_k\ge\etan=\varepsilon_n$. Applying the proposition to the remaining lags gives, at $\xi=\xi_*$, $\max(c_\xi\mathcal A_N,\mathcal J^{\rm cap}_N)\ge N/2$ for the capped pair sum $\mathcal J^{\rm cap}_N$.

\begin{remark}[Interpretation]\label{rem:endpoint}
\begin{enumerate}[label=(\roman*)]
\item \emph{Scale criticality.} At $\xi=\xi_*$, $\gamma_\xi=0$, and Lemma~\ref{lem:scal}(b) maps data $(b,1)$ to themselves: the equation is invariant under $X\mapsto\mu^{-(1-\alpha)}X_{\mu\cdot}$. Heuristically, over a time $h$ the drift moves a solution started at $0$ to $x\approx bh^{1-\alpha}$, and the noise at that level moves it by $x^\xi h^H$ and the ratio is $b^{\xi-1}h^{-(1-\xi)\gamma_\xi}$. So the noise dominates the drift at small scales iff $\xi<\xi_*$, and at $\xi_*$ every dyadic scale contributes equally. Proposition~\ref{prop:obstruction} is the trace of this in the argument: each lag contributes $\ell_k^{\frac12-\xi(1-\alpha)}=1$.
\item \emph{Calibration at $\alpha=0$.} For $\alpha=0$, $\xi_*=\frac12$, and the proposition reduces to $N\le(c\mathcal A_N)^{1/2}\mathcal J_N^{1/2}$. In this Markovian (Feller) situation, pathwise uniqueness holds by the Yamada--Watanabe theorem \cite{YW}. There the obstruction is genuine, not an artefact.
\item \emph{The tail exponent.} The obstruction is computed with the H\"older-type tail $\PP(S(t)\ge u)\le \cS\varepsilon u^{-\xi}t^{\xi-\frac12}$ of Lemma~\ref{lem:tail}. A sharper tail would not help at the endpoint if it is scale-consistent: by the scaling of Lemma~\ref{lem:scal}, an immigrant tail $\varepsilon u^{-p}$ linear in the mass on all scales must have $p=\frac{\alpha+\mathfrak A}{1+\mathfrak A}$ ($\mathfrak A=\frac H{1-\xi}$), and the corresponding window $\frac{1-\alpha}{1-p}<\kappa<\frac1p$ (cost terms $\m^{1-p}\ell^{\alpha-1}$, pair integrand $\m(r)^{-p}$) is nonempty iff $p<\frac1{2-\alpha}$, i.e.\ $(\alpha+\mathfrak A)(2-\alpha)<1+\mathfrak A$, i.e.\ $(1-\alpha)(\mathfrak A-(1-\alpha))<0$, i.e.\ $\gamma_\xi>0$, so it is again empty exactly from $\xi_*$ on. (The statement is heuristic: we have not proved a tail of this form.)
\end{enumerate}
\end{remark}

\subsection{\texorpdfstring{An immigration criterion}{An immigration criterion}}

The coupling argument of Section~\ref{sec:coupling} uses the restriction $\xi<\xi_*$ only through Lemma~\ref{lem:Hmacro}. Everything else (Sections~\ref{sec:markov}--\ref{sec:variance}, Lemma~\ref{lem:twocopies}, Proposition~\ref{prop:jointclose}) holds for all $\xi\in[\frac12,1)$, except that the final scaling to all data needs $\gamma_\xi\ne0$. This gives a criterion in terms of lone immigrants alone, and, with \cite[Thm.~1.1]{MS}, a statement about lone immigrants above the threshold.

\begin{theorem}[Immigration criterion]\label{thm:seedcrit}\label{thm:immcrit}
Let $\xi\in[\frac12,1)$, $\y>0$, $(k_n)$ family~B, $\varepsilon_n=\etan$, $w_n=\etan^2$, and $H_n$ as in Section~\ref{sec:variance}.
\begin{enumerate}[label=(\alph*)]
\item If there are $c,p>0$ with $\PP(H_n\ge c)\ge p$ for infinitely many $n$, then for every $b\in(0,p\y/(8K(T))]$ pathwise uniqueness fails for \eqref{eq:main} with data $(b,1)$. By Lemma~\ref{lem:scal}(a) it then fails for all $(b,\nu)$ with $b\le\nu^{1/(1-\xi)}p\y/(8K(T))$. If moreover $\xi\ne\xi_*$, it fails for all $b,\nu>0$.
\item If pathwise uniqueness holds for \eqref{eq:main} with data $(b_j,1)$ for a sequence $b_j\downarrow0$, then $H_n\to0$ in probability.
\end{enumerate}
\end{theorem}

\begin{proof}
(a) Let $S$ be the infinite set of such $n$, $b\le p\y/(8K(T))$ and $\varsigma:=\y/2$. As in the proof of Proposition~\ref{prop:varlb}: $b(p^\varsigma_n)^2G^\varsigma_n\le\Var(V^n_T|B)$ (Corollary~\ref{cor:lb}), $G^\varsigma_n\ge\frac14H_n$, and $\PP(p^\varsigma_n<\frac12)\le4bK(T)/\y\le\frac12p$. On $\{H_n\ge c\}\cap\{p^\varsigma_n\ge\frac12\}$, of probability at least $\frac12p$ for $n\in S$, $(p^\varsigma_n)^2G^\varsigma_n\ge\frac1{16}c$. So $\E(V^n_T-V'^n_T)^2=2\E\Var(V^n_T|B)\ge\frac1{16}bcp$ for $n\in S$ (Lemma~\ref{lem:twocopies}). By Proposition~\ref{prop:jointclose} a subsequence of $S$ converges in law to two solutions $(X,X')$ on one Brownian motion, and by uniform integrability (Proposition~\ref{prop:H5}) $\E(X_T-X'_T)^2\ge\frac1{16}bcp>0$. If $\xi\ne\xi_*$, then $\gamma_\xi\ne0$ and $\{\mu^{\gamma_\xi}b:\mu>0\}=(0,\infty)$, so Lemma~\ref{lem:scal}(b),(a) reach all data.
(b) If not, there are $c,p>0$ with $\PP(H_n\ge c)\ge p$ for infinitely many $n$. Choose $j$ with $b_j\le p\y/(8K(T))$ and apply (a).
\end{proof}

\begin{corollary}[Lone immigrants above the threshold]\label{cor:above}
Let $\xi\in(\xi_*,1)$ and $\y\in(0,\yzero]$. Then $H_n\to0$ in probability, while $\mu_*\le\E H_n\le\y K(T)$ for $n\ge n_5$. Consequently, $\E H_n^2\to\infty$.
\end{corollary}

\begin{proof}
$\sigma(x)=(x^+)^\xi$ is H\"older continuous of order $\xi\in(\frac1{2(1-\alpha)},1)$ and the drift density $b$ is bounded and continuous, so \cite[Thm.~1.1]{MS} gives pathwise uniqueness for \eqref{eq:main} with data $(b,1)$, for every $b>0$, with initial value $0$. Theorem~\ref{thm:seedcrit}(b) gives $H_n\to0$ in probability. The bounds on $\E H_n$ are Proposition~\ref{prop:EH}, whose proof (Proposition~\ref{prop:Q1}) does not use $\xi<\xi_*$. If $\E H_n^2$ stayed bounded along a subsequence, $(H_n)$ would be uniformly integrable along it, and $H_n\to0$ in probability would give $\E H_n\to0$ along it, contradicting $\E H_n\ge\mu_*>0$.
\end{proof}

\noindent Thus, above the threshold, the mean of the counting functional of lone immigrants stays bounded below, but it is carried by events of vanishing probability. The mark is designed to exclude such events below the threshold. At the endpoint, Theorem~\ref{thm:seedcrit} gives a one-sided criterion in terms of lone immigrants: \emph{either $H_n\to0$ in probability, or pathwise uniqueness fails for all sufficiently small $b$.} By Proposition~\ref{prop:obstruction}, dyadic mass-profile marks cannot decide which. The proof of Theorem~\ref{thm:seedcrit}(a) uses no scaling for small $b$. It applies to the kernels of Section~\ref{sec:general}, with family~G and a horizon $T\le\min(T_{\rm ker},T_L,1)$ in place of the fixed horizon $T$ above, by (G1)--(G4).


\section{Discussion and open problems}\label{sec:discussion}

This section records what we expect at the endpoint and lists questions that the paper leaves open. Statements in this section that are not proved are labelled as conjectures or questions.

\subsection{The endpoint}

We record what we expect, with the caveat that the evidence is indirect.

\medskip\noindent\textbf{Conjecture.} \emph{For $\alpha\in(0,\frac12)$ and $\xi=\xi_*=\frac1{2(1-\alpha)}$, pathwise uniqueness holds for \eqref{eq:main}.}

\medskip\noindent The evidence: the endpoint is scale-critical (Remark~\ref{rem:endpoint}(i)). At $\alpha=0$ the corresponding endpoint $\xi=\frac12$ is on the uniqueness side (Yamada--Watanabe), and the present method fails there for a structural reason (Proposition~\ref{prop:obstruction}), as it does at $\alpha=0$. The evidence against certainty: a failure of one method is not a proof of uniqueness, and the proof of \cite[Thm.~1.1]{MS} requires a strict inequality. For the stochastic heat equation, pathwise uniqueness holds for H\"older exponents above $\frac34$ \cite{MP11} and fails for $\sigma(u)=|u|^\gamma$, $\gamma<\frac34$ \cite{MMP14} (there with zero initial condition, a nonzero solution coexisting with $u\equiv0$). We do not know the status of the endpoint there either. By Theorem~\ref{thm:seedcrit}, the conjecture implies that $H_n\to0$ in probability at $\xi=\xi_*$.

\medskip\noindent\textbf{A speculative general picture.} For kernels with (RV) and $\sigma(x)=(x^+)^\xi$, Theorem~\ref{thm:general} and Proposition~\ref{prop:obstructionK} suggest that pathwise uniqueness holds if and only if $\int_0^1t^{-1/2}K(t)^{-\xi}\dd t=\infty$. This equivalence is consistent with \cite[Thm.~1.1]{MS} for $t^{-\alpha}$ (and, formally, with Yamada--Watanabe for $k\equiv1$, $K(t)=t$, which is outside (RV)), and it would make the outcome at the Mytnik--Salisbury exponent depend on logarithmic corrections to the kernel (Corollary~\ref{cor:log}). We have proved only the non-uniqueness half for small data, and we do not know of uniqueness results that cover the kernels of Corollary~\ref{cor:log}.

\medskip\noindent\textbf{Question (Osgood-type moduli).} At $\alpha=0$ the classical sufficient condition is of Osgood type: pathwise uniqueness holds whenever $|\sigma(x)-\sigma(y)|\le\rho(|x-y|)$ with $\int_{0+}\rho(x)^{-2}\dd x=\infty$ \cite{YW}. The scaling heuristic of Remark~\ref{rem:endpoint}(i) suggests the analogous condition $\int_{0+}\rho(x)^{-1/\xi_*}\dd x=\infty$ for the kernel $t^{-\alpha}$, that is, $\int_{0+}\rho(x)^{-2(1-\alpha)}\dd x=\infty$. For $\rho(x)=x^\xi$ this integral diverges if and only if $\xi\ge\xi_*$. Is this condition sufficient for pathwise uniqueness? Is its failure, for $\rho(x)=x^{\xi_*}\ell(x)$ with $\ell$ slowly varying and $\ell(0+)=\infty$, accompanied by non-uniqueness? We have not checked whether the argument of this paper extends to such moduli.

\subsection{Further open problems}

\begin{enumerate}[label=(\arabic*)]
\item \emph{Other Markovian approximations.} The two solutions of Theorem~\ref{thm:main} are limits of the scheme built on family~B (Lemma~\ref{lem:famB}), which uses \Ponef{} and \Ptwo. We do not know whether the standard multi-factor approximations used for rough volatility \cite{AJE19}, with the same immigration scheme, also produce two different limits.
\item \emph{A constructive proof for $x_0>0$.} For $x_0>0$, Theorem~\ref{thm:N} is proved by contradiction (Remark~\ref{rem:x0}(iv)), and it does not exhibit two solutions on one Brownian motion. A construction would require a separation mechanism for a scheme that is not small at the final time.
\item \emph{Superlinear mean reversion.} Drifts such as $b-cx^2$ are not in the class of Definition~\ref{def:drift}, since $\lambda^+_{\mathfrak b}=\infty$. We expect that Theorem~\ref{thm:drift} extends to drifts that are one-sided Lipschitz from above and bounded below by a line on every bounded interval. The argument would localise at the exit time from a large level. The immigrants that matter stay below a fixed level with high probability, and Part~B uses the drift only in a bounded tube. We have not checked the moment bounds and the closedness under such a localisation, so the extension remains heuristic.
\item \emph{Uniqueness in law.} The proofs do not use uniqueness in law, and we do not know whether it holds for \eqref{eq:general} with $\xi\in(\frac12,\xi_*)$. For $\xi=\frac12$ it follows from the affine structure of the equation.
\item \emph{All data for general kernels.} Theorem~\ref{thm:general} gives non-uniqueness only for $b\le b_0\nu^{1/(1-\xi)}$, because scaling is not available. It also does not cover nonzero initial values, and Theorem~\ref{thm:generaldrift} covers only small drifts. Part~A of Section~\ref{sec:nonzero} uses the scaling of Lemma~\ref{lem:scalmr} to pass from unit to short time intervals.
\end{enumerate}

\appendix

\section{\texorpdfstring{General estimates for Volterra equations}{General estimates for Volterra equations}}\label{app:general}

This appendix collects the analytic tools used throughout: a singular Gr\"onwall inequality (Lemma~\ref{lem:VG}), an $L^2$ bound on kernel increments (Lemma~\ref{lem:kinc}), a priori moment bounds (Lemma~\ref{lem:apriori}), and a closedness theorem for finitely many Volterra equations driven by one Brownian motion (Lemma~\ref{lem:close}). They are stated for a class of kernels that contains $k=t^{-\alpha}$, its Markovian approximations $k_n$ (Definition~\ref{def:family}), and the completely monotone kernels of Section~\ref{sec:general}. Moments uniform along the family cannot be obtained from the explicit second-moment formula of the affine case $\xi=\frac12$. They follow instead from the Gr\"onwall inequality of Lemma~\ref{lem:VG}. Throughout, $\sigma(x)=(x^+)^\xi$. Besides \eqref{eq:sigma}, the proofs use only $\sigma(x)^2\le x+x^2$ and $\sigma(x)^4\le x^2+x^4$ for $x\ge0$, which hold because $2\xi\in[1,2)$.

\emph{Kernel bounds.} Let $\mathfrak h\in(0,\frac12)$, $\mathfrak C>0$ and $R\in(0,\infty]$. A measurable function $\tilde k:(0,\infty)\to[0,\infty)$ satisfies $(\mathrm K_{\mathfrak h,\mathfrak C})$ on $(0,R]$ if
\begin{equation}\label{eq:Kbound}
\tilde k(t)^2\le\mathfrak C\,t^{2\mathfrak h-1}\qquad\text{for all }t\in(0,R]\cap(0,\infty).
\end{equation}
For finite $R$ we put $\mathsf Q_R:=\mathfrak C R^{2\mathfrak h}/(2\mathfrak h)$, so that $\int_0^R\tilde k^2\le\mathsf Q_R$, and $\mathsf K_R:=\mathfrak C^{1/2}R^{\mathfrak h+\frac12}/(\mathfrak h+\frac12)$ and $\mathfrak K_R:=\mathfrak C^{1/2}R^{\frac12-\mathfrak h}$, so that $\int_0^R\tilde k\le\mathsf K_R$ and $\tilde k(t)\le\mathfrak C^{1/2}t^{\mathfrak h-\frac12}\le\mathfrak K_R\,t^{2\mathfrak h-1}$ for $t\in(0,R]$. The kernel $k=t^{-\alpha}$, and every $k_n$ of a sequence with \Pone, satisfy $(\mathrm K_{H,1})$ on $(0,\infty)$. For them, $\mathsf Q_R=Q_R$. In Section~\ref{sec:general}, $k$ and the $k_n$ satisfy $(\mathrm K_{\frac12-a,\,\mathfrak c_{\rm ker}^2R^{2a}})$ on $(0,R]$ for every $R\ge1$ (Lemma~\ref{lem:K2}(a)).

\emph{Mittag-Leffler functions.} For $\mathfrak h\in(0,\frac12)$ and $c>0$ put
\[
r^{\mathfrak h}_c(t):=\sum_{j\ge1}\frac{(c\,\Gamma(2\mathfrak h))^j\,t^{2\mathfrak hj-1}}{\Gamma(2\mathfrak hj)}\quad(t>0),\qquad\mathsf E^{\mathfrak h}_c(R):=1+\int_0^Rr^{\mathfrak h}_c=\sum_{j\ge0}\frac{(c\,\Gamma(2\mathfrak h)R^{2\mathfrak h})^j}{\Gamma(2\mathfrak hj+1)} .
\]
For the exponent of $k=t^{-\alpha}$ we write $r_c:=r^H_c$ and $\mathsf E_c:=\mathsf E^H_c$.

\subsection{Gr\"onwall inequality and kernel increments}

\begin{lemma}[Volterra--Gr\"onwall]\label{lem:VG}
Let $\mathfrak h\in(0,\frac12)$ and $c>0$. The series defining $r^{\mathfrak h}_c$ converges uniformly on compact subsets of $(0,\infty)$, $r^{\mathfrak h}_c$ is continuous and positive, and $\mathsf E^{\mathfrak h}_c(R)<\infty$ for every $R$. Let $R>0$ and $u,f:[0,R]\to[0,\infty)$ be bounded and measurable, with
\[
u(t)\le f(t)+c\int_0^t(t-r)^{2\mathfrak h-1}u(r)\dd r\qquad(t\in[0,R]).
\]
Then $u(t)\le f(t)+\int_0^tr^{\mathfrak h}_c(t-r)f(r)\dd r$ for $t\in[0,R]$. In particular, if $f\le F$ on $[0,R]$ for a constant $F$, then $u\le F\,\mathsf E^{\mathfrak h}_c(R)$ on $[0,R]$.
\end{lemma}

\begin{proof}
\emph{The series.} By Stirling's formula, $\Gamma(2\mathfrak hj)^{1/j}\to\infty$ as $j\to\infty$, so $\sum_{j\ge1}z^j/\Gamma(2\mathfrak hj)$ converges uniformly on compact subsets of $[0,\infty)$. The $j$-th term of $r^{\mathfrak h}_c(t)$ is $t^{-1}(c\,\Gamma(2\mathfrak h)t^{2\mathfrak h})^j/\Gamma(2\mathfrak hj)$, so the series defining $r^{\mathfrak h}_c$ converges uniformly on compact subsets of $(0,\infty)$, and $r^{\mathfrak h}_c$ is continuous and positive. Since $\int_0^Rt^{2\mathfrak hj-1}\dd t=R^{2\mathfrak hj}/(2\mathfrak hj)$ and $2\mathfrak hj\,\Gamma(2\mathfrak hj)=\Gamma(2\mathfrak hj+1)$, integrating term by term (Tonelli's theorem) gives the series for $\mathsf E^{\mathfrak h}_c(R)$, which converges for the same reason.

\emph{The inequality.} Extend $u$ and $f$ by $0$ to $[0,R+1)$. The hypothesis then holds on $[0,R+1)$, and $u,f$ are nonnegative and integrable there. The generalized Gr\"onwall inequality of Ye, Gao and Ding \cite[Theorem~1]{YGD07} (see also \cite[Section~7.1]{Hen81}), applied with exponent $\beta=2\mathfrak h$, constant coefficient $g\equiv c$ and $a=f$, gives
\[
u(t)\le f(t)+\int_0^t\sum_{j\ge1}\frac{(c\,\Gamma(2\mathfrak h))^j}{\Gamma(2\mathfrak hj)}(t-r)^{2\mathfrak hj-1}f(r)\dd r=f(t)+\int_0^tr^{\mathfrak h}_c(t-r)f(r)\dd r\qquad(t\in[0,R]).
\]
If $f\le F$ on $[0,R]$, then $\int_0^tr^{\mathfrak h}_c(t-r)f(r)\dd r\le F\int_0^Rr^{\mathfrak h}_c=F\big(\mathsf E^{\mathfrak h}_c(R)-1\big)$, so $u\le F\,\mathsf E^{\mathfrak h}_c(R)$.
\end{proof}

\noindent The tightness of the approximating solutions (Lemma~\ref{lem:close}) and the noise estimates of the Girsanov tube (Lemma~\ref{lem:win1} and Section~\ref{subsec:partB}) need a bound on the increments of the kernels in $L^2$, uniformly along the family. The next lemma gives it for every convex kernel with \eqref{eq:Kbound}.

\begin{lemma}[Kernel increments]\label{lem:kinc}
Let $\tilde k\in C^1((0,\infty))$ be convex and nonincreasing, and let $\tilde k$ satisfy $(\mathrm K_{\mathfrak h,\mathfrak C})$ on $(0,R]$ for some $R\in(0,\infty]$. Then for every finite $\delta\in(0,R]$,
\[
\int_0^{R}\big(\tilde k(u)-\tilde k(u+\delta)\big)^2\dd u\le C_*\,\delta^{2\mathfrak h},\qquad C_*:=\mathfrak C\Big(\frac1{2\mathfrak h}+\frac{4^{\frac32-\mathfrak h}}{2-2\mathfrak h}\Big).
\]
For $k=t^{-\alpha}$ and for the $k_n$ of a sequence with \Pone{} ($\mathfrak h=H$, $\mathfrak C=1$, $R=\infty$), $C_*=\frac1{2H}+\frac{4^{1+\alpha}}{1+2\alpha}$.
\end{lemma}

\begin{proof}
We split the integral at $u=\delta$: near $0$ we use only \eqref{eq:Kbound}, and away from $0$ convexity bounds the increment by $\delta$ times the derivative.

\emph{Step 1 ($u<\delta$).} Here $0\le\tilde k(u)-\tilde k(u+\delta)\le\tilde k(u)\le\mathfrak C^{1/2}u^{\mathfrak h-\frac12}$, so
\[
\int_0^\delta\big(\tilde k(u)-\tilde k(u+\delta)\big)^2\dd u\le\mathfrak C\int_0^\delta u^{2\mathfrak h-1}\dd u=\frac{\mathfrak C\,\delta^{2\mathfrak h}}{2\mathfrak h}.
\]
\emph{Step 2 ($\delta\le u\le R$).} Since $\tilde k$ is convex, $|\tilde k'|$ is nonincreasing. Hence $\tilde k(u)-\tilde k(u+\delta)\le\delta|\tilde k'(u)|$, and $\tilde k(u/2)\ge\tilde k(u/2)-\tilde k(u)\ge\frac u2|\tilde k'(u)|$. Together with $\tilde k(u/2)\le\mathfrak C^{1/2}(u/2)^{\mathfrak h-\frac12}$,
\[
\tilde k(u)-\tilde k(u+\delta)\le\frac{2\delta\,\tilde k(u/2)}u\le2^{\frac32-\mathfrak h}\mathfrak C^{1/2}\delta u^{\mathfrak h-\frac32},\qquad\int_\delta^\infty\big(2^{\frac32-\mathfrak h}\mathfrak C^{1/2}\delta u^{\mathfrak h-\frac32}\big)^2\dd u=\frac{4^{\frac32-\mathfrak h}\mathfrak C}{2-2\mathfrak h}\,\delta^{2\mathfrak h}.
\]
Adding the two steps gives the claim.
\end{proof}

\subsection{A priori moments}

The next lemma bounds the moments of solutions of
\begin{equation}\label{eq:Aeq}
X_t=\gamma(t)+\big(\tilde k*\mathfrak d(X)\big)(t)+\int_0^t\tilde k(t-r)\sigma(X_r)\dd B_r .
\end{equation}
In \eqref{eq:Aeq} the drift $\mathfrak d:\R\to\R$ is continuous, and there are constants $\bar\lambda_{\mathfrak d}\ge0$ and $\lambda^-_{\mathfrak d}\in[0,\bar\lambda_{\mathfrak d}]$ with
\begin{equation}\label{eq:dbound}
|\mathfrak d(x)|\le\bar\lambda_{\mathfrak d}|x|\quad(x\in\R),\qquad\mathfrak d(x)\le\lambda^-_{\mathfrak d}\,x\quad(x\ge0).
\end{equation}
For the linear drift $\mathfrak d(x)=-\lambda x$ one can take $\bar\lambda_{\mathfrak d}=|\lambda|$ and $\lambda^-_{\mathfrak d}=\lambda^-$. For a drift $\mathfrak b$ in the sense of Definition~\ref{def:drift}, $\mathfrak d:=\mathfrak b-\mathfrak b(0)$ on $[0,\infty)$ and $\mathfrak d:=0$ on $(-\infty,0)$ satisfy \eqref{eq:dbound} with $\bar\lambda_{\mathfrak d}=\bar\lambda_{\mathfrak b}$ and $\lambda^-_{\mathfrak d}=\lambda^-_{\mathfrak b}$. Part~(a) gives finiteness for bounded kernels and is used in all martingale arguments of Sections~\ref{sec:markov}--\ref{sec:nonzero}. Part~(b) gives bounds that depend on the kernel only through \eqref{eq:Kbound}, hence are uniform along the family. For deterministic inputs and $\mathfrak d\le0$ on $[0,\infty)$, part~(c) gives bounds that are linear in powers of the input. Part~(d) gives such bounds for every drift with \eqref{eq:dbound}.

\begin{lemma}[A priori moments]\label{lem:apriori}
Let $R>0$, let $\mathfrak d$ satisfy \eqref{eq:dbound}, let $B$ be an $(\cF_t)$-Brownian motion, let $\gamma$ be an $\cF_0$-measurable random element of $C([0,\infty))$ with $\sup_{t\le R}|\gamma(t)|\le\Gamma_R$ a.s.\ for a deterministic constant $\Gamma_R$, let $\tilde k:(0,\infty)\to[0,\infty)$ be measurable with $\int_0^R\tilde k^2<\infty$, and let $X$ be a continuous adapted process that satisfies \eqref{eq:Aeq} a.s.\ for every $t\le R$.
\begin{enumerate}[label=(\alph*)]
\item\label{lem:apriori_a} (Bounded kernels.) Let $\tilde k=\mathrm k$ be nonincreasing and $C^1$ on $[0,\infty)$, and $C:=\mathrm k(0)$. Then for every $q\ge1$ there is a constant $\mathsf M^{\mathfrak d}_q=\mathsf M^{\mathfrak d}_q(\Gamma_R,C,R)$, depending only on $(q,\Gamma_R,C,R,\bar\lambda_{\mathfrak d})$, with $\E\sup_{t\le R}|X_t|^q\le\mathsf M^{\mathfrak d}_q$. For $\mathfrak d(x)=-\lambda x$ we write $\mathsf M^\lambda_q$, and $\mathsf M_q:=\mathsf M^0_q$. If $\gamma$ is deterministic, then $\E X_t=\gamma(t)+\int_0^t\mathrm k(t-r)\E\mathfrak d(X_r)\dd r$ for $t\le R$, and if moreover $\mathfrak d=0$, then $\E X_t^2=\gamma(t)^2+\int_0^t\mathrm k(t-r)^2\E\sigma(X_r)^2\dd r$ for $t\le R$.
\item\label{lem:apriori_b} (Moments uniform in the kernel.) Let $X\ge0$, let $\tilde k$ satisfy $(\mathrm K_{\mathfrak h,\mathfrak C})$ on $(0,R]$, and let $\sup_{t\le R}\E X_t^q<\infty$ for every $q\ge1$. Then for every $q\ge1$,
\[
\sup_{t\le R}\E X_t^q\le\mathsf M^*_q,
\]
where $\mathsf M^*_q=\mathsf M^*_q(\Gamma_R,R)$ depends only on $(q,\mathfrak h,\mathfrak C,\Gamma_R,R,\lambda^-_{\mathfrak d})$. In particular, it does not depend on $\bar\lambda_{\mathfrak d}$. Moreover $\E(1+X_t^2)^p\le\mathsf M^\circ_p:=2^{p-1}(1+\mathsf M^*_{2p})$ for $p\ge1$ and $t\le R$.
\item\label{lem:apriori_c} (Deterministic inputs.) Let $X$ and $\tilde k$ be as in (b), let $\mathfrak d\le0$ on $[0,\infty)$ (that is, $\lambda^-_{\mathfrak d}=0$), and let $\gamma$ be deterministic. Then $\E X_t\le\gamma(t)$ for $t\le R$, and $u_j(t):=\E X_t^j$ satisfies, on $[0,R]$,
\[
u_2\le f_2+r^{\mathfrak h}_{\mathfrak C}*f_2,\quad f_2:=\gamma^2+\tilde k^2*\gamma;\qquad u_4\le f_4+r^{\mathfrak h}_{c'_4}*f_4,\quad f_4:=8\gamma^4+8\mathsf c_4^4\mathsf Q_R\,\tilde k^2*u_2,
\]
with $c'_4:=8\mathsf c_4^4\mathsf Q_R\mathfrak C$. Since $r^{\mathfrak h}_c\ge0$, both bounds remain true with $f_2$, $f_4$ replaced by larger functions.

\item\label{lem:apriori_d} (Deterministic inputs, growth.) Let $X$ and $\tilde k$ be as in (b), and let $\gamma\ge0$ be deterministic. Then, on $[0,R]$, $u_1\le\bar\gamma:=\gamma+r^{\mathfrak h}_{c_1}*\gamma$ with $c_1:=\lambda^-_{\mathfrak d}\mathfrak K_R$, and
\[
u_2\le f_2+r^{\mathfrak h}_{c_2}*f_2,\quad f_2:=4\gamma^2+2\tilde k^2*\bar\gamma;\qquad u_4\le f_4+r^{\mathfrak h}_{c''_4}*f_4,\quad f_4:=27\gamma^4+27\mathsf c_4^4\mathsf Q_R\,\tilde k^2*u_2,
\]
with $c_2:=2\mathfrak C+4(\lambda^-_{\mathfrak d})^2\mathsf K_R\mathfrak K_R$ and $c''_4:=27(\mathsf c_4^4\mathsf Q_R\mathfrak C+(\lambda^-_{\mathfrak d})^4\mathsf K_R^3\mathfrak K_R)$.

\end{enumerate}
\end{lemma}

\begin{proof}
\emph{(a), Step 1 (pathwise bound).}\phantomsection\label{lem:apriori_proof_step_1} Put $N_t:=\int_0^t\sigma(X_u)\dd B_u$. For fixed $t$, It\^o's product rule \cite{RY} for $u\mapsto\mathrm k(t-u)N_u$ gives $\int_0^t\mathrm k(t-u)\dd N_u=C N_t+\int_0^t\mathrm k'(t-u)N_u\dd u$ a.s. Both sides are continuous in $t$, so this holds for all $t$ a.s. Since $\int_0^t|\mathrm k'|=C-\mathrm k(t)\le C$, \eqref{eq:Aeq} and \eqref{eq:dbound} give $|X_t|\le\Gamma_R+2C\sup_{u\le t}|N_u|+\bar\lambda_{\mathfrak d}C\int_0^t|X_u|\dd u$, and Gr\"onwall's lemma, applied pathwise, gives
\begin{equation}\label{eq:pathbound}
|X_t|\le\big(\Gamma_R+2C\sup_{u\le t}|N_u|\big)e^{\bar\lambda_{\mathfrak d}CR}\qquad\text{for all }t\le R,\ \text{a.s.}
\end{equation}
\emph{(a), Step 2 (localisation).}\phantomsection\label{lem:apriori_proof_step_2} Fix $p\ge1$. Let $\tau_m:=\inf\{t:|X_t|\ge m\}$ and $\psi_m(t):=\E\sup_{u\le t\wedge\tau_m}|N_u|^{2p}$, which is finite by BDG since $\langle N\rangle_{t\wedge\tau_m}\le(1+m^2)t$ by \eqref{eq:sigma}. On $\{u\le\tau_m\}$, \eqref{eq:pathbound} gives $|X_u|^{2p}\le2^{2p-1}e^{2p\bar\lambda_{\mathfrak d}CR}(\Gamma_R^{2p}+(2C)^{2p}\sup_{v\le u\wedge\tau_m}|N_v|^{2p})$. By BDG, H\"older's inequality, \eqref{eq:sigma} and $(1+x^2)^p\le2^{p-1}(1+|x|^{2p})$,
\[
\psi_m(t)\le\mathsf c_{2p}^{2p}\,t^{p-1}\,\E\int_0^{t\wedge\tau_m}(1+X_u^2)^p\dd u\le\mathsf c_{2p}^{2p}R^{p-1}2^{p-1}\int_0^t\Big(1+2^{2p-1}e^{2p\bar\lambda_{\mathfrak d}CR}\big(\Gamma_R^{2p}+(2C)^{2p}\psi_m(u)\big)\Big)\dd u\qquad(t\le R).
\]
So $\psi_m(t)\le A+B\int_0^t\psi_m$ for $t\le R$, with $A,B$ independent of $m$ and depending only on $(p,\Gamma_R,C,R,\bar\lambda_{\mathfrak d})$, and Gr\"onwall's lemma gives $\psi_m(R)\le Ae^{BR}$. Since $\tau_m\uparrow\infty$, monotone convergence gives $\E\sup_{u\le R}|N_u|^{2p}\le Ae^{BR}$, and \eqref{eq:pathbound} gives the moment bound with $\mathsf M^{\mathfrak d}_{2p}:=2^{2p-1}e^{2p\bar\lambda_{\mathfrak d}CR}(\Gamma_R^{2p}+(2C)^{2p}Ae^{BR})$. For $q\in[1,2)$ we use Lyapunov's inequality with $p=1$.

\emph{(a), Step 3 (means).}\phantomsection\label{lem:apriori_proof_step_3} By Step~2 and \eqref{eq:sigma}, $\E\int_0^t\mathrm k(t-u)^2\sigma(X_u)^2\dd u<\infty$, so $s\mapsto\int_0^s\mathrm k(t-u)\sigma(X_u)\dd B_u$, $s\le t$, is an $L^2$-martingale. Its value at $s=t$ has mean $0$ and second moment $\int_0^t\mathrm k(t-r)^2\E\sigma(X_r)^2\dd r$ (It\^o's isometry). The formula for $\E X_t$ follows by Fubini's theorem ($\E|\mathfrak d(X_r)|\le\bar\lambda_{\mathfrak d}\E|X_r|$), and for $\mathfrak d=0$ so does the formula for $\E X_t^2$.

\emph{(b).}\phantomsection\label{lem:apriori_proof_b} Put $Y_t:=\int_0^t\tilde k(t-r)\sigma(X_r)\dd B_r$. Since $X\ge0$, \eqref{eq:dbound} gives $\tilde k*\mathfrak d(X)\le\lambda^-_{\mathfrak d}(\tilde k*X)$, and \eqref{eq:Aeq} gives
\begin{equation}\label{eq:Aupper}
0\le X_t\le\gamma(t)+\lambda^-_{\mathfrak d}(\tilde k*X)(t)+Y_t\le\Gamma_R+\lambda^-_{\mathfrak d}(\tilde k*X)(t)+|Y_t|\qquad(t\le R).
\end{equation}
Fix $p\ge1$. By BDG for the martingale $s\mapsto\int_0^s\tilde k(t-r)\sigma(X_r)\dd B_r$, $s\le t$, \eqref{eq:jensen} with $\varrho=\tilde k(t-r)^2\dd r$ (mass $\le\mathsf Q_R$), \eqref{eq:sigma}, \eqref{eq:Kbound} and $(1+x^2)^p\le2^{p-1}(1+x^{2p})$,
\[
\E|Y_t|^{2p}\le\mathsf c_{2p}^{2p}\mathsf Q_R^{p-1}\int_0^t\tilde k(t-r)^2\E(1+X_r^2)^p\dd r\le\mathsf c_{2p}^{2p}\mathsf Q_R^{p-1}2^{p-1}\Big(\mathsf Q_R+\mathfrak C\int_0^t(t-r)^{2\mathfrak h-1}\E X_r^{2p}\dd r\Big).
\]
By \eqref{eq:jensen} with $\varrho=\tilde k(t-r)\dd r$ (mass $\le\mathsf K_R$) and $\tilde k(t-r)\le\mathfrak K_R(t-r)^{2\mathfrak h-1}$, $\E(\tilde k*X)(t)^{2p}\le\mathsf K_R^{2p-1}\mathfrak K_R\int_0^t(t-r)^{2\mathfrak h-1}\E X_r^{2p}\dd r$. So $u(t):=\E X_t^{2p}\le3^{2p-1}(\Gamma_R^{2p}+(\lambda^-_{\mathfrak d})^{2p}\E(\tilde k*X)(t)^{2p}+\E|Y_t|^{2p})$ satisfies $u(t)\le\mathsf a_p+\mathsf b_p\int_0^t(t-r)^{2\mathfrak h-1}u(r)\dd r$ on $[0,R]$, with $\mathsf a_p:=3^{2p-1}(\Gamma_R^{2p}+\mathsf c_{2p}^{2p}2^{p-1}\mathsf Q_R^p)$ and $\mathsf b_p:=3^{2p-1}\big(2^{p-1}\mathsf c_{2p}^{2p}\mathsf Q_R^{p-1}\mathfrak C+(\lambda^-_{\mathfrak d})^{2p}\mathsf K_R^{2p-1}\mathfrak K_R\big)$. By hypothesis $u$ is bounded on $[0,R]$, and it is measurable by Fubini's theorem. Lemma~\ref{lem:VG} gives $\sup_{t\le R}\E X_t^{2p}\le\mathsf a_p\mathsf E^{\mathfrak h}_{\mathsf b_p}(R)$. For $q\ge1$ and $p:=\max(q/2,1)$, Lyapunov's inequality gives $\E X_t^q\le\max(1,\E X_t^{2p})$, which gives (b) with $\mathsf M^*_q:=\max(1,\mathsf a_p\mathsf E^{\mathfrak h}_{\mathsf b_p}(R))$. The bound on $\E(1+X_t^2)^p$ follows from $(1+x^2)^p\le2^{p-1}(1+x^{2p})$.

\emph{(c).}\phantomsection\label{lem:apriori_proof_c} By (b), $\E\int_0^t\tilde k(t-r)^2\sigma(X_r)^2\dd r\le\mathsf Q_R\mathsf M^\circ_1$, so $Y_t$ is the value at $s=t$ of an $L^2$-martingale: $\E Y_t=0$ and $\E Y_t^2=\int_0^t\tilde k(t-r)^2\E\sigma(X_r)^2\dd r$. Hence $\E X_t=\gamma(t)+\E(\tilde k*\mathfrak d(X))(t)\le\gamma(t)$, since $\mathfrak d(X)\le0$. By \eqref{eq:Aupper}, with $\lambda^-_{\mathfrak d}=0$, $X_t^2\le(\gamma(t)+Y_t)^2$, so, with $\sigma(x)^2\le x+x^2$ for $x\ge0$ and $\E X_r\le\gamma(r)$,
\[
u_2(t)\le\gamma(t)^2+\int_0^t\tilde k(t-r)^2\big(u_1(r)+u_2(r)\big)\dd r\le f_2(t)+\mathfrak C\int_0^t(t-r)^{2\mathfrak h-1}u_2(r)\dd r .
\]
$u_2$ is bounded on $[0,R]$ by (b), and $f_2\le\Gamma_R^2+\mathsf Q_R\Gamma_R$, so Lemma~\ref{lem:VG} with $c=\mathfrak C$ gives $u_2\le f_2+r^{\mathfrak h}_{\mathfrak C}*f_2$. Next, by \eqref{eq:Aupper}, $X_t^4\le(\gamma(t)+Y_t)^4\le8\gamma(t)^4+8Y_t^4$. BDG at $s=t$, \eqref{eq:jensen} for $\varrho=\tilde k(t-r)^2\dd r$, and $\sigma(x)^4\le x^2+x^4$ for $x\ge0$ give $\E Y_t^4\le\mathsf c_4^4\mathsf Q_R\int_0^t\tilde k(t-r)^2(u_2(r)+u_4(r))\dd r$, so
\[
u_4(t)\le f_4(t)+c'_4\int_0^t(t-r)^{2\mathfrak h-1}u_4(r)\dd r ,
\]
and Lemma~\ref{lem:VG} with $c=c'_4$ gives $u_4\le f_4+r^{\mathfrak h}_{c'_4}*f_4$.

\emph{(d).}\phantomsection\label{lem:apriori_proof_d} The functions $u_1,u_2,u_4$ are bounded on $[0,R]$ by (b). Put $\mathcal D:=\tilde k*X\ge0$, so that $0\le X\le\gamma+\lambda^-_{\mathfrak d}\mathcal D+Y$ by \eqref{eq:Aupper}. As in (c), $\E Y_t=0$ and $\E Y_t^2=\int_0^t\tilde k(t-r)^2\E\sigma(X_r)^2\dd r$. Taking expectations, $u_1\le\gamma+\lambda^-_{\mathfrak d}\tilde k*u_1\le\gamma+c_1\int_0^t(t-r)^{2\mathfrak h-1}u_1(r)\dd r$, and Lemma~\ref{lem:VG} gives $u_1\le\bar\gamma$. Next, since the upper bound is nonnegative, $X_t^2\le4\gamma(t)^2+4(\lambda^-_{\mathfrak d})^2\mathcal D_t^2+2Y_t^2$. By \eqref{eq:jensen} with $\varrho=\tilde k(t-r)\dd r$, $\E\mathcal D_t^2\le\mathsf K_R\mathfrak K_R\int_0^t(t-r)^{2\mathfrak h-1}u_2(r)\dd r$, and $\sigma(x)^2\le x+x^2$ gives $\E Y_t^2\le(\tilde k^2*\bar\gamma)(t)+\mathfrak C\int_0^t(t-r)^{2\mathfrak h-1}u_2(r)\dd r$. Hence $u_2\le f_2+c_2\int_0^t(t-r)^{2\mathfrak h-1}u_2(r)\dd r$. Since $f_2$ is bounded on $[0,R]$, Lemma~\ref{lem:VG} gives the bound on $u_2$. Finally, $X_t^4\le27(\gamma(t)^4+(\lambda^-_{\mathfrak d})^4\mathcal D_t^4+Y_t^4)$, $\E\mathcal D_t^4\le\mathsf K_R^3\mathfrak K_R\int_0^t(t-r)^{2\mathfrak h-1}u_4(r)\dd r$ by \eqref{eq:jensen}, and $\E Y_t^4\le\mathsf c_4^4\mathsf Q_R\int_0^t\tilde k(t-r)^2(u_2(r)+u_4(r))\dd r$ as in (c). Hence $u_4\le f_4+c''_4\int_0^t(t-r)^{2\mathfrak h-1}u_4(r)\dd r$, and Lemma~\ref{lem:VG} gives the bound on $u_4$.

\end{proof}

\subsection{Closedness}

The next lemma is a limit theorem for finitely many Volterra equations on one Brownian motion whose kernels $k_n$ increase to $k$ and whose inputs are random, $\cF_0$-measurable, and uniformly close to deterministic limits. With one equation it gives existence of solutions. With two equations it gives two solutions on one Brownian motion. A drift $\mathfrak d$ with \eqref{eq:dbound} is included.

\begin{lemma}[Closedness]\label{lem:close}

Let $\mathfrak h\in(0,\frac12)$. Let $k\in C^1((0,\infty))$ be nonincreasing, and for every $R>0$ let $k$ satisfy $(\mathrm K_{\mathfrak h,\mathfrak C_R})$ on $(0,R]$ for a constant $\mathfrak C_R$. Let $k_n\in C^1([0,\infty))$ be convex and nonincreasing, with $0\le k_n\le k$ on $(0,\infty)$ and $\int_0^R(k-k_n)^2\to0$ for every $R$. Let $\mathfrak d$ satisfy \eqref{eq:dbound}, $J\in\N$, and let $g^1,\dots,g^J:[0,\infty)\to[0,\infty)$ be continuous. For each $n$ let $(\Omega^n,\mathcal A^n,(\cF^n_t),\PP^n)$ be a filtered space with an $(\cF^n_t)$-Brownian motion $B^n$, $\cF^n_0$-measurable random elements $\gamma^1_n,\dots,\gamma^J_n$ of $C([0,\infty))$, and continuous adapted processes $X^{n,1},\dots,X^{n,J}\ge0$ with
\[
X^{n,j}_t=\gamma^j_n(t)+\big(k_n*\mathfrak d(X^{n,j})\big)(t)+\int_0^tk_n(t-r)\sigma(X^{n,j}_r)\dd B^n_r\qquad(j\le J)
\]
a.s.\ for every $t$. Assume that for every $R>0$, $\rho_n(R):=\operatorname{ess\,sup}_\omega\sup_{t\le R}\sum_{j\le J}|\gamma^j_n(t)-g^j(t)|$ is finite for large $n$ and tends to $0$. Put $\Gamma_R:=1+\max_{j\le J}\max_{[0,R]}g^j$. Then:
\begin{enumerate}[label=(\alph*)]
\item\label{lem:close_a} for every $R>0$ there is $n_R$ such that $\sup_{t\le R}\E(X^{n,j}_t)^q\le\mathsf M^*_q(\Gamma_R,R)$ for $n\ge n_R$, $j\le J$ and $q\ge1$, with $\mathsf M^*_q$ as in Lemma~\ref{lem:apriori}(b) for $(\mathfrak h,\mathfrak C_R)$;
\item\label{lem:close_b} the laws of $(X^{n,1},\dots,X^{n,J},B^n)$ on $C([0,\infty))^{J+1}$ are tight;
\item\label{lem:close_c} every limit point is the law of a tuple $(X^1,\dots,X^J,W)$ on a filtered space on which $W$ is a Brownian motion, and for every $j\le J$: $X^j\ge0$ is continuous and adapted, $\E X^j_t=g^j(t)+\big(k*\E\mathfrak d(X^j)\big)(t)$ (so $\E X^j_t\le g^j(t)$ if $\mathfrak d\le0$ on $[0,\infty)$, and $\E X^j_t=g^j(t)-\lambda(k*\E X^j)(t)$ if $\mathfrak d(x)=-\lambda x$), $\sup_{t\le R}\E(X^j_t)^q\le\mathsf M^*_q(\Gamma_R,R)$ for all $R$ and $q$, and
\[
X^j_t=g^j(t)+\big(k*\mathfrak d(X^j)\big)(t)+\int_0^tk(t-r)\sigma(X^j_r)\dd W_r\qquad\text{a.s., for every }t.
\]
\end{enumerate}
For $k=t^{-\alpha}$ and a sequence $(k_n)$ with \Pone, the hypotheses on the kernels hold with $\mathfrak h=H$ and $\mathfrak C_R=1$ (Remark~\ref{rem:family}).

\end{lemma}

\begin{proof}
All steps except Step~3 concern one equation at a time. We fix $j$ and write $X^n:=X^{n,j}$, $\gamma_n:=\gamma^j_n$ and $g:=g^j$.

\emph{Step 0 (normalisation).}\phantomsection\label{lem:close_proof_step_0} Fix $R\ge1$, and $n_R$ with $\rho_n(R)\le1$ for $n\ge n_R$. Then $|\gamma_n|\le\Gamma_R$ on $[0,R]$ a.s.\ for $n\ge n_R$. Tightness on $C([0,\infty))$ is tightness of the restrictions to every $[0,R]$, and finitely many $n$ do not matter, so below $n\ge n_R$ and $t\le R$. Set $N^n:=\int_0^\cdot\sigma(X^n)\dd B^n$, $Y^n:=k_n*(\sigma(X^n)\dd B^n)$ and $\mathcal D^n:=k_n*\mathfrak d(X^n)$, so that $X^n=\gamma_n+\mathcal D^n+Y^n$.

\emph{Step 1 ((a)).}\phantomsection\label{lem:close_proof_step_1} Since $k_n$ is nonincreasing and $C^1$ on $[0,\infty)$, Lemma~\ref{lem:apriori}(a) gives $\E\sup_{t\le R}(X^n_t)^q<\infty$ for each $n$ and $q$. Since $k_n\le k$, $k_n$ satisfies $(\mathrm K_{\mathfrak h,\mathfrak C_R})$ on $(0,R]$, and Lemma~\ref{lem:apriori}(b) gives (a). In particular $\E(1+(X^n_t)^2)^p\le\mathsf M^\circ_p$ for $p\ge1$.

\emph{Step 2 (increments; (b)).}\phantomsection\label{lem:close_proof_step_2} For $0\le s<t\le R$ with $\delta:=t-s\le1$,
\[
Y^n_t-Y^n_s=\int_s^tk_n(t-r)\sigma(X^n_r)\dd B^n_r+\int_0^s\big(k_n(t-r)-k_n(s-r)\big)\sigma(X^n_r)\dd B^n_r .
\]
The first term involves $\int_0^\delta k_n^2\le\mathfrak C_R\delta^{2\mathfrak h}/(2\mathfrak h)$. For the second, Lemma~\ref{lem:kinc} for $k_n$ on $(0,R]$ with $u=s-r$ gives $\int_0^s(k_n(u+\delta)-k_n(u))^2\dd u\le C_*\delta^{2\mathfrak h}$, with $C_*$ for $(\mathfrak h,\mathfrak C_R)$. Let $p\ge1$. Apply BDG to each term, then \eqref{eq:jensen} with $\varrho$ $=k_n(t-r)^2\dd r$ on $[s,t]$ for the first and with $\varrho$ $=(k_n(t-r)-k_n(s-r))^2\dd r$ on $[0,s]$ for the second, \eqref{eq:sigma} and Step~1:
\[
\E|Y^n_t-Y^n_s|^{2p}\le\mathsf A_p\delta^{2\mathfrak hp},\qquad\mathsf A_p:=2^{2p-1}\mathsf c_{2p}^{2p}\mathsf M^\circ_p\big((\mathfrak C_R/(2\mathfrak h))^p+C_*^p\big).
\]
Likewise, BDG and \eqref{eq:jensen} with $\varrho$ $=\dd r$ on $[s,t]$ give $\E|N^n_t-N^n_s|^{2p}\le\mathsf c_{2p}^{2p}\mathsf M^\circ_p\delta^p$. For the drift term,
\[
\mathcal D^n_t-\mathcal D^n_s=\int_0^s\big(k_n(t-v)-k_n(s-v)\big)\mathfrak d(X^n_v)\dd v+\int_s^tk_n(t-v)\mathfrak d(X^n_v)\dd v ,
\]
and the total mass of the weights is at most $\int_0^s(k_n(u)-k_n(u+\delta))\dd u+\int_0^\delta k_n\le2K(\delta)$, where $K(\delta):=\int_0^\delta k\le\mathfrak C_R^{1/2}\delta^{\mathfrak h+\frac12}/(\mathfrak h+\tfrac12)$. Indeed, the first integral equals $K_n(s)-K_n(s+\delta)+K_n(\delta)\le K_n(\delta)\le K(\delta)$. Minkowski's integral inequality and $|\mathfrak d(X^n)|\le\bar\lambda_{\mathfrak d}X^n$ give $\E|\mathcal D^n_t-\mathcal D^n_s|^{2p}\le(2K(\delta))^{2p}\bar\lambda_{\mathfrak d}^{2p}\mathsf M^*_{2p}$.
Let $p_*$ be the smallest power of two with $p_*\ge2$ and $2\mathfrak hp_*>1$. For $|t-s|>1$ split $[s,t]$ into at most $R$ intervals of length $\le1$ and use Minkowski's inequality (this multiplies the constants by $R^{2p_*}$). We now use Kolmogorov's tightness criterion \cite{RY}: if continuous processes $Z^n$ on $[0,R]$ satisfy $Z^n_0=0$ and $\E|Z^n_t-Z^n_s|^{a}\le A|t-s|^{1+b}$ for some $a,b,A>0$ independent of $n$, their laws are tight in $C([0,R])$. It applies to $(Y^n)$, $(N^n)$ and $(\mathcal D^n)$ with $a=2p_*$ and $1+b=2\mathfrak hp_*$, resp.\ $1+b=p_*$, resp.\ $1+b=(2\mathfrak h+1)p_*$. The inputs $\gamma_n$ converge to $g$ uniformly on $[0,R]$, a.s., so their laws are tight, and the $B^n$ have the Wiener law. Since $X^n=\gamma_n+\mathcal D^n+Y^n$, the laws of
\[
Z^n:=\big((X^{n,j},N^{n,j},\mathcal D^{n,j})_{j\le J},B^n\big)
\]
are tight on $C([0,\infty))^{3J+1}$, with $N^{n,j}$ and $\mathcal D^{n,j}$ defined as $N^n$ and $\mathcal D^n$ for $X^{n,j}$. This proves (b). For later use we note the following: for $u,v\le R$ with $|u-v|\le1$,
\begin{equation}\label{eq:incr}
\E|X^n_u-X^n_v|^2\le3\big(2\rho_n(R)+\omega_g(|u-v|)\big)^2+3\mathsf A_1|u-v|^{2\mathfrak h}+12\bar\lambda_{\mathfrak d}^2K(|u-v|)^2\mathsf M^*_2,
\end{equation}
where $\omega_g$ is the modulus of continuity of $g$ on $[0,R]$, since $|\gamma_n(u)-\gamma_n(v)|\le2\rho_n(R)+\omega_g(|u-v|)$.

\emph{Step 3 (the limit noise is Brownian for the joint filtration).}\phantomsection\label{lem:close_proof_step_3} Let $\bar\varrho$ be a limit point of the laws of $Z^n$ along a subsequence $n'$ (every limit point of the laws of $(X^{n,1},\dots,X^{n,J},B^n)$ is a marginal of such a $\bar\varrho$), and let $((X^j,M^j,\mathcal D^j)_{j\le J},W)$ be the coordinate process on $C([0,\infty))^{3J+1}$ under $\bar\varrho$. Fix $t$, $f_1$ bounded continuous on $C([0,t])^{3J+1}$ and $f_2$ bounded continuous on $C([0,\infty))$. In the prelimit, $Z^n|_{[0,t]}$ is $\cF^n_t$-measurable and $B^n_{t+\cdot}-B^n_t$ is independent of $\cF^n_t$ with the Wiener law, so
\[
\E\big[f_1\big(Z^n|_{[0,t]}\big)f_2(B^n_{t+\cdot}-B^n_t)\big]=\E\big[f_1\big(Z^n|_{[0,t]}\big)\big]\,\E f_2(\beta),
\]
$\beta$ a Wiener process. Restriction and shift are continuous, so the identity passes to $\bar\varrho$. By the monotone class theorem, $W_{t+\cdot}-W_t$ is independent of the $\sigma$-field $\cF^0_t$ generated by all coordinates up to time $t$, with the Wiener law. Applying this at $t+\epsilon$ and letting $\epsilon\downarrow0$ gives independence of $\cF^0_{t+}$ (null sets do not matter). So $W$ is a Brownian motion for the usual augmentation $(\cG_t)$ of $(\cF^0_t)$, and all coordinates are continuous and $(\cG_t)$-adapted. $X^j\ge0$ by the portmanteau theorem. For $c>0$, $\E[(X^j_r)^q\wedge c]=\lim_{n'}\E[(X^{n',j}_r)^q\wedge c]\le\mathsf M^*_q(\Gamma_R,R)$, so $\E(X^j_r)^q\le\mathsf M^*_q(\Gamma_R,R)$ for $r\le R$.

\emph{Step 4 (the limit of $N^n$ is the It\^o integral).}\phantomsection\label{lem:close_proof_step_4} Fix $j$ and write $(X,M,\mathcal D):=(X^j,M^j,\mathcal D^j)$. Fix $t\le R$, $t_i:=it/\mathsf N$, $\lfloor r\rfloor_{\mathsf N}:=t_i$ on $[t_i,t_{i+1})$, and $S_{\mathsf N}(x,w):=\sum_{i<\mathsf N}\sigma(x_{t_i})(w_{t_{i+1}}-w_{t_i})$, a continuous function. By It\^o's isometry, \eqref{eq:sigma}, Jensen's inequality ($\xi\le1$) and \eqref{eq:incr} (for $t/\mathsf N\le1$),
\[
\E\big(N^n_t-S_{\mathsf N}(X^n,B^n)\big)^2=\E\int_0^t\big(\sigma(X^n_r)-\sigma(X^n_{\lfloor r\rfloor_{\mathsf N}})\big)^2\dd r\le t\,\mathsf i_n(t/\mathsf N)^\xi,
\]
where $\mathsf i_n(\delta)$ is the right side of \eqref{eq:incr} at $|u-v|=\delta$. For $c>0$, $z\mapsto z^2\wedge c$ is bounded and continuous, so along $n'$, $\E_{\bar\varrho}[(M_t-S_{\mathsf N}(X,W))^2\wedge c]\le \mathsf r_{\mathsf N}:=t\,\mathsf i_\infty(t/\mathsf N)^\xi$, where $\mathsf i_\infty$ is $\mathsf i_n$ with $\rho_n(R)$ replaced by $0$. Letting $c\uparrow\infty$, $\E_{\bar\varrho}(M_t-S_{\mathsf N}(X,W))^2\le \mathsf r_{\mathsf N}\to0$. On the other hand, $X$ is continuous and $(\cG_t)$-adapted and $W$ is a $(\cG_t)$-Brownian motion (Step~3), so by the convergence of left Riemann sums used in Step~6 of the proof of Lemma~\ref{lem:meas} \cite{RY}, $S_{\mathsf N}(X,W)\to\int_0^t\sigma(X_r)\dd W_r$ in probability. Hence $M_t=\int_0^t\sigma(X_r)\dd W_r$ a.s.\ for every $t$, and by continuity $M=\int\sigma(X)\dd W$ up to indistinguishability. The process $M$ is a continuous $(\cG_t)$-local martingale with $\langle M\rangle=\int\sigma(X)^2\dd r$.

\emph{Step 5 (kernel truncation and identification).}\phantomsection\label{lem:close_proof_step_5} \emph{The drift term.} The map $x\mapsto(k*\mathfrak d(x))(t)$ is continuous on $C([0,\infty))$, since $\mathfrak d$ is uniformly continuous on compacts, and $\E|\mathcal D^n_t-(k*\mathfrak d(X^n))(t)|\le\bar\lambda_{\mathfrak d}\mathsf M^*_1\int_0^R(k-k_n)\le\bar\lambda_{\mathfrak d}\mathsf M^*_1\big(R\int_0^R(k-k_n)^2\big)^{1/2}\to0$. Since $(\mathcal D^n_t,(k*\mathfrak d(X^n))(t))$ is a continuous function of $Z^n$, $\E_{\bar\varrho}[|\mathcal D_t-(k*\mathfrak d(X))(t)|\wedge1]=\lim_{n'}\E[|\mathcal D^{n'}_t-(k*\mathfrak d(X^{n'}))(t)|\wedge1]=0$, that is, $\mathcal D_t=(k*\mathfrak d(X))(t)$ a.s.

\emph{The stochastic term.} Fix $t\le R$ and $\delta\in(0,1]$, and put $k_\delta:=k(\cdot+\delta)\in C^1([0,\infty))$, and $0\le k-k_\delta\le k$. Put $\mathcal V_{\delta,t}(m):=k(\delta)m_t+\int_0^tk'(t-r+\delta)m_r\dd r$. Since $k'$ is integrable on $[\delta,t+\delta]$, $\mathcal V_{\delta,t}$ is continuous on $C([0,\infty))$. For every continuous semimartingale $m$ with $m_0=0$, It\^o's product rule applied to $r\mapsto k_\delta(t-r)m_r$ on $[0,t]$ gives $k_\delta(0)m_t=\int_0^tk_\delta(t-r)\dd m_r-\int_0^tk_\delta'(t-r)m_r\dd r$, that is,
\begin{equation}\label{eq:close-ibp}
\mathcal V_{\delta,t}(m)=\int_0^tk_\delta(t-r)\dd m_r ;
\end{equation}
we use this for $m=N^n$ and $m=M$.

\emph{Prelimit:} by \eqref{eq:close-ibp},
\[
X^n_t-\gamma_n(t)-\mathcal D^n_t-\mathcal V_{\delta,t}(N^n)=\int_0^t(k_n-k_\delta)(t-r)\sigma(X^n_r)\dd B^n_r=:\mathfrak r^n_\delta(t),
\]
and by It\^o's isometry, \eqref{eq:sigma}, Step~1 and $|k_n-k_\delta|\le(k-k_n)+(k-k_\delta)$,
\[
\E\mathfrak r^n_\delta(t)^2\le\mathsf M^\circ_1\int_0^R(k_n-k_\delta)^2\le2\mathsf M^\circ_1\Big(\int_0^R(k-k_n)^2+\mathsf v_R(\delta)\Big),\qquad\mathsf v_R(\delta):=\int_0^R(k-k_\delta)^2 .
\]
The first integral tends to $0$ as $n\to\infty$ by hypothesis, and $\mathsf v_R(\delta)\to0$ as $\delta\downarrow0$ by dominated convergence, since $k$ is continuous and $k^2$ is integrable on $(0,R]$.

\emph{Limit:} $|X^n_t-g(t)-\mathcal D^n_t-\mathcal V_{\delta,t}(N^n)|\le|\mathfrak r^n_\delta(t)|+\rho_n(R)$, so, truncating as in Step~4,
\[
\E_{\bar\varrho}\big(X_t-g(t)-\mathcal D_t-\mathcal V_{\delta,t}(M)\big)^2\le\limsup_{n'}\big(2\E\mathfrak r^{n'}_\delta(t)^2+2\rho_{n'}(R)^2\big)\le4\mathsf M^\circ_1\mathsf v_R(\delta).
\]
In the limit, by Step~4 and $\E\sigma(X_r)^2\le1+\E X_r^2\le\mathsf M^\circ_1$ (Step~3), $\int_0^tk(t-r)\sigma(X_r)\dd W_r$ exists as an $L^2$ integral, and by \eqref{eq:close-ibp} and It\^o's isometry $\E(\mathcal V_{\delta,t}(M)-\int_0^tk(t-r)\sigma(X_r)\dd W_r)^2\le\mathsf M^\circ_1\mathsf v_R(\delta)$. With $\mathcal D_t=(k*\mathfrak d(X))(t)$, $\E(X_t-g(t)-(k*\mathfrak d(X))(t)-\int_0^tk(t-r)\sigma(X_r)\dd W_r)^2\le10\mathsf M^\circ_1\mathsf v_R(\delta)$ for every $\delta\in(0,1]$. Letting $\delta\downarrow0$ proves the equation in (c). Its stochastic integral is an $L^2$ integral with mean $0$, so taking expectations and using Fubini's theorem gives the formula for $\E X^j_t$.
\end{proof}

\section{\texorpdfstring{Convergence of the Poisson-immigration solutions}{Convergence of the Poisson-immigration solutions}}\label{app:conv}

This appendix proves Propositions~\ref{prop:jointclose} and~\ref{prop:H5}. The inputs of the Poisson-immigration solutions converge to $bK$ uniformly on compacts in probability (Lemma~\ref{lem:shot}). The closedness Lemma~\ref{lem:close} with two equations then gives the joint convergence, and Lemma~\ref{lem:apriori}(c) gives the moment bounds.

The convergence of $V^n$ needs the random inputs to converge uniformly on compacts. The next lemma proves this by an integration by parts against the compensated counting process.

\begin{lemma}[Shot-noise inputs]\label{lem:shot}
For every $R>0$,
\[
\E\sup_{t\le R}\big|g^{\Pi_n}_n(t)-b\,(K_n*\iota_n)(t)\big|^2\le8C_n^2\big(4b\varepsilon_nR+b^2w_n^2\big),\qquad\sup_{t\le R}\big(|K_n-K|+|K_n*\iota_n-K|\big)\to0 .
\]
Moreover $\E g^{\Pi_n}_n(t)=b\,(K_n*\iota_n)(t)\le b\,K(t)$. Hence, under \eqref{eq:coupling}, $\sup_{t\le R}|g^{\Pi_n}_n-bK|\to0$ in probability. The same holds for $\Pi'_n$.
\end{lemma}

\begin{proof}
\emph{Step 1 (centring).}\phantomsection\label{lem:shot_proof_step_1} $\E\vartheta^{\Pi_n}_n(v)=b\int_0^\infty\iota_n(v-s)\dd s=b\bar\iota_n(v)$, and $k_n*(b\bar\iota_n)=b\,K_n*\iota_n$. By Fubini's theorem, $\E g^{\Pi_n}_n=b\,K_n*\iota_n$, and $K_n*\iota_n\le K$ because $K_n\le K$ is nondecreasing and $\iota_n$ is a probability density. We set $\hat Z_n(r):=\int_0^r(\vartheta^{\Pi_n}_n-b\bar\iota_n)=\varepsilon_n\sum_{s\in\Pi_n}\bar\iota_n(r-s)-b\int_0^r\bar\iota_n$. $\hat Z_n$ is absolutely continuous with $\hat Z_n(0)=0$.

\emph{Step 2 (integration by parts).}\phantomsection\label{lem:shot_proof_step_2} $k_n$ is $C^1$ and nonincreasing with $\int_0^t|k_n'|\le C_n$, so
\[
g^{\Pi_n}_n(t)-b(K_n*\iota_n)(t)=\int_0^tk_n(t-r)\dd\hat Z_n(r)=C_n\hat Z_n(t)+\int_0^tk_n'(t-r)\hat Z_n(r)\dd r ,
\]
whose modulus is at most $2C_n\sup_{r\le t}|\hat Z_n(r)|$.

\emph{Step 3 (comparison with the compensated process).}\phantomsection\label{lem:shot_proof_step_3} We set $\tilde\Pi_n(v):=\varepsilon_n\Pi_n[0,v]-bv$, a martingale with $\E\tilde\Pi_n(R)^2=b\varepsilon_nR$. Each $\bar\iota_n(r-s)\in[0,1]$ equals $1$ for $s\le r-w_n$ and $0$ for $s\ge r$, and $(r-w_n)^+\le\int_0^r\bar\iota_n\le r$. In addition $\Pi_n(\{0\})=0$ a.s. So $\tilde\Pi_n((r-w_n)^+)-bw_n\le\hat Z_n(r)\le\tilde\Pi_n(r)+bw_n$, and $\sup_{r\le R}|\hat Z_n|\le\sup_{v\le R}|\tilde\Pi_n(v)|+bw_n$. Doob's inequality gives $\E\sup_{v\le R}\tilde\Pi_n(v)^2\le4b\varepsilon_nR$.
The first claim now follows with Step~2 and $(x+y)^2\le2x^2+2y^2$.

\emph{Step 4 (deterministic part).}\phantomsection\label{lem:shot_proof_step_4} For $r\ge0$, $|(K_n*\iota_n)(r)-K_n(r)|\le\sup_{v\le w_n}\int_{(r-v)^+}^rk_n(s)\dd s\le\int_0^{w_n}k(s)\dd s=\frac{w_n^{1-\alpha}}{1-\alpha}$. The $K_n$ are nondecreasing and converge pointwise to the continuous $K$ (dominated convergence, \Pone{}). The convergence is uniform on $[0,R]$: given $\kappa'>0$, choose a grid $0=p_0<\dots<p_m=R$ with $K(p_{i+1})-K(p_i)\le\kappa'$. For $t\in[p_i,p_{i+1}]$ monotonicity gives $|K_n(t)-K(t)|\le\max_j|K_n(p_j)-K(p_j)|+\kappa'$. With $w_n\to0$ this gives the second claim. The last claim follows from Chebyshev's inequality and \eqref{eq:coupling}.
\end{proof}

\begin{proof}[Proof of Proposition~\ref{prop:jointclose}]
Lemma~\ref{lem:close} needs inputs close to $bK$ uniformly in $\omega$, but the shot-noise input is close only in probability. On an $\cF_0$-event of small probability we replace the Poisson-immigration solutions by the solution with the mean input. This changes the law of the triple by at most the probability of the events.

\emph{Step 1 (a diagonal truncation event).}\phantomsection\label{prop:H3_proof_step_1} For $j\ge1$ let $P_n(j):=\PP(\sup_{t\le j}|g^{\Pi_n}_n(t)-bK(t)|>1/j)$. Lemma~\ref{lem:shot} yields that $P_n(j)\to0$ as $n\to\infty$ for each $j$. Choose $N'_1<N'_2<\cdots$ with $P_n(j)\le1/j$ for $n\ge N'_j$, and for $n\ge N'_1$ let $j(n):=\max\{j\le n:N'_j\le n\}$. Then $j(n)\to\infty$ and $P_n(j(n))\le1/j(n)$. Put $R'_n:=j(n)$, $\rho'_n:=1/j(n)$ and
\[
\Omega_n:=\Big\{\sup_{t\le R'_n}\big|g^{\Pi_n}_n(t)-bK(t)\big|\le\rho'_n\Big\}\in\sigma(\Pi_n)\subset\cF_0,\qquad\PP(\Omega_n^c)\le\rho'_n\to0 .
\]
Define $\Omega'_n$ in the same way with $\Pi'_n$, which has the same probability.
\emph{Step 2 (the modified solutions).}\phantomsection\label{prop:H3_proof_step_2} Let $\bar X^n$ be the solution of Proposition~\ref{prop:wp}(a) for $k_n$ and $\vartheta=b\bar\iota_n$, whose input is $b(K_n*\iota_n)$, which is $(\cF_t)$-adapted and nonnegative. We set $\tilde V^n:=V^n\one_{\Omega_n}+\bar X^n\one_{\Omega_n^c}$ and $\gamma_n:=g^{\Pi_n}_n\one_{\Omega_n}+b(K_n*\iota_n)\one_{\Omega_n^c}$, an $\cF_0$-measurable random element of $C([0,\infty))$, $\gamma_n\ge0$. Define $\tilde V'^n$, $\gamma'_n$ in the same way with $\Pi'_n$, $\Omega'_n$. For bounded $\cF_0$-measurable $Z$ and progressive $\phi$ with $\int_0^t\phi^2<\infty$ a.s., $Z\int_0^t\phi\dd B=\int_0^tZ\phi\dd B$. With Remark~\ref{rem:versions} and the equation of $\bar X^n$,
\[
\tilde V^n_t=\gamma_n(t)+\int_0^tk_n(t-r)\sigma(\tilde V^n_r)\dd B_r,\qquad\tilde V'^n_t=\gamma'_n(t)+\int_0^tk_n(t-r)\sigma(\tilde V'^n_r)\dd B_r\qquad\text{a.s.}
\]
\emph{Step 3 (Lemma~\ref{lem:close}).}\phantomsection\label{prop:H3_proof_step_3} Fix $R$. For $n$ with $R'_n\ge R$, $\sup_{t\le R}(|\gamma_n-bK|+|\gamma'_n-bK|)\le2\max(\rho'_n,\rho^K_n(R))$ with $\rho^K_n(R):=\sup_{t\le R}|b(K_n*\iota_n)-bK|\to0$ (Lemma~\ref{lem:shot}). So Lemma~\ref{lem:close} applies to $(\tilde V^n,\tilde V'^n,B,\gamma_n,\gamma'_n)$ with $J=2$, $\lambda=0$ and $g^1=g^2=bK$: the laws of $(\tilde V^n,\tilde V'^n,B)$ are tight with limit points as in Lemma~\ref{lem:close}(c).

\emph{Step 4 (back to $V^n$).}\phantomsection\label{prop:H3_proof_step_4} $(V^n,V'^n,B)=(\tilde V^n,\tilde V'^n,B)$ on $\Omega_n\cap\Omega'_n$, so $|\E f(V^n,V'^n,B)-\E f(\tilde V^n,\tilde V'^n,B)|\le2\|f\|_\infty(\PP(\Omega_n^c)+\PP(\Omega_n'^c))\to0$ for bounded measurable $f$. Hence the two sequences of laws are tight together and have the same limit points.
\end{proof}

\begin{proof}[Proof of Proposition~\ref{prop:H5}]
Conditionally on $\Pi_n$, the input is a fixed bounded function. For such an input Lemma~\ref{lem:apriori}(c) bounds the second and fourth moments by quantities that are linear in powers of the input. Averaging over $\Pi_n$ then needs only pointwise moments of the shot noise. Recall $Q_T=\int_0^Tk(u)^2\dd u$.

\emph{Step 1 (fixed input).}\phantomsection\label{prop:H5_proof_step_1} Let $\mu\in\cN$, $\gamma:=g^\mu_n$ (bounded on $[0,T]$ by $\varepsilon_nC_n\mu[0,T]<\infty$) and $X:=F_n(B,\mu)\ge0$. By Proposition~\ref{prop:wp}(a), $\E X_t=\gamma(t)$ and the moments $u_j(t):=\E X_t^j$ are bounded on $[0,T]$. Lemma~\ref{lem:apriori}(c), with $\tilde k=k_n$, $\mathfrak h=H$, $\mathfrak C=1$, $\lambda=0$ and $R=T$ (so $\mathsf Q_T=Q_T$), and $k_n\le k$ give
\[
u_2\le f_2+r_1*f_2,\quad f_2:=\gamma^2+k^2*\gamma;\qquad u_4\le f_4+r_{c_4'}*f_4,\quad f_4:=8\gamma^4+c_4'k^2*u_2,\qquad c_4':=8\mathsf c_4^4Q_T .
\]

\emph{Step 2 (shot-noise moments).}\phantomsection\label{prop:H5_proof_step_2} Fix $t\le T$. Since $p_n=0$ on $(-\infty,0]$, only immigrants born before $t$ contribute to the input at time $t$:
\[
g^{\Pi_n}_n(t)=\int_{[0,\infty)}\varepsilon_np_n(t-s)\,\Pi_n(\dd s)=\sum_{s\in\Pi_n,\,s<t}\varepsilon_np_n(t-s),\qquad0\le\varepsilon_np_n(t-s)\le\varepsilon_nC_n\le\bar e .
\]
By the cumulant formula for Poisson integrals \cite{LP17}, applied to the integrand $s\mapsto\varepsilon_np_n(t-s)$ and the intensity $\frac b{\varepsilon_n}\dd s$, the $m$-th cumulant of $g^{\Pi_n}_n(t)$ is
\[
\frac b{\varepsilon_n}\int_0^t\big(\varepsilon_np_n(t-s)\big)^m\dd s\le\frac b{\varepsilon_n}\,\bar e^{m-1}\int_0^t\varepsilon_np_n(t-s)\dd s=b\bar e^{m-1}\int_0^tp_n(u)\dd u\le b\bar e^{m-1}K(T),
\]
since $\int_0^tp_n(u)\dd u=(K_n*\iota_n)(t)\le K(T)$. A moment of order $m\le4$ is a sum over the set partitions of $\{1,\dots,m\}$ (at most $15$) of products of cumulants. Hence, $\E g^{\Pi_n}_n(t)^m\le\mathsf M'_m:=15\max(1,bK(T))^m\max(1,\bar e)^m$ for $m\le4$, uniformly in $n$ and $t\le T$.

\emph{Step 3 (average).}\phantomsection\label{prop:H5_proof_step_3} By Lemma~\ref{lem:meas}(b), $\E(V^n_r)^j=\int\E F_n(B,\mu)_r^j\,\PP_{\Pi_n}(\dd\mu)$. By Tonelli's theorem, Step~1 and Step~2, for $r\le T$, $\E(V^n_r)^2\le F_2\mathsf E_1(T)=:\mathsf M''_2$ with $F_2:=\mathsf M'_2+Q_T\mathsf M'_1\ge\int f_2\dd\PP_{\Pi_n}$. Then $\int f_4\dd\PP_{\Pi_n}\le F_4:=8\mathsf M'_4+c_4'Q_T\mathsf M''_2$, and $\E(V^n_T)^4\le F_4\mathsf E_{c_4'}(T)$. The mean is $\int g^\mu_n(T)\PP_{\Pi_n}(\dd\mu)=b(K_n*\iota_n)(T)\le bK(T)$ by Lemma~\ref{lem:shot}. \emph{Order $b$.} Let $b\le1$. In Step~2 every product of cumulants contains at least one cumulant, and a product of $r$ cumulants of total order $m$ is at most $(bK(T))^r\bar e^{m-r}\le b\,K(T)\max(1,K(T))^{m-1}\max(1,\bar e)^m$. Hence $\E g^{\Pi_n}_n(t)^m\le b\,\mathsf M'^{\natural}_m$ for $m\le4$ and $t\le T$, with $\mathsf M'^{\natural}_m:=15K(T)\max(1,K(T))^{m-1}\max(1,\bar e)^m$. Using these bounds in place of $\mathsf M'_m$ in the bound $\int f_2\dd\PP_{\Pi_n}\le\mathsf M'_2+Q_T\mathsf M'_1$ above gives $\E(V^n_T)^2\le\mathsf M^\natural_2b$ with $\mathsf M^\natural_2:=(\mathsf M'^{\natural}_2+Q_T\mathsf M'^{\natural}_1)\mathsf E_1(T)$. The last claim follows from Step~1 with $\mu=\Pi_n+\delta_s$, whose input is $g^{\Pi_n}_n+\varepsilon_np_n(\cdot-s)\le g^{\Pi_n}_n+\bar e$, averaged with Lemma~\ref{lem:meas}(b).
\end{proof}

\bibliographystyle{amsalpha}
\bibliography{paper_xi_npu_base}

@article{AJE19,
  title={Multifactor approximation of rough volatility models},
  author={Abi Jaber, Eduardo and El Euch, Omar},
  journal={SIAM journal on financial mathematics},
  volume={10},
  number={2},
  pages={309--349},
  year={2019},
  publisher={SIAM}
}

@article{BDZ16,
  author  = {Bramson, Maury and Ding, Jian and Zeitouni, Ofer},
  title   = {Convergence in law of the maximum of nonlattice branching random walk},
  journal = {Ann. Inst. Henri Poincar\'e Probab. Stat.},
  volume  = {52},
  number  = {4},
  pages   = {1897--1924},
  year    = {2016},
  doi     = {10.1214/15-AIHP703}
}

@article{BMP10,
  author  = {Burdzy, K. and Mueller, C. and Perkins, E. A.},
  title   = {Nonuniqueness for nonnegative solutions of parabolic stochastic partial differential equations},
  journal = {Illinois J. Math.},
  volume  = {54},
  number  = {4},
  year    = {2010},
  pages   = {1481--1507}
}

@article{CC98,
  author  = {Carmona, P. and Coutin, L.},
  title   = {Fractional {B}rownian motion and the {M}arkov property},
  journal = {Electron. Commun. Probab.},
  volume  = {3},
  year    = {1998},
  pages   = {95--107}
}

@misc{CIR,
  author = {Huber, Florian},
  title  = {Pathwise non-uniqueness of the rough {CIR} and the rough {H}eston model},
  year   = {2026},
  note   = {Preprint, arXiv:2612.01310}
}

@misc{Neu26,
  author = {Neuman, Eyal},
  title  = {Pathwise nonuniqueness in the rough {H}eston model},
  year   = {2026},
  note   = {Preprint, arXiv:2612.02277; formal proof in Lean~4, \url{https://github.com/eyaln13/rough-heston-lean}}
}

@article{Chen15,
  author  = {Chen, Y.-T.},
  title   = {Pathwise nonuniqueness for the {SPDE}s of some super-{B}rownian motions with immigration},
  journal = {Ann. Probab.},
  volume  = {43},
  year    = {2015},
  number  = {6},
  pages   = {3359--3467}
}

@book{GLS,
  author    = {Gripenberg, G. and Londen, S.-O. and Staffans, O.},
  title     = {Volterra Integral and Functional Equations},
  publisher = {Cambridge Univ. Press},
  year      = {1990}
}

@article{GRR,
  author  = {Garsia, A. M. and Rodemich, E. and Rumsey, Jr., H.},
  title   = {A real variable lemma and the continuity of paths of some {G}aussian processes},
  journal = {Indiana Univ. Math. J.},
  volume  = {20},
  year    = {1970/71},
  pages   = {565--578}
}

@article{Gir,
  author  = {Girsanov, I. V.},
  title   = {An example of non-uniqueness of the solution of the stochastic equation of {K}. {I}t{\^o}},
  journal = {Theory Probab. Appl.},
  volume  = {7},
  year    = {1962},
  pages   = {325--331}
}

@article{HMP10,
  author  = {Hu, Xiaoyu and Miller, Jason and Peres, Yuval},
  title   = {Thick points of the {G}aussian free field},
  journal = {Ann. Probab.},
  volume  = {38},
  number  = {2},
  pages   = {896--926},
  year    = {2010},
  doi     = {10.1214/09-AOP498}
}

@book{IW,
  author    = {Ikeda, N. and Watanabe, S.},
  title     = {Stochastic Differential Equations and Diffusion Processes},
  edition   = {2nd},
  publisher = {North-Holland/Kodansha},
  year      = {1989}
}

@article{Kur,
  author  = {Kurtz, T. G.},
  title   = {Weak and strong solutions of general stochastic models},
  journal = {Electron. Commun. Probab.},
  volume  = {19},
  year    = {2014}
}

@article{Kur07,
  author  = {Kurtz, T. G.},
  title   = {The {Y}amada--{W}atanabe--{E}ngelbert theorem for general stochastic equations and inequalities},
  journal = {Electron. J. Probab.},
  volume  = {12},
  number  = {33},
  pages   = {951--965},
  year    = {2007}
}

@article{LP11,
  author  = {Last, G. and Penrose, M. D.},
  title   = {Poisson process {F}ock space representation, chaos expansion and covariance inequalities},
  journal = {Probab. Theory Relat. Fields},
  volume  = {150},
  year    = {2011},
  pages   = {663--690}
}

@book{LP17,
  author    = {Last, G. and Penrose, M.},
  title     = {Lectures on the {P}oisson Process},
  volume={7},
  year={2018},
  publisher={Cambridge University Press}
}

@article{MMP14,
  author  = {Mueller, C. and Mytnik, L. and Perkins, E.},
  title   = {Nonuniqueness for a parabolic {SPDE} with $\frac34-\varepsilon$-{H}{\"o}lder diffusion coefficients},
  journal = {Ann. Probab.},
  volume  = {42},
  year    = {2014},
  pages   = {2032--2112}
}

@article{MP11,
  author  = {Mytnik, L. and Perkins, E.},
  title   = {Pathwise uniqueness for stochastic heat equations with {H}{\"o}lder continuous coefficients: the white noise case},
  journal = {Probab. Theory Relat. Fields},
  volume  = {149},
  year    = {2011},
  pages   = {1--96}
}

@misc{MS,
  author  = {Mytnik, L. and Salisbury, T. S.},
  title   = {Uniqueness for {V}olterra-type stochastic integral equations},
  year    = {2015},
  note    = {arXiv:1502.05513}
}

@book{Oks03,
  author    = {{\O}ksendal, B.},
  title     = {Stochastic Differential Equations},
  edition   = {6th},
  publisher = {Springer},
  address   = {Berlin},
  year      = {2003}
}

@article{PS,
  author  = {Pr{\"o}mel, D. J. and Scheffels, D.},
  title   = {Pathwise uniqueness for singular stochastic {V}olterra equations with {H}{\"o}lder coefficients},
  journal = {Stoch. PDE: Anal. Comp.},
  volume={13},
  number={1},
  pages={308--366},
  year={2025},
  publisher={Springer}
}

@article{PZ32,
  author  = {Paley, R. E. A. C. and Zygmund, A.},
  title   = {A note on analytic functions in the unit circle},
  journal = {Proc. Cambridge Philos. Soc.},
  volume  = {28},
  number  = {3},
  pages   = {266--272},
  year    = {1932}
}

@book{RY,
  author    = {Revuz, D. and Yor, M.},
  title     = {Continuous Martingales and {B}rownian Motion},
  edition   = {3rd},
  publisher = {Springer},
  address   = {Berlin},
  year      = {1999}
}

@book{SSV10,
  author    = {Schilling, R. L. and Song, R. and Vondra{\v{c}}ek, Z.},
  title     = {Bernstein Functions. {T}heory and Applications},
  series    = {De Gruyter Studies in Mathematics},
  volume    = {37},
  publisher = {De Gruyter},
  address   = {Berlin},
  year      = {2010}
}

@book{SV,
  author    = {Stroock, D. W. and Varadhan, S. R. S.},
  title     = {Multidimensional Diffusion Processes},
  publisher = {Springer},
  address   = {Berlin},
  year      = {1979}
}

@article{Ver,
  author  = {Veraar, M.},
  title   = {The stochastic {F}ubini theorem revisited},
  journal = {Stochastics},
  volume={84},
  number={4},
  pages={543--551},
  year={2012},
  publisher={Taylor \& Francis}
}

@article{YW,
  author  = {Yamada, T. and Watanabe, S.},
  title   = {On the uniqueness of solutions of stochastic differential equations},
  journal = {J. Math. Kyoto Univ.},
  volume  = {11},
  year    = {1971},
  pages   = {155--167}
}

@article{YGD07,
  author  = {Ye, Haiping and Gao, Jianming and Ding, Yongsheng},
  title   = {A generalized {G}ronwall inequality and its application to a fractional differential equation},
  journal = {J. Math. Anal. Appl.},
  volume  = {328},
  number  = {2},
  pages   = {1075--1081},
  year    = {2007},
  doi     = {10.1016/j.jmaa.2006.05.061}
}

@book{Hen81,
  author    = {Henry, Daniel},
  title     = {Geometric Theory of Semilinear Parabolic Equations},
  series    = {Lecture Notes in Mathematics},
  volume    = {840},
  publisher = {Springer},
  address   = {Berlin},
  year      = {1981}
}

@misc{XZ26,
  author = {Xiong, Jie and Zheng, Jiayu},
  title  = {Pathwise nonuniqueness for fractional {V}olterra equations in the subcritical regime},
  year   = {2026},
  note   = {Preprint, arXiv:2612.05782}
}

\end{document}